\documentclass[12pt,a4paper]{article}
\usepackage[T1]{fontenc}
\usepackage[utf8]{inputenc}
\usepackage{lmodern}
\usepackage{needspace}
\usepackage{amsmath,amssymb,amsthm}
\usepackage[a4paper,textwidth=158mm,textheight=243mm,centering]{geometry}
\usepackage[unicode,colorlinks,linkcolor=black,citecolor=black,urlcolor=black,bookmarksnumbered,linktoc=all]{hyperref}
\hypersetup{bookmarksdepth=2,pdftitle={Products with scalar source in graded GK-theory},pdfauthor={Bernhard Burgstaller},pdfsubject={Fourier parameters and products over graded Frechet algebras}}

\newcommand{\TheoremItalics}{1}
\newcommand{\ExampleDefinitionRemarkItalics}{0}

\ifnum\TheoremItalics=1\relax
  \theoremstyle{plain}
\else
  \theoremstyle{definition}
\fi
\newtheorem{satz}{Theorem}[section]
\newtheorem{lemma}[satz]{Lemma}
\newtheorem{korollar}[satz]{Corollary}
\newtheorem{prop}[satz]{Proposition}

\ifnum\ExampleDefinitionRemarkItalics=1\relax
  \theoremstyle{plain}
\else
  \theoremstyle{definition}
\fi
\newtheorem{beispiel}[satz]{Example}
\newtheorem{definition}[satz]{Definition}

\ifnum\ExampleDefinitionRemarkItalics=1\relax
  \newtheoremstyle{italicremark}
    {.5\topsep}{.5\topsep}{\itshape}{}{\itshape}{.}{.5em}{}
  \theoremstyle{italicremark}
\else
  \theoremstyle{remark}
\fi
\newtheorem{remark}[satz]{Remark}

\newcommand{\C}{\mathbb C}
\newcommand{\R}{\mathbb R}
\newcommand{\Z}{\mathbb Z}
\newcommand{\GK}{\mathrm{GK}}
\newcommand{\InGroup}{\qquad\quad\textnormal{in}\quad}
\newcommand{\PP}{\mathcal P}
\newcommand{\Sc}{\mathcal S}
\newcommand{\otpi}{\mathbin{\widehat\otimes_{\pi}}}
\newcommand{\im}{\operatorname{im}}
\newcommand{\diag}{\operatorname{diag}}
\newcommand{\id}{\mathrm{id}}
\newcommand{\ev}{\operatorname{ev}}
\newcommand{\GKl}{\GK_{\mathrm{lift}}}
\newcommand{\GKe}{\GK_{\mathrm{eff}}}

\numberwithin{equation}{section}
\title{Products with scalar source in graded \(GK\)-theory}
\author{Bernhard Burgstaller\thanks{%
  \hangindent=1.8em
  Departamento de Matematica, Universidade Federal de Santa Catarina,\newline
  CEP 88.040-900 Florianópolis-SC, Brasil.\newline 
  \href{mailto:bernhardburgstaller@yahoo.de}{\nolinkurl{bernhardburgstaller@yahoo.de}\newline 
  \url{http://mathematik.work/bernhardburgstaller/index.html}}}}
\date{21 December 2026}

\begin{document}
\maketitle
\begin{abstract}
Let \(D,B\) be regular graded Fréchet \(m\)-algebras. For every pair of
admitted cycles \(z,y\) we construct a single \emph{scalar cycle} \(m\),
a cycle with trivially graded source \(\C\), such that
\[
 [z]\in\GK(\C,D),\quad [y]\in\GK(D,B),\qquad
             [z][y]=[m]\in\GK(\C,B).
\]
Both input operators may be nonsymmetric. A relative homotopy on the
original functional pair puts a scalar cycle into Fourier form.

For every graded Fréchet \(m\)-algebra \(B\), stable smooth homotopy
classes of Fourier parameters classify the full group \(\GK_\bullet(\C,B)\),
including words through nonregular coefficients. The classification
holds in both the lifted and effective presentations, before and after
imposing the coefficient Dirac relations and scalar completeness.
We also give a scalar cycle for an incoming parameter and a homomorphism
into the auxiliary algebra of a right cycle. The examples compute
winding numbers, unbounded fibre indices, a Hopf family and an order-two class.

\end{abstract}
\begingroup
\small
\setlength{\baselineskip}{13.5pt}
\hypersetup{linkcolor=blue}
\color{blue}
\makeatletter
\renewcommand*\l@section{\@dottedtocline{1}{0pt}{2em}}
\makeatother
\tableofcontents
\endgroup

\section{Introduction}\label{intro}
A word of cycles starting at the scalars has the form
\[
  \C\xrightarrow{[z]}D_0\xrightarrow{[y_1]}D_1
       \longrightarrow\cdots\xrightarrow{[y_n]}B .
\]
We ask for a single cycle representing its product and for a complete invariant
of the resulting class in \(\GK(\C,B)\). The generators in the presentation
of Definition~\ref{gkaxioms} are cycles. Multiplication reads the arrows
from left to right. We give an operator formula for a pair of cycles and
classify the full scalar-source group, including words with nonregular
intermediate algebras.

\subsection{The product and the scalar-source group}
Let \(D,B\) be regular graded Fréchet \(m\)-algebras
(Definition~\ref{regularcoeff}). Given admitted cycles with \([z]\in\GK(\C,D)\) and
\([y]\in\GK(D,B)\), the construction gives their product on a functional \(B\)-pair:
\[
 [z][y]=\Bigl[\bigl(\Pi Z,\lambda I,-\beta_\Omega(q)-\beta_\Omega(h)\mathcal T\bigr)\Bigr]
                 \InGroup\GK(\C,B).
\]
Here \(q,h\) are the two fixed cutoff functions. A Fourier parameter for
\(z\) and a normalization of \(y\) determine \(Z,\beta_\Omega,\mathcal T\)
(Theorem~\ref{parameterbeliebigerrechter}). Both input operators may be
nonsymmetric. Applying the formula again takes the next factor of the word.

For the classification, let \(B\) be any graded Fréchet \(m\)-algebra. Fix
\(X=\ell^1(\mathbb N)\), \(Y=c_0(\mathbb N)\), with the coordinate pairing
and infinitely many matching coordinates of each parity. Put
\(T_X(B)=\bigl(X\otpi Y\bigr)\otpi B\), with total grading \(\gamma\). The
\emph{Fourier parameter group} is
\begin{equation}\label{introst}
 \PP(B)=
 \Bigl\{\eta\in\bigl(1+T_X(B)\bigr)^\times:\ \gamma(\eta)=\eta^{-1}\Bigr\}
                  \big/\simeq_{\rm st}.
\end{equation}
Here \(\eta_0\simeq_{\rm st}\eta_1\) means smooth homotopy through such
invertibles after adding identity blocks. Addition is block sum.
Write \(x_\xi^B\) for the class of the Fourier cycle associated to
\(\xi=[\eta]\). The main result of Section~\ref{fullscalar} is
\begin{equation}\label{intromain}
 \PP(B)\ \xrightarrow[\ \xi\mapsto x_\xi^B\ ]{\ \cong\ }\
 \GK_\bullet(\C,B)\ \xrightarrow[\ \pi_\bullet\ ]{\ \cong\ }\
 \overline{\GK}_\bullet(\C,B),
 \qquad \bullet\in\{\mathrm{lift},\mathrm{eff}\}.
\end{equation}
In the lifted presentation the homotopies have smooth projective defect
lifts. The effective presentation also identifies the admitted endpoints
of represented paths. The bar imposes the coefficient Dirac relations
\eqref{dirstab:d} and scalar completeness \eqref{dirstab:v}.
Theorem~\ref{fullscalar:main} proves uniqueness of the Fourier parameter
class in each of these groups.

\subsection{Relation to split-exact and graded bivariant theories}
In \emph{On the \(K\)-theory in splitexact algebraic \(KK\)-theory},
the scalar-source group in the very special ungraded presentation was
identified with classical \(K\)-theory, in the sense of Phillips for
trivial group action \cite[Theorem~4.3]{ungraded}. Here the source is
still \(\C\), and the coefficients carry a genuine grading. For a cycle
\((M,\rho,F)\) the commutator defect is
\[
                   a\longmapsto F\rho(a)-\rho(\gamma_A a)F .
\]
The two graded matrix corners can contribute with opposite signs.
Sections~\ref{paare} and~\ref{geometrie} compute fibre indices, winding
numbers and an order-two class on the antipodal circle. This continues
the generators-and-relations program for rings and ungraded split-exact
products \cite{rings,priorproduct}. The companion article \cite{middle}
treats the other order of the scalar algebra, \(A\to\C\to B\).

For \(C^*\)-cycles, the algebras \(Y_z,X_z\), their corner maps and the
cycle generator \(\Delta_z\) occur in
\cite[\S\S\,1, 3]{symmetrie}. Section~\ref{scalarrelation} gives the
Fréchet algebras and their topologies. The algebraic corner theorem
\cite{corners} and its Fréchet counterpart
\cite[Theorems~5.1 and~6.2]{frechetcorners} supply inverses used in the
cycle calculation. For example, an even idempotent \(p\in M_n(D)\)
over a regular algebra gives
\[
 j_p(\lambda)=\lambda p,\qquad c_D(d)=e_{11}\otimes d,\qquad
                  \bigl[j_p\bigr][c_D]^{-1}\in\GK(\C,D).
\]
Theorem~\ref{matrixvorbeliebigem} computes its product by compression.
In graded Banach \(K\)-theory Van Daele uses homotopies of graded
invertibles \cite{v68vd}. For graded \(C^*\)-algebras Trout describes
\(KK(\C,B)\) by graded \(*\)-homomorphisms from the reflection-graded
line algebra into the graded stabilization of \(B\) \cite{trout}.

Cuntz's bivariant theories for locally convex algebras use classifying
maps of extensions and stable homotopy under suspension
\cite{cuntzold,cuntzweyl,cmr}. In \(kk^{\rm alg}\), a continuous linear
section gives six-term exact sequences and hence half-exactness
\cite[Theorem~8.5]{cuntzweyl}. Our splitting argument uses a continuous
even algebra section in the cases of Section~\ref{splitcycles}, including
the unitization of every regular coefficient algebra. As in the
\(C^*\)-case, the calculation exhibits a cycle operator for the product
(Section~\ref{cstarcalc}).

\subsection{Counterexamples to claims of Chakraborty, Tang and Yao}
The general Connes--Thom isomorphism of Chakraborty, Tang and Yao
\cite[Theorem~1.2, p.~2, and Theorem~4.1, pp.~9--10]{cty} is false under
the three hypotheses stated there. Take \(A=\C\), \(G=\{1\}\) and the
trivial action of \(\R^n\). Write \(L_n=\mathrm{Cl}_n\widehat\otimes\Sc(\R^n)\).
Corollary~4.11 of \cite[p.~15]{cty} would give \(H(L_n)\cong H(\C)\).
Forgetting the grading by \(U\) or taking the even subalgebra gives
\[
 \begin{aligned}
 H_U(D)&=kk_0\bigl(\C,U(D)\bigr), &
 H_U(L_1)&=0, & H_U(\C)&=\Z,\\
 H_{\rm ev}(D)&=kk_0(\C,D_{\bar 0}), &
 H_{\rm ev}(L_2)&=\Z\oplus\Z, & H_{\rm ev}(\C)&=\Z .
 \end{aligned}
\]
Both functors satisfy the required stability because the smooth
compact operators in \cite[\S\,2.3, p.~7]{cty} are trivially graded
(Proposition~\ref{cty:cor}). Even after forgetting the grading,
dimension two suffices. For \(G=\Z/2\) acting by reflection in a line,
Example~\ref{cty:reflection} gives
\[
           H_U(L_2\rtimes G)=0,\qquad H_U\bigl(\C[G]\bigr)=\Z\oplus\Z .
\]

There are also two problems with the construction of the maps.
The compression \(\alpha=P_+\varphi\) in \cite[\S\,2.2.3, pp.~5--6]{cty}
can fail to be multiplicative on \(M_{1|1}(\C)\). In fact,
\[
   \alpha(E_{12}E_{21})=E_{11}
        \ \ne\ 0=\alpha(E_{12})\alpha(E_{21}).
\]
The conjugated map can fail to preserve degree even for source \(\C\)
(Proposition~\ref{cty:maps}). Both failures occur for the proposed
Bott cycles in dimension two. Independently, for a smooth inner action
on \(M_2(\C)\), the commutator in \cite[Lemma~4.5, p.~11]{cty} lies
outside the smooth crossed product (Proposition~\ref{cty:symbol}).
These examples leave open the separate question of the isomorphism
for graded periodic cyclic homology in \cite[Corollary~4.12]{cty}.

Our construction uses the cycle relation \eqref{kkpresentation} and
the weak scalar relation \eqref{weakscalar} on the Fourier flip and
its normalized pullbacks.

Sections~\ref{normalform}--\ref{einfache} construct single-cycle
representatives. Sections~\ref{classification} and~\ref{symbols} recover
the parameter and compute its symbol. Sections~\ref{direkte}--\ref{schlussP}
give lifting criteria on the original pair and on regular auxiliary
coefficients. Section~\ref{fullscalar} removes the regularity restriction
from the scalar-source classification. Appendix~\ref{ctyapp} gives the
counterexamples in detail.

\subsection{AI Disclosure} 
 
This is joint work with OpenAI ChatGPT Astra 6, 6.2 and 6.3.  
The human author suggested the research topic, proposed  
using the strict topology for the adjoint-able operators with respect to the compact operators,
and helped to generalize results for unital algebras to general algebras by proposing to use 
splitexact sequences and fusing the 
so generated additional elements separately in a word. 
Overall, the manuscript was almost completely and autonomously 
mathematically done by ChatGPT including the text writing.  


\Needspace{7\baselineskip}
\section{Functional cycles and the presentation of graded \texorpdfstring{\(GK\)}{GK}}\label{rahmen}
For graded algebras \(A,D\), the notation \([u]\in\GK(A,D)\) records the source
and target of the arrow associated to an \((A,D)\)-cycle \(u\). We first
specify the functional pair, the two defect maps and the algebras attached
to \(u\). These data and the two families of cycles with source
\(\Sc(\R)\) enter Definition~\ref{gkaxioms}.

\subsection{Coefficient algebras and their functional modules}\label{coefficienttopology}
\begin{definition}[Regular graded Fréchet \(m\)-algebras]\label{regularcoeff}
A complex \emph{Fréchet algebra} \(D\) is a complete Hausdorff locally convex space with a countable
defining family of seminorms and jointly continuous multiplication. In a \emph{Fréchet \(m\)-algebra}
we choose an increasing family \((p_n)_{n\geq1}\) for which
\[
 p_n(ab)\leq p_n(a)p_n(b),\qquad
 d_\nu\longrightarrow d\ \Longleftrightarrow\
 p_n(d_\nu-d)\longrightarrow0\quad\text{for every }n .
\]
A \emph{grading} is a continuous algebra automorphism \(\gamma_D\) with \(\gamma_D^2=I\).
Its eigenspaces for \(+1,-1\) are \(D_{\bar0},D_{\bar1}\).
We call such a graded Fréchet \(m\)-algebra \emph{regular} when
\(D=\operatorname{span}\{ab:a,b\in D\}\) and there is a net \(u_\nu\in D_{\bar0}\) with
\[
 \sup_{d\in C}\bigl(p_n(u_\nu d-d)+p_n(du_\nu-d)\bigr)\longrightarrow0
 \quad(C\subset D\ \text{compact},\ n\geq1).
\]
\end{definition}
These hypotheses allow nonunital algebras and unbounded approximate identities. The finite
product condition implies the surjectivity of \(D\otpi D\to D\) used in \cite{frechetcorners}.

\begin{definition}[Columns and rows over \(D\)]\label{functionalpairs}
A \emph{functional pair} \((M,\Phi)\) over \(D\) consists of a graded right Fréchet
\(D\)-module \(M\) and a chosen graded left \(D\)-module \(\Phi\) of functionals.
A \emph{column} is an element \(x\in M\). A \emph{row} is an element \(\phi\in\Phi\).
The row space has its own Fréchet topology and is contained in
\[
 \operatorname{Hom}^{\mathrm{cont}}_D(M,D)
 =\bigl\{\phi:M\to D\mid \phi\text{ is continuous and linear},\
                         \phi(xd)=\phi(x)d\bigr\}.
\]
We require \(\bigcap_{\phi\in\Phi}\ker\phi=\{0\}\). The column action, the row action
\((d\phi)(x)=d\phi(x)\) and the pairing \((\phi,x)\mapsto\phi(x)\) are jointly continuous.
In particular, for each \(p_n\) on \(D\) there are continuous seminorms \(p\) on \(M\)
and \(q\) on \(\Phi\) such that \(p_n\bigl(\phi(x)\bigr)\leq p(x)q(\phi)\).
The gradings satisfy \(\gamma_M(xd)=\gamma_M(x)\gamma_D(d)\) and
\(\gamma_\Phi(\phi)=\gamma_D\circ\phi\circ\gamma_M\).
\end{definition}
The distinguished coordinate has columns \(D\). For regular \(D\) its rows are
\(\Phi_D=L(D)\) with the topology of \(D\), where \(L_d(x)=dx\). For every
other coefficient object, including auxiliary algebras, take
\[
 \ell:D^+\longrightarrow\operatorname{Hom}^{\rm cont}_D(D,D),\quad
 \ell(d+\alpha1)x=dx+\alpha x,\qquad \Phi_D=\ell\bigl(D^+\bigr)\cong D^+/\ker\ell .
\]
Here \(D^+=D\oplus\C1\) is always the external unitization. The identity
row separates columns in the latter model. Evaluation, the left module
action and composition with \(L_d\) descend continuously from multiplication
and the action of \(D^+\) on \(D\). We use the same rows on the padding coordinate.

\subsection{Compact operators on a functional pair}\label{ranktopology}
Let \((M,\Phi)\) be a functional pair over \(D\) (Definition~\ref{functionalpairs}).
A \emph{pair operator} \(S\in\mathcal L_D(M,\Phi)\), also written
\(\mathcal L_D(M)\), is a continuous right \(D\)-linear map \(M\to M\) for which
\(\phi\mapsto\phi\circ S\) maps \(\Phi\) continuously into itself.
The \emph{rank-one operator} determined by a column \(x\in M\) and a row
\(\phi\in\Phi\) is \(\theta_{x,\phi}(v)=x\phi(v)\). A \emph{finite-rank operator}
is a finite sum of these operators. Each rank factors through a copy
of the coefficient module \(D\) by its row and its column. In an even
rank whose row and column are both odd, the two even factor maps use \(\Pi D\).
The \textit{parity reversal} \(\Pi M\) has \((\Pi M)_{\bar j}=M_{\overline{j+1}}\)
and the same right module action as \(M\).
The \emph{finite-rank operator map} is
\[
 r_{\rm alg}:M\otimes_{\C}\Phi\longrightarrow\mathcal L_D(M,\Phi),
 \qquad \sum_i x_i\otimes\phi_i\longmapsto\sum_i\theta_{x_i,\phi_i}.
\]
Its kernel consists of the finite tensors for which
\(\sum_i x_i\phi_i(v)=0\) for every \(v\in M\).
The completion \(M\otpi\Phi\) is taken over \(\C\) for the \emph{projective seminorms}
\[
 (p\otimes_\pi q)(w)=
 \inf_{w=\sum_i x_i\otimes\phi_i}\sum_i p(x_i)q(\phi_i)
 \qquad(w\in M\otimes_\C\Phi).
\]
Here \(p,q\) run over the continuous seminorms of \(M,\Phi\), respectively.
The \emph{projective algebra of compact operators} \(J_M\) is the
completion of the finite-rank operators in the following \emph{quotient topology}. It is given by
\begin{equation}\label{rank}
 J_M=\bigl(M\otpi\Phi\bigr)/\overline{\ker r_{\rm alg}},\qquad
 \kappa_{p,q}(j)=\inf_{\pi_M(w)=j}(p\otimes_\pi q)(w).
\end{equation}
The closure is taken in the completion and \(\pi_M\) is the quotient map.
Multiplication is given on rank-one operators by
\(\theta_{x,\phi}\theta_{y,\psi}=\theta_{x\phi(y),\psi}\).
The \emph{compact-operator representation} extends the finite-rank operator map as
\[
 \lambda_M:J_M\longrightarrow\mathcal L_D(M,\Phi).
\]
Write
\begin{equation}\label{representedrank}
 K_M=\ker\lambda_M,\qquad
 R_M=J_M/K_M\ \cong\ \lambda_M(J_M)\ \mathrel{\triangleleft}\mathcal L_D(M,\Phi).
\end{equation}
The \emph{represented ideal of compact operators} \(R_M\) has the quotient topology from \(J_M\).
We use \emph{compact operators on a functional pair} in this projective sense.
For a Hilbert space with all vector rows the completion is the trace class
\(\mathcal S_1\) \textup{(Section~\ref{paare})}. In the analytic calculation of
Section~\ref{cstarcalc}, \(\mathbb K_B\) denotes the usual operator-norm
closure of the finite-rank Hilbert-module operators.
In particular \(K_M\) can be nonzero. Pair operators act on either side by
\(S\theta_{x,\phi}=\theta_{Sx,\phi}\) and
\(\theta_{x,\phi}S=\theta_{x,\phi\circ S}\).
For \(k\in K_M\) both products with every rank-one operator vanish. By density,
\begin{equation}\label{annih}
 K_MJ_M=J_MK_M=0 .
\end{equation}
The \emph{strict topology} on pair operators is defined by
\(S\mapsto\kappa_{p,q}(Sj)+\kappa_{p,q}(jS)\) for \(j\in J_M\).
A \emph{projective lift} (or \emph{lift to \(J_M\)}) of a linear operator-valued map \(C:A\to R_M\) is a continuous
linear map \(c:A\to J_M\) such that \(\lambda_M\bigl(c(a)\bigr)=C(a)\) for every \(a\in A\).

On the distinguished coordinate there is a continuous even algebra map
\(\kappa_D:D\to J_D\) with \(\lambda_D\kappa_D(d)=L_d\).
For regular \(D\), multiplication \(\mu:D\otpi D\to D\) induces
\(J_D\simeq D\). Indeed \(dD=0\) implies \(d=0\) by the right approximate
identity. In the quotient by the closed algebraic rank kernel,
\[
 \bigl[(1\otimes R_v)w\bigr]=\bigl[\mu(w)\otimes v\bigr],\qquad R_v(d)=dv .
\]
This follows first on tensors from associativity. For \(v=u_\nu\) the left
side tends to \([w]\) by compact-uniform approximation on the second factor
\cite[Lemma~2.3 and Proposition~2.4]{frechetcorners}. Hence the kernel
is exactly \(\ker\mu\). Surjectivity follows from \(D^2=D\), and the open
mapping theorem gives the topology. With rows \(\ell\bigl(D^+\bigr)\), instead,
\(\kappa_D(d)=[d\otimes\id_D]\) identifies \(J_D\) with
\(D/\{d:dD=0\}\). On each finite tensor \(x\otimes\ell(v)\) the inverse
identification sends the class to \(xv+\{d:dD=0\}\); the two maps are
continuous and inverse by density.
\subsection{Admitted cycles and scalar cycles}\label{admittedcycledef}
An \emph{admitted \((A,D)\)-cycle} \(z=(M,\rho,F)\), with \([z]\in\GK(A,D)\),
consists of a functional \(D\)-pair, an even, strictly continuous algebra
homomorphism \(\rho:A\to\mathcal L_D(M)\) acting jointly continuously on
columns and rows, and an odd pair operator \(F\). Its two defects
\begin{equation}\label{defekte}
 a\longmapsto F\rho(a)-\rho(\gamma_Aa)F,\qquad
 a\longmapsto \bigl(I-F^2\bigr)\rho(a)
\end{equation}
must have continuous linear projective lifts as in
\eqref{rank}--\eqref{representedrank}. Their degrees are one and zero,
respectively. Replacing a lift \(l\) by
\(\bigl(l+(-1)^j\gamma_J l\gamma_A\bigr)/2\) gives one of degree \(j\).
On a fixed pair a \emph{lifted smooth operator homotopy} consists of
cycles \((M,\rho_t,F_t)\) for which the maps
\[
 \begin{aligned}
 M&\longrightarrow C^\infty\bigl([0,1],M\bigr),&
 x&\longmapsto (t\mapsto F_t x),\\
 A\times M&\longrightarrow C^\infty\bigl([0,1],M\bigr),&
 (a,x)&\longmapsto\bigl(t\mapsto\rho_t(a)x\bigr)
 \end{aligned}
\]
are continuous, as are the corresponding maps on rows given by
\(\phi F_t\) and \(\phi\rho_t(a)\). The two defects in \eqref{defekte}
must admit continuous linear lifts from \(A\) to \(C^\infty\bigl([0,1],J_M\bigr)\).
For a Fréchet space \(H\) the \emph{smooth path topology} on
\(C^\infty\bigl([0,1],H\bigr)\) has defining seminorms
\[
            f\longmapsto\sup_{0\le t\le1}p\bigl(f^{(k)}(t)\bigr)
             \qquad(k\ge0,\ p\text{ a continuous seminorm on }H).
\]
Smoothness of the defects alone would allow jumps of the operators.
For example, on \(\C^{1|1}\) let \(P=E_{11}\) and \(F=E_{12}+E_{21}\).
The scalar cycles with data \((P,F)\) and \((I-P,-F)\) have identical
defects since \(F^2=I\) and \([-F,I-P]=[F,P]\). Their active lines
have opposite parities. A jump between them fails the smoothness
condition on columns.

A \emph{degenerate cycle} has both defects identically zero.

\phantomsection\label{scalarcycledef}A \emph{scalar cycle} is an admitted \((\C,D)\)-cycle for the trivial grading on \(\C\).
Writing \(P=\rho(1)\), its representation is determined by this even idempotent.
\[
 z=(M,\rho,F),\qquad \rho(\lambda)=\lambda P,\qquad
 P=\rho(1)=P^2\in\mathcal L_D(M)_{\bar 0},\qquad [z]\in\GK(\C,D).
\]
Thus the two operators that must lift are \(FP-PF\) and \(\bigl(I-F^2\bigr)P\).
On \(PM\) the scalar action is \(\lambda I\).

\noindent A \emph{symmetric cycle} \(z\) with \([z]\in\GK(A,D)\) has an even
pair operator \(p\) satisfying
\begin{equation}\label{cyclesym}
 p^2=I,\qquad p\rho(a)=\rho(a)p\quad(a\in A),\qquad pF=-Fp .
\end{equation}
Thus the two summands given by \((I\pm p)/2\) are graded submodules in their
own right. This is the functional-pair version of the additional even symmetry
in \cite[Definition~2.1]{symmetrie}, where \(p\) is a selfadjoint unitary on
the Hilbert module. The cycle condition \eqref{defekte} applies
equally to nonsymmetric cycles.

\subsection{The algebras and arrows of a padded cycle}\label{scalarrelation}
For any admitted cycle \(u=(M,\rho,F)\) with \([u]\in\GK(A,D)\), set
\[
 N=M\oplus D,\qquad \pi=\rho\oplus0,\qquad F_N=F\oplus0 .
\]
This addition of a distinguished coefficient coordinate is called \emph{padding}.
Let \(R_N=J_N/\ker\lambda_N\) be the represented ideal of compact
operators in \eqref{representedrank}. The \emph{auxiliary algebras of \(u\)} are
\begin{equation}\label{cyclealgebras}
 Y_u=R_N+\pi(A),\qquad X_u=R_N+\pi(A)+\pi(A)F_N .
\end{equation}
They carry the Fréchet quotient topologies of the surjections
\((j,a)\mapsto\lambda_N(j)+\pi(a)\) and
\((j,a,b)\mapsto\lambda_N(j)+\pi(a)+\pi(b)F_N\) from \(J_N\oplus A\)
and \(J_N\oplus A\oplus A\), respectively. The grading on the latter
space sends \((j,a,b)\) to \((\gamma_J j,\gamma_Aa,-\gamma_A b)\).
Modulo \(R_N\) multiplication uses \(F_N\pi(a)=\pi(\gamma_Aa)F_N\) and
\(\pi(a)F_N^2=\pi(a)\). These identities give closure under products.
The following maps are continuous even algebra homomorphisms. For \(j_u\)
a continuous projective lift is \(d\mapsto\diag\bigl(0,\kappa_D(d)\bigr)\).
\[
 \begin{aligned}
 s_u &: A\to Y_u, &s_u(a)&=\pi(a),\\
 j_u &: D\to Y_u, &j_u(d)\bigl(x,d'\bigr)&=\bigl(0,dd'\bigr),\\
 i_u &: Y_u\hookrightarrow X_u, &k_u&=i_u\circ j_u:D\to X_u .
 \end{aligned}
\]
Write \(\tau_u:Y_u\hookrightarrow\mathcal L_D(N)\) for the action on columns.
The triple with enlarged source and its pullback along an even continuous
homomorphism \(a:C\to Y_u\) are
\[
 \delta_u=(N,\tau_u,F_N),\qquad
 a^*\delta_u=(N,\tau_u\circ a,F_N).
\]
In particular \(s_u^*\delta_u\) is the original cycle with its padding.
For general \(a\), the two defects of \(a^*\delta_u\) take values
continuously in \(R_N\). When they lift continuously and linearly to \(J_N\),
this triple is an admitted \((C,D)\)-cycle in the sense of \eqref{defekte}.
The symbol \(\Delta_u=[\delta_u]\in\GK(Y_u,D)\) is used precisely when
\(\delta_u\) itself has both lifts on \(Y_u\). To test this, let
\(V=J_N\oplus A\), \(V_0=\ker(V\to Y_u)\), and let \(c_u,h_u:A\to J_N\)
be the two lifts of \(u\) on the padded pair. Put
\[
 c_0(j,b)=F_Nj-\gamma_J(j)F_N+c_u(b),\qquad
 h_0(j,b)=\bigl(I-F_N^2\bigr)j+h_u(b).
\]
Each restriction to \(V_0\) has values in \(K_N\). Both defects lift on
\(Y_u\) if and only if each restriction extends to a continuous linear
map \(V\to K_N\). Subtracting these extensions makes \(c_0,h_0\) descend.
Conversely, subtract the pullbacks of two lifts on \(Y_u\). Averaging
with the gradings gives the required odd and even lifts. In particular
\(K_N=0\) suffices. A specific pullback may have both lifts already
on its smaller source.

\subsection{Fourier parameters, stable homotopy and the Fourier cycle}\label{fourierdata}
Use the scalar pair \(X=\ell^1(\mathbb N)\), \(Y=c_0(\mathbb N)\) with the
sum norm and supremum norm, respectively. Their pairing is
\(\langle y,x\rangle=\sum_n y_nx_n\). Matching coordinates have the same
parity, with infinitely many coordinates of each parity. Put \(R_X=X\otpi Y\).
For every graded Fréchet \(m\)-algebra \(D\) the parameter algebra is
\(T_X(D)=R_X\otpi D\). For regular \(D\) its free functional pair is
\[
 X_D=X\otpi D,\qquad \Phi_{X_D}=D\otpi Y,\qquad
 (c\otimes y)(x\otimes d)=\langle y,x\rangle\,cd .
\]
For nonregular coefficients the parameter action in
Section~\ref{classification} amplifies the distinguished pair of
Section~\ref{coefficienttopology} or the given cycle pair, using their
chosen rows. All tensor products have the projective topology.
Write \(\Gamma_X\) for the coordinate grading on \(X\).

\begin{definition}[Fourier parameter and stable smooth homotopy]\label{fourierparameter}
A \emph{Fourier parameter over \(D\)} is an invertible element \(\eta\)
of the external unitization \(T_X(D)^+\) satisfying
\begin{equation}\label{param}
 \eta-I\in T_X(D),\qquad \gamma(\eta)=\eta^{-1}.
\end{equation}
Here \(\gamma(I)=I\) and
\(\gamma(S\otimes d)=\Gamma_X S\Gamma_X\otimes\gamma_D(d)\).
We also call \(\eta\) a \textit{symmetric parameter}.

\phantomsection\label{stableparameters}Two parameters are \emph{stably smoothly homotopic}, written \(\eta_0\simeq_{\rm st}\eta_1\), if, for some \(n\ge1\), there is a smooth
path \(u(t)\in I_n+M_n\bigl(T_X(D)\bigr)\) of invertibles satisfying
\[
 \begin{gathered}
  u(0)=\eta_0\oplus I_{n-1},\qquad u(1)=\eta_1\oplus I_{n-1},\\
  \gamma\bigl(u(t)\bigr)=u(t)^{-1}\qquad(0\le t\le1).
 \end{gathered}
\]
Each added block is the identity on a copy of the graded standard module.
The class of \(\eta\) in \(\PP(D)\) is its equivalence class under
\(\simeq_{\rm st}\), with block sum as addition.
\end{definition}

The following construction also works on a functional \(D\)-pair \((M,\Phi)\)
with a \emph{parameter on \(M\)}, an invertible \(w\in I+J_M\)
satisfying \(\gamma(w)=w^{-1}\). The unital extension
\(\lambda_M^+:J_M^+\to\mathcal L_D(M)\) sends \(I\) to \(I_M\).
For \(M=X_D\) over regular \(D\), the coordinate action identifies
\(J_{X_D}\) with \(T_X(D)\). Write \(S=\Sc(\R)\) for the Schwartz algebra
with pointwise product, seminorms
\(f\mapsto\sup_{t\in\R}\bigl(1+|t|\bigr)^r\bigl|f^{(s)}(t)\bigr|\) for \(r,s\ge0\) integral,
and reflection grading \((\gamma_S f)(t)=f(-t)\). On \(L=L^2(\R)\) let \(R\xi(t)=\xi(-t)\) be the grading and \(M_f\)
multiplication by \(f\). The \emph{Fourier projections} \(p_+\) and \(p_-=I-p_+\)
are the orthogonal projections onto positive and negative frequencies.
\[
 L=p_+L\oplus p_-L,\qquad
 \widehat{p_\pm\xi}=\mathbf 1_{\R_\pm}\,\widehat\xi\qquad(\xi\in L).
\]
On \(V_M=L\otpi M\) put
\[
 \alpha(f)=M_f\otimes I,\qquad
 U_w=p_+\otimes\lambda_M^+(w)+p_-\otimes I,\qquad
 \beta_w(f)=U_w\alpha(f)U_w^{-1}.
\]
For the total grading \(\Gamma=R\otimes\gamma_M\), reflection exchanges
\(p_+\) and \(p_-\). Thus
\(\Gamma U_w\Gamma=\Bigl(I\otimes\lambda_M^+\bigl(w^{-1}\bigr)\Bigr)U_w\).
The extra factor commutes with \(U_w\) and with \(\alpha(f)\). Hence
\(\Gamma\beta_w(f)\Gamma=\beta_w(\gamma_S f)\);
multiplicativity follows from conjugation by \(U_w\).
The rows on \(V_M\) are \(\Phi\otpi L'\), where \(L'\) is the continuous
linear dual with its Hilbert dual norm and
\((\phi\otimes\ell)(\xi\otimes x)=\ell(\xi)\phi(x)\).
Direct sums and parity reversals carry the corresponding rows.
For any functional pair \((E,\Phi_E)\), the rows on \(X\otpi E\) are
\(\Phi_E\otpi Y\) with pairing
\((\phi\otimes y)(x\otimes v)=\langle y,x\rangle\phi(v)\).

Fix a smooth odd cutoff \(\chi:\R\to[-1,1]\) equal to the sign function
for \(|t|\geq1\). Its two functions are
\[
 q=\sin(\pi\chi/2),\qquad h=\cos(\pi\chi/2),\qquad q^2+h^2=1 .
\]
The \emph{Fourier cycle} \(\mathcal F_M(w)\) has columns \(V_M\oplus\Pi V_M\),
scalar action \(\lambda\mapsto\lambda I\), and operator
\begin{equation}\label{fourierbeliebigesmodul}
 F_w=\begin{pmatrix}\alpha(q)&\alpha(h)\\
                    \beta_w(h)&-\beta_w(q)\end{pmatrix}.
\end{equation}
For a Fourier parameter \(\eta\) over regular \(D\) its \emph{Fourier class} is
\[
 x_\eta^D=\bigl[\mathcal F_{X_D}(\eta)\bigr]\in\GK(\C,D).
\]
At \(w=I\) the matrix squares to the identity and the scalar cycle is degenerate.

\subsection{The Fourier flip and its normalized pullbacks}\label{fourierflip}
Let \(\eta\) be a Fourier parameter over a regular \(D\)
(Definition~\ref{fourierparameter}) and take \(V=V_{X_D}\).
The \emph{Fourier flip} has source \(S=\Sc(\R)\) and is given by
\begin{equation}\label{fourierflipcycle}
 u_\eta=\left(V\oplus\Pi V,\
    f\longmapsto\diag\bigl(\alpha(f),\beta_\eta(\gamma_S f)\bigr),\
    \begin{pmatrix}0&I\\I&0\end{pmatrix}\right),
 \qquad \bigl[u_\eta\bigr]\in\GK(S,D).
\end{equation}
Its even symmetry is \(\diag(I,-I)\). The scalar functions \(q,h\) also
define the \emph{smooth dual Dirac cycle} on the regular \(S\)-pair
\[
 E_\C=\Bigl[\bigl(S,\lambda I,M_q\bigr)\Bigr]\in\GK(\C,S).
\]
Its scalar commutator vanishes. The square defect is multiplication by
\(h^2\), with rank-one lift \(\theta_{h,L_h}\in J_S\), since \(h\in C_c^\infty(\R)\).

For an admitted \emph{normalized right cycle}
\(y_0=(E_0,\sigma_0,T_0)\), meaning \(T_0^2=I\) and \([y_0]\in\GK(D,B)\),
set \(Z=L\otpi X\otpi E_0\) and put
\[
 \begin{aligned}
 \Theta(b\otimes d)&=b\otimes\sigma_0(d) &&(b\in R_X,\ d\in D),\\
 \Omega&=I+\Theta(\eta-I),&
 \mathcal T&=R\otimes\Gamma_X\otimes T_0 .
 \end{aligned}
\]
On \(Z\), define \(\beta_\Omega(f)=U_\Omega\bigl(M_f\otimes I\bigr)U_\Omega^{-1}\)
with \(U_\Omega=p_+\otimes\Omega+p_-\otimes I\). The
\emph{normalized pullback of the Fourier flip} has, after removal of
degenerate summands, the representative
\begin{equation}\label{fourierpullback}
 c_{\eta,y_0}=\bigl(\Pi Z,\ f\longmapsto\beta_\Omega(\gamma_S f),\
                    -\mathcal T\bigr),\qquad
 \bigl[c_{\eta,y_0}\bigr]\in\GK(S,B).
\end{equation}
On the other Fourier block the representation is \(M_f\otimes I\) and the
operator is \(\mathcal T\). Its graded commutator and its square defect
vanish. The representations on the displayed active blocks extend unitally
to \(S+\C1+\C q\), so they can be evaluated at both \(q\) and \(h\).

\subsection{The cycle presentation of graded \texorpdfstring{\(GK\)}{GK}}\label{gkdefinition}
\begin{definition}[Graded \(GK\)-theory with the weak scalar relation]\label{gkaxioms}
Fix the graded Fréchet \(m\)-algebras and auxiliary objects of the
presentation. The generators from \(A\) to \(D\) are the admitted
\((A,D)\)-cycles of \eqref{defekte}, including their padded models.
For a continuous even algebra homomorphism \(a:C\to Y_u\) the triple
\(a^*\delta_u\) is a generator when its two defects admit continuous
linear projective lifts on \(C\).
An even continuous homomorphism \(f:A\to D\) is represented by its
\emph{homomorphism cycle}
\[
 h_f=\Bigl(D\oplus D,\ a\longmapsto
          \diag\bigl(L_{f(a)},0\bigr),\,0\Bigr),\qquad [f]:=\bigl[h_f\bigr]\in\GK(A,D).
\]
The square defect of \(h_f\) has the lift
\(a\mapsto\diag\Bigl(\kappa_D\bigl(f(a)\bigr),0\Bigr)\) and its commutator is zero.
The group \(\GK(A,B)\) consists of finite
integral sums of composable words in the cycle generators from \(A\)
to \(B\), modulo the relations below. Composition is bilinear and
the product \(xy\) applies \(x\) first.
\[
 \GK(A,D)\times\GK(D,B)\longrightarrow\GK(A,B),\qquad
                    (x,y)\longmapsto xy .
\]

\begin{enumerate}
\item \emph{Cycle invariance and addition.}
Even isomorphisms of functional pairs and admitted smooth cycle homotopies
preserve a cycle class. Direct sum gives addition and a degenerate summand
gives zero. For \(u=(M,\rho,F)\) with \([u]\in\GK(A,D)\), the opposite
cycle \((\Pi M,\rho\circ\gamma_A,-F)\) represents \(-[u]\).

\item \emph{Homomorphism cycles and pullback.}
For composable continuous even algebra homomorphisms \(f,g\) impose
\([f][g]=[g\circ f]\) and \([\id_D]=1_D\). For any admitted cycle
\(v=(M,\rho,F)\) with \([v]\in\GK(C,D)\) and any such
\(f:C'\to C\), impose
\[
 [f][v]=\bigl[(M,\rho\circ f,F)\bigr]\InGroup\GK\bigl(C',D\bigr).
\]
The two lifts precompose with \(f\). If the enlarged cycle
\(\delta_u\) is admitted, this gives the \emph{simple form}
\([a]\Delta_u=[a^*\delta_u]\in\GK(C,D)\). Independently of its enlarged
source, \(s_u^*\delta_u\) is the original admitted cycle with padding.

\item \emph{The \(KK\)-relation.} For each padded cycle \(u\) for which
\(\Delta_u\in\GK(Y_u,D)\) is defined as above, impose
\begin{equation}\label{kkpresentation}
       \Delta_u[j_u][i_u]=[i_u]\InGroup\GK(Y_u,X_u).
\end{equation}

\item \emph{The weak left \(E_\C\)-relation.}
Let \(v=(M,\rho,F)\) be either the Fourier flip \(u_\eta\) in
\eqref{fourierflipcycle} or its normalized pullback \(c_{\eta,y_0}\) in
\eqref{fourierpullback}. Thus \([v]\in\GK(S,H)\), where \(H=D\) or
\(H=B\), respectively. On the active pair impose
\begin{equation}\label{weakscalar}
 E_\C[v]=\Bigl[\bigl(M,\lambda I,\rho(q)+\rho(h)F\bigr)\Bigr]\InGroup\GK(\C,H).
\end{equation}
\end{enumerate}
In the \emph{lifted presentation} \(\GKl\), fixed-pair homotopies are the
lifted smooth operator homotopies of Section~\ref{admittedcycledef}. In the
\emph{effective presentation} \(\GKe\), one also identifies the
two admitted endpoints of a path over \(B_I=C^\infty\bigl([0,1],B\bigr)\) whose
two defects have continuous values in the represented ideal. At
\(t=0,1\) require continuous \emph{even} maps \(u_t:M\to M_t\) and
\(v_t:\Phi\to\Phi_t\). For \(b\in B_I\), \(x\in M\), \(\phi\in\Phi\),
\[
 \begin{gathered}
 u_t(xb)=u_t(x)b(t),\qquad v_t(b\phi)=b(t)v_t(\phi),\\
 (v_t\phi)(u_tx)=\phi(x)(t),\qquad
 \overline{\operatorname{span}}\bigl(u_t(M)B^+\bigr)=M_t .
 \end{gathered}
\]
They intertwine the representations and the operators on columns and
the corresponding precomposition actions on rows. The endpoint pairs
satisfy Definition~\ref{functionalpairs}. We write \(\GK\) for assertions
valid in both presentations.
\end{definition}

Items \textup{(1)--(3)} give the Fréchet version of the cycle presentation
of \cite[\S\,3]{symmetrie}. Item \textup{(4)} is the additional scalar
requirement. For an admitted enlarged cycle, pullback at its original
representation, its distinguished corner and its inclusion gives
\begin{equation}\label{cyclearrows}
 \begin{aligned}
 {}[s_u]\Delta_u&=[u] &&\InGroup\GK(A,D),\\
 [j_u]\Delta_u&=1_D &&\InGroup\GK(D,D),\\
 \Delta_u[k_u]&=[i_u] &&\InGroup\GK(Y_u,X_u).
 \end{aligned}
\end{equation}
At \(j_u\) the active part is the identity cycle on \(D\), and its
complement has zero action. The last equality is \eqref{kkpresentation}.

The two instances of \eqref{weakscalar} can now be read off from their
operators. For the flip the resulting matrix is
\eqref{fourierbeliebigesmodul}. On the normalized pullback
\(\gamma_S q=-q\) and \(\gamma_S h=h\), so
\begin{equation}\label{weakinstances}
 \begin{aligned}
 E_\C\bigl[u_\eta\bigr]&=\bigl[\mathcal F_{X_D}(\eta)\bigr] &&\InGroup\GK(\C,D),\\
 E_\C\bigl[c_{\eta,y_0}\bigr]
   &=\Bigl[\bigl(\Pi Z,\lambda I,-\beta_\Omega(q)-\beta_\Omega(h)\mathcal T\bigr)\Bigr]
       &&\InGroup\GK(\C,B).
 \end{aligned}
\end{equation}
The graded Kasparov presentation adds tensor and Dirac relations at every
coefficient algebra \cite[\S\,4.2]{symmetrie}. The scalar-source product
uses only \eqref{weakscalar}. The following lemma derives its flip case
from those stronger relations with the indicated smooth exterior cycles.
Deriving its normalized-pullback case for every individual Fréchet
continuation from smooth Dirac relations remains open.

\subsection{Scalar recovery from the Dirac relations}\label{diracrecoverysection}
\begin{lemma}[Scalar recovery from the Dirac relations]\label{diracfourier}
Let \(D\) be a regular graded Fréchet \(m\)-algebra and let \(\eta\) be
a Fourier parameter over \(D\) \textup{(Definition~\ref{fourierparameter})}.
For the Fourier flip \(u_\eta\) of \textup{\eqref{fourierflipcycle}} with \(\bigl[u_\eta\bigr]\in\GK(S,D)\), the tensor and
Dirac relations of \cite[\S\,4.2]{symmetrie}, for the smooth scalar exterior cycles constructed below, give
\begin{equation}\label{scalarrecovery}
                E_\C\bigl[u_\eta\bigr]=x_\eta^D \InGroup\GK(\C,D).
\end{equation}
\end{lemma}
\begin{proof}
For a scalar cycle \(z=(M,\lambda I,G)\) with \([z]\in\GK(\C,D)\), the lifted defect algebra of
\eqref{formkohdefekt} has an odd element \(t\) acting as \(G\). Put
\[
 a_0=\cos(\pi t/2)\in J_M,\quad b_0=\sin(\pi t/2),\quad
 w=-e^{-\pi it},\quad K_0=-iR(p_+-p_-).
\]
Here \(p_\pm\) are the Fourier projections and \(R\) is reflection on \(L^2(\R)\).
On \(L^2(\R)\otpi M\) use the multiplication representation. The
two smooth exterior representatives are
\[
 W_\pm(G)=
 \bigl(L^2(\R)\otpi M,\ f\mapsto M_f\otimes I,\
          \pm K_0\otimes a_0+R\otimes b_0\bigr),\qquad \bigl[W_\pm(G)\bigr]\in\GK(S,D).
\] These specify the two exterior
representatives for the two Dirac classes \(d,d^\sharp\in KK\bigl(C_0(\R),\C\bigr)\)
of \cite[\S\,4.1]{symmetrie}. Their square is \(I\) and their
commutator lifts are trace-class Fourier cross terms tensored with
\(a_0\in J_M\). For a selfadjoint contraction \(G\) on a Hilbert module,
the completed cycles represent the usual exterior products by the connection
and positivity tests in \cite[Theorem~412]{lang}. Put
\(K=K_0\otimes a_0+R\otimes b_0\). On the second
summand of the flip \(u(w)\) the even change of coordinates
\(R e^{-\pi it/2}U_w^{-1}=-iK:\Pi V_M\to V_M\), with
\(V_M=L^2(\R)\otpi M\), changes its representation to multiplication.
The new flip matrix has off-diagonal entries \(iK,-iK\). A scalar
change of basis diagonalizes it to \(K,-K\), giving
\[
 \bigl[u(w)\bigr]=\bigl[W_+(G)\bigr]+\bigl[W_-(-G)\bigr] \InGroup\GK(S,D).
\]
By the two branch contractions of \cite[Lemma~4.2]{symmetrie},
\[
 E_\C\bigl[W_+(G)\bigr]=[z],\qquad
 E_\C\bigl[W_-(-G)\bigr]=0 \InGroup\GK(\C,D).
\]
The second contraction is applied to \((M,\lambda I,-G)\) with the
original grading. Hence \(E_\C\bigl[u(w)\bigr]=[z]\in\GK(\C,D)\).
Take \(z=\mathcal F_{X_D}(\eta)\) with \([z]=x_\eta^D\in\GK(\C,D)\). The reverse Fourier
homotopy in Lemma~\ref{reversepar} connects its exponential parameter,
after stabilization, to \(\eta\) on one even coordinate. Substitution
in the flip gives a cycle homotopy, since the Fourier cross terms lift
continuously in trace norm and the identity parameter gives a degenerate
flip. This proves \eqref{scalarrecovery}. The operator and path comparisons
are given in \cite[Theorem~412 and Corollary~413]{lang}.
\end{proof}

\subsection{Splitting cycles and change of coefficients}\label{splitcycles}
Let \(0\to I\xrightarrow{i} C\xrightarrow{q}Q\to0\) be a split
extension with \(I\) a closed graded ideal, with its subspace topology,
and \(s:Q\to C\) a continuous even algebra section. Write
\(\sigma=sq\). For regular \(I\) the splitting cycle and its identities are
\[
 r_s=\left[\left(I\oplus\Pi I,\
 c\mapsto\diag\bigl(L_c,L_{\sigma(\gamma_Cc)}\bigr),\
 \begin{pmatrix}0&I\\I&0\end{pmatrix}\right)\right]\in\GK(C,I).
\]
\begin{equation}\label{splitfromcycles}
 [i]r_s=1_I,\qquad [s]r_s=0,\qquad r_s[i]=1_C-[q][s].
\end{equation}
The first two identities hold for every such extension. For the third
suppose also that \(C\) is regular and \(cI=0\Rightarrow c=0\). To see the
first two, put \(b=c-\sigma(c)\). The commutator has off-diagonal entries
\(-L_{\gamma_I b},L_b\), lifted by the corresponding \(\kappa_I\)'s.
The square defect vanishes. Restricting to \(s(Q)\) gives a degenerate
cycle. On \(I\) the path from the flip to zero obtained by scaling it by
\(t\) has square defect \(\bigl(1-t^2\bigr)\diag(L_b,0)\).

For the third identity pad the flip by an even copy of \(I\). Now
\(J_N=R_N=M_3(I)\), so its enlarged cycle exists. On the corresponding
three \(C\)-coordinates set \(A(c)=\diag\bigl(c,\sigma(\gamma_Cc),0\bigr)\)
and \(W=F_{\rm flip}\oplus0\). Define
\[
 \Lambda\bigl(j+\pi(c)+\pi(b)W\bigr)=i^{(3)}(j)+A(c)+A(b)W\in M_3(C).
\]
A zero relation annihilates \(I^3\), hence each entry vanishes by
faithfulness. Restriction to \(I^3\) likewise checks the products and
grading. The quotient topology gives continuity. The zero operator
with this representation is an admitted cycle over \(C\) since
\(J_{C^3}=M_3(C)\), with the indicated block grading. Its pullback at
the last corner is \([i]\). At \(i_v s_v\), for the splitting cycle \(v\),
it is \(1_C-[\sigma]\), the sign coming from \(\Pi C\) and the twist by
\(\gamma_C\). Composing \eqref{kkpresentation} gives the third identity.

For \(U=D^+\), write \(\iota_D:D\to U\), \(\epsilon_D:U\to\C\) and
\(s_D(\alpha)=\alpha1\). For every regular \(D\) all three identities hold:
if \(D\) is nonunital, \((d+\alpha1)D=0\) with \(\alpha\ne0\) would
give a left unit \(-d/\alpha\); a two-sided approximate identity makes
any left unit a two-sided unit. The case \(\alpha=0\) follows from the
right approximate identity. For unital \(D\) we have \(U\cong D\times\C\). Put
\[
 \begin{aligned}
 p&=\iota_D(1_D),& m(d+\alpha1)&=d+\alpha1_D,\\
 \nu(\alpha)&=\alpha1_D,& b(\alpha)&=\alpha(1-p).
 \end{aligned}
\]
Both blocks are projectively compact, so scaling the flip to zero gives
\(r_D=[m]-[\nu\epsilon_D]\). Splitting the coefficient module at \(p\)
gives
\[
 1_U=[\iota_D m]+[b\epsilon_D],\qquad
 [s_D\epsilon_D]=[\iota_D\nu\epsilon_D]+[b\epsilon_D].
\]
Here juxtaposition inside brackets denotes ordinary composition of
homomorphisms. Subtraction gives \(r_D[\iota_D]=1_U-[\epsilon_D][s_D]\).
For \(D=0\) the assertion follows from \(s_D\epsilon_D=\id_U\).
In particular
\begin{equation}\label{split}
 r_D\in\GK\bigl(D^+,D\bigr),\qquad [\iota_D]r_D=1_D,\qquad [s_D]r_D=0 .
\end{equation}
For a scalar cycle \(z\) over regular \(D\), extend its pair actions in
place by the identity of \(U\), retaining its \(D\)-valued evaluations.
The coefficient identity proved below, after \eqref{parameterbeliebigprodukt}, is
\begin{equation}\label{koeffrechts}
 \bigl[z^+\bigr]=[z][\iota_D]\InGroup\GK\bigl(\C,D^+\bigr).
\end{equation}
For general sources this extension identifies the underlying modules
by \(x\otimes(d+\alpha1)\mapsto xd+\alpha x\). Formula
\eqref{koeffrechts} will only be used with scalar source.
\subsection{Inverse corners on a strong functional pair}\label{modulecorners}
For this subsection and the next two, let \(D\) be regular. For a functional
\(D\)-pair \((M,\Phi)\) (Definition~\ref{functionalpairs}), put \(Z=D\oplus M\) with rows
\(\Psi=\Phi_D\oplus\Phi\), both with direct-sum topologies. Evaluation is
\((L_c,\phi)(d,x)=cd+\phi(x)\). The regular block is \(J_D\cong D\) with its coefficient
topology \cite[Proposition~1.1]{ecken}\cite[Proposition~2.4]{frechetcorners}, and the \emph{module corner} is
\[
 e_M:D\longrightarrow J_Z,\qquad e_M(d)(a,x)=(da,0).
\]
An \emph{admitted inverse module corner} is an arrow \(r\in\GK(J_Z,D)\) with
\([e_M]r=1_D\) and \(r[e_M]=1_{J_Z}\). The column and row actions define \(e_M\).
The following criteria give the modules for which the cycle relations or
ordinary matrix stability supply this inverse.

Call \((M,\Phi)\) \emph{weak} if one net of even finite-rank operators \(v_\alpha\) satisfies
\begin{equation}\label{approx}
 v_\alpha x\longrightarrow x\quad(x\in M),\qquad
 \phi v_\alpha\longrightarrow\phi\quad(\phi\in\Phi)
\end{equation}
uniformly on compact subsets in the two Fréchet topologies. Since \(kv_\alpha=0\) for
\(k\in K_M\) and \(kv_\alpha\to k\) in \(J_M\), the compact-operator action is then faithful
\cite[Theorem~3.1]{frechetcorners}. A weak pair is \emph{strong} when the compact-operator actions
\[
 J_M\otpi M\longrightarrow M,\quad j\otimes x\longmapsto jx,\qquad
 \Phi\otpi J_M\longrightarrow\Phi,\quad \phi\otimes j\longmapsto\phi j
\]
are both surjective. For a strong pair the simple-form relation gives
\[
 [e_M]^{-1}=\bigl[(Z,L,0)\bigr]\in\GK(J_Z,D),\qquad L(j)z=jz .
\]
This is the inverse cycle on \(Z=D\oplus M\) in \cite[Theorem~5.1]{frechetcorners}.

\subsection{Matrix stability and inverse corners from functional extensions}\label{extensioncorner}
For this criterion take scalar columns \(P=\ell^1(\mathbb N)\) and rows \(Q=c_0(\mathbb N)\)
with all coordinates even, as in \cite[Definition~4.1]{frechetcorners}. Write
\(N_D=P\otpi D\), \(\Omega_D=D\otpi Q\) and \(\mathcal M(D)=\bigl(P\otpi Q\bigr)\otpi D\).
Let \(V:Z\to N_D\) and \(V^\flat:\Psi\to\Omega_D\) be continuous even module maps
preserving evaluation, \(\bigl(V^\flat\psi\bigr)(Vz)=\psi(z)\). They send the regular column
and row to a fixed even coordinate \(o\), and the complementary summands have zero
\(o\)-coordinate. The extension criterion is that for every finite list of rows
\(\psi_1,\ldots,\psi_m\in\Psi\) and \(t\in N_D\),
\[
 \Bigl(\bigl(V^\flat\psi_i\bigr)(t)\Bigr)_{i=1}^m
 \in\overline{\Bigl\{\bigl(\psi_i(z)\bigr)_{i=1}^m:z\in Z\Bigr\}}\ \subset D^m .
\]
Closure is taken in the product topology. Transport of rank-one operators gives
\[
 f:J_Z\to\mathcal M(D),\qquad
 f\bigl(\theta_{z,\psi}\bigr)=\theta_{Vz,V^\flat\psi},\qquad
 h_D:D\to\mathcal M(D),\quad h_D(d)=e_{oo}\otimes d .
\]
\phantomsection\label{matrixstability}A category is \textit{stable for this matrix model} if, for each coefficient
object \(C\), the classes of both even corner homomorphisms are invertible.
\[
 \begin{aligned}
 h_C &: C\longrightarrow\mathcal M(C), & d&\longmapsto e_{oo}\otimes d,\\
 c_{2,C} &: C\longrightarrow M_2(C), & d&\longmapsto\diag(d,0).
 \end{aligned}
\]
Here \(\mathcal M(C)=\bigl(P\otpi Q\bigr)\otpi C\), and both coordinates of \(M_2(C)\) are even.
The rank transport satisfies \(f\circ e_M=h_D\).
Under smooth homotopy invariance and matrix stability, the functional-extension
theorem \cite[Definition~6.1 and Theorem~6.2]{frechetcorners} gives
\[
              [e_M]^{-1}=[f]\,[h_D]^{-1}\InGroup\GK(J_Z,D).
\]
The criterion also applies to examples in which \(J_M\) has no approximate identity.

\subsection{The matrix corner of the Fourier module}\label{matrixfouriercorner}
Here \(X=\ell^1(\mathbb N)\) and \(Y=c_0(\mathbb N)\) have infinitely many coordinates
of each parity. Put \(X_D=X\otpi D\) and \(T_X(D)=\bigl(X\otpi Y\bigr)\otpi D\).
With the pairing of Section~\ref{fourierdata}, \(J_{X_D}\cong T_X(D)\) by the
coordinate truncation argument of \cite[Theorem~4.3]{frechetcorners}. Indeed the
truncations preserve both parities. For a finite coordinate set \(H\), the even operators
\(\sum_{i\in H}e_{ii}\otimes u_\nu\) approximate both columns and rows on compact sets.
Each is a finite sum of rank-one module operators because \(D^2=D\). On scalar columns and rows the
compact-operator actions split by inserting a fixed even basis column and its coordinate row.
Tensoring with the surjection \(D\otpi D\to D\) shows that the two actions are surjective over \(D\).
The same argument applies after deleting the distinguished even coordinate \(o\).
Thus the coordinate complement is strong, and the strong-pair formula gives
\[
 h_{X,D}:D\to T_X(D),\quad h_{X,D}(d)=e_{oo}\otimes d,\qquad
 \bigl[h_{X,D}\bigr]^{-1}=\bigl[(X_D,L,0)\bigr]\in\GK\bigl(T_X(D),D\bigr).
\]
Theorem~\ref{parameterbeliebigerrechter} admits any two functional input pairs carrying
the actions and defect lifts of Section~\ref{ranktopology}. The strong pair \(X_D\) supplies
the matrix parameter for the Fourier representative of the scalar class.

\section{A Fourier parameter for every scalar cycle}\label{normalform}
On the standard pair \(X_D=\ell^1(\mathbb N)\otpi D\) of
Section~\ref{fourierdata}, each Fourier parameter \(\eta\) gives the scalar
cycle \(\mathcal F_{X_D}(\eta)\) of \eqref{fourierbeliebigesmodul}. Conversely,
the following theorem obtains such a parameter from an arbitrary scalar cycle.

\begin{satz}[Scalar normal form]\label{alleskalarfrei}
Let \(D\) be a regular graded Fréchet \(m\)-algebra (Definition~\ref{regularcoeff}).
Every admitted scalar cycle \(z\) with \([z]\in\GK(\C,D)\) admits a Fourier parameter \(\eta\) satisfying
\eqref{param} such that
\[
              [z]=\bigl[\mathcal F_{X_D}(\eta)\bigr]=x_\eta^D\InGroup\GK(\C,D).
\]
The free Fourier pair is weak in the sense of \eqref{approx}. If \(D\) is Banach, finitely many free graded coordinates suffice.
\end{satz}

\subsection{Recovery on the active pair}\label{normalform:active}
Let \(z=(M,\rho,F)\) be the scalar cycle of Theorem~\ref{alleskalarfrei}. Compress the representation \(\lambda\mapsto\lambda P_0\) to the active pair \((P_0M,\Phi P_0)\).
The commutator with \(P_0\) lifts both off-diagonal blocks of the operator. Scaling these blocks to
zero gives a cycle homotopy. Write \(G\) for the active operator, \(J\) for its algebra of compact operators, and
\(K=\ker\lambda_M\) on this pair.

To lift the square defect, choose \(d\in J_{\bar0}\) lifting \(I-G^2\) and let \(L_G,R_G\)
denote the left and right actions of \(G\) on \(J\). Then
\begin{equation}\label{formkohdefekt}
 r=d-\tfrac12 L_G(L_G-R_G)d
   =\tfrac12\bigl(d+d^2+L_GR_Gd\bigr),\qquad \lambda_M(r)=I-G^2,\quad L_Gr=R_Gr .
\end{equation}
Indeed \(v=(L_G-R_G)d\) belongs to \(K\). By \eqref{annih},
\[
    L_G^2v=R_G^2v=v,\qquad (L_G+R_G)v=0,\qquad (L_G-R_G)L_Gv=2v .
\]
In the algebra \(J\oplus\C1\oplus\C t\) with
\(tj=L_Gj,\ jt=R_Gj,\ t^2=1-r\) the associativity condition for the triple \(t,t,t\) is precisely
\(L_Gr=R_Gr\). The remaining associativities follow from the multiplier identities and
\eqref{annih}. Equivalent submultiplicative seminorms exist \cite[Lemma~121 and the subsequent
functional calculus]{lang}. Consequently \(w=-\exp(-\pi i t)\) belongs to \(1+J\), since both symbol
values at \(t=\pm1\) are one, and \(\gamma(t)=-t\) gives the symmetry.

We first recover \(z\) on the original \(D\)-pair. In the scalar
Fourier-to-shift comparison \cite[\S\S\,3--9]{ganzervergleich},
the Fourier matrix for \(-\exp(-\pi i\zeta)\), after the profile
homotopy and a graded change of basis, is intertwined with
\[
 \begin{pmatrix}\zeta I&S_0\bigl(1-\zeta^2\bigr)\\ S_0^*&-\zeta I\end{pmatrix}
 \quad\text{modulo }\bigl(1-\zeta^2\bigr)H_1(\zeta),
\]
where \(S_0\) is the unilateral forward shift and \(H_1\) is an entire
trace-class family. This is the scalar operator comparison, before taking
cycle classes. Expanding the entire family gives a projective lift of the error:
\[
 H_1(\zeta)=\sum_{n\ge0}H_n\zeta^n,\qquad
              \sum_{n\ge0}H_n\otimes t^n r\in\mathcal S_1\otpi J .
\]
For each submultiplicative seminorm \(p\), use a Cauchy circle of radius
greater than \(p(t)\); the same estimate evaluates the entire intertwiner
and its inverse. Its grading identity makes the intertwiner even.
Rank tensors on the two factors map continuously to rank tensors on the
amplified pair. A projectively lifted perturbation gives a lifted linear
homotopy, by expanding the square. In the profile homotopy the only crossed
Fourier blocks required are those of \(h_s,q_sh_s\). For the interpolation
of the profile angle to \(\arctan x\) their dyadic trace-norm bounds are
\(O\bigl(2^{-j}\bigr)\) on the \(j\)-th outer annulus, also after path
differentiation \cite{ganzervergleich,peller}. At the shift endpoint the
first even coordinate carries \(G\); on every remaining pair the block is
\[
 \begin{pmatrix}G&I-G^2\\I&-G\end{pmatrix},\qquad
 \begin{pmatrix}G&I-G^2\\I&-G\end{pmatrix}^{\!2}=I .
\]
This proves \(\bigl[\mathcal F_M(w)\bigr]=[z]\in\GK(\C,D)\).
Here and below \(M\) denotes the compressed active pair.

\subsection{Transfer to the free pair}
\begin{proof}[Proof of Theorem~\ref{alleskalarfrei}]
For the active parameter \(w\) just constructed, set \(U=D^+\), \(V=M^+\oplus X_U\) and \(W=M\oplus X_D\).
The superscript \(+\) extends the actions by the identity and keeps the
original rows and columns. Evaluation at the scalar quotient on the free
summand, and zero on the old summand, defines column and row symbols
\(\epsilon_c,\epsilon_r\). Their kernels are respectively the columns
and rows of \(W\). Let
\(\sigma:J_V\to R_X\) send \(\theta_{v,\phi}\) to
\(\theta_{\epsilon_c v,\epsilon_r\phi}\) and write \(\mathcal I=\ker\sigma\).
This even homomorphism descends on ranks since the column symbol is
surjective and the pairing commutes with scalar evaluation.
Relative transfer \cite[Theorems~69 and~71]{lang} gives
\begin{equation}\label{transfer}
 \begin{gathered}
 (t\mapsto B_t-I)\in C^\infty\bigl([0,1],\mathcal I\bigr),\qquad
 \gamma(B_t)B_t=I,\\
 B_0=\diag(w,I),\qquad B_1=\diag\bigl(I,(\iota_D)_*\eta\bigr),\qquad
                 \eta-I\in T_X(D).
 \end{gathered}
\end{equation}
The ideal condition holds along the whole path, including when
\(\overline{MD}\subsetneq M\). To obtain a lifted path over \(D\), use
the continuous trilinear map
\[
 \mu:\mathcal I\times J_V\times\mathcal I\longrightarrow J_W,\qquad
 \mu\bigl(a,\theta_{v,\phi},c\bigr)=[av\otimes\phi c].
\]
The two outer symbols vanish, so \(av\) and \(\phi c\) belong to the
small column and row spaces. Their seminorms obey the joint module
estimates. Each finite zero rank on \(V\) gives a finite zero rank on
\(W\), since the resulting operator is \(a\,0\,c\). The projective
estimate therefore passes to the closed rank kernel. On \(W\) this map
represents the restriction of \(abc\).

For \(z\in\C^\times\) put
\[
 \psi_s(z)=z\exp\Bigl[-s\bigl(z-z^{-1}\bigr)/2\Bigr],\qquad
 H_3(z)=\bigl(\psi_1(z)-1\bigr)/(z-1)^3 .
\]
Since \(\psi_1(e^w)=\exp(w-\sinh w)\), \(H_3\) extends holomorphically
at \(1\), and \(\psi_s\bigl(z^{-1}\bigr)=\psi_s(z)^{-1}\). Laurent calculus in the
smooth path algebra applies to \(B_t\) and \(\gamma(B_t)=B_t^{-1}\).
With \(k_t=B_t-I\) set
\[
 b_t=I+\mu\bigl(k_t,k_t H_3(B_t),k_t\bigr),\quad n_t=\gamma(b_t)b_t-I,\quad
                         u_t=b_t(I-n_t/2).
\]
On \(W\), \(b_t\) represents \(\psi_1(B_t)\), so \(n_t\in K_W\).
Since \(n_t^2=0\) and \(\gamma(n_t)b_t=b_t n_t\), the corrected
\(u_t\in1+J_W\) satisfies \(\gamma(u_t)u_t=I\).
At the endpoints the corrected lift and the flattened prescribed parameter
have the same action. Two symmetric lifts modulo a square-zero ideal
are joined by their affine segment: the symmetry equation along the
segment is linear in their difference. Attach these segments and the
paths \(\psi_s\) to obtain the exact endpoints \(\diag(w,I)\),
\(\diag(I,\eta)\). Reparametrize each piece to be constant near its ends.

For this small-pair path let \(A_f=\alpha(f)\),
\(D_f=\beta_{u_t}(f)-A_f\), \(B_f=\beta_{u_t}(f)\). For \(f=h,qh\),
the two crossed blocks lift \(D_f\) to
\(\mathcal S_1(L)\otpi J_W\), with coefficients \(u_t-I,u_t^{-1}-I\).
Direct multiplication gives
\[
 F_{u_t}^{\,2}-I=
 \begin{pmatrix} A_hD_h&D_hB_q-D_{qh}\\
                 D_hA_q-D_{qh}&-B_hD_h\end{pmatrix}.
\]
Thus substitution in \eqref{fourierbeliebigesmodul} is a lifted homotopy
over \(D\). The identity-parameter summands are degenerate.
This proves the asserted equality. On the free pair, simultaneous finite
coordinate projections on \(X,Y,L,L'\), followed by an even approximate
unit in \(D\), approximate the chosen compact column and row sets.
The resulting operators are finite rank since \(D^2=D\).
For Banach \(D\) truncate \(\eta-I\) to a finite matrix in norm. Along
the segment from \(\eta\) to the truncated unit \(v\), correction by
\(v\bigl(\gamma(v)v\bigr)^{-1/2}\) is defined by the norm-convergent binomial
series for a sufficiently large truncation. This proves the assertion
about the free sequence coordinates.
\end{proof}

\Needspace{7\baselineskip}
\section{The product formula and finite words}\label{fusionart}
Let \(D,B\) be regular graded Fréchet \(m\)-algebras. For admitted cycles \(z,y\),
one step of the product calculation is
\[
 \C\xrightarrow{[z]}D\xrightarrow{[y]}B,\qquad
 [z][y]=[m]\in\GK(\C,B)
\]
with a single scalar cycle \(m\). Choose \([z]=x_\eta^D\) by
Theorem~\ref{alleskalarfrei}. Formula~\eqref{parameterbeliebigprodukt}
gives the operator of \(m\) for any right cycle \(y\) satisfying \eqref{defekte}.

\begin{satz}[Product of two cycles]\label{parameterbeliebigerrechter}
Let \(D,B\) be regular graded Fréchet \(m\)-algebras, and let \(z=(M,\rho,F)\) and
\(y=(E,\sigma,T)\) be admitted cycles on functional pairs as in
Definition~\ref{functionalpairs} and \eqref{defekte}, with
\[
      [z]\in\GK(\C,D),\qquad [y]\in\GK(D,B).
\]
Choose \(\eta\in 1+T_X(D)\) with \([z]=x_\eta^D\) by Theorem~\ref{alleskalarfrei}.
Normalize \(y\) to \(y_0=(E_0,\sigma_0,T_0)\), \(T_0^2=I\), by
\eqref{rightnormal}. For \(R\) the reflection on \(L=L^2(\R)\), put
\[
 \begin{aligned}
 Z&=L\otpi X\otpi E_0,&
 \Theta(b\otimes d)&=b\otimes\sigma_0(d),\\
 \mathcal T&=R\otimes\Gamma_X\otimes T_0,&
 \Omega&=I+\Theta(\eta-I).
 \end{aligned}
\]
Let \(\beta_\Omega(f)=U_\Omega\bigl(M_f\otimes I\bigr)U_\Omega^{-1}\), where
\(U_\Omega=p_+\otimes\Omega+p_-\otimes I\) uses the two frequency
projections. With \(q,h\) the cutoff functions of Section~\ref{fourierdata},
the product is
\begin{equation}\label{parameterbeliebigprodukt}
 [z][y]=\Bigl[\bigl(\Pi Z,\lambda I,-\beta_\Omega(q)-\beta_\Omega(h)\mathcal T\bigr)\Bigr] \InGroup\GK(\C,B).
\end{equation}
The right-hand side has a Fourier representative on a weak pair over \(B\) as in \eqref{approx}.
\end{satz}
\begin{proof}
First normalize the right cycle on \(E_0=E\oplus\Pi E\). With \(r=I-T^2\), \(t=T(I+r/2)\) and \(g=(3I+r)/4\) put
\begin{equation}\label{rightnormal}
  \sigma_0(d)=\diag\bigl(\sigma(d),0\bigr),\qquad
  T_0=\begin{pmatrix}t&rg\\r&-t\end{pmatrix},\qquad t^2+r^2g=I .
\end{equation}
Then \(T_0^2=I\). Along the segment \(A_v\) from \(\diag(T,-T)\)
to \(T_0\) the square defect is
\[
 I-A_v^2=(1-v)\diag\bigl(r+vr^2,r+vr^2\bigr).
\]
Multiplying by \(\sigma_0(d)\) gives a polynomial family of projective
lifts, using the given lift of \(r\sigma(d)\). For the commutator use
\(\bigl[r,\sigma(d)\bigr]=-T\delta(d)-\delta(\gamma d)T\), where
\(\delta(d)=T\sigma(d)-\sigma(\gamma d)T\). The individual terms again
have polynomial lifts. Thus normalization preserves \([y]\). When
\(T^2=I\), one may use \((E,\sigma,T)\) directly.

Write \(N=X\otpi E_0\), \(D_T=\Gamma_X\otimes T_0\) and \(a=\eta-I\).
The symmetry of \(\eta\) gives \(\Omega^{-1}=I+\Theta(\gamma a)\).
The compact-operator algebras of \(N\) and \(Z=L\otpi N\) are
\begin{equation}\label{zweifachrohideal}
 J_N=R_X\otpi J_{E_0},\qquad J_Z=\mathcal S_1(L)\otpi J_N .
\end{equation}
Indeed the kernel of the finite-rank operator map can be checked on finite scalar coordinates. The coordinate projections
converge on both tensor factors and preserve the closure of the algebraic relations
\cite[Lemma~76]{lang}.

For \(O_\pm(f)=p_\pm M_f p_\mp\) and \(d_T(a)=D_T\Theta(a)-\Theta(\gamma a)D_T\) one has
\[
 C_f=\mathcal T\beta_\Omega(f)-\beta_\Omega\bigl(f\circ(-\id)\bigr)\mathcal T
     =RO_+(f)\otimes d_T(a)+RO_-(f)\otimes d_T(\gamma a).
\]
The defect lifts of \(y\) lift \(d_T(a)\) to \(J_N\). For \(f\in\Sc(\R)\) the off-diagonal Fourier
blocks depend continuously on the function in trace norm \cite{peller}. With \(Q=\beta_\Omega(q)\),
\(H=\beta_\Omega(h)\) and \(G=-Q-H\mathcal T\), the identities \(QH=HQ\) and \(Q^2+H^2=I\) give
\[
                 G^2-I=C_{qh}-C_h Q+H C_h\mathcal T\in\lambda_Z(J_Z).
\]
By \eqref{zweifachrohideal} the right-hand side supplies an actual projective lift. The trace-class
estimate is needed only for \(h\) and \(qh\).

For the class calculation let \(P=\bigl(L\otpi X\bigr)\oplus\Pi\bigl(L\otpi X\bigr)\oplus\C_o\),
where \(o\) is even, and \(u=u_\eta\). The padded source is \(P\otpi D\).
Its projective compact algebra is \(J_P\otpi D\) and acts faithfully.
Indeed a rank on elementary tensors has coefficient \(dc\);
the reverse map descends through the closed multiplication kernel
on \(D\otpi D\) computed in Section~\ref{ranktopology}. Simultaneous
finite truncations of scalar rows and columns converge on both tensor
factors. In each finite corner the assertion is the faithful action of
\(M_n(D)\). Hence \(\Delta_u\) exists on its entire source.

Write \(F_P\) for the flip on the first two blocks and zero on \(o\),
and \(m(f)=\diag\bigl(M_f\otimes I_X,M_{\gamma_S f}\otimes I_X,0\bigr)\).
For \(D\ne0\) the quotient topology identifies \(X_u\), as a space, with
\[
 \bigl(J_P\otpi D\bigr)\ \oplus\
 \mathcal B,\qquad \mathcal B=\bigl\{m(f)+m(g)F_P:f,g\in S\bigr\}.
\]
Indeed the difference between the twisted and untwisted representations
is a sum of the crossed blocks of \(f\), tensored with
\(\eta-I,\eta^{-1}-I\). It is continuously projective for \(f\in S\).
An element of \(\mathcal B\) in the ideal, sliced at a fixed free
coordinate and at \(d\in D,\ell\in D'\) with \(\ell(d)=1\), would have
\(M_f,M_g\) compact on \(L^2(\R)\); both then vanish. This proves directness,
and the continuous change by the crossed terms identifies the two quotient
topologies. The case \(D=0\) has identity parameter and degenerate product.

On \(P\otpi E_0\) set
\[
 \Lambda(k\otimes d)=k\otimes\sigma_0(d),\qquad
 \Lambda(b)=b\otimes I\ (b\in\mathcal B),\qquad W_0=\Gamma_P\otimes T_0 .
\]
The mixed products use the left and right actions of \(\mathcal B\) on
\(J_P\), so \(\Lambda\) is an even algebra homomorphism. The commutator
of \(W_0\) vanishes on \(\mathcal B\); on \(k\otimes d\) its lift is
\(\Gamma_P k\otimes\widetilde\delta_0(d)\), where
\(\widetilde\delta_0\) lifts \(T_0\sigma_0(d)-\sigma_0(\gamma_Dd)T_0\).
The square defect is zero. Thus \(\ell=\bigl(P\otpi E_0,\Lambda,W_0\bigr)\) is
admitted, and \([k_u][\ell]=[y]\in\GK(D,B)\) since only \(o\) is active on
pullback. For \(u=u_\eta\) the restriction along \(i_u\circ s_u\) is the
normalized pullback \(c=c_{\eta,y_0}\) of \eqref{fourierpullback}, up to
degenerate summands. Indeed the representation on \(\Pi Z\) is
\(f\mapsto\beta_\Omega(\gamma_S f)\) and the operator is \(-\mathcal T\).
Hence \([s_u][i_u][\ell]=\bigl[c_{\eta,y_0}\bigr]\in\GK(S,B)\)
\cite[\S\S\,5--9]{fusion}. Its scalar operator is \(G=-Q-H\mathcal T\).
Apply \eqref{weakscalar} first to \(u_\eta\) and then to \(c_{\eta,y_0}\),
as displayed separately in \eqref{weakinstances}.
Using \eqref{kkpresentation} between the two applications gives
\[
 x_\eta^D [y]=E_\C[s_u]\Delta_u[k_u][\ell]
             =E_\C[s_u][i_u][\ell]=\bigl[(\Pi Z,\lambda I,G)\bigr]\in\GK(\C,B).
\]
Theorem~\ref{alleskalarfrei} over \(B\) now gives the weak normal form.
\end{proof}

\subsection{Change of coefficients and iteration}
For a continuous even algebra homomorphism \(f:D\to B\) of regular
coefficients, apply the product formula to \(h_f\). Polynomial
normalization gives the flip on \(B\oplus\Pi B\). With
\(V_0=R\otimes\Gamma_X\otimes I_B\), interchanging the two blocks
and conjugating by \(\diag(-V_0,I)\) changes the product matrix
\[
 -\begin{pmatrix} M_q&M_hV_0\\ \beta_{f_*\eta}(h)V_0&
                                  \beta_{f_*\eta}(q)\end{pmatrix}
 \quad\text{into }F_{f_*\eta}.
\]
Here \(V_0M_qV_0=-M_q\) and \(V_0M_hV_0=M_h\).
Hence \(x_\eta^D[f]=x_{f_*\eta}^B\), also for nonunital homomorphisms.
For a scalar \(z\) and its in-place extension \(z^+\), the old pair
has the same projective ranks over both coefficient algebras. The large
path in \eqref{transfer} gives \(\bigl[z^+\bigr]=x_{(\iota_D)_*\eta}^{D^+}\);
the small path gives \([z]=x_\eta^D\). Taking \(f=\iota_D\) proves
\eqref{koeffrechts} and \(\bigl[z^+\bigr]r_D=[z]\).
\begin{korollar}[Iteration and the target ideal]\label{wortohnepaarapprox}
Let \(D_0,\ldots,D_n\) be regular graded Fréchet \(m\)-algebras. For admitted cycles with
\(\bigl[y_j\bigr]\in\GK\bigl(D_{j-1},D_j\bigr)\), \(1\le j\le n\), and \([z]\in\GK(\C,D_0)\), each
\(j\) admits a weak cycle \(m_j\) and a free parameter \(\eta_j\) over \(D_j\) such that
\[
 [z][y_1]\cdots \bigl[y_j\bigr]=\bigl[m_j\bigr]=x_{\eta_j}^{D_j}=\bigl[m_j^+\bigr]r_{D_j} \InGroup\GK\bigl(\C,D_j\bigr).
\]
The same holds for finite sums and differences of these words.
\end{korollar}
\begin{proof}
Apply the product formula of Theorem~\ref{parameterbeliebigerrechter} to
\(\bigl[m_{j-1}\bigr]\bigl[y_j\bigr]\), starting with \(m_0=z\). Use
Theorem~\ref{alleskalarfrei} to choose the next parameter \(\eta_j\). Direct sum gives addition and parity reversal gives the additive
inverse. The last equality follows from \eqref{koeffrechts} and \eqref{split}.
A corner or split arrow may be used here when it has an admitted cycle
representative with the displayed regular endpoints. Simple forms are treated in
Section~\ref{einfache}.
\end{proof}

\subsection{The same product in graded Kasparov theory}\label{cstarcalc}
Let \(D,B\) be separable graded \(C^*\)-algebras and let
\[
 [z]=\bigl[(M,\lambda I,G)\bigr]\in KK(\C,D),\qquad
 [y]=\bigl[(E,\sigma,T)\bigr]\in KK(D,B)
\]
be Hilbert-module classes with \(G=G^*\) and \(\|G\|\leq1\). On the
Hilbert-module tensor product \(V=M\widehat\otimes_\sigma E\), put
\(\widetilde G=G\widehat\otimes1\) and choose an odd \(T\)-connection \(C_T\).
This means that for homogeneous \(m\in M\), the map \(V_m e=m\otimes e\)
satisfies \(C_T V_m-(-1)^{|m|}V_mT\in\mathbb K_B(E,V)\), with the
corresponding relation for \(V_m^*\). Blackadar's product formula
\cite[Proposition~18.10.1]{kasproduct} gives
\begin{equation}\label{analyticproduct}
 [z]\otimes_D[y]
   =\left[\left(V,\lambda I,\
       \widetilde G+\bigl(1-\widetilde G^2\bigr)^{1/2}C_T\right)\right] \InGroup KK(\C,B).
\end{equation}
Indeed the scalar left action commutes with the displayed operator, as
required in that proposition. For example, take an even projection
\(p\in M_n(D)\), let \([p]=\bigl[(pD^n,\lambda I,0)\bigr]\), and set
\(P=\sigma^{(n)}(p)\) on \(E^n\). Then \(V=PE^n\), and compression
gives the connection \(PT^{(n)}P\). Formula~\eqref{analyticproduct} reads
\[
        [p]\otimes_D[y]=\Bigl[\bigl(PE^n,\lambda I,PT^{(n)}P\bigr)\Bigr] \InGroup KK(\C,B).
\]

\begin{korollar}[The Fourier product operator in graded Kasparov theory]\label{hilbertfourierproduct}
Let \(B\) be a separable graded \(C^*\)-algebra, let \(S_0=C_0(\R)\)
have the reflection grading, and let
\(e=\Bigl[\bigl(S_0,\lambda I,M_q\bigr)\Bigr]\in KK(\C,S_0)\), with \(q,h\) as in
Section~\ref{fourierdata}. For a Kasparov cycle \(c=(E,\rho,T)\) with
\([c]\in KK(S_0,B)\) and nondegenerate \(\rho\), write \(\bar\rho\) for its
multiplier extension. Then
\[
 e\otimes_{S_0}[c]
   =\Bigl[\bigl(E,\lambda I,\bar\rho(q)+\bar\rho(h)T\bigr)\Bigr]\InGroup KK(\C,B).
\]
For the Hilbert-module version of the normalized pullback in \eqref{fourierpullback},
take a symmetric unitary parameter and a \(*\)-representation. With
\(c=\bigl(\Pi Z,\, f\mapsto\beta_\Omega(\gamma f),-\mathcal T\bigr)\) this gives
\[
 e\otimes_{S_0}[c]
   =\Bigl[\bigl(\Pi Z,\lambda I,-\beta_\Omega(q)-\beta_\Omega(h)\mathcal T\bigr)\Bigr]
      \InGroup KK(\C,B).
\]
\end{korollar}
\begin{proof}
The difference \(q(t)-t\bigl(1+t^2\bigr)^{-1/2}\) belongs to \(S_0\), so \(q\)
represents the dual Dirac class \(e\). On \(S_0\widehat\otimes_\rho E=E\)
the creation map for \(f\in S_0\) is \(\rho(f)\). The Kasparov commutators
therefore make \(T\) a connection, and \eqref{analyticproduct} applies with
\(h=\bigl(1-q^2\bigr)^{1/2}\), since \(|\chi|\le1\). On the Fourier block,
\(\gamma q=-q\), \(\gamma h=h\), and the right operator is \(-\mathcal T\).
This gives the operator in \eqref{parameterbeliebigprodukt}.
\end{proof}

\subsection{A split arrow preceding a cycle}
For regular \(D\) and an admitted cycle \(y=(E,\sigma,T)\) with
\([y]\in\GK(D,B)\), take the normalized operator of
Theorem~\ref{parameterbeliebigerrechter}, denoted by \(T_0\), and let scalars act on both summands.
Then
\begin{equation}\label{beliebigesdeltak}
 \widetilde y=\Bigl(E\oplus\Pi E,\ d+\lambda 1\longmapsto
                  \diag\bigl(\sigma(d),0\bigr)+\lambda I,\ T_0\Bigr),
 \qquad r_D [y]=[\widetilde y]\in\GK\bigl(D^+,B\bigr).
\end{equation}
Pullback along \(\iota_D\) gives the class \([y]\) after polynomial normalization. On the scalar
section the action is \(\lambda I\) and the operator squares to one. This pullback is degenerate.
Split exactness and \eqref{split} determine the class on \(D^+\) by these two pullbacks. For \(D=B\)
and the regular identity cycle with \(\bigl[(B,L,0)\bigr]=1_B\in\GK(B,B)\) the calculation gives
\[
 r_B=\left[\left(B\oplus\Pi B, b+\lambda 1\longmapsto
 \begin{pmatrix}L_b+\lambda I&0\\0&\lambda I\end{pmatrix}, \begin{pmatrix}0&I\\I&0\end{pmatrix}\right)\right].
\]
Thus a split arrow can be evaluated before the next letter. At the end of the word
Corollary~\ref{wortohnepaarapprox} leaves a single arrow \(r_{D_j}\).

\section{Simple forms and the algebra of defect lifts}\label{einfache}
Let \(y=(N,\pi,F)\) be an admitted padded cycle with \([y]\in\GK(A,B)\).
An arbitrary continuous even algebra homomorphism \(a:D\to Y_y\) gives
an operator representation \(\rho=\tau_y a\) on \(N\). It always acts
on scalar parameters by Theorem~\ref{relativesynthetischefusion}. If the
two defects of \(\rho\) lift, write \(k_a=(N,\rho,F)\). If the two
defects on all of \(Y_y\) lift, pullback gives the \emph{simple form}
\begin{equation}\label{simpleform}
 [a]\Delta_y=[k_a]\InGroup\GK(D,B),\qquad
 \bigl[s_y\bigr]\Delta_y=[y]\InGroup\GK(A,B).
\end{equation}
In later statements an expression \([a]\Delta_y\) always designates
this defined arrow. The lift and factorization tests themselves apply to
every \(a\); an arrow specified by a different construction is compared
by the explicit pullback equality in Theorem~\ref{nuklearerpraefix}. Write
\[
 J=J_N,\qquad K=\ker\lambda_N,\qquad q:J\twoheadrightarrow R=J/K .
\]

Let \(\rho(d)\) be the operator \(a(d)\) on \(N\) and put
\begin{equation}\label{effsynthetischedefekte}
 C(d)=F\rho(d)-\rho(\gamma_Dd)F,\qquad H(d)=\bigl(I-F^2\bigr)\rho(d).
\end{equation}
Both maps are continuous into \(R\). Given the admitted lifts \(c_y,h_y:A\to J\), their lifts on
\(J\oplus A\) are \(Fj-\gamma_J(j)F+c_y(s)\) and \(\bigl(I-F^2\bigr)j+h_y(s)\). On the kernel of the
representation these take values in \(K\). Passing to the quotient by \(K\) gives
\eqref{effsynthetischedefekte}. The actions on \(J\), on columns and on rows descend as well.

\begin{satz}[Lifting the commutator and the square defect]\label{defektquelle}
Let \(y=(N,\pi,F)\) be an admitted padded cycle with \([y]\in\GK(A,B)\).
Let \(a:D\to Y_y\) be a continuous even algebra homomorphism, and let
\(\rho(d)=a(d)|_N\). Write \(C(d)=F\rho(d)-\rho(\gamma_Dd)F\) and
\(H(d)=\bigl(I-F^2\bigr)\rho(d)\) for its represented defects. Put
\[
 J=J_N,\qquad K=\ker\lambda_N,\qquad q:J\twoheadrightarrow J/K.
\]
The \emph{full defect algebra} \(P=P_a\) is the closed subspace
\begin{equation}\label{quellebeiderlifte}
 P=\bigl\{(d,c,h)\in D\oplus J\oplus J:q(c)=C(d),\ q(h)=H(d)\bigr\}
\end{equation}
with operations
\begin{equation}\label{produktderdefektquelle}
 \begin{aligned}
 (d,c,h)\bigl(d',c',h'\bigr)&=\Bigl(dd',\,c\rho\bigl(d'\bigr)+\rho(\gamma_Dd)c',\,h\rho\bigl(d'\bigr)\Bigr),\\
 \gamma_P(d,c,h)&=(\gamma_Dd,-\gamma_Jc,\gamma_Jh).
 \end{aligned}
\end{equation}
It is a graded Fréchet \(m\)-algebra. The projection onto \(D\) is open and
\[
 p(d,c,h)=d,\qquad L=\ker p=0\oplus K\oplus K,\qquad L^2=0.
\]
The two coordinates \(c,h\) give continuous linear lifts of the defects of \(\rho p\).
\end{satz}
\begin{proof}
One has \(C(dd')=C(d)\rho(d')+\rho(\gamma_Dd)C(d')\) and \(H(dd')=H(d)\rho(d')\). These identities
give closure under multiplication. Associativity follows from the commuting left and right actions.
For local \(m\)-convexity take on \(J\) an equivalent defining family controlling both \(D\)-actions
by a submultiplicative seminorm on \(D\). This is obtained by including the one-sided and two-sided
actions on its unit ball \cite[Theorem~131]{lang}. The sum of the three resulting seminorms is
submultiplicative for \eqref{produktderdefektquelle}. The two lift fibres of \(q\) are nonempty, and
the open mapping theorem applies to the closed Fréchet space \(P\). The description of \(L\) and
\(L^2=0\) follows directly from the product.
\end{proof}

\begin{lemma}[Lifting symmetric parameters]\label{quadratnullparameter}
Let \(p:P\to D\) be a continuous surjective even \emph{algebra homomorphism}
of Fréchet algebras with \((\ker p)^2=0\). On the
finite standard or on \(X=\ell^1,\ Y=c_0\) let \(R_X=X\otpi Y\). Then every parameter
\[
 \eta=I+a,\quad a\in R_X\otpi D,\qquad \gamma(\eta)\eta=I
\]
lifts to \(\omega=I+\widetilde a\) with \(\widetilde a\in R_X\otpi P\) and
\(\gamma(\omega)\omega=I\). The fibre over \(\eta\) is an affine space over a complex linear
subspace of the kernel. Smooth parameter paths lift with both prescribed symmetric endpoint lifts.
\end{lemma}
\begin{proof}
The map \(p_X=\id_{R_X}\otimes p\) is a Fréchet surjection. Its kernel \(K_X\) is the closure of the
image of \(R_X\otimes\ker p\) by the quotient property of the completed projective tensor product of
Fréchet spaces \cite[Proposition~3.8]{taylor}. Continuity of multiplication and \((\ker p)^2=0\)
imply \(K_X^2=0\). Choose \(b\) with \(p_Xb=a\) and compute in the external unitization of
\(R_X\otpi P\).
\begin{equation}\label{quadratnullkorrektur}
 v=I+b,\qquad n=\gamma(v)v-I\in K_X,\qquad
 \omega=v\bigl(I-\tfrac12n\bigr).
\end{equation}
One has \(\gamma(n)v=vn\). Hence
\[
 \gamma(\omega)\omega=(I+n)\bigl(I-\tfrac12 n\bigr)^2=I.
\]
Applying \(\gamma\) gives the other inverse identity. For a symmetric lift \(\omega_0\) any other
lift has the form \(\omega_0+k\) with \(k\in K_X\) and \(\gamma(\omega_0)k+\gamma(k)\omega_0=0\).
The last condition is linear because \(\gamma\) is the complex-linear grading.

For paths one has \(C^\infty\bigl([0,1],V\bigr)=C^\infty\bigl([0,1]\bigr)\otpi V\) for Fréchet spaces \(V\) \cite[Ch.~45
and Theorem~50.1]{treves}. The projective quotient first gives a smooth lift of \(a(t)\). At \(0,1\)
adjust the values by adding \((1-t)k_0+t k_1\) with \(k_0,k_1\in K_X\). The polynomial correction
\eqref{quadratnullkorrektur} fixes both symmetric endpoint values and gives the required path.
\end{proof}
\begin{beispiel}[A parameter over an extension without an algebra section]
\label{quadratnullklein} Let \(P=\C[t]/\bigl(t^3\bigr)\), \(D=\C[\tau]/\bigl(\tau^2\bigr)\), \(p(t)=\tau\), with
\(t,\tau\) odd. The extension has no algebra section. Every lift of \(\tau\) is of the form
\(t+\alpha t^2\) and has square \(t^2\ne0\). For the symmetric parameter \(\eta=1+\tau\) the
correction \eqref{quadratnullkorrektur} gives in the specified unital algebras
\[
 v=1+t,\qquad n=-t^2,\qquad
 \omega=1+t+\tfrac12t^2,\qquad
 \bigl(1-t+\tfrac12t^2\bigr)\omega=1 .
\]
\end{beispiel}

\Needspace{24\baselineskip}
\subsection{The scalar cycle of an incoming parameter}
\begin{satz}[The Fourier cycle of a scalar product]\label{relativesynthetischefusion}
Let \(D,B\) be regular graded Fréchet \(m\)-algebras, let \(y=(N,\pi,F)\)
be an admitted padded cycle with \([y]\in\GK(A,B)\), and let
\(a:D\to Y_y\) be a continuous even algebra homomorphism. Write \(\rho(d)=a(d)|_N\).
On \(W=N\oplus\Pi N\) use the normalization \(S\) of \(F\) from
\eqref{rightnormal} and \(\rho_0=\diag(\rho,0)\). For
\(\xi=[\eta]\in\PP(D)\) form \(\beta_\Omega,\mathcal T\) from
\(\eta,\rho_0,S\) as in Theorem~\ref{parameterbeliebigerrechter}. Then
\[
 Z=L^2(\R)\otpi X\otpi W,\qquad
 m_a(\eta)=\bigl(\Pi Z,\lambda I,-\beta_\Omega(q)-\beta_\Omega(h)\mathcal T\bigr)
\]
is a scalar cycle. Its class gives a map
\[
 \mathfrak T_a:\PP(D)\longrightarrow\GK(\C,B),\qquad
 \xi\longmapsto\bigl[m_a(\eta)\bigr]=x_\theta^B
\]
for a Fourier parameter \(\theta\) over \(B\). If \(k_a=(N,\rho,F)\) is admitted
and \([z]=x_\eta^D\in\GK(\C,D)\), then
\begin{equation}\label{simplefourierproduct}
       [z][k_a]=\bigl[m_a(\eta)\bigr]=\bigl[\mathcal F_{X_B}(\theta)\bigr]
                                      \InGroup\GK(\C,B).
\end{equation}
In particular the left side is \([z][a]\Delta_y\) whenever \(\Delta_y\)
is defined. For \emph{every} admitted right cycle with \([y]\in\GK(D,B)\),
take \(a=s_y\). This gives
\begin{equation}\label{ordinaryfourierproduct}
 \begin{gathered}
   {}[z][y]=\bigl[\mathcal F_{X_B}(\theta)\bigr]=x_\theta^B\InGroup\GK(\C,B),\\
   \theta-I\in T_X(B),\qquad \gamma(\theta)=\theta^{-1}.
 \end{gathered}
\end{equation}
More generally, put \(P=P_a\), let \(p:P\to D\) be the projection in
\eqref{quellebeiderlifte}, and set \(k_P=(N,\rho p,F)\). In a presentation containing \(P\), the triangular algebra constructed below
and the auxiliary objects of its splitting cycle, let \(v\in\GK(D,B)\) and \([z]=x_\eta^D\in\GK(\C,D)\). Then
\[
 [p]v=[k_P]\ \text{in }\GK(P,B)
       \quad\Longrightarrow\quad
 [z]v=\bigl[m_a(\eta)\bigr]\InGroup\GK(\C,B).
\]
\end{satz}
\begin{proof}
The normalized defect \(\delta(d)=S\rho_0(d)-\rho_0(\gamma_Dd)S\)
is continuous into \(R_W\). Indeed, writing \(r=I-F^2\),
\(\bigl[r,\rho(d)\bigr]=-FC(d)-C(\gamma_Dd)F\), each block is a finite sum of
\(C,H\) and their products with fixed pair operators.
Write \(Q=\beta_\Omega(q)\), \(H_0=\beta_\Omega(h)\).
For \(b=\eta-I,\gamma(\eta-I)\), take a projective lift of the individual
tensor \(\bigl(k\otimes d\mapsto\Gamma_X k\otimes\delta(d)\bigr)(b)\).
These lifts exist because \(R_X\otpi J_W\to R_X\otpi R_W\) is a
Fréchet surjection. They supply the two crossed blocks of \(C_h,C_{qh}\)
in the square defect. Explicitly, with \(C_f=\mathcal T\beta_\Omega(f)-
\beta_\Omega(\gamma_S f)\mathcal T\) for \(f=h,qh\),
\[
 (-Q-H_0\mathcal T)^2-I=C_{qh}-C_h Q+H_0C_h\mathcal T .
\]
For a smooth path tensor the same surjection with \(C^\infty\bigl([0,1]\bigr)\).
This gives a lifted homotopy. The identity parameter gives a degenerate
cycle and block sum gives addition. If \(k_a\) is admitted,
Theorem~\ref{parameterbeliebigerrechter} gives the first product formula
on this very pair.

There is also a computation through a regular coefficient for every \(a\).
Extend \(\rho_0\) unitally by \(\rho_1(d+\alpha1)=\rho_0(d)+\alpha I\).
The unital commutator graph, with projection \(\pi_a\) to \(D^+\), is
\begin{equation}\label{onecoordinate}
 \mathcal U_a=\bigl\{(u,c)\in D^+\oplus J_W:
       \lambda_W c=S\rho_1(u)-\rho_1(\gamma u)S\bigr\}.
\end{equation}
Its multiplication is \((u,c)(v,k)=\bigl(uv,c\rho_1(v)+\rho_1(\gamma u)k\bigr)\),
its grading is \((\gamma u,-\gamma_J c)\), and its unit is \((1,0)\).
The seminorm argument of Theorem~\ref{defektquelle} applies.
The projection has square-zero kernel. Lift \((\iota_D)_*\eta\) to
\(\omega\) over \(\mathcal U_a\) by Lemma~\ref{quadratnullparameter}.
For \(k_{\mathcal U}=(W,\rho_1\pi_a,S)\) the second coordinate lifts
the commutator. Its product operator sees exactly the original
\(\Theta(\eta-I)\), whence
\[
 x_\omega^{\mathcal U_a}[k_{\mathcal U}]=\bigl[m_a(\eta)\bigr]\InGroup\GK(\C,B).
\]
Theorem~\ref{alleskalarfrei} gives the parameter \(\theta\).

For the assertion about \(v\) we need the third splitting identity for
\(P^+\), including nonregular \(P\). For \(A=P\) or the triangular algebra
\(T\) below, let \(r_A\) be the unitization flip of Section~\ref{splitcycles}.
Its commutator lifts by \(\kappa_A\). Restriction gives
\[
       [\iota_A]r_A=1_A\ \text{in }\GK(A,A),\qquad
       [s_A]r_A=0\ \text{in }\GK(\C,A).
\] In \(M_2\bigl(P^+\bigr)\) put
\[
 T=\left\{\begin{pmatrix}b&x\\0&\lambda1\end{pmatrix}:
                    b\in P,\ x\in P^+,\ \lambda\in\C\right\},
 \qquad j(b)=\diag(b,0),\qquad \pi_T(t)=t_{11}.
\]
The action of \(T^+\) on \(T\) is faithful: testing an annihilator
\(t+\alpha1\) on \(e_{22}\) kills the off-diagonal entry and gives
\(\lambda+\alpha=0\); testing on \(e_{12}\) gives \(b+\alpha1=0\)
in the \emph{external} unitization of \(P\). Thus \(J_T=T\) by the
distinguished-row computation. The three-coordinate representation
\(\Lambda\) of Section~\ref{splitcycles} now applies to \(T\subset T^+\):
its algebra of compact operators on the padded ideal is \(M_3(T)\) and the target
coefficient \(T^+\) is unital. It gives
\(r_T[\iota_T]=1_{T^+}-[\epsilon_T][s_T]\).
The arrows \(\bigl[\pi_T^+\bigr]r_P,r_T[\pi_T]\) agree on the ideal and the
scalar section of \(T^+\), hence are equal by this identity. As
\(\pi_T j=\id_P\), composition gives
\[
 r_P[\iota_P]=\bigl[j^+\bigr]r_T[\iota_T]\bigl[\pi_T^+\bigr]
                  =1_{P^+}-[\epsilon_P][s_P].
\]
Finally let \(k_+=\bigl(W,b+\alpha1\mapsto\rho_0(pb)+\alpha I,S\bigr)\).
Both \(\bigl[p^+\bigr]r_Dv\) and \([k_+]\) restrict to \([k_P]\) on \(P\)
and to zero on the scalar section. The just proved identity makes them
equal. Lift \(\eta\) to \(\omega_P\) over \(P\) and write
\(\widehat\omega=(\iota_P)_*\omega_P\). Naturality between the regular
coefficients \(P^+,D^+\) and the operator formula give
\[
 [z]v=x_{\widehat\omega}^{P^+}\bigl[p^+\bigr]r_Dv
       =x_{\widehat\omega}^{P^+}[k_+]=\bigl[m_a(\eta)\bigr]\InGroup\GK(\C,B).
\]
\end{proof}

\subsection{Iteration and prescribed scalar prefixes}
\begin{korollar}[Iteration of the scalar product]\label{allewoerter}
Let \(v_j\in\GK\bigl(D_{j-1},D_j\bigr)\), \(1\le j\le n\), where \(D_0=\C\),
\(D_n=B\) and all displayed coefficients are regular. Suppose each \(v_j\)
is an admitted cycle, or has the pullback comparison and auxiliary
objects of Theorem~\ref{relativesynthetischefusion}. Then
\[
 v_1\cdots v_n=\bigl[\mathcal F_{X_B}(\theta)\bigr]=x_\theta^B
                           \InGroup\GK(\C,B)
\]
for a Fourier parameter \(\theta\) over \(B\) \textup{(Definition~\ref{fourierparameter})}.
This extends to finite signed sums and to the corners and split arrows of
Corollary~\ref{wortohnepaarapprox}.
\end{korollar}
\begin{proof}
Start with \(1_\C\), apply Theorem~\ref{relativesynthetischefusion} to each
factor, and take direct sums and opposites for signed sums.
\end{proof}

\Needspace{17\baselineskip}
\begin{satz}[A regular coefficient for a prescribed prefix]\label{nuklearerpraefix}
Let \(z\) be a scalar cycle with \([z]=x_\eta^D\in\GK(\C,D)\), let
\(D,B\) be regular, and let \(a:D\to Y_y\) be a continuous even algebra
homomorphism for a padded cycle \(y=(N,\pi,F)\) with \([y]\in\GK(A,B)\).
Denote the two defects \eqref{effsynthetischedefekte} by \(C,H\)
and its projective algebra of compact operators \eqref{rank} by \(J=J_N\). Suppose there are an even continuous homomorphism \(j:Q\to D\) from regular
\(Q\) and a symmetric parameter \(\omega\) over \(Q\) whose image is smoothly symmetrically
homotopic to \(\eta\). If \(Cj,Hj\) have continuous linear lifts to \(J\), the pullback cycle
\(k=(N,\rho j,F)\) is admitted. Let \(v\in\GK(D,B)\) satisfy
\([j]v=[k]\in\GK(Q,B)\); in particular one can take \(v=[a]\Delta_y\)
whenever the enlarged cycle is admitted. Then
\begin{equation}\label{nuklearerproduktschritt}
 \begin{aligned}
 {}[z]v&=x_\omega^Q[j]v=x_\omega^Q[k]
   &=[m]=\bigl[m^+\bigr]r_B\InGroup\GK(\C,B).
 \end{aligned}
\end{equation}
Here \(m\) is a single weak scalar cycle with \([m]\in\GK(\C,B)\). For a regular square-zero extension \(Q\twoheadrightarrow D\) it
suffices to have the two continuous linear defect lifts on \(Q\).
\end{satz}
\begin{proof}
The lifts make the pullback an admitted cycle. Naturality, the product formula and scalar normal
form give \eqref{nuklearerproduktschritt}. In the last case Lemma~\ref{quadratnullparameter}
supplies the parameter for every prefix.
\end{proof}

\section{Classification of scalar-source words}\label{classification}
Let \(B\) be a regular graded Fréchet \(m\)-algebra and \(w=[u_1]\cdots[u_n]\)
a word in admitted cycles through regular intermediate algebras. For
\(w\in\GK_\bullet(\C,B)\), \(\bullet\in\{\mathrm{lift},\mathrm{eff}\}\), one has
\[
 \bigl\{[\eta]\in\PP(B)\mid x_\eta^B=w\bigr\}
                  =\bigl\{\Psi_B^\bullet(w)\bigr\}.
\]
The evaluation \(\Psi_B^\bullet\) is also defined on words through nonregular
algebras (Theorem~\ref{injective}).

\subsection{The quotient map \texorpdfstring{\(Q_B\)}{QB} and evaluation of a word}\label{evaluatefourier}
\phantomsection\label{quotientmap}The \textit{quotient map} imposes the
additional endpoint identifications of the effective presentation in
Definition~\ref{gkaxioms}. For any word \(w\) from \(\C\) to \(B\),
\[
 Q_B:\GKl(\C,B)\twoheadrightarrow\GKe(\C,B),\qquad
                   [w]_{\rm lift}\longmapsto[w]_{\rm eff}.
\]
For regular \(B\) and \(\xi=[\eta]\in\PP(B)\) write \(x_\xi^B=x_\eta^B\in\GK(\C,B)\)
for its Fourier class \eqref{fourierbeliebigesmodul}. Let \(e\in T_X(\C)\) be
the projection onto one even coordinate. The identity cycle
\(z_0=(\C,\lambda I,0)\) has exponential parameter \(-1\) on this line,
so the construction in Theorem~\ref{alleskalarfrei} gives
\[
 \delta_\C=[1-2e]\in\PP(\C),\qquad
 x_{\delta_\C}^{\C}=[z_0]=1_\C\in\GK(\C,\C).
\]
The parameter \(\delta_\C\) generates \(\PP(\C)\cong\Z\). Indeed, after finite reduction, if \(\Gamma\) is the coordinate
grading then \((1-\eta\Gamma)/2\) is an idempotent. Its rank minus the rank of \((1-\Gamma)/2\) is a
complete stable invariant and equals one on \(\delta_\C\). Here finite reduction follows by
truncation in norm and the symmetric correction \(b\bigl(\gamma(b)b\bigr)^{-1/2}\) near an invertible
symmetric parameter, applied also to paths relative to their finite endpoints.

For a word of admitted cycles \(u_j\) with \(\bigl[u_j\bigr]\in\GK\bigl(D_{j-1},D_j\bigr)\),
\(D_0=\C\), \(D_n=B\), the evaluation is
\[
 [u_1]\cdots[u_n]\longmapsto
 (L_{u_n}\circ\cdots\circ L_{u_1})(\delta_\C).
\]
Here \(L_{u_j}:\PP\bigl(D_{j-1}\bigr)\to\PP\bigl(D_j\bigr)\) is the action of one cycle,
constructed in Section~\ref{parameteractionsection}.

\subsection{Inverting the distinguished corner on parameters}\label{parametercornersection}
For a graded Fréchet \(m\)-algebra \(B\), let
\(\iota_B:B\to B^+\) denote the external unitization inclusion.
We first record a left inverse on parameters, independently of any
classification of cycles. Write \(\epsilon:B^+\to\C\) for the augmentation
and \(s:\C\to B^+\) for its scalar section. For a parameter \(\eta\)
over \(B^+\), put \(v=(s\epsilon)^+(\eta)\), extending the coefficient
map to unitized matrices. On \(X\oplus\Pi X\) let \(\widetilde\gamma\)
act by \(\gamma\) on entries and change both off-diagonal signs. Put
\begin{equation}\label{unitparam}
 \begin{aligned}
 h(v)&=\tfrac12\begin{pmatrix}1+v&1-v\\ v^{-1}-1&1+v^{-1}\end{pmatrix},\\
 d_s(\eta)&=h(v)^{-1}\diag\bigl(\eta,v^{-1}\bigr)\,\widetilde\gamma\bigl(h(v)\bigr).
 \end{aligned}
\end{equation}
The entries of \(h(v)\) commute and its determinant is one. Since
\(\diag\bigl(v,v^{-1}\bigr)\widetilde\gamma\bigl(h(v)\bigr)=h(v)\), we obtain
\[
 d_s(\eta)-I=h(v)^{-1}\diag(\eta-v,0)\,\widetilde\gamma\bigl(h(v)\bigr).
\]
This lies over \(B\) by the split augmentation. Twisted conjugation
preserves the symmetry equation. The formula respects smooth paths,
block sums and stabilization. Identify \(\Pi X\) with a second
copy of \(X\) by a fixed parity-exchanging coordinate permutation
and use the dual permutation on rows. If \(\eta\) comes
from \(B\), then \(v=I\) and \(d_s(\eta)=\diag(\eta,I)\). Thus
\[
 d_s(\iota_B)_*=\id_{\PP(B)} .
\]
This is the unitization case of \cite[Theorem~370]{lang}.

For a pair \((M,\Phi)\) over any coefficient \(B\), the corner
\(e=e_B:b\mapsto\diag\bigl(\kappa_B(b),0\bigr)\) satisfies
\[
 e_*:\PP(B)\xrightarrow{\ \cong\ }\PP(J_{B\oplus M}).
\]
For regular \(B\) this is \cite[Theorem~373]{lang}. Here is the
extension to the rows \(\ell\bigl(B^+\bigr)\). Write \(U=B^+\) and extend the
actions on \(M,\Phi\) in place. The kernel of the scalar augmentation of
\(J_{U\oplus M^+}\) is
\[
 H=\begin{pmatrix}B&\Phi\\ M&J_M\end{pmatrix}.
\]
The mixed blocks use their original topologies by inserting the unit
column or row of \(U\). The unital corner theorem for \(U\) and split
exactness of \(\PP\) for the two augmentations
\cite[Theorems~370 and~373]{lang} give \(\PP(B)\cong\PP(H)\).
Put \(A_0=\{b:bB=0\}\), \(M_0=\{m:mB=0\}\).
The closed graded ideal \(N_0=\left(\begin{smallmatrix}A_0&0\\M_0&0\end{smallmatrix}\right)\)
satisfies \(N_0 H=0\): \(\phi(M)\subset B\) and
\(\theta_{m_0,\phi}=0\) already on finite ranks. The quotient \(H_0=H/N_0\)
has the same parameter group by Lemma~\ref{quadratnullparameter}.

Let \(C_{12}\) be \(B\otpi\Phi\) modulo the closure of its finite tensors
acting as zero from \(M\) to \(B\). The block forms of the two algebras are
\[
 J_c=J_{B\oplus M}=\begin{pmatrix}B/A_0&C_{12}\\M/M_0&J_M\end{pmatrix},
 \qquad H_0=\begin{pmatrix}B/A_0&\Phi\\M/M_0&J_M\end{pmatrix}.
\]
For example, the lower left block sends \(m\otimes\ell(u)\) to
\(mu+M_0\), with inverse \(m+M_0\mapsto\theta_{m,\id_B}\).
The continuous even algebra map \(f:J_c\to H_0\) is the identity on the
three common blocks and sends \([b\otimes\phi]_{12}\) to \(b\phi\).
Products of two elements of \(H_0\) lift bilinearly to \(J_c\). Use
the entries of the product on the common blocks, and use
\[
 \mu(a,b)_{12}=[d\otimes\psi]_{12}+\ell_1(\phi,j),\qquad
 \ell_1\bigl(\phi,\theta_{x,\chi}\bigr)=\bigl[\phi(x)\otimes\chi\bigr]_{12}
\]
when \(a_{11}=d+A_0,\ a_{12}=\phi,\ b_{12}=\psi,\ b_{22}=j\).
Elements of \(A_0\) kill all row values. A finite zero rank on \(M\)
remains a zero row after composition with \(\phi\). These observations
give well-defined continuous maps on the projective quotients. On ranks,
and hence by continuity, \(f\mu(a,b)=ab,\ \mu(fx,fy)=xy\).

After amplification by \(R_X\) the same identities hold. To see the
effect on parameters use the function \(\psi_s\) in the proof of
Theorem~\ref{alleskalarfrei} and \(h_2(z)=\bigl(\psi_1(z)-1\bigr)/(z-1)^2\).
For \(u=1+k\) symmetric over \(H_0\), put \(b=1+\mu\bigl(k,kh_2(u)\bigr)\);
then \(f^+(b)=\psi_1(u)\). The amplified kernel annihilates its source
algebra by the second identity for \(\mu\). Consequently
\(b\Bigl(1-\bigl(\gamma(b)b-1\bigr)/2\Bigr)\) is a symmetric lift of the flattened parameter.
For \(u=f^+(v)\) the construction gives \(\psi_1(v)\) itself. The same
calculation on paths proves that \(f_*\) is invertible. Since \(fe\)
is inclusion into \(H\) followed by its square-zero quotient, the
assertion about \(e_*\) follows.

We shall also need to compare the two free corners before and after
unitization. Denote the quotient by \(p:H\to H_0\) and the inclusion by
\(j:H\to J^+=J_{B^+\oplus M^+}\). Let \(i_M,i_M^+\) insert the
\(J_M\)-block into \(J_c,J^+\), respectively. The extension of the
coefficient action by the identity leaves \(J_M\) unchanged. On parameter
groups the map
\[
 \Theta_M=j_*p_*^{-1}f_*:\PP(J_c)\longrightarrow\PP\bigl(J^+\bigr)
\]
satisfies
\[
 \Theta_M(e_B)_*=(e_{B^+})_*(\iota_B)_*,\qquad
 \Theta_M(i_M)_*=\bigl(i_M^+\bigr)_* .
\]
Indeed \(fe_B\) and \(fi_M\) are the projections under \(p\) of the
two corresponding diagonal block inclusions into \(H\). For regular \(B\) the corresponding map \(\Theta_M\) is induced
directly by extending the ranks on the free coordinate from \(B\)
to \(B^+\). In the lower left block this is well defined since
\(mB=0\) implies \(\phi(m)B=0\) for every row \(\phi\), hence \(m=0\)
by the right approximate identity and separation. The upper right
block is a row on \(M\), and the diagonal blocks extend by inclusion.
In general the comparison is needed on classes.
If \(B\ne0\) and \(B^2=0\), then \(e_B=0\), whereas
\(L_{\iota_B(b)}1=b\) on \(B^+\). Hence a homomorphism
\(J_c\to J^+\) carrying the first corner to the second need not exist.

\phantomsection\label{freeamplification}We now define the free Fourier
class for every \(D\). Use the distinguished rows \(\Phi_D\) of
Section~\ref{coefficienttopology} and the rows \(\Phi_D\otpi Y\) on
\(X_D=X\otpi D\). For any functional pair \(N\) there is a continuous
even algebra map
\[
 R_X\otpi J_N\longrightarrow J_{X\otpi N},\qquad
 \theta_{v,\ell}\otimes\theta_{m,\phi}
 \longmapsto\theta_{v\otimes m,\,\phi\otimes\ell}.
\]
Tensoring a finite null rank in either factor with a rank in the other
gives a null rank. The projective estimate gives descent to the closed
kernels, and multiplication follows on rank-one generators.
Composition with \(\id_{R_X}\otimes\kappa_D\) gives
\(\chi_D:T_X(D)\to J_{X_D}\). For \(\xi=[\eta]\in\PP(D)\) write
\[
 \mathcal F_{X_D}(\eta):=\mathcal F_{X_D}\bigl(I+\chi_D(\eta-I)\bigr),\qquad
 x_\xi^D=\bigl[\mathcal F_{X_D}(\eta)\bigr]\InGroup\GK(\C,D).
\]
On the right the argument is a parameter on the pair \(X_D\).
Along a symmetric parameter path, the square-defect formula at the end of
the proof of Theorem~\ref{alleskalarfrei} gives smooth projective lifts.
Identity blocks are degenerate and block sum gives cycle addition.
This extends the original Fourier class for regular \(D\).

\subsection{The exponential parameter and the two Fourier identities}\label{parameteractionsection}
For an active scalar operator \(G\) on \(Z\), let
\(\mathfrak R_B(Z,G)\in\PP(B)\) be its transferred exponential parameter.
Take \(-\exp(-\pi iG)\) in \(1+R_Z\), lift its stable class through
\(J_Z\to R_Z\) by Lemma~\ref{quadratnullparameter}, insert it in the
\(J_Z\)-block of \(J_{B\oplus Z}\) on one even external coordinate, and
apply \(e_*^{-1}\). For \(d=I-G^2\) the exponential minus \(I\) is
\(a(d)+G b(d)\), where
\[
 a(s)=-1-\cos\bigl(\pi\sqrt{1-s}\bigr),\qquad
 b(s)=i\,\frac{\sin\bigl(\pi\sqrt{1-s}\bigr)}{\sqrt{1-s}} .
\]
Both functions are entire by their power series and vanish at zero.
These series converge in the represented \(m\)-algebra; \(G\) acts
continuously on its ideal. For scalar action \(\lambda P\), first compress to \(PZ\).
For an admitted cycle \(u\) with \([u]\in\GK(D,B)\), the operator formula
of Theorem~\ref{relativesynthetischefusion} on the representation of \(u\) defines
\[
 L_u:\PP(D)\longrightarrow\PP(B),\qquad
 [\eta]\longmapsto\mathfrak R_B\bigl(m_u(\eta)\bigr).
\]
This evaluation uses the projective lifts at individual tensors,
so is defined for arbitrary coefficient objects. It adds under direct
sums and agrees with relative transfer over regular \(B\).

\begin{lemma}[The two Fourier identities]\label{reversepar}
For a Fourier parameter \(\eta\) over \(B\) as in \eqref{param} and an admitted
scalar cycle \(z\) with \([z]\in\GK(\C,B)\), with polynomial
normalization \(z^{\rm n}\), one has
\[
  \mathfrak R_B\bigl(\mathcal F_{X_B}(\eta)\bigr)=[\eta],
  \qquad L_{z^{\rm n}}(\delta_\C)=\mathfrak R_B(z).
\]
For an admitted normalized continuation \(c=(M,\rho,T_0)\) with \([c]\in\GK\bigl(\Sc(\R),B\bigr)\), restrict to its active reducing block,
where \(T_0^2=1\) and \(\rho\) extends unitally to \(\Sc(\R)+\C1+\C q\). Set
\(\epsilon_q=\bigl[-\exp(-\pi i q)\bigr]\in\PP\bigl(\Sc(\R)\bigr)\) on one even coordinate. Then
\begin{equation}\label{leftindividual}
 L_c\bigl(\epsilon_q\bigr)=
 \mathfrak R_B\bigl(M,\lambda I,\rho(q)+\rho(h)T_0\bigr).
\end{equation}
This holds separately for each continuation, including the one with \(-T_0\).
\end{lemma}
\begin{proof}
Put \(\mathfrak e(u)=-\exp(-\pi i u)\). For a scalar variable \(\zeta\in\C^\times\),
formula~\eqref{fourierbeliebigesmodul} gives \(F_\zeta\) with \(U_\zeta=\zeta p_++p_-\). The reverse
Fourier comparison \cite[Theorem~378 and Lemma~379]{lang} gives, after adjoining an identity
summand, a based homotopy of holomorphic families
\[
 \mathfrak e\bigl(F_\zeta\bigr)\oplus1\ \sim\ 1+(\zeta-1)e .
\]
The homotopy is symmetric under inversion of \(\zeta\) and grading. Its difference from one, with
all path derivatives, is trace class uniformly on compact annuli. This is the operator comparison
before passing to cycle classes. In particular the entire division \(\bigl(\mathfrak e(u)-1\bigr)/\bigl(1-u^2\bigr)\)
converts the lifted square defect into a lifted exponential. If \(\sum_n C_{s,n}\zeta^n\) is the
Laurent expansion of the difference from one, its value at \(\zeta=1\) is zero. Substitution of
\(\eta\) is therefore
\[
            \sum_{n\in\Z} C_{s,n}\otimes(\eta^n-1).
\]
For each submultiplicative seminorm the norms of \(\eta,\eta^{-1}\) are finite. Cauchy estimates on
a larger annulus give convergence with all \(s\)-derivatives in the projective topology of the compact operators. The
last coordinate carries \(I+\chi_B(\eta-I)\). To read off its class,
place it on one even external coordinate in \(J_{B\oplus X_B}\).
After stabilization, rotate its copy of \(X\) onto the external \(X\)
over the free \(B\)-line. The two coordinate pairs are complemented and
even-isomorphic, including their rows. The rotation acts on the
parameter algebra itself since
\[
 R_X\otpi J_{B\oplus X_B}=J_{X\otpi(B\oplus X_B)}
\]
by the finite-coordinate argument of \eqref{zweifachrohideal}, which
uses no regularity of \(B\). On rank tensors this rotation
puts exactly \(\kappa_B\) on the coefficient of each matrix entry.
Thus the resulting class is \((e_B)_*[\eta]\), proving the first
identity without any faithfulness assumption on \(\kappa_B\).

For \eqref{leftindividual} write \(s(u)=\sin(\pi u/2)\),
\(v(u)=\cos(\pi u/2)\). We first distinguish the parameter variable
\(y\) from the Fourier variable \(x\). Set \(\chi_r=(1-r)\chi+r q\).
In the input use \(\mathfrak e\bigl(\chi_r(y)\bigr)\) from \(r=1\) to \(0\).
Next use the outer profiles \(\Bigl(s\bigl(\chi_r(x)\bigr),v\bigl(\chi_r(x)\bigr)\Bigr)\) from
\(r=0\) to \(1\). These paths give
\[
 \mathfrak e\bigl(q(y)\bigr)\ \leadsto\ \mathfrak e\bigl(\chi(y)\bigr),\qquad
 \bigl(q(x),h(x)\bigr)\ \leadsto\ \Bigl(s\bigl(q(x)\bigr),v\bigl(q(x)\bigr)\Bigr).
\]
The input differs from one on a fixed compact set. The cosine profiles
and their products with the sine profiles are smooth paths in \(\Sc(\R)\).
Their crossed Fourier blocks vary smoothly in trace norm, so the
square-defect formula of Theorem~\ref{parameterbeliebigerrechter} lifts
throughout. Set \(\omega=\rho^+\bigl(\mathfrak e(\chi)\bigr)\),
\(V_T=R\otimes T_0\). The initial diagonal blocks of the next path are
\[
 M_{s(q)}+M_{v(q)}V_T,\qquad
 -\beta_\omega\bigl(s(q)\bigr)-\beta_\omega\bigl(v(q)\bigr)V_T .
\]
The first squares to \(I\) by reflection. The second is the deformed
product on the parity-reversed copy. On a scalar
amplification \(K\) put \(\mathcal T_K=\Gamma_K\otimes T_0\) and \(\partial H=\mathcal
T_KH-\gamma(H)\mathcal T_K\). For the odd Fourier comparison operator \(D\) set \(S=s(D)\),
\(C=v(D)\). The calculation which controls continuation is
\[
 (S+C\mathcal T_K)^2-1
     =\partial(CS)-\partial(C)S+C\partial(C)\mathcal T_K .
\]
The off-diagonal Fourier blocks of \(h,qh\) are trace class. In the deformation of the Fourier
matrix to the shift, the nonconstant terms of \(C,CS\) are trace-class families divisible by
\(1-u^2\). For the first interpolation the relevant assertions are
\[
 D_t^2-(D_t^\circ)^2,\quad
 (D_t-D_t^\circ)\bigl(1-(D_t^\circ)^2\bigr)
       \in \bigl(1-u^2\bigr)\mathcal O\bigl(\C,\mathcal S_1(K)\bigr),
\]
where \(D_t\) scales both off-diagonal entries of \(F_{\mathfrak e(u)}\) by \(t\), and \(D_t^\circ\)
is the same matrix at Fourier parameter \(1\). These identities follow by multiplying the four
Fourier blocks and using \(q^2+h^2=1\). The ensuing profile and shift homotopies, including their
trace-class estimates, are given in \cite[Theorem~384 and Lemmas~385--386]{lang}. At the shift
endpoint the first even coordinate carries \(u\) and its complement an exact involution. Evaluation
at \(u=\chi\) leaves \(\rho(q)+\rho(h)T_0\) on that coordinate. The admitted defect lift of \(T_0\)
and the displayed square identity give actual smooth projective lifts all along the comparison. The proof
uses each continuation on its own and preserves \(2\)-torsion.

For the scalar generator write \(z=(M,\lambda P_0,F)\) and
\(Q_0=I-P_0\). Before applying \eqref{rightnormal}, compress by the path
\[
 F_a=P_0FP_0+Q_0FQ_0+(1-a)(P_0FQ_0+Q_0FP_0),\qquad 0\le a\le1 .
\]
Both mixed entries lift by the commutator with \(P_0\). Expanding the
square and then the polynomial normalization gives smooth lifts along
the path. The inactive part has identity input in the Fourier formula.
It remains to normalize \(G=P_0FP_0|_{P_0M}\). With \(r=I-G^2\) the
normalized operator on \(P_0M\oplus\Pi(P_0M)\) is
\[
 T_0=\begin{pmatrix}G(I+r/2)&r(3I+r)/4\\ r&-G(I+r/2)\end{pmatrix}.
\]
The order matters. For \(P_0=E_{11}\), \(F=E_{12}+E_{21}\)
on \(\C^{1|1}\), normalizing \(F\) directly gives zero in the upper
right block since \(F^2=I\). Compression first gives \(G=0\) and
hence \(r(3I+r)/4=I\) on the active line.
Write \(P\) for the first projection and add an inactive flip on
\(\bigl(\ell^2\oplus\Pi\ell^2\bigr)\otpi P_0M\). Pairing the countably many
coordinates of opposite parity, including the original reversed copy,
gives an odd involution \(J\) on the complement of \(P\).
Keep the notation \(T_0\) for the extended operator. Represent \(\C
e\oplus\mathrm{Cl}_1\) by sending its central projection \(e\) to \(P\) and its odd generator on the
Clifford summand to \(0\oplus J\). For this generator \(g\) one has \(1-g^2=e\) and \(\mathfrak
e(g)=1-2e\). The same entire calculation at \(g\) applies since the errors contain
\(1-g^2\). It yields
\[
 s(g)+v(g)T_0=(0\oplus J)+PT_0
   =\begin{pmatrix}G(1+r/2)&PT_0(1-P)\\0&J\end{pmatrix}.
\]
The upper right entry is \(r(3+r)/4\) on the original parity-reversed copy and zero on the padding.
This entry and \(Gr/2\) have projective lifts. Scaling both to zero leaves \(G\oplus J\), proving the
second identity \cite[Corollaries~387--388]{lang}.
\end{proof}

\subsection{Recovering the Fourier parameter from the scalar class}\label{recoverclasssection}
\begin{satz}[Recovery of the parameter from the scalar class]\label{injective}
Let \(B\) be a regular graded Fréchet \(m\)-algebra. In both presentations
there is a homomorphism
\[
 \Psi_B^\bullet:\GK_\bullet(\C,B)\longrightarrow\PP(B),\qquad
 \Psi_B^\bullet\bigl(x_\eta^B\bigr)=[\eta],\qquad
                 \bullet=\mathrm{lift},\mathrm{eff}.
\]
It satisfies
\[
                 \Psi_B^{\rm lift}=\Psi_B^{\rm eff}\circ Q_B .
\]
For any two Fourier parameters over \(B\) this gives
\[
 x_\eta^B=x_\omega^B\ \text{in }\GK_\bullet(\C,B)
       \quad\Longleftrightarrow\quad
       \eta\simeq_{\rm st}\omega .
\]
\end{satz}
\begin{proof}
Extend the word evaluation of Section~\ref{evaluatefourier} additively.
To descend to \(\GK_\bullet(\C,B)\), each defining relation must preserve
the action on every input parameter. Even pair isomorphisms preserve the corner and exponential
constructions. Smooth fixed-pair homotopies give smooth paths by the
square-lift formula. A normalized degenerate cycle has \(C_f=0\), so
its product operator squares to \(I\). The opposite is checked on
\(M\oplus\Pi M\), with representation \(\diag(\rho,\rho\gamma_D)\),
using the path
\[
 \begin{pmatrix}\cos(t)F&\sin(t)I\\ \sin(t)I&-\cos(t)F\end{pmatrix},
                 \qquad 0\le t\le\pi/2 .
\]
Its commutator is diagonal and scaled by \(\cos t\); its square defect
is scaled by \(\cos^2t\). The endpoint is a degenerate flip.

For an even algebra homomorphism \(f\), direct substitution in
\(\Theta(\eta-I)\) gives \(L_{f^*u}=L_u f_*\).
On the cycle \(h_g\) the matrix conjugation after
Theorem~\ref{parameterbeliebigerrechter} is the universal Fourier matrix
with coefficients \(\kappa_Bg(d)\) on the distinguished block.
Lemma~\ref{reversepar} and the inverse corner therefore give \(L_{h_g}=g_*\),
including the identity at nonregular coefficients.

For later use the analytic parameter action of any represented
\(a:D\to Y_y\), with \(p_a:P_a\to D\), is
\begin{equation}\label{actonp}
 \begin{aligned}
 L_{a,\Delta}&=L_{k_{P_a}}(p_a)_*^{-1}=L_y^\Delta a_*,
 &L_y^\Delta&=L_{\id_{Y_y},\Delta},\\
 L_{af,\Delta}&=L_{a,\Delta}f_*,
 &\bigl(k_y\bigr)_* L_{a,\Delta}&=\bigl(i_ya\bigr)_* .
 \end{aligned}
\end{equation}
The first line uses Lemma~\ref{quadratnullparameter} with fixed endpoints.
Pulling back the defect coordinates gives the graph for \(af\). Thus the
first line and naturality are operator identities, also when the enlarged
cycle has only represented defects.

To check \eqref{kkpresentation}, put \(Y=Y_y,\ H=X_y\). The operator \(F\)
multiplies \(H\) continuously on both sides: use the ideal property of
\(R_N\), \eqref{defekte} and
\(\bigl[F^2,\pi(d)\bigr]=F C(d)+C(\gamma d)F\) on the displayed generators.
The quotient algebras are locally \(m\)-convex by
\cite[Lemmas~392--393 and Theorem~394]{lang}. With \(0\le t\le1\)
normalize \(tF\) by \eqref{rightnormal}, giving a multiplier involution
\(S_t\). In the product calculation over \(H\), keep the representation
\(b\mapsto\diag\bigl(i_y(b),0\bigr)\) and \(\Omega\) fixed. Its commutator with \(S_t\) has entries smooth in \(H\).
The crossed blocks of \(h,qh\) give
\[
  \bigl(t\mapsto G_t^2-I\bigr)\in C^\infty\bigl([0,1],J_{W_0}\otpi H\bigr),\qquad
  W_0=\Pi\bigl(L\otpi X\otpi(\C\oplus\Pi\C)\bigr).
\]
The resulting exponential path gives the target comparison of
\cite[Theorem~390]{lang}. For clarity, choose one even coordinate
\(p_0\) of \(W_0\). The padded pair \(N\) already contains the free
\(B\)-line. Rotate the extra free summand used in the transfer onto that
line in the \(p_0\)-coordinate after stabilization. With \(e_N:B\to J_N\)
the free corner, \(j_X:J_N\to H\) the represented rank map and
\(h_{W_0}(x)=p_0\otimes x\), the comparison at \(t=1\) is
\[
  \bigl(\id_{J_{W_0}}\otimes j_X\bigr)\bigl(p_0\otimes e_N(b)\bigr)=h_{W_0}\bigl(k_y(b)\bigr).
\]
The same rank map carries the commutator lifts and hence the exponential
to their represented values. At \(t=0\) the operator is the homomorphism
flip for \(i_y\). The first identity of Lemma~\ref{reversepar}, with
the same rotation of scalar coordinates, now gives
\[
  (h_{W_0})_*\bigl(k_y\bigr)_*L_y^\Delta(\xi)=(h_{W_0})_*\bigl(i_y\bigr)_*\xi .
\]
This corner is injective on parameters by the unital corner theorem for
\(H^+\) and split injectivity of \(\PP(H)\to\PP\bigl(H^+\bigr)\).
Cancelling it proves the target identity on every input, in particular
the \(KK\)-relation whenever its two arrows occur in the presentation.

The cycle \(E_\C\) sends \(\delta_\C\) to \(\epsilon_q\) by its scalar
profile. Since \(\PP(\C)=\Z\delta_\C\), \eqref{leftindividual} checks
the weak scalar relation on its entire parameter group, separately
for the flip and each prescribed normalized pullback.

It remains to compare the endpoints of an effective path over
\(B_I=C^\infty\bigl([0,1],B\bigr)\). At \(t=0,1\) the map
\[
 j_t:J_M\longrightarrow J_{M_t},\qquad
       \theta_{x,\phi}\longmapsto\theta_{u_t x,v_t\phi}
\]
is an even continuous algebra homomorphism. A finite zero relation
vanishes on \(u_t(M)B^+\), whose linear span is dense. This gives
descent to the rank quotient. The intertwining identity for columns
also sends \(K_M\) into \(K_{M_t}\) by density. Both conclusions
persist after amplification and adjoining a free coordinate.

Use the defect graph \(p_I:P_I\to D\) of the whole path and lift the
input to \((p_I)_*^{-1}\xi\). The maps
\((d,c,h)\mapsto(d,j_tc,j_th)\) into the endpoint graphs preserve this
lift on classes. For the resulting active pair \(Z\) extend the
coefficient action to \((B_I)^+\) in place, keeping all original
rows and columns. Insert the exponential class in the \(J_Z\)-block
of \(J_{(B_I)^+\oplus Z^+}\) and invert its unital corner. This gives
one class \(\zeta\in\PP\bigl((B_I)^+\bigr)\). The rank maps on the unitized
pairs commute with the free corners and with insertion of the active
blocks. At the endpoint pair \(Z_t\), the two identities for
\(\Theta_{Z_t}\) in Section~\ref{parametercornersection} give
\[
 \begin{aligned}
 (e_{B^+})_* \bigl(\ev_t^+\bigr)_*\zeta
   &=\Theta_{Z_t}(e_B)_* L_{u(t)}(\xi)\\
   &=(e_{B^+})_*(\iota_B)_* L_{u(t)}(\xi).
 \end{aligned}
\]
Thus \(\bigl(\ev_t^+\bigr)_*\zeta=(\iota_B)_*L_{u(t)}(\xi)\).
This extends the regular-target comparison of \cite[Theorem~396]{lang}.
The two evaluations of the smooth parameter family agree on classes.
Applying \eqref{unitparam} proves equality of the endpoint actions,
so the evaluation descends in both presentations.

On a Fourier cycle the two identities of Lemma~\ref{reversepar} give
\(\Psi_B^\bullet\bigl(x_\eta^B\bigr)=[\eta]\).
\end{proof}
\Needspace{7\baselineskip}
\subsection{Classification through regular intermediate algebras}
\begin{satz}[Classification for regular intermediate coefficients]\label{classifyall}
Let \(B\) be regular. In either presentation let \(W_B^\bullet\) be the
subgroup of \(\GK_\bullet(\C,B)\) generated by finite words in admitted
cycles whose intermediate coefficients are regular. Then
\[
 \Phi_B^\bullet:\PP(B)\xrightarrow{\ \cong\ } W_B^\bullet,\qquad
                    [\eta]\longmapsto x_\eta^B .
\]
Its inverse evaluates an admitted word \(w=[y_1]\cdots[y_n]\) at the scalar
identity parameter \(\delta_\C\):
\[
 (\Phi_B^\bullet)^{-1}(w)=\Psi_B^\bullet(w)
              =L_{y_n}\cdots L_{y_1}(\delta_\C).
\]
The quotient map restricts to the isomorphism
\[
 Q_B\big|_{W_B^{\rm lift}}:W_B^{\rm lift}\xrightarrow{\ \cong\ } W_B^{\rm eff},
 \qquad
 Q_B\circ\Phi_B^{\rm lift}=\Phi_B^{\rm eff}.
\]
On the full groups one has
\[
 \GK_\bullet(\C,B)=\Phi_B^\bullet\bigl(\PP(B)\bigr)\oplus\ker\Psi_B^\bullet .
\]
\end{satz}
\begin{proof}
Start with the scalar identity and multiply by the successive admitted
cycle generators, applying Theorem~\ref{parameterbeliebigerrechter} at
each step. Theorem~\ref{alleskalarfrei} gives a Fourier representative
of the result. Direct sums and opposites treat signed sums. Conversely a
Fourier class is itself a scalar cycle. Theorem~\ref{injective} gives
injectivity and the splitting. Both presentations have the same Fourier
representatives and \(Q_B\) maps one to the other.
\end{proof}

For a fixed list of allowed objects there is a second application.
Let \(v\in\GK(D,B)\) satisfy \([p]v=[k_P]\) for the full defect graph of
\(a:D\to Y_y\), where this comparison is defined. Given \(\xi=[\eta]\),
one has, in either presentation,
\[
 \Psi_B^\bullet\bigl(x_\eta^Dv\bigr)
   =L_v(\xi)=L_{k_P}\bigl(p_*^{-1}\xi\bigr)=\Psi_B^\bullet\Bigl(\bigl[m_a(\eta)\bigr]\Bigr) .
\]
The last equality follows on the operator itself, since \(\rho p\) acting
on a lift of \(\eta-I\) gives \(\rho\) acting on \(\eta-I\).
If \(x_\eta^Dv\in W_B^\bullet\), the two scalar classes coincide already
for this list of objects. Without a known Fourier representative the
display gives their parameter values; the triangular construction of
Theorem~\ref{relativesynthetischefusion} supplies a class comparison in
the indicated enlargement.

\section{The symbol of an incoming parameter}\label{symbols}
Let \(y=(N,\pi,F)\) be an admitted padded cycle with \([y]\in\GK(A,B)\),
where \(A,B\) and \(Y_y=R_N+\pi(A)\) are regular graded coefficients
\textup{(Definition~\ref{regularcoeff}, \eqref{cyclealgebras})}.
Put \(I=\pi^{-1}(R_N)\). First suppose that \(I\) is closed. With \(C=A/I\),
the two symbol maps and the image of the second on Fourier parameters are
\[
 \begin{aligned}
 q_A&:A\twoheadrightarrow C,   &q_A(a)&=a+I,\\
 q_Y&:Y_y\twoheadrightarrow C, &q_Y\bigl(r+\pi(a)\bigr)&=a+I,\\
 S_y&=(q_Y)_*\PP\bigl(Y_y\bigr)\subseteq\PP(C).
 \end{aligned}
\]
The following exactness calculation uses the projective Fourier standard. For graded Banach
\(K\)-theory compare Van Daele \cite{v68vd}.

\subsection{Fourier parameters of a closed ideal}
Write \(X=\ell^1(\mathbb N)\), \(Y=c_0(\mathbb N)\) for its chosen
rows, and \(T(E)=\bigl(X\otpi Y\bigr)\otpi E\). Both coordinate parities
occur infinitely often. Let \(J\) be a closed graded two-sided ideal
of a Fr\'echet \(m\)-algebra \(E\), with the subspace topology. Write
\[
 i:J\hookrightarrow E,\qquad q:E\twoheadrightarrow E/J,\qquad
 L=\ker\bigl(T(q):T(E)\longrightarrow T(E/J)\bigr).
\]
All parameter units below are the adjoined identities. Write
\(p_T\) for the projective seminorm induced by the two coordinate
norms and a submultiplicative seminorm \(p\) on \(E\).

\begin{lemma}[A three-factor lift to the ideal]\label{v68-triple}
For a closed graded ideal \(i:J\hookrightarrow E\) as above, use
\(T(E)=T_X(E)\) of \eqref{param} and put
\[
 q:E\twoheadrightarrow E/J,\qquad L=\ker T(q).
\]
The map \(T(i)\) is injective. There is a continuous trilinear map
\[
 m:T(E)\times L\times T(E)\longrightarrow T(J),\qquad
               T(i)m(u,k,v)=ukv .
\]
In particular the inclusion of \(1+T(J)\) in \(1+L\) gives a bijection
between their stable smooth homotopy classes of symmetric elements,
where the paths on the latter side are taken in \(1+L\).
\end{lemma}
\begin{proof}
The finite simultaneous truncations of rows and columns are
contractions on the two coordinate factors and converge strongly to
the identity on each projective tensor product. Indeed they converge
on elementary tensors, which are dense, and are contractions in every
\(p_T\). Each finite matrix over \(J\) embeds entrywise in the matrix
algebra over \(E\). Applying the truncations proves injectivity.

For \(\phi\in X'\) and \(z\in X\), let \(k(\phi,z)\in E\) denote
the contraction of the two coordinate factors of \(k\). Then
\(q\bigl(k(\phi,z)\bigr)=0\), and
\(p\bigl(k(\phi,z)\bigr)\le\|\phi\|\|z\|p_T(k)\). In the free matrix convention
of \eqref{rank}, set
\[
 m(x\otimes\phi\otimes d,\ k,\ z\otimes\psi\otimes e)
              =x\otimes\psi\otimes d\,k(\phi,z)\,e .
\]
Its coefficient lies in \(J\), with \(p\)-bound \(p(d)\|\phi\|\|z\|p_T(k)p(e)\). Thus
\[ (p|_J)_T\bigl(m(u,k,v)\bigr)\le p_T(u)p_T(k)p_T(v).\]
Restrictions of the defining seminorms of \(E\) generate the topology
of \(J\). Completion proves the first assertion about \(m\).

For an invertible complex variable define
\[
 \psi_s(z)=z\exp\!\left(-\tfrac{s}{2}\bigl(z-z^{-1}\bigr)\right),\quad
 H(z)=\frac{\psi_1(z)-1}{(z-1)^3},\qquad 0\le s\le1 .
\]
The function \(H\) is holomorphic on \(\mathbb C^\times\), since
\(\psi_1(e^w)=\exp(w-\sinh w)=1+O\bigl(w^3\bigr)\) at zero. Also
\(\psi_s\bigl(z^{-1}\bigr)=\psi_s(z)^{-1}\) and \(\psi_s(1)=1\).
For a symmetric \(b=1+k\) with \(k\in L\), the path \(\psi_s(b)\)
stays symmetric in \(1+L\). The endpoint has the lift
\begin{equation}\label{v68-cubic}
            \psi_1(b)-1=T(i)m\bigl(k,k,k H(b)\bigr).
\end{equation}
Laurent series evaluate in the unitized Fr\'echet \(m\)-algebra.
In each submultiplicative seminorm the norms of \(b,b^{-1}\) bound
the two tails by scalar series on a compact annulus enlarged on both
sides. The same calculation in the smooth path algebra applies to a
smooth family, since its inverse is its grading. The unit plus the
right-hand lift in \eqref{v68-cubic} is symmetric by injectivity of
\(T(i)\). This proves surjectivity on relative homotopy classes. Given
a homotopy in \(1+L\) between images of two parameters from \(J\),
apply \eqref{v68-cubic} along it. At its endpoints the lifts equal
the flattened original parameters by injectivity. The two flattening
paths over \(J\) complete the required homotopy. Stabilizing by identity
blocks commutes with every formula. Paths can be joined using smooth
reparametrizations constant near their endpoints.
\end{proof}

\begin{satz}[Half-exactness of the Fourier parameter group]\label{v68-exact}
Let \(J\) be a closed graded two-sided ideal of a Fréchet \(m\)-algebra \(E\),
with its subspace topology. For the inclusion \(i\) and quotient \(q\) in
\[
 0\longrightarrow J\xrightarrow{i}E\xrightarrow{q}E/J\longrightarrow0
\]
the Fourier parameter groups \eqref{introst} satisfy
\begin{equation}\label{v68-exactid}
    \ker\bigl(q_*:\PP(E)\to\PP(E/J)\bigr)
             =\operatorname{im}\bigl(i_*:\PP(J)\to\PP(E)\bigr).
\end{equation}
\end{satz}
\begin{proof}
Take a representative \(b\) of a class in the kernel. After a common
stabilization choose a smooth symmetric path \(v(t)\) from \(q^+(b)\)
to \(1\) in the amplified quotient, where \(q^+\) here denotes the
unitization of \(T(q)\). Its logarithmic derivative satisfies
\[
   c(t)=\tfrac12 v'(t)v(t)^{-1}\in T(E/J),\qquad
              v'=cv-v\gamma(c).
\]
The map \(T(q)\) is a Fr\'echet surjection by the projective quotient
property. A smooth lift \(\widetilde c(t)\) exists by applying the
same property to \(C^\infty\bigl([0,1]\bigr)\otpi T(q)\), using the smooth path
identification in Lemma~\ref{quadratnullparameter}. Solve
\(g'=\widetilde c g,\ g(0)=1\) in the unitization of \(T(E)\).
The ordered integrals of degree \(n\) are bounded in each defining
seminorm by \(\sup_t p_T\bigl(\widetilde c(t)\bigr)^n/n!\). The right equation
\(\bigl(g^{-1}\bigr)'=-g^{-1}\widetilde c\) gives the inverse. The product
rule and uniqueness, checked by conjugating by \(q^+(g)\) or in each
Banach completion, give
\[
  \widetilde v(t)=g(t)b\gamma\bigl(g(t)\bigr)^{-1},\qquad
  q^+\bigl(\widetilde v(t)\bigr)=v(t).
\]
Thus \(b\) is smoothly homotopic to a symmetric element of \(1+L\).
Lemma~\ref{v68-triple} represents its class by a parameter over \(J\).
The reverse inclusion follows from \(qi=0\).
\end{proof}

\Needspace{21\baselineskip}
\subsection{Splitting the symbol map}
\begin{satz}[The compact ideal and the symbol]\label{decomp}
Let \(y=(N,\pi,F)\) be an admitted padded cycle with \([y]\in\GK(A,B)\),
for regular graded \(A,B\) and regular \(Y_y=R_N+\pi(A)\) as in
\eqref{cyclealgebras}. Suppose \(I=\pi^{-1}(R_N)\) is closed. Put
\[
 \begin{aligned}
 q_A&:A\twoheadrightarrow A/I,    &q_A(a)&=a+I,\\
 q_Y&:Y_y\twoheadrightarrow A/I, &q_Y\bigl(r+\pi(a)\bigr)&=q_A(a),\\
 S_y&=(q_Y)_*\PP\bigl(Y_y\bigr)\subseteq\PP(A/I).
 \end{aligned}
\]
Write \(s_y=\pi\), let \(j_y:B\to Y_y\) be the distinguished corner of
\eqref{cyclearrows}, and put \(L=L_y^\Delta=L_{\id_{Y_y},\Delta}\)
for the parameter action defined by the defect graph in \eqref{actonp}.
There is an isomorphism
\[
 \PP\bigl(Y_y\bigr)\xrightarrow{\ \cong\ }\PP(B)\oplus S_y,\qquad
            p\longmapsto \bigl(L(p),(q_Y)_*p\bigr).
\]
In particular
\begin{equation}\label{sumcriterion}
 p\in \bigl(s_y\bigr)_*\PP(A)+\bigl(j_y\bigr)_*\PP(B)
       \quad\Longleftrightarrow\quad
 (q_Y)_*p\in(q_A)_*\PP(A).
\end{equation}
For a Banach source \(A\) the same conclusions hold for arbitrary \(I\) upon taking \(C=A/\overline I\).
\end{satz}
\begin{proof}
For closed \(I\), the normal-form topology identifies \(R_N\) with the closed kernel of \(q_Y\): the
map \(I\to R_N\) induced by \(\pi\) is continuous by the closed graph theorem, and the open mapping
theorem gives the identification. Half-exactness (Theorem~\ref{v68-exact}) gives
\[
       \ker(q_Y)_*=\im\Bigl(\PP(R_N)\longrightarrow\PP\bigl(Y_y\bigr)\Bigr).
\]
The free corner \(B\to J_N\) and its square-zero quotient \(J_N\to R_N\) induce parameter isomorphisms.
Their composite into \(Y_y\) is \(j_y\). Moreover \(L\bigl(j_y\bigr)_*=1\) and \(L\bigl(s_y\bigr)_*=L_y\), by the corner
identity and pullback in \eqref{actonp}. Consequently the section \(h_y\) and the inverse of the displayed
isomorphism are
\[
 \begin{aligned}
 h_y(s)&=p-\bigl(j_y\bigr)_*L(p) &&\bigl((q_Y)_*p=s\bigr),\\
 (\beta,s)&\longmapsto \bigl(j_y\bigr)_*\beta+h_y(s).
 \end{aligned}
\]
The first line is independent of the lift \(p\). Since \(q_Ys_y=q_A\),
this also proves \eqref{sumcriterion}.

For Banach \(A\), use \(V=R_N\rtimes_\pi A\) and the maps
\[
       \tau(r,a)=r+\pi(a),\qquad t(r,a)=a,\qquad
       \ker\tau=K=\Bigl\{\bigl(-\pi(i),i\bigr):i\in I\Bigr\}.
\] If the two symbol classes agree, lift their
smooth comparison using logarithmic transport as in Theorem~\ref{v68-exact} so that the symbol
representatives agree. Lift the parameter over \(Y_y\) linearly to \(1+T(V)\). Its \(A\)-coordinate
\(u\) differs from the chosen symmetric lift \(v\) by an element of
\(\ker T\bigl(A\to A/\overline I\bigr)\). The image of \(R_X\otimes\overline I\)
is dense in this kernel by the projective quotient property, and finite
tensors over \(I\) are dense in that image. Subtracting the corresponding
finite graph tensors over \(K\) makes \(u\) arbitrarily close to \(v\) in the
single norm of \(T(A)^+\), while fixing the \(Y_y\)-coordinate. Choose the approximation so that their segment \(u_s=(1-s)u+sv\) satisfies
\[
         \sup_{0\le s\le1}\bigl\|\gamma(u_s)u_s-1\bigr\|<1 .
\] The inverse-square-root correction on the graph algebra
converges: \(K\) annihilates \(R_N\) on both sides, so all higher powers of its error are controlled
by powers of the \(A\)-coordinate error \cite[Proposition~408 and Corollary~409]{lang}. The
corrected lift has \(A\)-class \([v]\). Split exactness for \(V\to A\) now gives
\(p-\bigl(s_y\bigr)_*[v]\in\bigl(j_y\bigr)_*\PP(B)\), including the case \([v]=0\). This gives the kernel identity and
the same inverse.
\end{proof}

\subsection{Products with prescribed symbol}
\begin{korollar}[The product on the symbol summand]\label{originaltest}
Under the hypotheses of Theorem~\ref{decomp}, write \(p\in\PP\bigl(Y_y\bigr)\),
\(s=(q_Y)_*p\in S_y\), and \(h_y(s)=p-\bigl(j_y\bigr)_*L_y^\Delta(p)\).
Then for the analytic action of Section~\ref{einfache} one has
\[
 \mathfrak T_{\id_{Y_y}}\bigl(h_y(s)\bigr)=0,\qquad
 \mathfrak T_{\id_{Y_y}}(p)=x_{L_y^\Delta(p)}^B
                                      \InGroup\GK(\C,B).
\]
If the enlarged cycle \(\Delta_y\) is admitted, then for every regular
\(D\), continuous even algebra homomorphism \(a:D\to Y_y\), and
\(\xi\in\PP(D)\),
\begin{equation}\label{residual}
 x_\xi^D[a]\Delta_y=x^B_{L_{a,\Delta}(\xi)}
                                     \InGroup\GK(\C,B).
\end{equation}
\end{korollar}
\begin{proof}
Theorem~\ref{relativesynthetischefusion} represents
\(\mathfrak T_{\id_{Y_y}}(p)\) by a scalar cycle.
Its image under \(\Psi_B^\bullet\) is \(L_y^\Delta(p)\) by
\eqref{actonp}, since the normalized graph operator evaluates the
very same parameter. By Theorem~\ref{classifyall} this determines the
cycle class. The formula for \(h_y(s)\) now follows from
\(L_y^\Delta\bigl(j_y\bigr)_*=\id\). If \(\Delta_y\) exists, pull back along \(a\)
and use \eqref{simplefourierproduct}.
\end{proof}

\begin{remark}[Comparison with a specified arrow]\label{shortob}
Let \(v\in\GKl(D,B)\) be a specified arrow with \([p_a]v=[k_{P_a}]\).
For a regular scalar input the difference
\[
  x_\xi^D v-\mathfrak T_a(\xi)\in\ker\Psi_B^{\rm lift}
\]
vanishes if the product belongs to \(W_B^{\rm lift}\), or if the
auxiliary objects of the triangular construction are available.
Membership in \(\ker Q_B\) would further require equality after
effective quotient. The quotient \(S_y/(q_A)_*\PP(A)\) tests whether
a symbol comes from \(A\) in \eqref{sumcriterion}. A nonzero coset can
occur together with a nonzero, explicitly represented product.
\end{remark}

\begin{beispiel}[Two nonsplit quotients and a nonzero product]\label{nonsplitex}
Give \(G=M_{2|1}(\C)=\operatorname{End}\bigl(\C^{2|1}\bigr)\) its inner grading and put
\[
 \begin{aligned}
 A&=\Bigl\{f\in C\bigl([0,1],G\bigr):f(0)=0\Bigr\}, &q_A(f)&=f(1),\\
 B_0&=\Bigl\{b\in C\bigl([0,1],G\bigr):b(0)=0,\ b(1)\in\C1_G\Bigr\},
 &B&=B_0\oplus\C .
 \end{aligned}
\]
On \(N_0=B_0\oplus\Pi B_0\oplus B_0\) represent \(f\) by \(\diag\Bigl(f(1-t),\gamma\bigl(f(1-t)\bigr),0\Bigr)\) and flip
the first two copies. On the scalar target summand represent \(g=f(1)\) on
\(\C^{2|1}\oplus H\oplus\Pi H\oplus\C\) by \(\diag\bigl(g,g\otimes1,\gamma(g)\otimes1,0\bigr)\), where
\(H=\C^{2|1}\otimes W\) and \(W\) has a nonzero null-action projective tensor as in
Example~\ref{echterkernprodukt}. Flip the middle copies and use zero on the other two. The only
active square defect is the finite-dimensional \(g\)-block. The resulting cycle \(y\) with \([y]\in\GK(A,B)\) has
\(\ker\lambda_N\ne0\).

Here \(I=\ker q_A\). The first component of \(Y_y\) consists of matrix
paths with endpoint conditions
\[
            b(0)=\diag\bigl(g,\gamma(g),0\bigr),\qquad b(1)\in M_3(\C1_G).
\] A section of \(q_Y\) would
lift a rank-one diagonal idempotent of \(G\) to a path of ordinary matrix ranks two and a multiple of
three. A section of \(q_A\) would lift \(1_G\) to an idempotent path from zero. Constant rank rules
out both sections. Nevertheless the projection \(e\) onto the active coordinates belongs to \(Y_y\)
and \(q_Y(e)=1_G\). The complementary block is the free corner.
In the mixed blocks, \(e+e_B(u_\nu)\) approximates both module actions
uniformly on compact sets by the projective tensor estimates. In the
last block \(B^2=B\); the decomposition into the parts \(eb\),
\((1-e)be\), and \((1-e)b(1-e)\) gives \(Y_y^2=Y_y\)
\cite[Example~410]{lang}. The cone \(A\) contracts by rescaling its
variable (smooth the parameter path in norm and correct by inverse square root). Graded corner inversion
identifies \(\PP(G)\) with \(\Z\). For the unit homomorphism
\(\iota:\C\to G\), the parameter \(\iota_*\delta_\C\in\PP(G)\)
of \([\iota]\in\GK(\C,G)\) has graded rank \(2-1=1\). Consequently
\[
    (q_A)_*\PP(A)=0,\qquad S_y=(q_Y h)_*\PP(\C)=\Z,\qquad h(\lambda)=\lambda e .
\]
Let \(j_\C(\lambda)=(0,\lambda)\in B\). The symbol of \(h_*\delta_\C\)
is the generator, so neither membership condition in \eqref{sumcriterion}
holds for this input. The pullback \(k_h=(N,h,F)\) is admitted: the flip
summands are degenerate and its only active square defect is the
finite-dimensional block of graded dimension one. Consequently
\[
  \mathfrak T_{\id_{Y_y}}(h_*\delta_\C)=[k_h]=[j_\C]\InGroup\GK(\C,B),
  \qquad [j_\C][\mathrm{pr}_\C]=1_\C .
\]
Theorem~\ref{injective} detects the last identity by
\(\delta_\C\in\PP(\C)\cong\Z\).
\end{beispiel}

\section{Compact operators, matrix corners and fibre indices}\label{paare}
Matrix compression computes products with idempotent classes. The examples below also
give products on input modules with nonsurjective row action or nonfaithful compact-operator action.
\subsection{Compact operators on a functional pair}
On a Hilbert \(D\)-module, \(\phi_\xi(x)=\langle\xi,x\rangle_D\) with fixed \(\xi\) is a row.
Allowing all \(\xi\) gives a point-separating family since \(\phi_x(x)=0\) implies \(x=0\). For a
single vector \(\xi\) over \(D=\C\) its row kernel is \(\xi^\perp\). With all Hilbert-space vector
rows the algebra of compact operators is \(J_H=\mathcal S_1(H)\) with the trace norm. The diagonal compact operator
with entries \(1/n\) has infinite trace norm.

\begin{beispiel}[The two graded matrix corners]\label{matrix}
Let \(A=M_{1|1}(\C)\) have even diagonal and odd off-diagonal entries. Consider
\(c_+(\lambda)=\lambda e_{11}\) and \(c_-(\lambda)=\lambda e_{22}\). By the corner relation of
Section~\ref{rahmen} the inverse is \([c_+]^{-1}=\Bigl[\bigl(\C^{1|1},L,0\bigr)\Bigr]\in\GK(A,\C)\). Pullback along
\(c_+\) leaves the even line active, and pullback along \(c_-\) leaves the odd line. Parity reversal
gives
\[
  [c_+][c_+]^{-1}=1_{\C},\qquad [c_-][c_+]^{-1}=-1_{\C}.
\]
For a nonunital target take \(B=c_0(\mathbb N_0,A)\), \(f(a)=\delta_0a\). Finite coordinate
truncations form an even contractive approximate identity. Each value \(b\in B\) factors with scalar
factor \(\bigl(\|b_n\|^{1/2}1_A\bigr)_n\). The product is
\[
  [c_-][f]=-\bigl[\lambda\longmapsto\lambda\delta_0e_{11}\bigr] \InGroup\GK(\C,B).
\]
Evaluation at the zeroth coordinate takes the right-hand side to \(-[c_+]\).
\end{beispiel}

\begin{beispiel}[A Fréchet cycle with nonsurjective row action]\label{folge}
Over \(A=s(\mathbb N)\), the algebra of rapidly decreasing sequences with pointwise product, take
\(H=s(\mathbb N)\) and \(\Phi=\ell^2(\mathbb N)\), all trivially graded. The row indexed by
\(y\in\Phi\) is \(\phi_y(x)=\bigl(e^{-n}y_nx_n\bigr)_{n\ge1}\). For \(A\) finite truncations form a
compact-uniform approximate identity and pointwise factorization using \(\bigl(|a_n|^{1/2}\bigr)_n\) gives
\(A^2=A\). Coordinate truncations are finite-rank operators and converge to the identity uniformly
on compact sets in \(s\) and \(\ell^2\). The weighted supremum norms give
\(\im\bigl(A\otpi\Phi\to\Phi\bigr)\subseteq s\). For the reverse inclusion take
\(d\in s\) and factor it as
\[
      d=(nd_n)_n\,(1/n)_n,\qquad (nd_n)_n\in s,\quad (1/n)_n\in\ell^2 .
\] Every right compact-operator action on the rows factors through this coefficient action. The
row indexed by \((1/n)_n\) consequently lies outside the image even after adjoining the regular
\(A\)-coordinate.

Let \(p\) be the first coordinate projection, \(H'=(I-p)H\) with restricted rows \(\Phi(I-p)\), and
let \(i:H'\hookrightarrow H\) denote inclusion and \(r:H\to H'\) projection. On the graded pair
\(M=H\oplus\Pi H'\) with identity scalar action,
\[
  F=\begin{pmatrix}0&i\\ r&0\end{pmatrix},\qquad
  I-F^2=\begin{pmatrix}p&0\\0&0\end{pmatrix}\in J_M .
\]
On \(H'\oplus\Pi H'\) the operator \(F\) is the degenerate flip. The remaining summand is the even
regular line \(\delta_1 A\). Thus \(\bigl[(M,\lambda I,F)\bigr]=[\lambda\mapsto\lambda\delta_1]\in\GK(\C,A)\). For
\(\mathrm{ev}_k:A\to\C,\ a\mapsto a_k\) the product is
\[
  \bigl[(M,\lambda I,F)\bigr][\mathrm{ev}_k]=
    \begin{cases}1_{\C},& k=1,\\0,& k>1.\end{cases}
\]
The original row action on the active summand \(M\) is nonsurjective.
\end{beispiel}

\begin{beispiel}[Transfer with nondense coefficient action]
\label{nichtdichterangtransfer} Take \(B=M_{1|1}(\C)\), \(D=c_0(\mathbb N,B)\) and
\[
 M=\ell^\infty(\mathbb N,B),\qquad \Phi=\ell^1(\mathbb N,B),
                 \qquad \phi_y(x)_n=y_nx_n .
\]
The finite truncations form a bounded even approximate identity in \(D\). The factorization
\(a_n=\Bigl(\sqrt{\|a_n\|}\,1_B\Bigr)\Bigl(a_n/\sqrt{\|a_n\|}\Bigr)\), setting the second factor to zero when \(a_n=0\),
gives \(D^2=D\). Evaluations separate the columns. From \(\theta_{x,\phi_y}(z)_n=x_ny_nz_n\) and its
continuous right inverse \(y\mapsto\mathbf1\otimes\phi_y\) we obtain \(J_M\cong\ell^1(\mathbb N,B)\)
with pointwise multiplication. Moreover \(\overline{MD}=c_0(\mathbb N,B)\subsetneq M\).
Every finite-rank operator sends the constant unit column \(\mathbf1\)
into \(c_0\); its image has distance at least one from that column.
Thus \eqref{approx} fails already on the compact set \(\{\mathbf1\}\).

For \(e_n=\mathbf1_{\{n=1\}}e_{11}\) let \(L_e\) be multiplication by \(e\). On \(M^+\) one has
\(L_e=\theta_{\mathbf1,\phi_e}\). Between \(M^+\) and a single free even coordinate, \(u\mapsto eu\)
and \(x\mapsto ex\) give continuous compact-operator blocks in the two directions. An explicit transfer of
\(I-2L_e\) for \(c=\cos t,\ s=\sin t,\ 0\le t\le\pi/2\) is
\[
       I-2\begin{pmatrix}
                  c^2 L_e & cs L_e\\ cs L_e & s^2 L_e
           \end{pmatrix}.
\]
At the endpoints the idempotent lies in the original and the free block, respectively. The transfer
in \cite[Theorem~71]{lang} also applies to every other symmetric Fourier parameter on the same pair.
\end{beispiel}

\subsection{Kernels of the compact-operator representation}
\begin{beispiel}[Nonfaithful compact-operator action and a nonzero product]
\label{echterkernprodukt} Choose a complex Banach space \(V\) without the approximation property
\cite{enflo}. One may complexify a real example since real parts of complex approximants would yield
finite-rank approximation on its real part. The tensor characterization of the approximation
property \cite[Chapter~4]{ryanap} gives
\[
       0\ne n\in
       \ker\bigl(V\otpi V'\longrightarrow\mathcal L(V)\bigr).
\]
The compact-operator action is injective on \(V\otimes V'\). Hence \(n\) gives a nonzero element of \(J_V\) with
convention \eqref{rank}. Put \(E=\C^{1|1}\oplus V\) with \(V\) even and use its full Banach dual for
the rows. The diagonal \(V\)-block gives \(K_E\ne0\). For \(A=M_{1|1}(\C)\) and \(B=\C\) put
\(\sigma(a)=a\oplus0\) and \(T=0\). All actions of \(A\) have finite rank, giving
\(\bigl[(E,\sigma,0)\bigr]\in\GK(A,\C)\). The generated pair is the
finite standard pair on \(\C^{1|1}\). By \cite[Theorem~78]{lang} and the matrix corner relation, the
values for \(c_\pm(\lambda)=\lambda e_{11},\,\lambda e_{22}\), in order, are
\[
 [c_+]\,\bigl[(E,\sigma,0)\bigr]=1_\C,\qquad
 [c_-]\,\bigl[(E,\sigma,0)\bigr]=-1_\C .
\]
Both product values occur with a nonfaithful representation of the compact operators on the original pair.
\end{beispiel}

\begin{beispiel}[An invisible commutator]\label{unsichtbarerkommutator}
Take a scalar pair \((V,V')\) and a nonzero tensor \(0\ne n\in V\otpi V'\) with zero action as in
Example~\ref{echterkernprodukt}. On \(V\oplus\Pi V\) let \(G\) be the flip. The operator \(I-G^2=0\)
has the even lift \(d=\diag(n,0)\). In the four direct compact-operator blocks,
\[
        (L-R)d=\begin{pmatrix}0&-n\\ n&0\end{pmatrix},\qquad
        r=\tfrac12\begin{pmatrix}n&0\\0&n\end{pmatrix}.
\]
The first matrix explains why commutation of the represented operators alone does not give the
relation \(t^2=1-d\) in the abstract algebra.
\end{beispiel}

\begin{beispiel}[A diagonal trace-class test]\label{diagonalgrenze}
Let \(D_0=\C\), \(H=\ell^2(\mathbb N)\), and let \(e_{kk}\) be the projection onto the \(k\)th unit
vector. For \(R_k=\alpha_ke_{kk}\) one has
\begin{equation}\label{l1grenze}
 (R_k)_k\in\operatorname{ev}\!\left(\mathcal S_1(H)\otpi c_0\right)
 \quad\Longleftrightarrow\quad \sum_k|\alpha_k|<\infty .
\end{equation}
For necessity use the following functionals on elementary tensors.
\[
 L_m(S\otimes b)=\sum_{k=1}^m\omega_k
        \langle S e_k,e_k\rangle b_k,\qquad |\omega_k|\le1 .
\]
For a rank-one operator, Cauchy--Schwarz gives \(\sum_k\bigl|\langle S e_k,e_k\rangle\bigr|\le\|S\|_1\), which extends in
trace norm. Thus \(\|L_m\|\le1\) for the projective tensor norm. Given a preimage \(w\), choose
\(\omega_k\alpha_k=|\alpha_k|\) to obtain \(\sum_{k\le m}|\alpha_k|=\bigl|L_m(w)\bigr|\le\|w\|_\pi\).
Conversely the series \(\sum_k\alpha_ke_{kk}\otimes\delta_k\) converges absolutely. For
\(\alpha_k=1/k\) the sequence \(\|R_k\|_1\) tends to zero although the family lies outside the ideal of compact operators. Along a fixed rank-one direction, \(\bigl(k^{-1}e_{11}\bigr)_k\) belongs to the ideal by the single tensor
\(e_{11}\otimes(1/k)_k\).

This distinction occurs in cycles. For trivially graded \(A=C^\infty\bigl([0,1]\bigr)\) and \(B=c_0\) set, on \(H\otpi B\),
\[
 \pi(f)(k)=f(0)I+\alpha_ke_{kk},\qquad
 \alpha_k=f(1/k)-f(0).
\]
This is multiplicative fibrewise. Since \(|\alpha_k|\le\|f'\|_\infty/k\), on elementary tensors one has
\[
 \left\|\sum_k\alpha_k\xi_k b_k\,e_k\otimes\delta_k\right\|_\pi
    \le\|\alpha\|_2\|\xi\|_2\|b\|_\infty .
\]
The same estimate holds on rows, so \(\pi\) is a continuous pair representation. On \((H\oplus\Pi
H\oplus\C)\otpi B\) use the representation \(\diag\bigl(\pi(f),\pi(f),f(1)L_{\delta_1}\bigr)\) and the flip of
the first two copies, extended by zero on the third. The first pair of summands is degenerate. The
class is \(\bigl[f\mapsto f(1)\delta_1\bigr]\). For \(f(t)=t\) the sequence symbol vanishes, but compression
to the first summand has the fibres \(k^{-1}e_{kk}\) of \eqref{l1grenze}. Thus \cite[Eq.~(29)]{lang}
fails for every section of this norm quotient. The class formula already follows from
\cite[Theorem~8]{lang} with \(p=\diag(I,-I,I)\).
\end{beispiel}

\Needspace{16\baselineskip}
\subsection{Finite matrix compression}
\begin{satz}[Product with an idempotent class]\label{matrixvorbeliebigem}
Let \(D,B\) be regular graded Fréchet \(m\)-algebras and let
\(e\in M_{r|s}(D)\) be an even idempotent with first coordinate even, and let \(y=(E,\rho,T)\)
be an admitted cycle with \([y]\in\GK(D,B)\) in the sense of \eqref{defekte}. With \(j_e(\lambda)=\lambda e\), \(c_D(d)=e_{11}d\), coordinate
parities \(\varepsilon_i\) and
\[
 E^{r|s}=\bigoplus_i\Pi^{\varepsilon_i}E,\qquad
 T^{r|s}=\diag\bigl((-1)^{\varepsilon_i}T\bigr),\qquad
 P_e=\Bigl(\rho\bigl(e_{ij}\bigr)\Bigr)_{ij},
\]
one has
\begin{equation}\label{matrixformbeliebigerechts}
 [j_e][c_D]^{-1}[y]=
 \Bigl[\bigl(P_e E^{r|s},\lambda I,P_e T^{r|s}|_{P_e E^{r|s}}\bigr)\Bigr] \InGroup\GK(\C,B).
\end{equation}
\end{satz}
\begin{proof}
The matrix representation on \(E^{r|s}\) amplifies \(\rho\). Its two defects are the entries of the
defects of \(y\), with the row sign \((-1)^{\varepsilon_i}\) for the commutator. They lift into the
algebra of compact operators of the finite sum. Pullback along \(c_D\) leaves the first summand active and gives
\([y]\), determining the amplification by the corner relation. Pullback along \(j_e\) gives scalar
action \(\lambda P_e\). The commutator with \(P_e\) has a projective lift, so the two off-diagonal blocks
of \(T^{r|s}\) can be scaled to zero. The remaining rows are \(\Phi_{E^{r|s}}P_e\).
\end{proof}
For idempotents over \(D^+\), use in \eqref{matrixformbeliebigerechts} the cycle \(\widetilde y\) with \([\widetilde y]\in\GK\bigl(D^+,B\bigr)\) from
\eqref{beliebigesdeltak}. This gives the two compressions for \(\Bigl(\bigl[j_p\bigr]-\bigl[j_q\bigr]\Bigr)[c_{D^+}]^{-1}r_D
[y]\).

The following condition on \(D\) gives one such compression for each scalar prefix. Suppose the
grading is implemented by an even continuous double multiplier \(u\) with \(u^2=1\) via
\(\gamma_D(d)=udu\). Suppose the topology of \(D^+\) is defined by increasing seminorms \(p_k\),
that \(p_0\) is a norm, and that
\[
 p_k(ab)\le\sum_{l=0}^k\binom{k}{l}p_l(a)p_{k-l}(b).
\]
Then for every scalar cycle \(z\) with \([z]\in\GK(\C,D)\) there is an even idempotent depending only on \(z\), denoted by \(e\in
M_{r|s}\bigl(D^+\bigr)\), such that
\[
 [z]=[j_e][c_{D^+}]^{-1}r_D,\qquad
 [z][y]=[j_e][c_{D^+}]^{-1}[\widetilde y].
\]
For the Fredholm stabilization producing \(e\) see \cite[Theorems~104 and~112]{lang}. For unital
\(D\), the action of \(Jx=\Gamma_M(x)u\) on the active pair immediately gives an even pair
involution with \(JG+GJ=0\). For nonunital \(D\) the multiplier acts on an enlarged pair. No prior
action of \(u\) on \(M\) is required.

\subsection{Evaluation at even and odd coordinates}
\begin{beispiel}[Two signs in different sequence topologies]\label{partitionsecken}
On \(X=\ell^1(\mathbb N_0)\) with all rows \(X'=\ell^\infty\), finite partitions control both sides
of the pair. Separate the parities and, for each cell, choose a representative \(m_C\in C\). Then
\[
 S_{\mathcal P}x=\sum_{C\in\mathcal P}e_{m_C}\sum_{k\in C}x_k,
 \qquad \bigl(S_{\mathcal P}^\vee f\bigr)(k)=f(m_C)\quad(k\in C).
\]
Isolate finitely many column coordinates and partition the remaining indices by the values of a
finite family of rows, to the required accuracy. This gives simultaneous approximation. For
\(A=M_{1|1}(\C)\), \(v=e_{12}+e_{21}\) and \(h(a)=(a,vav,0,\ldots)\), evaluation followed by corner
inversion takes the even corner arrow \([c_+][h]\) to the values \((1_\C,-1_\C,0,\ldots)\). The same
word factors through \(s(\mathbb N_0,A)\) by composing \(a\mapsto\delta_0a\) with
\(b\mapsto(b_0,vb_0v,0,\ldots)\in c_0(\mathbb N_0,A)\). On this intermediate \(\ell^2\)-pair the
images of both coefficient actions are only \(s(\mathbb N_0,A)\).

Another intermediate algebra is \(D=\prod_{m\ge0}M_{1|1}\bigl(\ell^1(\Z)\bigr)\) with convolution and the
product topology. It is neither normable nor nuclear. Taking the even matrix corner in the zeroth
factor and then the augmentation \(c\mapsto\sum_n c_n\) leaves \([c_+]\). After corner inversion the
product is \(1_\C\).
\end{beispiel}

\begin{beispiel}[Three right cycles on bounded columns]\label{nichtschwacherbuchstabe}
Write \(H=M_{1|1}\bigl(\ell^1(\Z)\bigr)\) and \(v=(e_{12}+e_{21})\delta_0\). On \(E=\ell^\infty(\mathbb N,H)\)
the rows \(y\in\ell^1(\mathbb N,H)\) act by \(\phi_y(x)_n=y_nx_n\). Every finite-rank operator sends the
constant unit column into \(c_0\). For \(A=s(\mathbb N,H)\) and \(B=c_0(\mathbb N,H)\), put
\[
              h(a)_n=va_nv,\qquad \bigl[(E,L_h,0)\bigr]=[h]\InGroup\GK(A,B).
\] If \(j_l\) is the positive matrix corner
in coordinate \(l\), evaluation at \(k\), augmentation and corner inversion give
\(-\delta_{lk}1_\C\). For \(A=B\) the represented ideal of compact operators \(L_{\ell^1}\) is dense in the image
\(L_{c_0}\). On two copies put \(d=\delta_1 1_H\), \(p=1-d\), and take
\[
 \rho(a)=\diag\bigl(L_{h(a)},L_{p h(\gamma a)}\bigr),\qquad
 F=\begin{pmatrix}0&L_p\\L_p&0\end{pmatrix}.
\]
Only the first coordinate stays active. Its pairing is
\(-\delta_{l1}\delta_{k1}1_\C\in\GK(\C,\C)\).

For rows \(C_w=\bigl\{y:n\|y_n\|\to0\bigr\}\) on the same \(E\) the algebra of compact operators on three copies is
\(M_3(C_w)\). For the representations with indices \(\alpha(n)=n\) or
\(\alpha(n)=1+\nu_2(n)\) (where \(\nu_2\) is the dyadic valuation), a
cycle homotopy with compact-operator-valued defects leaves the first two coordinates. There
one has evaluation at the first and evaluation conjugated by \(v\) at the second. The product is
\[
       (\delta_{l1}\delta_{k1}-\delta_{l2}\delta_{k2})1_\C .
\]
With the second choice each coordinate has infinitely many preimages. Every nonzero element of the
intermediate algebra acts outside the ideal of compact operators \cite[Example~87]{lang}.
\end{beispiel}

\begin{beispiel}[Unbounded positive and alternating fibre indices]\label{unbeschraenktefasern}
With \(H=M_{1|1}\bigl(\ell^1(\Z)\bigr)\) put \(D=\prod_{\nu\ge1}s(\mathbb N_0,H)\). On the fixed sequence
standard let \(P_\nu^+\) project onto the first \(\nu\) even coordinates, and put
\(e=e_{11}\delta_0\in H\). Set
\[
 \mathcal P=\bigl(P_\nu^+\otimes(\delta_{k0}e)_k\bigr)_\nu,
 \qquad \eta=I-2\mathcal P .
\]
Each product seminorm sees only finitely many fibres. Evaluation at \((\nu,0)\), augmentation and
corner inversion give \(\nu\,1_\C\). A finite corner of size \(N\) could only realize rank
differences up to \(N\). This example requires the infinite sequence standard.

Next take \(D=\prod_{n\ge1}M_{1|1}(\C)\) and \(B=\prod_{n\ge1}\C\).
Let \([z]\in\GK(\C,D)\) use \(n\) even corners in fibre \(n\).
The right class \([y]\in\GK(D,B)\) is fibrewise corner inversion with
conjugation by the odd flip in every even fibre. For \(V_n=\C^n\) in
even degree when \(n\) is odd and in odd degree when \(n\) is even,
\[
 \begin{aligned}
 {}[z][y]&=\bigl[(\textstyle\prod_n V_n,\lambda I,0)\bigr] &&\InGroup\GK(\C,B),\\
 [z][y][\ev_n]&=(-1)^{n-1}n\,1_\C &&\InGroup\GK(\C,\C).
 \end{aligned}
\] The product topology allows the active rank to grow without bound from fibre
to fibre \cite[Theorems~98--101 and Example~102]{lang}.
\end{beispiel}

\begin{beispiel}[Spectral circles and fibre evaluation]\label{synthetischbeidezeichen}
For \(D=c_0\bigl(\mathbb N,M_{1|1}(\C)\bigr)\) put \(p=(e_{11},e_{22},0,\ldots)\),
\(h_n=2^{-n-2}1\). On \(D\oplus\Pi D\) use the odd operator with
\(G_{12}=L_{1-h}\), \(G_{21}=I\); on the separate summand \(pD\)
use zero. The square defect is \(\diag\bigl(L_h,L_h,I_{pD}\bigr)\).
The circle \(|z|=1/2\) separates the last summand. Moving \(1-h\)
linearly to \(1\) leaves only \(pD\) in the scalar class \(z\).
For \(A=M_{1|1}(\C)\) let \(V=\C^{1|1}\), and use the representation
\(\pi(b)=b\oplus(1\otimes b)\oplus(1\otimes\gamma b)\oplus0\),
with an even multiplicity space on the middle copies and opposite
parities there. The operator flips the middle copies and is zero on
the outer copies. Put \(g_m(d)=\pi(d_m)\). Its pullback \(k_{g_m}\)
has a projective finite-dimensional lift on the first block; its flip
blocks are degenerate. Thus
\[
 [z]\bigl[k_{g_m}\bigr]=(\delta_{m1}-\delta_{m2})1_\C\InGroup\GK(\C,\C).
\]
On \(X=\{0,1\}^{\mathbb N}\), take \(D=C\bigl(X,M_{1|1}(\C)\bigr)\),
\(u(x)=\sum_{j\ge1}2^{-j}x_j\), and \(e(x)=e_{11}\) on \(x_1=1\),
\(e_{22}\) on \(x_1=0\). Replace \(h,pD\) by \(u,eD\). The local
separating radii are \(3/4\) on \(x_1=0\) and \(1/4\) on \(x_1=1\).
The defect spectrum contains \([0,1]\); evaluation at \(x\) gives
\((2x_1-1)1_\C\) \cite[Examples~96--97]{lang}.
\end{beispiel}

\subsection{Descent from the unitized target}
On a weak scalar Fréchet pair let \(F_0=\left(\begin{smallmatrix}0&B_0\\
A_0&0\end{smallmatrix}\right)\) be an odd pair operator with \(I-B_0A_0\) and \(I-A_0B_0\) in the
respective ideals of compact operators. Then
\[
 k=\operatorname{ind}A_0
   =\operatorname{Tr}(I-B_0A_0)-\operatorname{Tr}(I-A_0B_0).
\]
An odd compact perturbation yields \(F_*^2=I-P\), \(PF_*=F_*P=0\) and
\(\dim PX=|k|\). The supertrace is constant for the induced evaluation
fibres of the weak path pairs in \cite[Corollary~54]{lang}. For a Fourier representative with
Hilbert standard \(H\), grading \(\Gamma\), filled scalar parameter \(v\) and trace-class \(v-I\),
this gives
\begin{equation}\label{formelparameterindex}
 \operatorname{ind}F_v^+=-\tfrac12\operatorname{Tr}\bigl((v-I)\Gamma\bigr)
 =\operatorname{Tr}\left(\frac{I+\Gamma}{2}-\frac{I+v\Gamma}{2}\right).
\end{equation}
Thus \(|k|\) is the smallest residual dimension. For the transferred
unitized word representatives of \cite[Theorem~57]{lang}, scalar
evaluation has index zero.
\begin{beispiel}[Zero scalar evaluation and nontrivial descent]
On \(D=c_0\bigl(\mathbb N_0,M_{1|1}(\C)\bigr)\) take \(e=\delta_0e_{11}\), \(p=1-e\in D^+\),
\(c_e(\lambda)=\lambda e\). The difference \([\lambda\mapsto\lambda p]-[s_D]=-[c_e][\iota_D]\) has
zero scalar class. On one odd regular coordinate its square defect contains \(\id_D\), the constant
unit sequence outside \(J_D\cong D\). After the finite-rank Fredholm correction the operator
descends with value \(-[c_e]\). On the two-dimensional graded standard one has
\(\omega=-I+2p_+\otimes e\) with scalar value \(v=-I\). By \eqref{formelparameterindex} the index is
zero. For the usual rotation \(g_t\) of the two coordinates use the
twisted path \(g_t^{-1}\omega\gamma(g_t)\). At \(t=\pi/2\) it gives
\(I-2p_-\otimes e\), of class \(-[c_e]\). On a single even coordinate
\(v=-I\) would have index one.
\end{beispiel}

\section{Circle products, bundles and winding numbers}\label{geometrie}
For the reflection grading, a circle product leaves one even coordinate. For the exchange
grading, the Hardy cycle evaluates a Fourier class by its winding number.
\subsection{The outer grading by reflection}
\begin{beispiel}[The circle with reflection]\label{spiegelkreis}
Let \(A=C^\infty\bigl(S^1\bigr)\) with \(\gamma_A(a)(\theta)=a(-\theta)\). Its Fréchet topology
is defined by the submultiplicative seminorms
\(p_n(a)=\sum_{j=0}^n\bigl\|\partial_\theta^j a\bigr\|_\infty/j!\).
Give \(B=c_0\bigl(\mathbb N,M_{1|1}(\C)\bigr)\) the supremum norm and the matrix grading.
Reflection gives an outer grading automorphism of \(A\)
since \(A\) is commutative and reflection is nontrivial. Let \(e=\delta_1 e_{11}\in B\).
On the Hilbert space of antiperiodic functions
\[
 H_{1/2}=\bigl\{\xi\in L^2_{\rm loc}(\R):\xi(\,\cdot+2\pi)=-\xi\bigr\},
 \qquad
 \|\xi\|_{H_{1/2}}^2=\int_0^{2\pi}\bigl|\xi(\theta)\bigr|^2\,d\theta ,
\]
use the grading \(R\xi(\theta)=\xi(-\theta)\). Put
\(Je_m=\operatorname{sgn}(m)e_m\) for \(e_m(\theta)=e^{im\theta}\),
\(m\in\mathbb Z+\tfrac12\). Since
\(RJR=-J\), the operator \(F=-iRJ\) is an odd involution. The right cycle \(y\) with \([y]\in\GK(A,B)\) is
\[
 y=\bigl(H_{1/2}\otpi eB,\ a\mapsto M_a\otimes I,\ F\otimes I\bigr),
 \qquad \Phi=Be\otpi H_{1/2}' .
\]
Its ideal of compact operators is \(\mathcal S_1\bigl(H_{1/2}\bigr)\otpi eBe\), where \(eBe=\C e\). Symmetric Fourier
truncations approximate both sides. The graded commutator is \(-iR[J,M_a]\otimes I\). Translation by
\(k\in\mathbb Z\) changes the signs of exactly \(|k|\) frequencies. Thus
\[
 \bigl\|[J,M_a]\bigr\|_1\le 2\sum_{k\in\mathbb Z}|k|\,\bigl|\widehat a(k)\bigr|.
\]

In \(M_{1|1}(A)\) consider the even idempotents
\[
 p(\theta)=\tfrac12
 \begin{pmatrix}1+\cos\theta&\sin\theta\\
                 \sin\theta&1-\cos\theta\end{pmatrix},
 \qquad q=e_{11}.
\]
In the unital algebra \(A\) write \(x=\Bigl(\bigl[j_p\bigr]-\bigl[j_q\bigr]\Bigr)[c_A]^{-1}\in\GK(\C,A)\), \(c_A(a)=e_{11}\otimes a\).

Since \(F^2=I\) the \(q\)-pullback is degenerate. Write \(c=\cos(\theta/2),\ s=\sin(\theta/2),\
v=(c,s)^{\mathrm T}\). Multiplication by \(v\) identifies the periodic functions with the
\(p\)-summand in \(H_{1/2}\oplus\Pi H_{1/2}\), since \(vv^{\mathrm T}=p\), \(v^{\mathrm T}v=1\) and
\(v(-\theta)=\diag(1,-1)v(\theta)\). Under this even identification the compression of
\(\diag(F,-F)\) becomes \(-iR_0 C\), with periodic reflection \(R_0\) and
\[
 C=cJc+sJs,\qquad
 Ce_n=\tfrac12\Bigl(\operatorname{sgn}\bigl(n+\tfrac12\bigr)
                    +\operatorname{sgn}\bigl(n-\tfrac12\bigr)\Bigr)e_n,
 \quad n\in\mathbb Z.
\]
On the nonzero frequencies \((-iR_0C)^2=I\). The operator vanishes on the constant even mode.
Scaling out the compact-operator-valued off-diagonal blocks preserves the class under compression. The remaining
cycle \((eB,\lambda I,0)\) is the active summand of the homomorphism cycle for
\(\lambda\mapsto\lambda e\). Hence
\begin{equation}\label{kreisergebnis}
  x [y]=[\lambda\mapsto\lambda e] \InGroup\GK(\C,B).
\end{equation}
Evaluation at the first sequence coordinate followed by inversion of the even matrix corner takes
the product to \(1_{\C}\).
\end{beispiel}

\begin{beispiel}[Evaluation, homotopy and boundary ranks on the circle]
Let \(A=C^\infty\bigl(S^1\bigr)\) with \(\gamma a(t)=a(-t)\). On two sequence copies define, for
\(U=e_{12}+e_{21}\), \(V=-i e_{12}+i e_{21}\),
\[
 m_t(a)=\tfrac12\bigl(a(t)+a(-t)\bigr)I+\tfrac12\bigl(a(t)-a(-t)\bigr)U .
\]
Since \(VU=-UV\) the cycle with representation \(m_{\pi/2}\) and operator \(V\)
is degenerate. After adjoining the regular \(A\)-coordinate, the resulting cycle
has class \(\bigl[a\mapsto(0,a)\bigr]\in\GK(A,B)\), where \(B=s(\mathbb N)\oplus A\).
For the nonsurjective row action take the pair of \cite[Example~17]{lang}
with rapidly decreasing columns and exponentially weighted Hilbert rows.
With the unit homomorphism \(\iota:\C\to A\), its scalar pullback is
\[
 [\iota]\,\bigl[a\mapsto(0,a)\bigr]=\bigl[\lambda\mapsto(0,\lambda1_A)\bigr]\InGroup\GK(\C,B).
\]

Let \(D_0=\C^3\) carry the transposition of its last two coordinates and take \(e=(1,0,0)\) and
\(B=c_0(\mathbb N,D_0)\). Beginning with the second sequence coordinate use successive dyadic circle
grids for \(t_k\). For \(m_{t_k}\) use \(T_k=\cos(1/k)V+\sin(1/k)U\). The commutator is
\(\bigl(a(t_k)-a(-t_k)\bigr)\sin(1/k)I\) and lies in the sequence ideal. The path \(1/k\mapsto s/k\) makes the
sequence tail degenerate at \(s=0\) although the cluster set of the values of \(\cos t_k\) is the
interval \([-1,1]\). The first coordinate contributes the homomorphism
\(a\mapsto a(0)\delta_1e\) from \(A\) to \(B\). Precomposing with
\(\iota\) gives \(\lambda\mapsto\lambda\delta_1 e\).

For the interval example take the source \(A_{\rm int}=C^\infty\bigl([0,1],D_0\bigr)\),
graded by transposition on its values. Set \(I=C_0\bigl((0,1),D_0\bigr)\),
\(w(t)=t(1-t)\). On the interval block choose rows
\(\phi_v(x)=wvx\) for \(v\in I\); its compact operators are
\(\bigl\{M_{wf}: f\in I\bigr\}\), with the norm of the factor \(f\).
The representation on the two interval copies and the isolated copy
is \(\diag\bigl(M_a,M_{\gamma a},L_{a(0)}\bigr)\), with
\[
 E=I\oplus\Pi I\oplus D_0,\qquad
 F=\begin{pmatrix}0&I+M_{w^2}&0\\ I&0&0\\0&0&0\end{pmatrix}.
\]
For the unitized and padded model \(\widehat y\) take
\(B=I\oplus D_0\) and \(N=\bigl(E^+\oplus B^+\bigr)\oplus B^+\) as in
\cite[Example~30]{lang}. In \(X_{\widehat y}/J_N\) the class of
\(g(t)1_{D_0}\), \(g(t)=3t^2-2t^3\), acting by the extended
representation, is idempotent because
\(g(1-g)=w^2(3-2t)(1+2t)\).
In the first scalar fibre an idempotent lift would give a matrix path \(b\)
with
\[
 b(0)=\diag(0_2,C),\qquad b(1)=\diag(I_2,C),\qquad
 \operatorname{rank} b(1)-\operatorname{rank} b(0)=2 .
\]
Rank is constant on an idempotent path, so the quotient has no algebra section. Replacing the operator's factor \(I+M_{w^2}\) by
\(I+sM_{w^2}\) leaves the homomorphism cycle
\(\Bigl[a\mapsto\bigl(0,a(0)\bigr)\Bigr]\in\GK(A_{\rm int},I\oplus D_0)\)
\cite[Example~30]{lang}.

For \(A'=A\oplus\C\) and \(B'=\Sc(\R)\) graded by reflection take a smooth odd sign cutoff
\(g:\R\to[-1,1]\) and put \(P(t)=p\Bigl(\pi\bigl(1+g(t)\bigr)\Bigr)\) with the idempotent \(p\) of
Example~\ref{spiegelkreis}. Let \(x\in\GK(\C,A')\) be the relative class of \(p,e_{11}\) on the first
summand and \([y]\in\GK(A',B')\) the Schwartz cycle of \cite[Example~36]{lang}.
Write \(x_{P,e_{11}}\) for the relative scalar cycle class given by these
two idempotents with the flip. Since \(P(0)=e_{22}\), one obtains
\[
 \begin{aligned}
 x[y]&=x_{P,e_{11}} &&\InGroup\GK\bigl(\C,B'\bigr),\\
 x[y][\ev_0]&=-2\,1_\C &&\InGroup\GK(\C,\C).
 \end{aligned}
\] The difference of endpoint ranks again precludes
an algebra section of the given extension \cite[Examples~17, 20, 30 and~36]{lang}.
\end{beispiel}

\subsection{The Hardy cycle}\label{hardycycle}
Take a unital ungraded \(A\) and give \(D=A\oplus A\) the exchange grading. Let \(\pi\) be a
continuous unital representation on \(H\) and \(P\) an orthogonal projection such that
\(a\mapsto\bigl[P,\pi(a)\bigr]\) is continuous in trace norm. The following operators on \(H\oplus H\) define
the cycle \(y_P\) with \([y_P]\in\GK(D,\C)\).
\[
 \Gamma=\begin{pmatrix}0&I\\I&0\end{pmatrix},\quad
 \rho(a,b)=\diag\bigl(\pi(a),\pi(b)\bigr),\quad
 T=\begin{pmatrix}0&-i(2P-I)\\i(2P-I)&0\end{pmatrix}.
\]
The exchange makes \(\omega_v=\bigl(v,v^{-1}\bigr)\) a symmetric matrix parameter.
Write \(x_v=x_{\omega_v}^D\in\GK(\C,D)\). If \(U=\pi_n(v)\) is
unitary and \(P_n=I_n\otimes P\), then
\begin{equation}\label{tauschindexformel}
 x_v [y_P]=-\operatorname{ind}(P_n U|_{P_nH^n})\,1_\C
        =\operatorname{Tr}(U^*P_nU-P_n)\,1_\C .
\end{equation}
Fourier compression reduces the product operator to the relative pair \((U^*P_nU,P_n)\). Its index
is the signed difference of the two finite defect dimensions \cite[Theorem~118]{lang}. On
\(A=C^\infty\bigl(S^1\bigr)\) take \(\pi(f)=M_f\) and let \(P\) project onto the modes \(k\ge0\). Then \(P
M_\zeta|_{PH}\) is the unilateral shift. For \(x_m=x_{\zeta^m}\) this gives
\[
                    x_m[y_P]=m\,1_\C\InGroup\GK(\C,\C).
\]
Finite matrix reduction and the determinant winding number give
\[
 \mathcal Z(D)=\langle x_1\rangle
   \xrightarrow[\cong]{\ \xi\mapsto\xi [y_P]\ }\langle1_\C\rangle ,
\]
where \(\mathcal Z(D)\subseteq\GK(\C,D)\) consists of the classes represented by individual scalar cycles \cite[Corollary~127]{lang}.
\begin{beispiel}[The same winding number on a nonweak right pair]
\label{tauschkreisnichtschwach} Let \(W\) be a complex Banach space without the approximation
property \cite{enflo}. For \(w\in W,\ \varphi\in W'\) with \(\varphi(w)=1\) put
\(e(w')=w\varphi(w')\). On \(V=\ell^2(\mathbb Z,W)\) with rows \(\ell^2(\mathbb Z,W')\) let \(S\)
act by bilateral shift. For \(f\in C^\infty\bigl(S^1\bigr)\) and Fourier coefficients \(f_j\) set
\[
 \pi(f)=\sum_j f_j S^j,\qquad
 (\mathcal P x)_k=\mathbf1_{\{k\ge0\}}e(x_k).
\]
The same construction with \(V,\mathcal P\) gives a cycle \(y_W\) with
\([y_W]\in\GK(D,\C)\), where \(D=C^\infty\bigl(S^1\bigr)^{\oplus2}\) has the exchange grading. Each \(\bigl[\mathcal P,S^j\bigr]\) is
a sum of \(|j|\) scalar rank-one operators of projective norm at most \(|j|\|w\|\|\varphi\|\). Hence \(\bigl[\mathcal
P,\pi(f)\bigr]\) has a projective lift depending continuously on \(f\). A simultaneous finite-rank approximation to
the identity would, by restriction and evaluation at column \(k=0\), approximate the identity of
\(W\) uniformly on all compact sets by finite-rank operators. On the other hand \(W=\C w\oplus\ker\varphi\)
splits the cycle into the Hardy cycle and an involutive cycle graded-commuting on both summands of
\(D\). On this right input pair one therefore also has
\[
                    x_m[y_W]=m\,1_\C\InGroup\GK(\C,\C).
\]
\end{beispiel}

\begin{beispiel}[The cut circle and the open line]\label{schwartzgeradewindung}
On \(M=C^\infty\bigl([0,1]\bigr)^{\oplus2}\) take in each component the functions flat at both endpoints as
rows. Multiplication by a smooth \(s\) equal to zero near zero and one near one gives for
\(v\bigl(e^{2\pi it}\bigr)=e^{2\pi i s(t)}\) the Fourier parameter \(\bigl(v,v^{-1}\bigr)\). The active operator is
multiplication by \(\bigl(1-2s,-(1-2s)\bigr)\). The square defect vanishes at both ends, where finite-rank operators cannot approximate the constant column. For the right cycle of Example~\ref{tauschkreisnichtschwach},
with \([y_W]\in\GK\Bigl(C^\infty\bigl(S^1\bigr)^{\oplus2},\C\Bigr)\), one obtains
\[
                         x_v[y_W]=1_\C\InGroup\GK(\C,\C).
\]
Neither input pair admits a common finite-rank approximation.

On \(A=\Sc(\R)\) with pointwise product put \(v_m(t)=e^{2\pi i m\vartheta(t)}\) for a smooth
\(\vartheta\) that is zero at the left end and one at the right. The Cayley coordinate extends
Schwartz functions flatly across the missing point of the circle. Pullback of the Hardy cycle gives
the cycle \(y_{\R}\) with \([y_{\R}]\in\GK(A\oplus A,\C)\), with exchange grading on \(A\oplus A\).
The determinant of a normalized finite loop has a winding number, and a loop of winding
zero is smoothly contractible after stabilization. The free normal form gives
\[
 \mathcal Z(A\oplus A)=\langle x_{v_1}\rangle,\qquad
 x_{v_m}=m x_{v_1},\qquad x_{v_m} [y_{\R}]=m\,1_\C .
\]
The finite matrix reduction in this Schwartz topology is proved in \cite[Example~129]{lang}.
\end{beispiel}

\subsection{The Hopf family and the smooth rotation torus}
\begin{beispiel}[The Hopf family, fixed points and the open plane]\label{sphaerenwort}
On \(S^2\) put
\[
 p(x)=\frac12\begin{pmatrix}1+x_3&x_1-i x_2\\
                              x_1+i x_2&1-x_3\end{pmatrix},
 \qquad \frac1{2\pi i}\int_{S^2}\operatorname{Tr}(p\,dp\wedge dp)=1
\]
with the indicated orientation. Choose \(f_\nu:S^2\to S^2\) of degree \(\nu\). Using in fibre
\(\nu\) of Example~\ref{unbeschraenktefasern} the projection \(p\bigl(f_\nu(x)\bigr)\otimes\delta_{k0}e\), two
free coordinates suffice for the whole family. One suffices pointwise. A continuous one-coordinate
transfer would make the Hopf line stably constant after evaluation at the first fibre, contradicting
its Chern number. Conjugation by the odd matrix flip gives a product family of signed rank \(-1\)
and Chern number \(-\nu\).

For \(B=C^\infty\bigl(S^2\bigr)\) with \(\tau(x_1,x_2,x_3)=(-x_1,-x_2,x_3)\) the same projection is an even
idempotent in \(D=M_{1|1}(B)\). Put \(c_B(b)=e_{11}b\) and
\(j_d(\lambda)=\lambda d\) for \(d=p,e_{11}\). The product over \(D\) is
\[
 \Bigl(\bigl[j_p\bigr]-[j_{e_{11}}]\Bigr)\,[c_B]^{-1}
   =\Bigl[\bigl(p(B\oplus\Pi B)\oplus\Pi B,\lambda I,0\bigr)\Bigr]\InGroup\GK(\C,B).
\]
Its evaluations at the north and south poles are \(0\) and \(-2\,1_\C\),
since \(p(N)=e_{11}\) and \(p(S)=e_{22}\).

On the open plane \(S^2\setminus\{N\}\) put \(A=C_0\bigl(\R^2\bigr)\) with the
trivial grading and \(D=M_{1|1}(A)\) with its matrix grading. Set
\(p_\infty=p(N)\) and \(c_A(a)=e_{11}a\).
In \(M_2\bigl(D^+\bigr)\), with both outer coordinates even, put
\(Q=p_\infty\otimes I_2\) and \(P=Q+(p-p_\infty)\otimes e_{11}\).
The relative scalar cycle \(z\) for \(P,Q\) has columns
\(PD^2\oplus\Pi QD^2\) and off-diagonal entries \(PQ,QP\).
Its class \([z]\in\GK(\C,D)\) gives
\[
 [z]\,[c_A]^{-1}
  =\left[\left(pA^2\oplus\Pi p_\infty A^2,\ \lambda I,\
       \begin{pmatrix}0&p p_\infty\\p_\infty p&0\end{pmatrix}\right)\right]
             \InGroup\GK(\C,A).
\]
All point evaluations vanish. The compactly supported class is the Hopf line minus the constant
line, of first Chern number one. The construction on the original module requires no action of the
grading multiplier \cite[Examples~75, 109 and~115]{lang}.
\end{beispiel}

\begin{beispiel}[Two winding numbers on the smooth rotation torus]
Take \(VU=e^{2\pi i\theta}UV\), \(\theta\notin\mathbb Q\) and \(A=\mathcal
A_\theta^\infty\otpi\mathrm{Cl}_1\) with odd Clifford generator \(v\). For a finite symmetric
parameter \(h\) put \(G=h|_{v=1}\), using the underlying ungraded
algebra homomorphism. For the finite coordinate grading \(\Gamma\),
the inverse reconstruction is \(h=G e_++\Gamma G^{-1}\Gamma e_-\),
where \(e_\pm=(1\pm v)/2\). The torus trace \(\tau\bigl(U^kV^l\bigr)=
\delta_{k0}\delta_{l0}\) and the two derivations with \(\partial_1\bigl(U^kV^l\bigr)=2\pi i k U^kV^l\),
\(\partial_2\bigl(U^kV^l\bigr)=2\pi i l U^kV^l\) give
\[
 \nu_j(G)=\frac1{2\pi i}(\tau\circ\operatorname{Tr})
                       \bigl(G^{-1}\partial_jG\bigr).
\]
For even idempotents \(p,q\) on an admitted \(B\)-pair with \(p-q\in J_M\), denote by \(x_{p,q}\)
the scalar class in \(\GK(\C,B)\) on \(M\oplus\Pi M\) with representation \(\lambda\diag(p,q)\) and flip.
Write \(x_h=x_h^A\in\GK(\C,A)\) and orient the coordinate Fredholm cycles \(y_j^{p,q}\)
with \(\bigl[y_j^{p,q}\bigr]\in\GK(A,B)\) as in \cite{tors,rieffeltori}. With this orientation,
\[
 x_h\bigl[y_j^{p,q}\bigr]=\nu_j(G)x_{p,q}\InGroup\GK(\C,B).
\] For the two classes of \(U,V\), the matrix of products in \(\GK(\C,B)\)
is \(\diag\bigl(x_{p,q},x_{p,q}\bigr)\). For
\[
 G=\begin{pmatrix}U^2&U^2(U+V)\\0&V^{-3}\end{pmatrix}
\]
the off-diagonal entry can be scaled to zero. Thus the two products are
\[
 x_h\bigl[y_1^{p,q}\bigr]=2x_{p,q},\qquad x_h\bigl[y_2^{p,q}\bigr]=-3x_{p,q}
                         \InGroup\GK(\C,B).
\]
\end{beispiel}

\subsection{An order-two scalar class}
\begin{beispiel}[Order two on the antipodal circle]\label{torsionnew}
Let \(A=C^\infty\bigl(S^1\bigr)\) with \((\gamma f)(z)=f(-z)\), and let \(\eta_*\) equal \(-1\) on one even
coordinate and \(1\) elsewhere. Then
\[
        \PP(A)=\Z/2\,[\eta_*],\qquad
        x_{\eta_*}^A=[\C\longrightarrow A,\ \lambda\mapsto\lambda1] .
\]
Indeed compact families of parameters can be truncated to a common matrix size. Interpolating the
truncation and applying \(b\bigl(\gamma(b)b\bigr)^{-1/2}\) restores symmetry, with smooth convergence in every
derivative. For a finite matrix let \(D_N\) denote the coordinate grading. On a half-circle the parameter is a path \(v:g\to\tau(g)\).
Given any path \(h:1\to g\), define the based loop by concatenation:
\[
 \tau(g)=D_Ng^{-1}D_N,\qquad h*v*\overleftarrow{\tau h},
\]
where the arrow denotes path reversal. Changing \(h\) by winding \(k\) changes the
determinant winding of the loop by \(2k\). Since the determinant induces an isomorphism on
\(\pi_1\bigl(GL_N(\C)\bigr)\), this parity classifies the paths. The half-turn to \(-1\) gives the nontrivial
class. By Theorem~\ref{injective} its Fourier class \(x_{\eta_*}^A\in\GK(\C,A)\) survives with lifted and with effective homotopies.

Consider the product with trivially graded target \(D=C\bigl(\mathbb{RP}^2\bigr)\). Write \(P\) for
sections of the complexified tautological line and \(Q\) for the trivial line. The two line bundles and the two shift modules give
\[
 P\oplus P\simeq Q\oplus Q,\qquad [P]-[Q]\ne0\ \text{in }K_0(D),\qquad
 T=(S^*\otimes1_P)\oplus\bigl(S\otimes1_Q\bigr).
\] Extend \((T^*)^2\) to a unitary \(W\) by a finite-rank
correction using \(2P\simeq2Q\). The graded cycle \(y\) with \([y]\in\GK(A,D)\) is given on two opposite-parity copies by
\[
       F=\begin{pmatrix}0&T^*\\T&0\end{pmatrix},\qquad
       U=\begin{pmatrix}0&-W\\1&0\end{pmatrix},\qquad
       \rho(f)=f(U).
\]
Both \(1-F^2\) and \(FU+UF\) have finite-rank lifts. The resulting commutator lift for \(f\) is
bounded in projective norm by a constant times \(\sum_n |n|\,\bigl|\widehat f(n)\bigr|\). Restriction to
scalars leaves precisely \(P\) even and \(Q\) odd. Hence
\[
 x_{\eta_*}^A[y]=\bigl[(P,\lambda I,0)\bigr]-\bigl[(Q,\lambda I,0)\bigr]\InGroup\GK(\C,D).
\]
To detect this product in the stated presentation, write
\(b_D:K_0(D)\to\GK(\C,D)\) for the map sending a finite projective
module to its scalar zero-operator cycle
\cite[Proposition~375 and Theorem~376]{lang}. The displayed product
is \(b_D\bigl([P]-[Q]\bigr)\). Here is a left inverse on these classes.
For trivial grading on \(D\) and a finite Fourier parameter \(u\)
on coordinates graded by \(\Gamma\), put
\[
 d_D\bigl([u]\bigr)=\left[\tfrac12(I-u\Gamma)\right]
                  -\left[\tfrac12(I-\Gamma)\right]\in K_0(D).
\]
Indeed \((u\Gamma)^2=I\), so \((I-u\Gamma)/2\) is idempotent.
Adding identity coordinates adds the same idempotent twice.
The finite-coordinate reduction at the end of
Theorem~\ref{alleskalarfrei} works uniformly on a compact Banach
parameter path, keeping finite endpoints fixed after a common
enlargement. Thus \(d_D:\PP(D)\to K_0(D)\) is well defined.
For an idempotent \(p\in M_n(D)\), place its \(n\) coordinates in even
degree. The zero-operator cycle on \(pD^n\) has exponential \(-I\)
there. Extending by \(I\) on \((1-p)D^n\) gives \(I-2p\).
Equivalently, this is the single-even-corner parameter of
\(\lambda\mapsto\lambda p\), followed by inversion of the even matrix
corner as in \eqref{matrixformbeliebigerechts}. In particular
\[
 d_D\,\Psi_D^\bullet\, b_D\bigl([p]\bigr)=[p]\InGroup K_0(D).
\]
The product therefore has order two in both presentations. It is
annihilated by two since \(2P\simeq2Q\), and its detected class is
the nonzero reduced class of the complexified tautological line.
\end{beispiel}

\Needspace{7\baselineskip}
\section{Lifts on the original pair and flat ideals}\label{direkte}
The two defects in \eqref{effsynthetischedefekte} may already lift on
\(D\). The following criteria then give a right cycle on the original
pair and compute its product with every scalar cycle.

\begin{satz}[Lifting the defects on the original module]\label{direktkriterien}
Let \(D,B\) be regular graded Fréchet \(m\)-algebras. Let \(y=(N,\pi,F)\)
be an admitted padded cycle with \([y]\in\GK(A,B)\) and let
\(a:D\to Y_y\) be a continuous even algebra homomorphism. Write
\(\rho(d)=a(d)|_N\),
\(J=J_N\) for the compact-operator algebra \textup{\eqref{rank}},
\(K=\ker\lambda_N\), and \(q:J\twoheadrightarrow J/K\).
Under any one of conditions \textup{(1)--(3)} below there are continuous
linear maps \(\widetilde C,\widetilde H:D\to J\) with
\[
 \begin{aligned}
 q\widetilde C(d)&=F\rho(d)-\rho(\gamma_Dd)F,&
 q\widetilde H(d)&=\bigl(I-F^2\bigr)\rho(d) \qquad(d\in D).
 \end{aligned}
\]
On the original functional \(B\)-pair \(N\) this gives \(k_a=(N,\rho,F)\)
and the product
\begin{equation}\label{originalpairproduct}
 \begin{aligned}
 {}[k_a]&=\bigl[(N,\rho,F)\bigr] &&\InGroup\GK(D,B),\\
 [z][k_a]&=[z]\bigl[(N,\rho,F)\bigr]
       =\bigl[\mathcal F_{X_B}(\theta)\bigr] &&\InGroup\GK(\C,B)
 \end{aligned}
\end{equation}
for every admitted scalar cycle \(z\) with \([z]\in\GK(\C,D)\).
Here \(\theta\) is a Fourier parameter over \(B\) as in \eqref{param}.
When \(\Delta_y\) exists, \([k_a]=[a]\Delta_y\) by pullback.

\begin{enumerate}
\item \(\rho(D)K=K\rho(D)=0\). It also suffices that \(\dim\mathrm{span}\bigl(\rho(D)K+K\rho(D)\bigr)<\infty\).
\item For an even central \(u\in D\) the two endomorphisms \(k\mapsto\rho(u)k-k\rho(u)\) and
\(k\mapsto k\rho(u)\) have continuous linear left inverses on \(K\).
\item \(D\) has \((\mathrm{DN})\) and \(K\) has \((\Omega)\) as in
\eqref{interpolationconditions}, with at least one of the Fréchet
spaces nuclear. Alternatively \(D\) is a nuclear Fréchet space and \(K\) a Banach space in its
subspace topology. In the latter assertion \(K\) may also be a complemented subspace of a countable
projective limit of Banach spaces with surjective bonding maps.
\end{enumerate}
\end{satz}
\begin{proof}
For trivial kernel actions, \(PL=LP=0\). The open surjection \(P\to D\) therefore makes the product
of arbitrary preimages descend to a continuous balanced map on \(D\times D\). Multiplication induces \(\mu:D\widehat\otimes_D D\cong D\). Indeed, in
the balanced completion,
\[
   \mu(z)=0\quad\Longrightarrow\quad
   u_\nu z=u_\nu\otimes\mu(z)=0,\qquad u_\nu z\longrightarrow z.
\]
Thus \(\ker\mu=0\). Surjectivity
follows from \(D^2=D\) and continuity of the inverse from the open mapping theorem. This gives a
continuous section and both lifts. For finite-dimensional action space first separate that space by
a linear projection \cite[Theorems~236 and~245]{lang}.

In the second case let \(t\in P\) be an even lift of \(u\). By centrality the commutator \([t,x]\)
of an element \(x\in P\) belongs to \(L\). On \(L=0\oplus K\oplus K\) the commutator is
\[
   \bigl[t,(0,k,h)\bigr]=\bigl(0,\,\rho(u)k-k\rho(u),\,-h\rho(u)\bigr).
\] The left inverses give a continuous projection from \(P\) onto
\(L\). In the third case take the two Fréchet extensions
\[
 0\longrightarrow K\longrightarrow
 \bigl\{(d,j)\in D\oplus J:q(j)=V(d)\bigr\}\longrightarrow D\longrightarrow0,
                    \qquad V=C,H .
\] Vogt's splitting theorem gives
linear sections under the stated interpolation hypotheses \cite{vogt}. The cases of a Banach kernel
and its projective generalization follow from linear lifting for nuclear domains \cite[Theorems~247
and~252]{lang}.
\end{proof}
The \emph{interpolation conditions} for increasing seminorms are
\begin{equation}\label{interpolationconditions}
 \begin{aligned}
 (\mathrm{DN}):\ &\exists j_0\ \forall j\ \exists k,C:
       p_j(x)^2\le C p_{j_0}(x)p_k(x),\\
 (\Omega):\ &\forall j\ \exists h\ge j\ \forall k\ge h\ \exists
       \theta\in(0,1),C:
       p_h^*(l)\le C p_j^*(l)^\theta p_k^*(l)^{1-\theta}
 \end{aligned}
\end{equation}
with \(p_j^*(l)=\sup_{p_j(x)\le1}\bigl|l(x)\bigr|\). If \(K\) is complemented in \(J\), the continuous linear
right inverse of \(q\) suffices. One can also use nuclear defect maps of the form
\(d\mapsto\sum\lambda_j l_j(d)v_j\) with \(\bigl(\lambda_j\bigr)\in\ell^1\), \(\bigl(l_j\bigr)\) equicontinuous and
\(v_j\to0\) in \(J/K\). Null sequences lift to null sequences through an open Fréchet quotient.
Composition with a nuclear \(j:Q\to D\) in Theorem~\ref{nuklearerpraefix} gives the same test after
change of coefficients.

\subsection{Compression and kernel actions}
\begin{beispiel}[A Hardy coordinate and a padding coordinate]
On \(A=C^\infty\bigl(S^1\bigr)^{\oplus2}\) let \(\alpha_\ell(f_1,f_2)=\Bigl(f_1\bigl(\zeta^\ell\bigr),f_2\bigl(\zeta^\ell\bigr)\Bigr)\). On
\(A\oplus\C\) put \(a_\ell(f,c)=\pi\bigl(\alpha_\ell(f)\bigr)+j_y(c)\), where \(j_y(c)\) is the scalar padding
coordinate of the Hardy cycle \(y\) with \([y]\in\GK(A,\C)\) from Section~\ref{hardycycle}.
Write \(k_{a_\ell}\) for the pullback on the Hardy and padding blocks.
Its commutator lifts by the Hardy estimate after \(\alpha_\ell\);
the scalar padding contributes its homomorphism cycle. Thus
\[
  \bigl(x_m[i_A]+n[i_\C]\bigr)\bigl[k_{a_\ell}\bigr]=(\ell m+n)1_\C\InGroup\GK(\C,\C).
\]
After flat Cayley extension the same formula holds over \(\Sc(\R)^{\oplus2}\oplus\C\). At
\((\ell,m)=(2,1)\) the classes \(n=-1,-2\) give the values \(1_\C,0\).

A second calculation retains the entire Schwartz component. Take \(H=\ell^1(\mathbb N_0)\) with
convolution and character \(\epsilon(h)=h_0\), \(D=\Sc(\R,H)^{\oplus2}\), \(B=\C\oplus D\). Let
\(L\) act componentwise by \(\epsilon\) followed by Cayley extension. On the first block use
\(\pi(Ld)\) and on the padding use \(i_D d\). For the normalized loop of winding number \(m\) with
class \(\xi_m\in\GK(\C,D)\) one gets
\[
 \xi_m[k_a]=m[i_\C]+\xi_m[i_D] \InGroup\GK(\C,B).
\]
Projection from \(B\) recovers both summands.
\end{beispiel}

\begin{beispiel}[Separated kernel actions and a common support point]
In \(D=s\bigl(\mathbb N,M_{1|1}(\C)\bigr)\) represent the first two coordinates on different pair blocks so
that on the nontrivial kernel block \(K_{12}=\ker\bigl(V\otpi V'\to\mathcal L(V)\bigr)\) an even central \(u\)
acts by \(\rho(u)k=2k\) and \(k\rho(u)=k\). Both operators in Theorem~\ref{direktkriterien}(2) are
the identity. The projected defect lifts give the cycle \(k_a\) of
Theorem~\ref{direktkriterien}. An active third matrix coordinate gives
\([j_3][k_a]=1_\C\in\GK(\C,\C)\)
\cite[Example~246]{lang}.

On \(D=\Sc(\R,\C\oplus\C)\) with exchange grading the two kernel actions can instead use the same
first Taylor jet. The jet block with \(\diag\bigl(L_{j(d)},L_{\gamma j(d)}\bigr)\) and flip is degenerate. For
\(i:\C\to C^\infty\bigl(S^1\bigr)\), the constant homomorphism, the additional Hardy block gives
\(\xi_m[k_a]=m[i]\in\GK\Bigl(\C,C^\infty\bigl(S^1\bigr)\Bigr)\). The kernel may be the whole field \(C^\infty\bigl(S^1,K_0\bigr)\). In a second
representation the evaluation point varies with \(\tau(t)=\cos t\). On a kernel line \(k_*\) a
central scalar function acts from both sides by \((f\circ\tau)k_*\). At every evaluation in \(t\)
the Hardy pairing is again \(m\,1_\C\) \cite[Examples~250 and~254]{lang}. Central separation and
linear interpolation thus test different properties.
\end{beispiel}

\subsection{Flat coefficients and independent gaps}
Let \(M\) be a compact smooth manifold and \(Z\subseteq M\) closed and invariant under the smooth
involution. For a unital graded Banach algebra \(H\) with compatible grading, the
following algebra of flat functions is regular:
\[
 I_Z(H)=\bigl\{f\in C^\infty(M,H): j_z^k f=0\ \ (z\in Z,\ k\ge0)\bigr\}.
\]
For \(D=I_Z(H)\), every admitted scalar cycle \(z\) with \([z]\in\GK(\C,D)\)
and every simple form \([a]\Delta_y\in\GK(D,B)\) with regular \(B\)
give a single-cycle product using regular auxiliary coefficients.
Use cutoffs away from \(Z\). Taylor estimates on flat functions make the error small
in each finite order. For regularity, factor the functions through common flat scalar factors
\cite{francisflach,meyerwhitney}\cite[Theorems~255--257]{lang}. The argument also covers
\(H=C^\infty(T,H_0)\) for second-countable, possibly noncompact \(T\) and a unital graded Banach
algebra \(H_0\). For a unital Fréchet \(m\)-algebra \(H_0\) openness of the unit group in
\(\bigl(R_X\otpi H_0\bigr)^+\) suffices \cite[Theorem~265]{lang}.

\begin{beispiel}[Cantor gaps, an accumulation point and a jet quotient]\label{flachcantorpaarungen}
For \(M=S^1\), \(\varnothing\ne Z\subsetneq S^1\) and \(D=I_Z(\C)^{\oplus2}\) with exchange grading,
let \(L_I\) parametrize a component \(I=(\alpha,\beta)\) of the complement as an open circle with
positive orientation. For a normalized invertible matrix \(v\) the corresponding coordinate is
\[
 m_I=\frac{1}{2\pi i}\int_\alpha^\beta
       \operatorname{tr}\bigl(v^{-1}\partial_\theta v\bigr)\,d\theta,
 \qquad \mathcal Z(D)\cong
       \bigoplus_{I\in\pi_0\left(S^1\setminus Z\right)}\langle1_\C\rangle .
\]
Only finitely many gaps contribute to any one parameter. A loop \(w_I\) of winding one with
\(w_I-1\) compact in \(I\) gives its generator. For the ternary Cantor set, the parameter \(v=w_{I_1}^2w_{I_2}^{-1}\)
has coordinates
\[
            m_{I_1}=2,\qquad m_{I_2}=-1,\qquad
            m_I=0\quad\bigl(I\notin\{I_1,I_2\}\bigr).
\] In the product \(\prod_j D\) one may
instead take \(\eta_j=\bigl(w_{I_j},w_{I_j}^{-1}\bigr)\) on distinct gaps. The \((j,I)\)-pairing is
\(\delta_{I,I_j}1_\C\). A common compact support in the complement could meet only finitely many of
the gaps.

For \(Z=\{1\}\) choose \(x_j=e^{i/j}\) and \(B=\prod_j W^+\) with \(W=\bigl\{c:\sum_l
e^{l^r}|c_l|<\infty\ (r\ge1)\bigr\}\). On a nonzero kernel vector the \(j\)th fibre acts on both sides by
\(f\bigl(x_j\bigr)\). Each product seminorm uses finitely many support points. The whole field lacks compact
support in the open gap and its kernel misses \((\Omega)\). The Hardy component still gives
\(m[i]\), and after each scalar evaluation \(m1_\C\) \cite[Example~264]{lang}.

Flatness only at the boundary of a cylinder gives, with \(U=C^\infty\bigl(S^1\bigr)\) and \(U_{\rm
fl}=I_{\{1\}}(\C)\), the algebra \(D_0=\Bigl\{f\in C\bigl([0,1],U\bigr):f(0)\in U_{\rm fl}\Bigr\}\). At the circle point the Taylor map gives the exact sequence
\[
 0\longrightarrow C\bigl([0,1],U_{\rm fl}\bigr)\longrightarrow D_0
   \longrightarrow C_0\bigl((0,1]\bigr)[[T]]\longrightarrow0 .
\] For parameter homotopy first scale the formal
variable \(T\mapsto sT\), leaving the constant jet. Scaling the interval
then gives a norm-continuous Banach parameter path. Partition it into
nearby endpoints and join them by smooth local paths, correcting the
symmetry by \(v\bigl(\gamma(v)v\bigr)^{-1/2}\). Reparametrizing at the joins
gives a smooth contraction of each parameter. There are no nonzero idempotents in
\(D_0^{\oplus2}\). The loop of winding \(n\) in the flat ideal pairs to \(n1_\C\)
\cite[Example~243]{lang}.
\end{beispiel}

\section{Intermediate algebras with regular auxiliary coefficients}\label{klassen}
In Sections~\ref{klassen}--\ref{schlussP} the factorization problem is the
following. Given \(a:D\to Y_y\) and a scalar prefix \([\eta]\), find a
regular \(Q\), a continuous even algebra map \(j:Q\to D\) and
\(\omega\in\PP(Q)\) with \(j_*\omega=[\eta]\) such that the two defects
lift on \(Q\). This computes \(\mathfrak T_a\bigl([\eta]\bigr)=x_\omega^Q\bigl[k_j\bigr]\)
also for represented data. For a specified \(v\in\GK(D,B)\) it computes
\(x_\eta^Dv\) whenever \([j]v=\bigl[k_j\bigr]\). In particular all displayed
word formulas hold for a simple form \([a]\Delta_y\) as in \eqref{simpleform}.
Throughout, when using this word notation, let
\([a]\Delta_y\in\GK(D,B)\) be such a simple form,
with \(y\) an admitted cycle and \([y]\in\GK(A,B)\). The target \(B\) may be any
regular graded Fréchet \(m\)-algebra. For several classes of \(D\) we place the Fourier parameter
between two factors of one regular algebra.

\subsection{Factorization through a regular algebra}
\begin{lemma}[Two outer factors]\label{zweiaussenalgebra}
Let \(S\) be the algebra of functions smooth on the closed unit disc, holomorphic in its interior
and flat at \(1\). Let \(P=P_a\) be the graded defect algebra of \eqref{quellebeiderlifte}.
For a continuous homomorphism \(\tau:S\to P_{\bar0}\) there exist a regular
algebra \(Q\) and a continuous injective even homomorphism \(G:Q\to P\). For each \(f,g\in S\) the
map on \(P^+\) has a continuous linear lift \(L_{f,g}:P^+\to Q\) such that
\[
                  G\,L_{f,g}(x)=\tau(f)x\tau(g)\qquad\bigl(x\in P^+\bigr).
\]
\end{lemma}
\begin{proof}
Set \(V=S\otpi P^+\otpi S\). On \(S\oplus V\) let \(S\) act on the first factor on the left and on
the last factor on the right in \(V\). For elementary tensors the product is
\[
 (f\otimes x\otimes g)(h\otimes y\otimes k)
       =f\otimes x\tau(gh)y\otimes k .
\]
The homomorphism defined on elementary tensors by
\[
       (s,f\otimes x\otimes g)\longmapsto\tau(s)+\tau(f)x\tau(g)
\]
extends continuously. Quotient by its closed kernel and give the image the
quotient topology. The functions flat at \(1\), namely \(E_t(\zeta)=\exp\bigl(-t/\sqrt{1-\zeta}\bigr)\),
\(E_t(1)=0\), form for \(t\downarrow0\) a compact-uniform approximate identity on \(S\) and on the
outer factors. Every null sequence in \(S\) factors through a common element of \(S\) with cofactors
tending to zero \cite[Lemmas~150 and~158]{lang}. A projective series expansion therefore gives
factorization in the outer tensor factor. This proves \((S\oplus V)^2=S\oplus V\), regularity of the
quotient, and the assertion.
\end{proof}
For example take \(u\in 1+D_{\bar0}\) with \(p^+(u^n)\le C_p(1+n)^{M_p}\) in each seminorm. For any
even lift \(\tilde u\) in \(P^+\) its powers are again polynomially bounded by
\eqref{produktderdefektquelle}. The commutator coordinate contains a sum of \(n\) terms, each
involving two powers. Taylor functional calculus \(f\mapsto f(\tilde u)\) thus gives \(\tau\). If
the smooth stable class of the given parameter contains \(1+f(u)c g(u)\), lift its middle coordinate
through the projective quotient. Square-zero correction on the resulting source and
Theorem~\ref{nuklearerpraefix} give fusion \cite[Theorem~160]{lang}. The factors need not be central
on \(D\).

\subsection{Banach, differential and sequence algebras}
\begin{satz}[Banach, differential and sequence coefficients]\label{klassenkatalog}
For each coefficient algebra \(D\) below, let \(B\) be regular graded and let
\([a]\Delta_y\in\GK(D,B)\) be any simple form \eqref{simpleform} associated
to an admitted cycle \(y\) with \([y]\in\GK(A,B)\).
For every admitted scalar cycle \(z\) with \([z]\in\GK(\C,D)\) the product is
\begin{equation}\label{catalogueproduct}
 [z]\,[a]\,\Delta_y=\bigl[\mathcal F_{X_B}(\theta)\bigr]=x_\theta^B
                        \InGroup\GK(\C,B).
\end{equation}
\[
 \theta\in I+T_X(B),\qquad \gamma(\theta)=\theta^{-1}.
\]
The Fourier cycle \textup{\eqref{fourierbeliebigesmodul}} is on the fixed weak
pair over \(B\). All auxiliary coefficients in \textup{\eqref{nuklearerproduktschritt}}
can be chosen regular.
\begin{enumerate}
\item \(D\) is a graded Banach algebra with bounded two-sided approximate identity, or a countable
product of such algebras with the product topology.
\item \(D\) is a graded \(\sigma\)-\(C^*\)-algebra, that is, a complete Hausdorff graded
\(*\)-algebra defined by countably many \(C^*\)-seminorms. One may also take \(D=A^\infty_\alpha\)
for a jointly continuous action of a finite-dimensional real Lie group by even \(*\)-automorphisms
of such an algebra \(A\).
\item \(D=\varprojlim E_n\) is regular. Each dense graded Fréchet \(*\)-subalgebra \(E_n\subset
A_n\) of a \(C^*\)-algebra has on \(E_n^+\) a defining family of grading-invariant seminorms
\[
 d_0(x)=\|x\|_{A_n^+},\qquad d_j(xy)\le\sum_{i=0}^j d_i(x)d_{j-i}(y).
\]
The bonding maps \(A_{n+1}\to A_n\) are continuous even
\(*\)-homomorphisms inducing surjections \(E_{n+1}\twoheadrightarrow E_n\).
\item For unital graded Fréchet \(m\)-algebras \(F_n\ne0\) with increasing
defining grading-invariant submultiplicative seminorms \(q_{n,k}\),
normalized by \(q_{n,k}(1)=1\), put
\[
 D=\bigl\{(x_n): (1+n)^k q_{n,k}(x_n)\to0\text{ for every }k\bigr\},
 \quad p_k(x)=\sup_n(1+n)^k q_{n,k}(x_n).
\]
Here a countable family of prefixes has a common central factor. Every approximate identity of \(D\)
is already unbounded in \(p_1\).
\end{enumerate}
\end{satz}
\begin{proof}[Proof]
For Banach coefficients apply Sinclair's half-line convolution to the coefficients of the given
parameter to choose \(u\) with \(\bigl\|u^k\bigr\|\le1+C\sqrt{k}\). The flat calculus gives the outer factors.
For an approximate identity indexed by a net, select a sequence successively for the countably many
tensor coefficients \cite{sinclair}\cite[Theorems~169 and~277]{lang}. In the \(\sigma\)-\(C^*\) case
localize at each stage using a positive even contraction, preserving the previous quotient value at
the next stage. A diagonal smooth path gives in the limit
\[
      \eta\simeq 1+v,\qquad bv=vb=v,\quad 0\le b_n\le1 .
\]
For differential seminorms the Leibniz rule gives \(d_{n,j}\bigl(e^{itb_n}\bigr)\le C_{n,j}\bigl(1+|t|\bigr)^j\) and the
same localization in the smooth topology \cite{blackadarcuntz}\cite[Theorems~267 and~272]{lang}. For
the group action use derivative seminorms of orbit maps. The original seminorms on \(A\) need not be
invariant \cite[Corollary~280]{lang}. For sequence coefficients the tails are small at each higher
weight. Choose weight orders increasing sufficiently slowly for all given projective tensors. This yields
a central factorization for the family \cite[Theorem~284]{lang}. Every approximate identity must
converge in coordinate \(n\) to \(1_{F_n}\), proving the last assertion.
\end{proof}

\subsection{Unbounded approximate identities}
\begin{beispiel}[Graded coefficients without a bounded approximate identity]
\label{koethelokal} Use Pirkovskii's Köthe algebra \cite[Lemmas~10.1--10.3 and
Proposition~10.4]{pirk}. We give the weights and the factorization needed for the product. Enumerate
\(\mathbb N^2\) diagonally by \(\nu(i,j)=\binom{i+j-1}{2}+i\), \(i,j\ge1\). In \(K\) the coordinate
vectors \(e_m\) multiply by \(e_m e_l=e_{\min(m,l)}\). One has
\[
 \begin{aligned}
 w_h(i,j)&=\begin{cases} j^h,&i<h,\\i^h,&i\ge h,\end{cases}\\
 q_n(x)&=\max_{1\le h\le n}\sum_{i,j\ge1}\bigl|x_{\nu(i,j)}\bigr|w_h(i,j),
 &K&=\bigl\{x:q_n(x)<\infty\text{ for every }n\bigr\}.
 \end{aligned}
\]
The weights are at least one. Since the product of two coordinate vectors is one of them, the
\(q_n\) are submultiplicative. Finite sequences are dense. On row \(n\) one has
\(q_n\bigl(e_{\nu(n,j)}\bigr)\le M_n=n^n\). For every finite sequence \(a\) one has \(a e_m=a\) for
sufficiently large \(m\). The \(q_n\) bound and density now give approximation in each prescribed
seminorm \cite[Eq.~(35)]{lang}.

For every bounded set \(U\subset K\) the \(\ell^1\) tails tend to zero uniformly. The two parts of the tail, indexed by \(i>R\) and by
\(i\le R,\ j>J\), are bounded by \(\sup_U q_1/R\) and
\(\sup_U q_{R+1}/J^{R+1}\), respectively. Thus for large \(m\),
\[
                 \sup_{u\in U}\left|\sum_{l\ge m}u_l\right|<\tfrac12 .
\]
The inner sum is
the \(m\)th coordinate of \(e_m u\). A bounded approximate identity would make it converge to one
for each fixed \(m\).

The algebraic condition \(K^2=K\) also holds. Fix \(x\in K\) and put \(c_n=2^{-n}/(1+M_n)\),
\(e_{r_0}=0\). Choose \(r_n>r_{n-1}\) in row \(n\) so large that \(q_n(x-xe_{r_n})\le
2^{-n}c_{n+1}\), using the approximation in \(q_n\). The elements \(d_n=e_{r_n}-e_{r_{n-1}}\) are
pairwise orthogonal idempotents. One has
\[
       a=\sum_n c_n d_n\in K,\qquad
       b=\sum_n c_n^{-1}x d_n\in K,\qquad ab=x .
\]
For fixed \(h<n\), \(q_h(c_n d_n)\le c_n(M_n+M_{n-1})\) and \(q_h\bigl(c_n^{-1}x d_n\bigr)\le
2^{1-n}+2^{-n}c_{n+1}/c_n\). Both series converge absolutely in each seminorm. The product of
equally long partial sums is \(x e_{r_n}\).

Now let \(B=K^3\) be graded by exchanging the last two factors. Diagonal choices of local units give
simultaneous approximation on the three factors \cite[Eq.~(35)]{lang}. The first projection would
map any bounded approximate identity to one in \(K\). Applying the product formula
\cite[Corollary~26]{lang} therefore covers all admitted weak second pairs over this graded \(B\). To
distinguish two coordinates in a product take \(A=C^\infty\bigl(S^1\bigr)\) with reflection
and the scalar cycle \(z=(A,\lambda I,0)\) with \([z]\in\GK(\C,A)\). For \(m\ne l\) let \(p_j=e_j-e_{j-1}\), \(e_0=0\), and
\[
 h_m(a)=\bigl(a(0)p_m,0,0\bigr),\qquad h_l(a)=\bigl(a(\pi)p_l,0,0\bigr).
\]
Both homomorphisms are even because the evaluation points are fixed. On \(B\oplus\Pi B\) the
representation \(\diag\bigl(L_{h_m(a)},L_{h_l(a)}\bigr)\) with zero operator gives a cycle \(y\) with
\([y]=[h_m]-[h_l]\in\GK(A,B)\). The continuous characters \(\chi_j(x)=\sum_{k\ge j}x_k\) are multiplicative
because \(\min(k,r)\ge j\) holds exactly when \(k,r\ge j\). For the first projection
\(\operatorname{pr}_1:B\to K\) this gives
\[
 [z][y]\bigl[\chi_j\circ\operatorname{pr}_1\bigr]
             =\bigl(\delta_{jm}-\delta_{jl}\bigr)\,1_{\C}.
\]
\end{beispiel}

\subsection{Convolution and sequence coefficients}
\begin{beispiel}[Banach-valued convolution with all polynomial moments]
\label{faltungmomente} Let \(H\) be a unital graded Banach algebra with \(\|1_H\|=1\). Consider the
Bochner convolution algebras
\[
   L=L^1(\R,H),\qquad
   D=\bigcap_{k\ge0}L^1\Bigl(\R,\bigl(1+|x|\bigr)^k\,dx;H\Bigr),
   \qquad (\alpha_t F)(x)=e^{itx}F(x).
\]
The grading acts on the values. The action is strongly continuous and isometric on \(L\). Its
generator is \(\partial F(x)=ixF(x)\) on the natural domain. This follows by dominated convergence
for \(xF\in L^1\) and conversely by an almost everywhere convergent subsequence of the difference
quotients converging in \(L^1\). Thus \(D=L_\alpha^\infty\) with the displayed moment seminorms. For
\(s\ge1\) use the even kernels
\[
                 d_s(x)=s e^{-sx}\,\mathbf1_{(0,\infty)}(x)\,1_H .
\]
Continuity of translations and concentration at \(0\) give two-sided approximation in \(L\) for
\(s\to\infty\). One has \(\bigl\|\partial^k d_s\bigr\|_1=k!s^{-k}\). For \(k>0\) this norm tends to zero. The
Leibniz rule now gives a bounded approximate identity in the Fréchet topology of \(D\).

For \(n\ge1\) let \(L_j\) be the ordinary Laguerre polynomial with \(L_j(0)=1\). In the external unitization,
\[
 (1-d_s)^n=1-
   \left[x\longmapsto
     s e^{-sx}\mathbf1_{(0,\infty)}(x)
               \sum_{j=0}^{n-1}L_j(sx)\,1_H\right] .
\]
Indeed \(d_s^{*k}(x)=s e^{-sx}(sx)^{k-1}/(k-1)!\) on \(x>0\) with value coefficient \(1_H\). The
binomial formula and \(\sum_{j=l}^{n-1}\binom jl=\binom n{l+1}\) give the indicated sum.
Orthogonality of \(L_j\) for \(e^{-t}dt\) yields
\begin{equation}\label{laguerremoment}
  \bigl\|(1-d_s)^n\bigr\|_{L^+}
  \le1+
    \left(\int_0^\infty e^{-t}
               \left|\sum_{j=0}^{n-1}L_j(t)\right|^2dt\right)^{1/2}
  =1+\sqrt n .
\end{equation}
For the normalization multiply the generating functions \((1-z)^{-1}\exp\bigl(-tz/(1-z)\bigr)\) in the
variables \(z,w\) and integrate against \(e^{-t}dt\). For small \(z,w\) the integral equals
\((1-zw)^{-1}\). Comparing coefficients gives \(\int_0^\infty e^{-t}L_i(t)L_j(t)\,dt=\delta_{ij}\)
\cite[§§\,18.3, 18.12]{dlmflaguerre}.

The Banach product theorem \cite[Theorem~161]{lang} applies to \(L\) and its smooth version
\cite[Theorem~163]{lang} to \(D\). For either algebra \(E=L,D\) this covers
every admitted scalar cycle \(z\) with \([z]\in\GK(\C,E)\) and every simple
form \([a]\Delta_y\in\GK(E,B)\) with regular \(B\). For
\(H=M_{1|1}(\C)\) the example is noncommutative and genuinely graded. The estimate
\eqref{laguerremoment} uses only the scalar convolution kernels.
\end{beispiel}

\begin{beispiel}[A telescope, a boundary fibre and a diagonal sequence]
Let \(\mathcal K=\mathcal K\bigl(\ell^2\bigr)\), let \(p\) be a rank-one projection and let
\(\delta(k)=s_0ks_0^*+s_1ks_1^*\) denote doubling by isometries with orthogonal ranges. The
\(\sigma\)-\(C^*\) telescope is
\[
 L=\left\{(f_n)\in\prod_{n\ge0}C\bigl([0,1],\mathcal K\bigr):
                 f_n(1)=\delta\bigl(f_{n+1}(0)\bigr)\right\},\qquad D=L\oplus L
\]
with exchange grading. On segment \(n\) use \(v_n=1+\bigl(e^{2\pi i c_n\theta}-1\bigr)p\) with \(\theta\)
increasing from zero to one and \(c_{2j}=1,c_{2j+1}=0\). The parameter \(\bigl(v,v^{-1}\bigr)\) is smoothly
null-homotopic on each finite subinterval. A global stable contraction would give integers
satisfying \(k_n=c_n+2k_{n+1}\). Hence \(3k_0+1=4^m(1+3k_{2m})\) for every \(m\), an impossibility.
Theorem~\ref{klassenkatalog} gives the product with every simple form \([a]\Delta_y\in\GK(D,B)\) for regular \(B\).

For continuous matrix functions on \(S^1\times[0,\infty)\) smooth in the circle variable with
boundary values in \(\C e_{11}\), doubling gives a differential intermediate algebra. The boundary
homomorphism \(f(\zeta,0)=\lambda_f(\zeta)e_{11}
\mapsto\lambda_f\bigl(\zeta^\ell\bigr)\) sends the loop of winding \(m\) to the Hardy pairing \(m\ell\,1_\C\).

In part (4) of Theorem~\ref{klassenkatalog} take \(F_n=\prod_j C^\infty\bigl(S^1\bigr)^{\oplus2}\) in each
fibre. Take \(q_{n,k}\) to see only the first \(k\) inner coordinates
and on each the sum of the sup norms of circle derivatives of orders
\(l\le k\), weighted by \(1/l!\); take the maximum over those coordinates
and both copies. For every integer sequence \((m_n)\) the formula
\[
 g_{n,j}(\zeta)=\bigl(1+e^{-n}\bigr)\zeta^{m_n\mathbf1_{\{j=n\}}},
 \qquad \eta(n,j)=\bigl(g_{n,j},g_{n,j}^{-1}\bigr)
\]
defines a one-coordinate parameter. Its diagonal Hardy pairings are \(m_n1_\C\). Factoring the given
parameter with a power-bounded element and the predetermined flat factor
\(f(z)=\exp\bigl(-1/\sqrt{1-z}\bigr)\) of the power calculus would force \(e^{-n}\le C e^{-\delta(1+n)^2}\)
\cite[Example~285]{lang}.
\end{beispiel}

\subsection{Annulus algebras and holomorphic coefficients}
Write \(A_\C=\bigl\{f\in\mathcal O(\C):f(x)\to0\ (x\to+\infty)\bigr\}\), with the
seminorms of \eqref{v49funktionsalgebra} for \(\Omega=\C\), \(H=\C\).
\begin{beispiel}[An annulus without a scalar holomorphic action]\label{v57ohnewirkung}
Let \(K_0=\bigl\{1/2\le|\zeta|\le1\bigr\}\), let \(U(K_0)\) consist of continuous functions holomorphic in the
interior, and put \(I_1=\bigl\{f\in U(K_0):f(1)=0\bigr\}\). Grade \(D=I_1^{\oplus2}\) by exchanging the
summands. The sequence \(1-\bigl((1+\zeta)/2\bigr)^n\) is a bounded approximate identity. An even cutoff with
polynomially bounded exponential group would have real point evaluations and hence would be
holomorphically constant and zero. In fact every continuous homomorphism \(A_\C\to D_{\bar0}\) from
the scalar holomorphic algebra defined in Section~\ref{quotienten} vanishes
\cite[Example~340]{lang}.

One fixed lift nevertheless realizes all winding numbers. With \(E_t\) from
Lemma~\ref{zweiaussenalgebra} and \(t=1/4\) one has
\[
 w(\zeta)=1+E_t(\zeta)(\zeta-1),\qquad
 \bigl|w(\zeta)-\zeta\bigr|\le\tfrac14\sqrt{|1-\zeta|}<\tfrac12 .
\]
The segment from \(\zeta\) to \(w\) consists of invertibles. The differences \(w^{\pm m}-1\) belong
to the smooth flat annulus ideal. Thus \(\bigl(w^m,w^{-m}\bigr)\) lifts the prescribed class through the fixed
regular inclusion of this ideal. Restriction to \(|\zeta|=3/4\) gives \(m\,1_\C\). A compact
circular domain with several holes has one winding coordinate per hole \cite[Corollary~154 and
Example~155]{lang}.
\end{beispiel}

\begin{beispiel}[Boundary matrix values and bounded supports]
In the \(j\)-th matrix factor on the annulus \(K_0\), take the nilpotent
Jordan block \(N_j\). Then
\[
 v_j(\zeta)=\zeta\bigl(I_j+(1-\zeta)N_j\bigr),\qquad
 \det v_j(\zeta)=\zeta^j,\qquad \operatorname{wind}\bigl(\det v_j\bigr)=j .
\]
On the test circle the nilpotent part scales linearly to zero. The single
parameter \(\bigl(v,v^{-1}\bigr)\) in the unitization of the product of annulus ideals gives all \(j1_\C\) on
evaluation. The degree of the required power bounds may grow with the fibre.

In the annulus algebra \(A=\bigl\{F\in U(K_0,M_2):F(1)\in\C e_{11}\bigr\}\) the approximation
\(d_s=\diag\bigl(1,(1-\zeta)/(s+1-\zeta)\bigr)\) is noncentral. For
\(v=\left(\begin{smallmatrix}2&\zeta-1\\0&\zeta\end{smallmatrix}\right)\) only the second coordinate
contributes to the winding. Since \(\det v=2\zeta\), the Hardy products of the coordinate powers are
\[
             \operatorname{wind}\bigl(\det v^j\bigr)\,1_\C=j1_\C
                         \InGroup\GK(\C,\C).
\]

A different topology is obtained from \(A_j=M_2(I_1)\), \(\|a\|_j=\sup_{K_0}\bigl\|\diag(1,j)a(\zeta)\bigr\|\)
and \(A=\Bigl\{\bigl(a_j\bigr):\bigl\|a_j\bigr\|_j\to0\Bigr\}\) with the supremum norm. This Banach algebra has no bounded
approximate identity. The Hardy pairings of individual scalar classes of \(A^{\oplus2}\) are exactly
the finitely supported sequences in \(\langle1_\C\rangle\). A finite list \(\bigl(m_j\bigr)\) is realized by
\(\bigl(\diag(\zeta^{m_j},1)\bigr)_j\), for example \((2\,1_\C,0,-1_\C,0,\ldots)\) \cite[Example~174]{lang}.
\end{beispiel}

\begin{beispiel}[The punctured plane, a ray and a strip]\label{holobeispiel}
Let \(\Omega_+=\C\setminus\{1,2,\ldots\}\) and let \(T\subset\mathcal L\bigl(\ell^1\bigr)\) be the closed span
of the upper matrix units. In \(D=\bigl(\mathcal O(\Omega_+)\otpi T\bigr)^{\oplus2}\), for \(p=e_{11}\) the
function \(V=1+(g-1)\otimes p\) gives the parameter \(\bigl(V,V^{-1}\bigr)\). For prescribed \(m_j\in\Z\)
choose
\[
 E_r(t)=(1-t)\exp\left(\sum_{k=1}^r t^k/k\right),\quad
 r_j=j+\biggl\lceil\log_2\Bigl(1+\bigl|m_j\bigr|\Bigr)\biggr\rceil,\quad
 g(z)=\prod_{j\ge1}E_{r_j}(z/j)^{m_j}.
\]
The product and its inverse converge on compact subsets of the punctured domain. The \((1,1)\)
coordinate on the test circle about \(j\) has winding \(m_j\). One free coordinate realizes all
values.

For \(\Omega_-=\C\setminus\{-1,-2,\ldots\}\), take
\(D=A_{\Omega_-}(\C)^{\oplus2}\) with exchange grading, using the
ray-decay topology of Section~\ref{quotienten}. Let \(I_W\) consist
of pairs vanishing on
\(W=\bigcup_{n\ge1}\bigl\{(n+1/2)e^{\pi i k/n}:0\le k<2n\bigr\}\).
The quotient \(q:D\to D/I_W\) admits evaluations in every direction.
For nonconstant polynomials \(\inf_W\Re P=-\infty\); the product over
this quotient is covered by \cite[Theorem~289 and Example~293]{lang}.
A second arrow is the restriction \(h:D\to S_{\rm strip}\) to the
punctured strip \(|\Im z|<1\), where the target is the closure of the
restrictions in the topology of \cite[Example~295]{lang}. This arrow
is injective by the identity theorem. The small circles about the
deleted points lie in the strip, giving arbitrary prescribed
\(m_j1_\C\) along this one right homomorphism \cite[Corollary~301]{lang}.
\end{beispiel}

\section{Radical quotients, jets and resolvents}\label{quotienten}
Let \(\pi:D\twoheadrightarrow A\) be an even continuous quotient of Fréchet \(m\)-algebras with
\(D\) regular. Let \(D_p\) denote completion for a defining submultiplicative seminorm and \(I_p\)
the closure of the kernel image in \(D_p\). Assume
\begin{equation}\label{stufenradikal}
                 I_p\subseteq\operatorname{rad}\bigl(D_p^+\bigr)
\end{equation}
on a cofinal system. Then \(\pi\) induces a bijection on stable smooth
homotopy classes of symmetric parameters, also with prescribed symmetric
endpoint lifts. Lift a given path through the projective Fréchet quotient
and correct its two endpoint values affinely in the kernel. For the lifted
unit \(v=1+\widetilde a\) put \(n=\gamma(v)v-1\).
In the standard amplification \(n\) belongs stagewise to the radical
\cite[Theorem~175 and proof]{lang}. At each Banach stage the resolvents
\(\bigl(1-zn(t)\bigr)^{-1}\), with every fixed path derivative, are bounded
on the compact set \(|z|=2,\ 0\le t\le1\). Cauchy estimates there give
\(\sup_t\bigl\|\partial_t^j n(t)^l\bigr\|\le C_j2^{-l}\). Thus the binomial
series for \((1+n)^{-1/2}\) converges smoothly. The correction
\(v(1+n)^{-1/2}\) is symmetric and fixes symmetric endpoints. Applying
this to representatives and to paths gives the stated bijection.
The product comparison uses the separate lift of the two cycle defects.
The kernel is \textit{stagewise nilpotent} if for every defining seminorm \(p\)
some power \(I_p^{\,n(p)}\) is zero.

\subsection{A holomorphic intermediate algebra}
For a domain \(\Omega\subset\C\) containing \(J_0=[1,\infty)\) and a unital graded Fréchet
\(m\)-algebra \(H\) define
\begin{equation}\label{v49funktionsalgebra}
 \begin{aligned}
 A_\Omega(H)&=\bigl\{f\in\mathcal O(\Omega,H):f(x)\to0\ (x\to+\infty)\bigr\},\\
 p_k(f)&=\max\left\{\sup_{z\in K_k}q_k\bigl(f(z)\bigr),\ \sup_{x\in J_0}q_k\bigl(f(x)\bigr)\right\}
 \end{aligned}
\end{equation}
with compact exhaustion \(K_k\) and defining seminorms \(q_k\) of \(H\). Write \(A_\C=A_{\C}(\C)\).
The elements \(h_t(z)=e^{-tz}\) form, as \(t\downarrow0\), a bounded approximate identity on
\(A_\Omega(H)\) after multiplication by \(1_H\). Exact common factorization of the projective tensors
matters in the Fréchet case.
\Needspace{7\baselineskip}
\begin{satz}[A holomorphic intermediate algebra]\label{v49haupt}
Let \(\Omega\subset\C\) be a domain containing \([1,\infty)\), \(H\) a unital
graded Fréchet \(m\)-algebra and \(D=A_\Omega(H)\) the algebra of holomorphic
functions with decay and seminorms given by \eqref{v49funktionsalgebra}.
Then \(D\) is regular. For every regular target \(B\), every admitted scalar
cycle \(z\) with \([z]\in\GK(\C,D)\) and every simple form
\([a]\Delta_y\in\GK(D,B)\) of \textup{\eqref{simpleform}}, the product is
\[
 \begin{gathered}
  {}[z]\,[a]\,\Delta_y=\bigl[\mathcal F_{X_B}(\theta)\bigr]=x_\theta^B
                         \InGroup\GK(\C,B),\\
  \theta\in I+T_X(B),\qquad \gamma(\theta)=\theta^{-1}.
 \end{gathered}
\]
Here \(y\) is an admitted padded cycle with \([y]\in\GK(A,B)\) and
\(a:D\to Y_y\) is any even continuous homomorphism. The operator of the
Fourier cycle on the fixed weak pair over \(B\) is \textup{\eqref{fourierbeliebigesmodul}}.
All auxiliary coefficients in \textup{\eqref{nuklearerproduktschritt}} can be chosen regular.
\end{satz}
\begin{proof}[Proof]
For \(v=\eta-I\) choose a zero-free entire function \(\beta\in A_\C\) positive on \(J_0\),
decreasing there sufficiently slowly that \(v=e c e\) factors in the projective topology of the compact operators. Here
\(e=\bigl(w\mapsto e^{-1/w}\bigr)\circ\beta\), and the choice is made using a projective series expansion of
\(v\) \cite[Lemmas~297, 298 and~300]{lang}. The holomorphic calculus for the associated functions
flat at zero in a sector lifts through the square-zero extension \(P\to D\). At a Banach stage
put \(x=\lambda-b\) and let \(y\) lift its two-sided quotient inverse.
Both errors belong to the square-zero kernel. The corrected inverse is
\[
 z=y(2-xy)=(2-yx)y,\qquad
 xz=1-(1-xy)^2=1,\quad zx=1-(1-yx)^2=1 .
\] Flatness makes the additional resolvent power
integrable also on the two small contour rays. The Cauchy integral gives a multiplicative lift of
the calculus \cite[Theorem~299]{lang}. The proof of Lemma~\ref{zweiaussenalgebra} by projective
tensor products applies to this flat scalar algebra and provides a regular auxiliary source. Common
factorization and the approximate identity also give \(D^2=D\) and regularity.
\end{proof}
For \(\Omega=\C\setminus\{-1,-2,\ldots\}\) and \(H=\C^{\oplus2}\) with exchange grading put
\(A=A_\Omega(\C)\) and \(\mathcal U=\bigl\{g\in1+A:g^{-1}\in1+A\bigr\}\). Then
\[
 \mathcal U/\exp(A)\cong\prod_{j\ge1}\Z,\qquad
 g\longmapsto\bigl(\operatorname{wind}g(-j+\,\cdot\,/4)\bigr)_j .
\]
Every integer winding sequence thus has a one-coordinate representative. Use a Weierstrass product
normalized on the real ray. A function with zero winding at every puncture has a holomorphic
logarithm normalized to tend to zero there \cite[Corollaries~288 and~301]{lang}. In this
intermediate algebra the only element of \(1+D_{\bar0}\) with stagewise polynomially bounded
positive powers is the identity. Every continuous homomorphism from a Banach algebra to \(D\)
vanishes. The theorem covers this case as well.

\subsection{Tests for lifting a scalar calculus}
For a given parameter put \(v=\pi_*\eta-I\in T_X(A)\) and suppose \(\jmath:A_\C\to A_{\bar0}\) satisfies
\begin{equation}\label{v50einseitig}
        \jmath(h_t)v\to v\quad\text{or}\quad v\jmath(h_t)\to v
                       \qquad(t\downarrow0).
\end{equation}
For the estimates below set
\begin{equation}\label{loggrowth}
 \ell_1(n)=\log(e+n),\quad \ell_{i+1}=\log(e+\ell_i),\quad
 M_{k,s}=\ell_1\cdots\ell_{k-1}\ell_k^s .
\end{equation}
\begin{satz}[Kernel powers and a single lift]\label{tests}
Let \(\pi:D\twoheadrightarrow A\) be an even Fréchet \(m\)-algebra quotient
with \(D\) regular and stagewise radical kernel as in \eqref{stufenradikal}.
For a Fourier parameter \(\eta\) over \(D\) put \(v=\pi_*\eta-I\).
Suppose \(\jmath:A_\C\to A_{\bar0}\) is a continuous homomorphism satisfying
the one-sided approximation \eqref{v50einseitig} for \(v\). Let \(B\) be regular, let \(y\) be an admitted cycle with
\([y]\in\GK(A',B)\), and let \(a:D\to Y_y\) be any even continuous
homomorphism. If either condition below holds, the product of the
Fourier class \(x_\eta^D\in\GK(\C,D)\) with the simple form
\([a]\Delta_y\in\GK(D,B)\) of \textup{\eqref{simpleform}} is
\begin{equation}\label{kerneltestproduct}
 x_\eta^D\,[a]\,\Delta_y=\bigl[\mathcal F_{X_B}(\omega)\bigr]=x_\omega^B
                          \InGroup\GK(\C,B).
\end{equation}
\[
 \omega\in I+T_X(B),\qquad \gamma(\omega)=\omega^{-1}.
\]
All auxiliary coefficients in \textup{\eqref{nuklearerproduktschritt}} can be
chosen regular. We use
\(J_0=[1,\infty)\) and the functions \(M_{k,s}\) of \eqref{loggrowth}.
\begin{enumerate}
\item A compact group acts by even automorphisms, \(\pi\) is equivariant and \(\jmath(A_\C)\) is
fixed. For some fixed \(k\ge1\) suppose that at each stage with
\(J_p=\overline{\im\bigl((\ker\pi)_{\bar0}^{\rm fix}\to D_p\bigr)}\)
\[
 \forall u\in J_p\ \exists s>1, C>0\quad
      \|u^n\|^{1/n}\le C/M_{k,s}(n)\qquad(n\ge1).
\]
In particular \(J_p=0\) suffices. The group may be trivial. A factorial estimate \(\|u^n\|\le
C^n/(n!)^s\) with \(s>0\) is sufficient.
\item For \(d\in\mathbb N\), \(d\ge1\) put \(F_d(w)=e^{-w^{-(d+1)}}\). On \(J_0\) choose a positive
zero-free \(\beta\in A_\C\) so that \(v=\bar e^2c\) or \(v=c\bar e^2\) with \(\bar
e=\jmath(F_d\circ\beta)\) and \(c\in T_X(A)\). Such a choice exists under \eqref{v50einseitig}. For
an even lift \(b\) of \(\jmath(\beta)\) and a fixed \(0<\theta<\pi/\bigl(2(d+1)\bigr)\) assume at each stage
\begin{equation}\label{v53test}
 H_{p,\theta}(b;r)=
 \max_{\pm}\Bigl\| \bigl(re^{\pm i\theta}1-b_p\bigr)^{-1}\Bigr\|
       \le C_p\exp\bigl(C_p r^{-d}\bigr)\qquad\bigl(0<r<r_p\bigr).
\end{equation}
\end{enumerate}
Another test starts with \(b\in D_{\bar0}\) itself. If \(v=\bar b^2 c,\ c\bar b^2\) or \(\bar b
c\bar b\), \(\bar b=\pi(b)\), and a continuous homomorphism \(\chi:A_\C\to D_{\bar0}\) gives the
one-sided approximation \(\chi(h_t)b\to b\) or \(b\chi(h_t)\to b\), the class has a symmetric
representative \(I+bh'b\) after possibly doubling the standard, and
\eqref{kerneltestproduct} again holds with regular auxiliary coefficients.
\end{satz}
\begin{proof}[Proof]
The first test controls the Neumann series on a contour suited to the flat factor by the roots of
the kernel powers. Compact group averaging gives an even invariant lift, placing the inversion
errors in the stated fixed-point kernel \cite[Theorems~308 and~314]{lang}. For the second test
choose \(\theta<\phi<\pi/\bigl(2(d+1)\bigr)\) and take the algebra of functions holomorphic on \(\C^\times\)
satisfying
\[
 \sup_{0<|w|\le1,\ |\arg w|\le\phi}
       \bigl|f(w)\bigr|\exp\bigl(j|w|^{-d}\bigr)<\infty\qquad(j\ge1).
\]
Their flatness makes the Cauchy integral on both rays absolutely convergent after the square-zero
lift. Common factorization and rectangular block rotation give the regular coefficient
\cite[Theorem~318]{lang}. For the last test perform the rotation at the given \(b\) once the
one-sided action gives a flat factor \cite[Theorem~322]{lang}.
\end{proof}
A single real half-ray permits a different test. If the spectrum of \(x\in D_{\bar0}\) lies in
\(K_1=\bigl\{\Re w\ge0,|w|\le1\bigr\}\) at every stage, it suffices for some \(0<\alpha<1/2\) that
\[
 \forall p\ \exists j\ge1:\quad
 \int_0^1 e^{-j/r^\alpha}
   \Bigl(1+p^+\bigl((r1+x)^{-1}\bigr)\Bigr)^2\,dr<\infty .
\]
Here, up to smooth symmetric homotopy, the quotient parameter must have the form \(I+\bar b\bar
c\bar b\) with \(\bar c\in T_X\bigl(A^+\bigr)\), or the one-sided square form with \(\bar c\in T_X(A)\). Write
\(\bar b=f(\pi x)\) for some \(f\) in the flat slit calculus. Its functions are holomorphic on
\(0<|w|<3,\ |\arg w|<\pi\) with separate continuous boundary values on the slit and outer circle and
satisfy \(\sup \bigl|f(w)\bigr|e^{j|w|^{-\alpha}}<\infty\) for all \(j\). For a stagewise radical quotient
with regular \(A\) this gives the same product step \cite[Theorem~203]{lang}.

\subsection{Radical kernels and factorial estimates}
\begin{beispiel}[The Volterra ideal and a matrix corner]
In \(V=L^1(0,1)\) with truncated convolution the powers of \(k(x)=1\) are
\(k^{*j}(x)=x^{j-1}/(j-1)!\). The ideal is radical, but the positive powers of the lift \(1+k\)
satisfy
\[
 \bigl\|(1+k)^n-1\bigr\|_1=\sum_{j=1}^n \binom{n}{j}/j! .
\]
No fixed polynomial in \(n\) bounds this sum. In \(A=c_0\bigl(\mathbb N,M_{1|1}(\C)\bigr)\oplus V\) every
unital subalgebra has zero component on the Volterra summand, whereas finite matrix sections
approximate the semisimple quotient. Let \(j_j\) be the lifted even corner in coordinate \(j\), \(q\) the
projection onto the sequence quotient, \(\ev_i\) its \(i\)th evaluation,
and \(c_+:\C\to M_{1|1}(\C)\) the even corner. Then
\[
 \bigl[j_j\bigr][q][\ev_i][c_+]^{-1}=\delta_{ij}\,1_\C\InGroup\GK(\C,\C).
\]
\end{beispiel}

\begin{beispiel}[The formally deformed cylinder]
For \(S=\Sc(\R\times\mathbb T)\) the product on \(\mathfrak S=S[[\hbar]]\) is
\[
 (F\star G)_l=\sum_{i+j+r=l}\frac1{r!}
        (\partial_x^r F_i)\bigl(\partial_\theta^r G_j\bigr).
\]
In \(D=\mathfrak S^{\oplus2}\) with exchange grading the symbol kernel is stagewise nilpotent.
Already modulo \(\hbar^2\) an algebra section is impossible because the antisymmetric part of the
first product term is nonzero on commuting symbols. Every scalar cycle \(z\) with \([z]\in\GK(\C,D)\) is represented by a loop
depending only on \(x\) on the open line, with winding number \(m\). Thus \(\mathcal
Z(D)\cong\langle1_\C\rangle\), with fusion through the regular Schwartz inclusion \cite[Lemma~180
and Theorem~181]{lang}.
\end{beispiel}

\begin{beispiel}[Factorial weights and logarithmic kernel powers]
For \(s>1\) give the power series algebra \(J_s\) the norm \(\bigl\|\sum a_lT^l\bigr\|=\sum |a_l|/(l!)^s\).
The first jet is the quotient onto \(\C[\epsilon]/\bigl(\epsilon^2\bigr)\). On the annulus put
\(u(\zeta)=\zeta+(1-\zeta)T\). At the fibre \(\zeta=-1\) and for fixed \(k\), the \(T^k\)
coefficient of the \(n\)th power of any lift of its first jet has leading degree \(k\) in \(n\). For
the indicated lift one also has
\[
 \sup_\zeta\bigl\|u(\zeta)^n\bigr\|\le
  \sum_{k=0}^n\binom{n}{k}\frac{2^k}{(k!)^s}
  \le \exp\bigl((s+1)(2n)^{1/(s+1)}\bigr).
\]
Its winding parameter of degree two gives \(2\,1_\C\).

Replace \((l!)^{-s}\) in the weighted matrix blocks by \(w_l=\bigl(\log(e+l)\bigr)^{-l}\). The first jet kernel then contains an element \(x\) with
\[
      \|x^n\|=w_{2n},\qquad
      \lim_{n\to\infty}\bigl((n!)^s w_{2n}\bigr)^{1/n}=\infty
                                  \quad(s>0).
\] Finite matrix sections in the quotient still give fusion. In the Fréchet
version \(q_m\bigl(\sum_l a_lT^l\bigr)=\sum_l m^l w_l|a_l|\) the sources are nonnormable. On the logarithmic
jet cylinder \(p_1(x^n)^{1/n}=2/\bigl(\log(e+2n)\bigr)^2\), and the Hardy group is the direct sum of the
cyclic groups of the matrix blocks. The matrix \(\diag\bigl(\zeta^2,1\bigr)\) supported in the first block
gives \((2\,1_\C,0,\ldots)\) \cite[Examples~187, 189 and~194]{lang}.
\end{beispiel}

\begin{beispiel}[One-sided approximation and the real half-ray]
Let \(K_0\) be the closed annulus. In its upper triangular matrix functions put \(e=e_{11}\),
\(P=\left(\begin{smallmatrix}1&1\\0&0\end{smallmatrix}\right)\) and \(v_m=I+(\zeta^m-1)P\). The
convolution action \(g\mapsto\widehat g\bigl((1-\zeta)^{-1}\bigr)e\) approximates the difference of the
parameter \(\bigl(v_m,v_m^{-1}\bigr)\) from the left. On the right the error for \(m\ne0\) is at least two in
supremum norm. The upper left coordinate on the test circle gives \(m\,1_\C\). A nonsplit quotient
of weighted triangular blocks allows arbitrarily slow kernel powers. For every decreasing positive null sequence \((\alpha_n)\) the kernel
contains an element \(x\) with
\[
                  p_m(x^n)^{1/n}=m\alpha_{n+1}.
\] The
parameter \(I+\bigl(\zeta^2-1\bigr)\left(\begin{smallmatrix}1&\psi\\0&0\end{smallmatrix}\right)\) gives
\(2\,1_\C\) with the same one-sided gap \cite[Examples~199 and~200]{lang}.

In \(D=\Sc(\R)^{\oplus2}\) every continuous homomorphism \(L^1(\R_+)\to D\) vanishes. Otherwise the
bounded images of the convolution kernels would have a cluster point in the Montel space, acting as
a unit on the generated image and giving a nonzero idempotent. A compactly supported cutoff \(x\)
with \(0\le x\le1\), equal to one on the support of \(v_m-1\), satisfies the real resolvent test.
Using \(f(1)=1\) leaves \(\eta_m-I=f(x)(\eta_m-I)f(x)\). The Hardy pairing is \(m1_\C\).
\end{beispiel}

\subsection{Function quotients, jets and boundary resolvents}
\begin{beispiel}[A quotient of function algebras without a continuous linear section]
\label{hilbertquotientohnelinearenschnitt} Choose a dense sequence \((v_i)\) in the unit sphere of
\(\ell^2\) and take \(S:\ell^1\to\ell^2,\ S(a)=\sum_i a_i v_i\). Each \(y\in\ell^2\) has a preimage
of norm at most \(2\|y\|\). At each step subtract from the remainder \(r\ne0\) a term \(\|r\|v_i\)
with error at most \(\|r\|/2\). Write \(\C\oplus E\) for the unital algebra with square-zero ideal
\(E\) and the sum norm. Then
\[
       C_0\bigl(\mathbb N,\C\oplus\ell^1\bigr)
       \ \longrightarrow\
       C_0\bigl(\mathbb N,\C\oplus\ell^2\bigr),\qquad
       f_n=(c_n,a_n)\longmapsto (c_n,Sa_n)
\]
is surjective by choosing coordinate preimages with this bound. A continuous linear section,
restricted to and evaluated at one coordinate, would give a bounded right inverse \(R\) of \(S\).
Thus \(Re_n\) would be weakly null in \(\ell^1\) with \(\|Re_n\|_1\ge1\). From a weakly null
sequence in \(\ell^1\) with norms \(\ge1\), coordinatewise convergence selects a subsequence with
mass \(>3/4\) and exterior mass \(<1/4\) on disjoint finite intervals. Choosing coordinate phases on
these intervals gives one \(\ell^\infty\) functional with real parts exceeding \(1/2\) on the
subsequence, a contradiction.

Double both algebras with exchange grading. An even action approximating the identity from both
sides on the whole quotient is given on each copy by
\[
           \bar\Theta(g)_n=
                  \bigl(\widehat g(n),\,n\widehat g'(n)e_n\bigr).
\]
The square-zero product rule is differentiation of a product of Laplace transforms. The kernels
\(e^{-nt},nt e^{-nt}\) are uniformly bounded and vanish as \(n\to\infty\) at each \(t>0\). For
\(g=k_\lambda\) the entries at fixed \(n\) tend to \((1,0)\), giving approximation on \(C_0\). The
resulting product criterion holds for every even quotient action in this example
\cite[Theorem~216]{lang}.
\end{beispiel}

\begin{beispiel}[First jets and increasing jet orders over an annulus]
For \(J_j=\C[T]/\bigl(T^{j+1}\bigr)\) and \(\bigl\|\sum b_lT^l\bigr\|_m=\sum m^l|b_l|\) take sequences of \(J_j\)-valued
annulus functions vanishing at \(1\) and tending to zero in each norm. The first jet gives a
nonsplit quotient onto the corresponding Banach sequence algebra. A convolution action there has in
fibre \(j\) the form
\[
 \bar\Theta(g)_j=\widehat g\bigl(w_j\bigr)+d_j\widehat g'\bigl(w_j\bigr)T,\qquad
 w_j=a_j^{-1}+(1-\zeta)^{-1},\quad d_j=-c/a_j .
\]
For \(a_j=e^{-j}\) and \(c>4\) the entire action has no homomorphic lift. The single coefficient
\(\bar\Theta\bigl(e^{-\cdot}\bigr)\) still lifts with a polynomial resolvent bound. At the critical scale
\(a_j=j^{-2}\) every lift of this coefficient fails the integral test for \(0<\alpha<1/2\). On
taking \(W_j=\log\bigl(1+w_j\bigr)\) and \(M_j=d_j/\bigl(1+w_j\bigr)\) instead, one has
\[
 (\Theta g)_j=\sum_{l=0}^j\frac{M_j^l}{l!}\widehat g^{(l)}\bigl(W_j\bigr)T^l,
 \quad x'_j=\bigl(1+W_j+M_jT\bigr)^{-1},\quad
 p_m^+\Bigl(\bigl(r1+x'\bigr)^{-1}\Bigr)\le C_m/r .
\]
The modified coefficient lifts and its constant jet still realizes every prescribed Hardy value \(n1_\C\).

For \(R_j=e^{j^2}\) and \(h_j=\bigl\lceil R_j^2\bigr\rceil\) truncate from degree \((j+1)h_j\) to degree
\(h_j\). At higher stages give \(T^l\) weight \(m^{l/h_j}\). The nilpotence orders are unbounded.
Taking at \(\zeta=-1\) the value \(\rho_j=\bigl(R_j-j\bigr)/\bigl(R_j+3/2\bigr)\), the logarithmic jet
\(-\sum_{l=1}^{h_j}\rho_j^l T^l/l\) has norm asymptotic to \(1+\log\bigl(R_j+3/2\bigr)\). A common modified
convolution action lifts also on the enlarged family of blocks \cite[Examples~219 and~228]{lang}.
\end{beispiel}

\begin{beispiel}[Logarithmic depth and the sharp two-ray bound]\label{strahlbeispiel}
Let \(A_0=A_{\Omega_-}(F)\), \(F=\C[\xi]/\bigl(\xi^2\bigr)\) and \(W_s=\bigl\{\sum
c_lu^l:\sum|c_l|/(l!)^s<\infty\bigr\}\). The pairs \(\Bigl(f,\bigl(d_j\bigr)\Bigr)\in A_0\times\prod_jW_{1/j}\) with
\(q_{1/j}\bigl(d_j\bigr)=f(1)\), \(q_s(u)=\xi\), give a nonsplit extension after doubling. Each stage has a
factorial bound whose exponents may tend to zero. The scalar part of the punctured plane lifts and
realizes every winding sequence.

A logarithmic variant uses for \(s_\nu=1+1/\nu\) the weights
\[
 w_\nu(l)=\left(\prod_{i=1}^l\ell_1(i)\ell_2(i)^{s_\nu}\right)^{-1/2}
\]
and prescribes the first jets at \(f(j)\) for all \(j\). The kernel condition of Theorem~\ref{tests}
holds at depth two. At depth one it fails at the first stage for every \(s>1\).

For the weight \(w(l)=\bigl(\prod_{i=1}^l\log(e+i)\bigr)^{-1/2}\), a primitive
cube root \(\omega\) acts by \(u\mapsto\omega u\) on the series space
\(W\) and by \(\xi\mapsto\omega\xi\) on its jet quotient. The two
actions preserve the defining fibre condition. The fixed kernel contains
only degrees divisible by three. Averaging suffices for the product although the full kernel fails every
finite logarithmic depth test. For a positive function \(x=\beta(t)\to0\) compare in the fibre the
two lifts of \(x\)
\[
 b_c(t)=x\bigl(1+c u^2\bigr),\qquad b_c^{\log}(t)=x\bigl(1+c\log(e+1/x)u^2\bigr).
\]
For each fixed angle \(0<\theta<\pi/2\) one has \(H_{p,\theta}(b_c;r)=O(1/r)\), whereas
\[
 \lim_{r\downarrow0}\frac{\log\log\Bigl(e^e+H_{p,\theta}\bigl(b_c^{\log};r\bigr)\Bigr)}
                              {\log(1/r)}=\frac{|c|}{\sin\theta}.
\]
Consequently \(b_c^{\log}\) satisfies the test \eqref{v53test} for suitable \(d,\theta\) exactly
when \(|c|<\pi/2\). For the single cutoff family \(F_{q,t}(w)=e^{-t w^{-q}}\) with integer \(q\ge2\)
the sharp boundary is \(C_q=q\sin\bigl(\pi/(2q)\bigr)\). For \(|c|<C_q\) one has
\(\Bigl\|F_{q,t}\bigl(b_c^{\log}(x)\bigr)\Bigr\|\) tending to zero for every \(t>0\). At equality this holds for
sufficiently large \(t\), while small \(t\) gives divergence. At fixed
\(q\) the boundary assertion uses the coefficient estimates of
\cite[Theorem~324]{lang}. For \(|c|\ge\pi/2\) no element of the fibre
extension has the prescribed values \(F_{q,t}\bigl(b_c^{\log}(x)\bigr)\) for this
cutoff: their \(W\)-norm diverges as \(x\downarrow0\).
See \cite[Examples~307, 313, 317 and~321]{lang}.
\end{beispiel}

\section{The closed two-sided ideal}\label{idealartikel}
\subsection{A fixed outer factor}
The scalar algebra \(A_\C\) is the algebra of entire functions decaying on
\([1,\infty)\), with the topology of \eqref{v49funktionsalgebra}. The next
criterion determines which parameters admit the same outer factor on both
sides after adding identity coordinates.

\begin{satz}[Quotient test for a fixed factor]\label{v57haupt}
Let \(\pi:D\twoheadrightarrow A\) be an even quotient with regular \(D\)
and stagewise radical kernel \eqref{stufenradikal}. Fix a continuous
homomorphism \(\chi:A_\C\to D_{\bar0}\). Put
\begin{equation}\label{v57ideal}
 \begin{aligned}
 E(w)&=e^{-e^w},& e&=\chi(E),\\
 J'_0&=\overline{\operatorname{span}}\, A^+(\pi\chi)(A_\C)A^+,&
 q&:A\twoheadrightarrow A/J'_0 .
 \end{aligned}
\end{equation}
For every Fourier parameter \(\eta\) over \(D\),
\begin{equation}\label{v57form}
 q_*\pi_*\eta\simeq_{\rm st}I
 \quad\Longleftrightarrow\quad
 \eta\simeq_{\rm st} I_Y+eHe\quad\text{for some }H\in T_Y(D).
\end{equation}
Here \(Y\) is a stabilized graded sequence module and \(T_Y(D)\) is its
algebra of compact matrices. The relation \(\simeq_{\rm st}\) is smooth
homotopy through symmetric invertibles after adjoining identities. Finitely
many copies of the standard can be interlaced preserving parity. Under either condition, for every
simple form \([a]\Delta_y\in\GK(D,B)\) of \textup{\eqref{simpleform}} with regular \(B\),
\[
 x_\eta^D\,[a]\,\Delta_y=\bigl[\mathcal F_{X_B}(\theta)\bigr]=x_\theta^B
                          \InGroup\GK(\C,B).
\]
Here \(\theta\) is a Fourier parameter over \(B\) and the auxiliary
coefficients in \textup{\eqref{nuklearerproduktschritt}} are regular.
In particular, the quotient condition holds whenever
\[
             \pi_*\eta-I\in\overline{\im\bigl(R_X\otimes J'_0\longrightarrow T_X(A)\bigr)} .
\]
If \(J'_0=A\), the same outer factor \(e\) works for all prefixes.
\end{satz}
\begin{proof}
Write \(J'=J_0'\) and \(\bar e=\pi(e)\). For \(f\in A_\C\) and \(b>0\), with \(g_b(w)=f(w)e^{4 e^w-b
e^{2w}}\), one has
\[
 E^4 g_b=f e^{-b e^{2w}}\longrightarrow f \quad (b\downarrow0)
                       \qquad\text{in }A_\C .
\]
Split the real ray into a compact initial piece and a tail on which \(f\) is small in supremum norm.
Hence \(\overline{\mathrm{span}}\,J'\bar e^2J'=J'\). Exactness for stable smooth parameters allows
\(\pi_*\eta\) with trivial quotient value to be represented up to homotopy by \(1+h\) with \(h\in
T(J')\). The subspace topology on the ideal suffices for this exactness \cite[Theorem~238]{lang}.

On \(M_2(J')\) use \(X\bullet Y=Xd^2Y\) with \(d=\diag(1,\bar e)\). Then \(X\mapsto dXd\) is an even
homomorphism to the ordinary matrix algebra. The second corner is full since in each block products
through this corner contain the dense space \(\operatorname{span}J'\bar e^2J'\). Relative rotation
at the Banach stages with smooth paths at the projective limit \cite[Lemmas~335, 336 and
Theorem~337]{lang} gives
\[
 \diag(1+h,1)\simeq\diag\bigl(1,1+\bar e\bar H\bar e\bigr).
\]
Lift the middle projective tensor by \(D\) to \(H'\) and put \(V=1+eH'e\), \(n=\gamma(V)V-1=e k e\). At
each stage the error lies in the radical. In \(V(1+n)^{-1/2}\) one may factor out both copies of
\(e\), since \(n^j=e\bigl(k e n^{j-2}e k\bigr)e\) for \(j\ge2\). This produces a symmetric parameter \(1+eHe\)
in the original stable class. The converse follows from \(q(\bar e)=0\). The calculus for
\(E=F\circ\beta\), \(\beta(w)=e^{-w}\), \(F(z)=e^{-1/z}\) lifts through the defect algebra. The
sector version of Lemma~\ref{zweiaussenalgebra} and Theorem~\ref{nuklearerpraefix} give the product.
\end{proof}

For an even convolution action \(\vartheta:L^1(\R_+)\to A_{\bar0}\) use
\(J'=\overline{\mathrm{span}}\,A^+\vartheta\bigl(L^1\bigr)A^+\) instead. If \(\bar u=1-\vartheta\bigl(e^{-\cdot}\bigr)\)
admits an even lift \(u\in1+D_{\bar0}\) with \(p^+\bigl(u^l\bigr)\le C_p(1+l)^{M_p}\), we obtain
\eqref{v57form} with \(e=E_1(u)\) from Lemma~\ref{zweiaussenalgebra}. This uses density of
\(h_1*L^1(\R_+)\) with the semigroup kernel
\[
 h_t(x)=\frac{t}{2\sqrt\pi x^{3/2}}\exp\left(-x-\frac{t^2}{4x}\right)
 \quad(t,x>0).
\]
A functional annihilating \(h_1*L^1\) annihilates, by \(h_s*h_t=h_{s+t}\), all \(h_t*L^1\) for
\(t>1\). Holomorphic continuation in \(t\) and \(h_t*f\to f\) give density \cite[Lemma~341 and
Theorem~342]{lang}.

\Needspace{12\baselineskip}
\subsection{Banach images and common factors}
\begin{korollar}[Families of Banach images]\label{v59banach}
For a quotient \(\pi:D\twoheadrightarrow A\) satisfying the hypotheses
of Theorem~\ref{v57haupt}, let \(C_i\) be graded Banach algebras with bounded two-sided approximate identities, let
\(s_i:C_i\to A\) be continuous even algebra homomorphisms, and put
\[
 J_I=\overline{\operatorname{span}}\sum_{i\in I}A^+s_i(C_i)A^+,
 \qquad q_I:A\twoheadrightarrow A/J_I .
\]
Suppose the \(s_i\) admit continuous even algebra homomorphisms
\[
 \begin{gathered}
  j_i:C_i\longrightarrow D,\qquad \pi\circ j_i=s_i,\\
  j_i\bigl((C_i)_{\bar0}\bigr)\,j_h\bigl((C_h)_{\bar0}\bigr)=0
       \qquad(i\ne h).
 \end{gathered}
\]
If \(\ker\pi\) is stagewise nilpotent, it suffices that
\(s_i\bigl((C_i)_{\bar0}\bigr)\,s_h\bigl((C_h)_{\bar0}\bigr)=0\) in \(A\) for \(i\ne h\). For each Fourier parameter \(\eta\) over \(D\) with
\(q_{I*}\pi_*\eta\simeq_{\rm st}I\), and every simple form
\([a]\Delta_y\in\GK(D,B)\) of \textup{\eqref{simpleform}} with regular \(B\),
there is a Fourier parameter \(\theta\) over \(B\) such that
\[
 x_\eta^D\,[a]\,\Delta_y=\bigl[\mathcal F_{X_B}(\theta)\bigr]=x_\theta^B
                        \InGroup\GK(\C,B).
\]
Every countable family of such prefixes has a common outer factor. For countable
\(I\) and bounded two-sided sequential approximate identities one factor works for all these
parameters.
\end{korollar}
\begin{proof}
After stabilization a prefix with trivial quotient parameter comes from \(T(J_I)\). Approximate its
projective tensor in the first \(n\) seminorms by finite sums over \(u s_i(c)v\). A countable set of
parameters uses only countably many \(i,c\). These coefficients belong to Banach subalgebras with
bounded sequential approximate identities. The half-line convolution
construction on these subalgebras gives homomorphisms whose compositions
with \(j_i\) (or with \(s_i\) in the quotient) are denoted by \(\psi_i\).
Their images annihilate one another for distinct indices. Put
\(k(t)=e^{-t}\) and \(T_bf(t)=e^{-bt}f(t)\), so
\(T_b(f*g)=(T_bf)*(T_bg)\). If \(c_{ri}\) bounds \(\psi_i\) in seminorm
\(p_r\), choose \(b_i\ge0\) so \(K_r=\sum_i c_{ri}/(1+b_i)<\infty\)
for every \(r\). The elements used in the common calculus are
\[
 u_0=1-\sum_i\psi_i\bigl(T_{b_i}k\bigr),\qquad E_1(u_0)=\sum_i\psi_i\bigl(T_{b_i}h_1\bigr),
\]
with \(h_1\) the convolution kernel above. The first series converges
by the choice of \(b_i\), the second by
\(\|T_bh_1\|_1=e^{-\sqrt{1+b}}\).
Vanishing of the mixed products gives
\(p_r\bigl(u_0^l-1\bigr)\le K_r l\bigl(1+\sqrt l\bigr)\)
\cite[Lemma~349 and Theorem~350]{lang}. The convolution test supplies
the factor. In the stagewise nilpotent case do this first in the quotient
and then lift the even element with its polynomial power bounds.
\end{proof}
For finitely many images pairwise commutation of their even parts suffices. For arbitrary images
four continuous even multipliers with \(v_i t_h=\delta_{ih}1\), \(i,h\in\{1,2\}\) suffice in
\(M(D)\), or in \(M(A)\) in the nilpotent quotient case. They place the contributions in disjoint
corners. Without this assumption, for \(\pi=\id_D\) and \(r\) arbitrary images the result holds
after the corner \(c_D:D\to M_r(D)\) for every simple form
\([\alpha]\Delta_v\in\GK\bigl(M_r(D),B\bigr)\) \cite[Corollaries~352, 353 and Lemma~354]{lang}.

\subsection{Matrix corners and fibre ranks}
\begin{beispiel}[A full corner and two independent corners]\label{ringmitrangabfall}
On the annulus of Example~\ref{v57ohnewirkung} let \(U=U(K_0)\), \(I=I_1\). Put
\[
 S_0=\begin{pmatrix}U&I\\I&I\end{pmatrix},\quad S=S_0^{\oplus2},
 \qquad p=(e_{11},e_{11})
\]
with exchange grading. The even idempotent \(p\) is full. Indeed \(f e_{22}\), \(f\in I\), are
limits of \((f e_{21})p_0(h_\delta e_{12})\), \(p_0=e_{11}\),
\(h_\delta=(1-\zeta)/(\delta+1-\zeta)\). On the other hand \(\alpha=\bigl(\zeta I_2,\zeta^{-1}I_2\bigr)\)
satisfies in the maximum norm
\[
 \operatorname{dist}\left(\alpha-I,
       \bigcup_{e^2=e\in S_{\bar0}}(eS\cup S e)\right)=3 .
\]
For a regular stagewise radical lift \(D\to S\) the Hardy pairing identifies \(\mathcal Z(D)\) with
\(\langle1_\C\rangle\). On a lift of \(\alpha\) its value is \(2\,1_\C\), the determinant winding of
the two diagonal coordinates.

Replace \(S_0\) by functions \([0,1]\to M_2(U)\) diagonal at the left endpoint and valued in
\(Ue_{11}\) at the right. Put \(p_1=e_{11}\), \(p_2(t)=R_{\pi t/2}e_{22}R_{\pi t/2}^{-1}\) with
planar rotation \(R\). Modulo the ideal generated by \(p_1\) the element \(p_2\) is the identity.
For
\[
 w_{m,n}=\bigl(I+(\zeta^m-1)p_1\bigr)\bigl(I+(\zeta^n-1)p_2\bigr)
\]
the left boundary coordinates give \(m1_\C,n1_\C\). If \(mn\ne0\),
no parameter over \(pSp\) for any even idempotent \(p\) of the
\emph{original} \(S\) is stably homotopic to \(w_{m,n}\). Indeed
the endpoint forces the constant rank of \(p\) to be at most one,
so at least one of the two left boundary evaluations kills \(p\).
That winding vanishes on \(pSp\) and on its stabilizations
\cite[Example~242]{lang}.
\end{beispiel}

\begin{beispiel}[Rank drop in disc fibres]
Take \(K=\bigl\{1/2\le|\lambda|\le2\bigr\}\), \(p_n=e_{11}\) and \(F_0=\C[\xi]/\bigl(\xi^2\bigr)\). For a unital algebra \(Z\) put
\[
 \begin{aligned}
 E_{n,Z}&=\Bigl\{g\in U\bigl(\overline{\mathbb D},M_n(Z)\bigr):g(1)\in Zp_n\Bigr\},\\
 T_{n,Z}&=\Bigl\{(G,d)\in U\bigl(K,E_{n,Z}\bigr)\oplus C_0\bigl([1,\infty),E_{n,Z}\bigr):
                                      G(1)=d(1)\Bigr\}.
 \end{aligned}
\]
The graded double of the quotient \(T_{n,W}\to T_{n,F_0}\) for the logarithmic series algebra \(W\)
of Example~\ref{strahlbeispiel} with \(q(u)=\xi\) is nonsplit. The scalar action in the first matrix
corner generates the full closed ideal since the \((l,l)\) entries are approximated by products
through \(e_{11}\). In fibre \(n=2\) the parameter
\[
 U(\lambda,z)=\diag\left(\lambda,
                 \exp\bigl((1-z)^6(\lambda-1)\bigr)\right)
\]
together with the identity component on the ray, gives Hardy value \(1_\C\).
The divisor \(b=h^3\diag\bigl(1,(1-z)^2\bigr)\), with \(h=1\) on the annulus and
\(h(t)=1/t\) on the ray, lies in the algebraic ideal and has \(b(-1,0)=I_2\).
After evaluation and augmentation to complex matrices, every image of
a continuous algebra homomorphism from the scalar calculus
\(A_\C\) has rank at most one \cite[Lemma~331]{lang}. In this estimate
the semigroup matrices \(B_t=\psi\bigl(e^{-t\,\cdot}\bigr)\) have a small
spectral group vanishing at the boundary. Its holomorphic trace is real
and nonnegative, hence constant and zero. Analytic continuation gives
a factor \(\lambda^{n-1}\) in the characteristic polynomial, and
\(B_t=B_{t/n}^{\,n}\) kills the nilpotent blocks. Approximation by
\(\psi\bigl(e^{-t\,\cdot}f\bigr)\) extends the bound to \(\psi(f)\). Thus left or
right multiplication through such an image cannot approximate \(b\).

In the countable product with unbounded \(n\) take the parameter with \(n\)th annulus component
\[
 U_n=\lambda^{m_n}e^{\lambda-1}p_n+
             e^{(1-z)^2(\lambda-1)}(I_n-p_n)
\]
For every sequence \((m_n)\) its Hardy pairings are \(m_n1_\C\). A single Banach stage detects only
part of the invertibility and fibre-winding information. For this parameter no uniform finite
algebraic decomposition exists, while the closed ideal gives fusion \cite[Examples~328
and~332]{lang}.
\end{beispiel}

\subsection{Winding numbers and countable supports}
\begin{beispiel}[A proper quotient ideal on the punctured plane]
Let \(M=\C\setminus\mathbb N_{\ge1}\), \(Z_k=\C[u]/\bigl(u^k\bigr)\) and \(H_k=c_0(\mathbb N,Z_k)\). The
coefficient quotient from \(D=C^\infty\bigl(M,H_3^{\oplus2}\bigr)\) to \(A=C^\infty\bigl(M,H_2^{\oplus2}\bigr)\) has
square-zero kernel. For \(\chi(f)_l=f(l)1_{Z_3}\) the generated ideal is full. A single parameter
realizes arbitrary winding numbers about the points \(j\), namely \(m_j\). It may be identically one
near a given compact set and have winding one in a distant gap.

For \(D=\mathcal O\bigl(M,H_3^{\oplus2}\bigr)\) and \(A=\mathcal O\bigl(M,H_2^{\oplus2}\bigr)\) take
\(\chi(f)_l=f(l)1_{Z_3}\) for odd \(l\) and zero elsewhere. The quotient now detects the even
coordinates. With the Weierstrass products \(g_s\) of Example~\ref{holobeispiel} choose
\[
 \begin{gathered}
 U_1=g_m,\qquad U_2=e^z g_\nu,\qquad \eta=\bigl(U,U^{-1}\bigr),\\
 U_l=e^{z/l}\quad(l\ge3\text{ odd}),\qquad
 U_l=1\quad(l\ge4\text{ even}).
 \end{gathered}
\]
The first two coordinates give pairings \(m_j1_\C\) and \(\nu_j1_\C\). For this parameter the fixed-factor test reads
\[
 \eta\simeq_{\rm st}I+eHe\ \text{for some }H
       \quad\Longleftrightarrow\quad \nu_j=0\quad(j\ge1).
\]
The Banach stages of the holomorphic algebra may have proper dense bonding images
\cite[Example~339]{lang}.
\end{beispiel}

\begin{beispiel}[Countably many prefixes for an approximate identity indexed by a net]
\label{v58abzaehlbar} Let \(\Lambda\) be uncountable, let \(I_1\) be the annulus ideal of
Example~\ref{v57ohnewirkung}, and take \(C=c_0(\Lambda,I_1)\) and \(D=C\oplus C\) with exchange
grading. The diagonal image \(j(c)=(c,c)\) generates the full closed ideal. Finite truncations of
the even diagonal units from \(I_1\) give a bounded approximate identity. For each \(e\in D_{\bar0}\) choose \(\alpha\in\Lambda\) outside its
countable support. Set \(\eta_\alpha=\bigl(\lambda,\lambda^{-1}\bigr)\) on this
coordinate and take the identity elsewhere. On the first exchange summand,
the winding of the inner test circle satisfies
\[
       \operatorname{wind}\bigl(\eta_{\alpha,1}\bigr)=1,\qquad
       (I+eLe)_\alpha=I,\qquad \operatorname{wind}(I)=0 .
\] Smooth parameter homotopy preserves these numbers after stabilization, as in the proof
of \cite[Corollary~346]{lang}. Thus a single outer factor can fail for the whole family of prefixes.
\end{beispiel}

\begin{beispiel}[Annulus matrices and completeness of the Hardy coordinates]\label{v58beispiel}
Let \(H_c\) be the Banach algebra of bounded sequences in \(I_1\) with relatively compact range. Let
\(V\) consist of families \(x(n)\in M_n(I_1)\), \(n\ge2\), for which the zero-extended entries
\(x_{ij}\in H_c\) satisfy
\[
     p_r(x)=\sum_{i,j\ge1}(ij)^r\bigl\|x_{ij}\bigr\|_{H_c}<\infty
                               \qquad(r=0,1,\ldots).
\]
Give \(D=V^{\oplus2}\) the exchange grading. The first corner
\(j(f)(n)=\Bigl(fE_{11}^{(n)},fE_{11}^{(n)}\Bigr)\) generates the closed ideal \(D\). For every approximate
identity its lower limit in the seminorm \(p_0\) is, for every \(n\), at least \(n\). Every
homomorphism \(A_\C\to D_{\bar0}\) vanishes. The Banach image \(j(I_1)\) admits the fixed factor
\[
  e=j(b),\qquad b(\lambda)=\exp\left(-\sqrt{2/(1-\lambda)}\right),
  \qquad b(1)=0 .
\]
The second corner carries the Hardy parameters. The full calculation with \(L_0=\langle1_\C\rangle\) gives
\[
 \mathcal Z(D)\ \cong \Bigl\{(l_n)_{n\ge2}\in L_0^{\mathbb N_{\ge2}}:
                              \bigl|\{l_n:n\ge2\}\bigr|<\infty\Bigr\}.
\]
The first full corner compresses every parameter into the Banach corner \(H_c^{\oplus2}\). After
finite matrix reduction the relatively compact range gives only finitely many winding values.
Conversely each bounded integer sequence \((m_n)\) gives a one-coordinate representative with second
diagonal winding \(m_n\). The stable smooth parameter classes are exactly \(\ell^\infty\bigl(\mathbb
N_{\ge2},\Z\bigr)\) \cite[Theorem~347]{lang}.
\end{beispiel}

\begin{beispiel}[Finite support per hole and overlapping Banach images]\label{v59beispiel}
Put \(V=\mathcal O\bigl(\C\setminus\mathbb N_{\ge1},s(\mathbb N)\bigr)\), \(D=V^{\oplus2}\) with exchange
grading. The topology is given by
\[
 p_{K,r}(f)=\sup_{z\in K,i\ge1}(1+i)^r\bigl|f_i(z)\bigr|,
                   \qquad K\Subset\C\setminus\mathbb N_{\ge1}.
\]
The embeddings \(j_i(c)=(c\delta_i,c\delta_i)\) together generate the full ideal. Each Banach image
with bounded left approximate identity has finite coordinate support. On a fixed compact set its
approximate units in coordinate \(i\) are bounded by \(C/(1+i)\). Once this bound is less than one,
approximation on the image forces that coordinate to vanish. The holomorphic identity theorem
extends the vanishing. A common outer factor for all prefixes is \(e_i(z)=\exp\bigl(-2^{i/2}\bigr)\).

For a one-coordinate parameter \(\bigl(U,U^{-1}\bigr)\) the stable homotopy classes and their group in \(\GK\) are given by
\[
 m_{ik}=\operatorname{wind} U_i(k+\,\cdot\,/4),\qquad
 \prod_{k\ge1}\bigoplus_{i\ge1}\Z,\qquad
 \mathcal Z_1(D)\cong\prod_{k\ge1}\bigoplus_{i\ge1}\langle1_\C\rangle
\]
Only finitely many coordinates are active per hole since on each test circle \(U_i-1\to0\)
uniformly. Conversely take Weierstrass products with sufficiently high correction orders. The Hardy
pairing in \((i,k)\) is \(m_{ik}1_\C\) \cite[Theorem~356]{lang}.

In \(M_2(V)^{\oplus2}\) occupy, for each \(i\), coordinates \(i,i+1\) with \(p=E_{11}\) and
\(q=\tfrac12\left(\begin{smallmatrix}
1&1\\1&1\end{smallmatrix}\right)\) respectively. Neighbouring images fail to commute because \(pq\ne
qp\). Conjugation by \(2^{-1/2}\left(\begin{smallmatrix}1&-1\\1&1\end{smallmatrix}\right)\) in the
second occupied coordinate takes \(q\) to \(E_{22}\). The separated images still generate the full
ideal. Corollary~\ref{v59banach} gives each product over this algebra.
\end{beispiel}

\section{Regular subalgebras of the defect algebra}\label{schlussP}
Fix a continuous even algebra homomorphism \(a:D\to Y_y\) as in
Section~\ref{einfache} and retain \(p:P\to D\) and \(J,K,L,C,H,\rho\) of
Section~\ref{einfache}. A regular subalgebra \(S\subseteq P\) with \(p(S)=D\) would suffice, by
Theorem~\ref{nuklearerpraefix}, for every prefix of this arrow. The multiplication of \(P\) gives an
exact criterion for its existence.

\begin{lemma}[The part of the kernel annihilated on the left]\label{v60voll}
For the full defect algebra \(p:P\twoheadrightarrow D\) of \eqref{quellebeiderlifte}
over regular \(D\), put \(K=\ker\bigl(\lambda_N:J_N\to\mathcal L_B(N)\bigr)\). Then
\[
 P\text{ is regular}
 \quad\Longleftrightarrow\quad
 P\text{ has a left approximate identity}
 \quad\Longleftrightarrow\quad K=0 .
\]
More generally, suppose \(G:W\to P\) is an even continuous homomorphism, \(W\) a Fréchet algebra
with a left approximate identity and \(pG:W\to D\) surjective. Then \(H:D\to R\) has a continuous
linear lift \(D\to J\).
\end{lemma}
\begin{proof}
For \(v=(d,c,h)\in P\) and \(k\in K\), equation \eqref{produktderdefektquelle} gives
\[
                  v(0,0,k)=(0,0,0).
\]
A left approximate identity forces \(k=0\). When \(K=0\), the map \(p\) is a continuous bijection
between Fréchet spaces and hence a topological algebra isomorphism. For the last assertion let
\(h_G\) be the third coordinate of \(G\). For \(x\in\ker(pG)\) and \(w\in W\) one has
\(h_G(wx)=h_G(w)\rho\bigl(pG(x)\bigr)=0\). Left approximation gives \(h_G(x)=0\). The open mapping theorem
makes \(h_G\) descend to a continuous linear map on \(D\), and \(qh_G=H pG\).
\end{proof}
\subsection{The commutator graph}
Put
\begin{equation}\label{v60graph}
 Q_C=\bigl\{(d,c)\in D\oplus J:q(c)=C(d)\bigr\},\qquad \pi_C(d,c)=d .
\end{equation}
Write also \(\pi=\pi_C\). The product consists of the first two coordinates of
\eqref{produktderdefektquelle}. The continuous surjection \(P\to Q_C\) forgets the square
coordinate. The following lifting argument controls both defects on \(Q_C\).
\begin{lemma}[Separate left and right units on the kernel]
\label{v60erw} Let \(\pi:Q\twoheadrightarrow D\) be an even Fréchet \(m\)-extension with \(D\)
regular and \(L=\ker\pi,\ L^2=0\). Assume \(L\subseteq Q^2\), where products mean finite sums of
products. For each continuous seminorm \(v\) on \(L\) suppose there exist even \(t_\ell,t_r\in Q\)
with
\[
       v(k-t_\ell k)=v(k-kt_r)=0\qquad(k\in L).
\]
Then \(Q\) is regular. Both hypotheses hold if two fixed even elements act respectively as left and
right identity on \(L\).
\end{lemma}
\begin{proof}
From \(\pi\bigl(Q^2\bigr)=D^2=D\) and \(L\subseteq Q^2\) one gets \(Q^2=Q\). Let \(s\) be a continuous
submultiplicative seminorm on \(Q\). For \(v=s|_L\) choose \(t_\ell,t_r\) as above. Write \(Q_s\)
for the Hausdorff Banach completion at \(s\) and \(j_s:Q\to Q_s\) for the canonical map. The
continuous linear maps \(x\mapsto j_s\bigl((1-t_\ell)x\bigr)\) and \(x\mapsto j_s\bigl(x(1-t_r)\bigr)\) vanish on \(L\).
The open map \(\pi\) makes them descend to continuous linear maps \(U_s,V_s:D\to Q_s\).

For an even compact-uniform approximate identity \(e_\nu\) in \(D\) choose even preimages \(b_\nu\in
Q\). In the external unitization put
\begin{equation}\label{v60sand}
       w_\nu=1-(1-t_\ell)(1-b_\nu)(1-t_r)\in Q_{\bar0}.
\end{equation}
For \(x\in Q\), \(d=\pi(x)\), one has
\[
 \begin{aligned}
 j_s(x-w_\nu x)&=U_s\Bigl((1-e_\nu)\bigl(1-\pi(t_r)\bigr)d\Bigr),\\
 j_s(x-xw_\nu)&=V_s\Bigl(d\bigl(1-\pi(t_\ell)\bigr)(1-e_\nu)\Bigr).
 \end{aligned}
\]
The arguments converge uniformly on compact subsets of \(Q\) to zero in \(D\). Both errors become
arbitrarily small in \(s\). For finitely many seminorms take their maximum and for finitely many
compact sets their union. Directing these choices by the tests and tolerance gives a common even,
two-sided compact-uniform approximate identity on \(Q\).
\end{proof}
\begin{lemma}[Recovering the second projective lift]\label{v60quadrat}
For the graph \(\pi:Q_C\to D\) of \eqref{v60graph} and
the kernel of the compact-operator representation \(K=\ker\lambda_N\), suppose that for each continuous seminorm
\(v\) on \(K\) there exists \(r\in D_{\bar0}\) with
\(v\bigl(k-k\rho(r)\bigr)=0\) for all \(k\in K\). For \(H(d)=\bigl(I-F^2\bigr)\rho(d)\), there is a continuous even linear map
\[
 \widetilde H:Q_C\to J,\qquad q\circ\widetilde H=H\circ\pi
             \quad(q:J\to J/K).
\]
\end{lemma}
\begin{proof}
Write \(\xi=(d,c,h)\in P\) and \(c^\gamma=-\gamma_Jc\), so \(q(c^\gamma)=C(\gamma_Dd)\). For even
\(r\in D\) choose even \(h_r\in J\) above \(H(r)\). Put
\[
 \begin{aligned}
 B_r(\xi)&=\rho(d)h_r-\bigl(Fc+c^\gamma F\bigr)\rho(r),\\
 L_r(\xi)&=h\rho(r)-B_r(\xi).
 \end{aligned}
\]
From \(F C(d)+C(\gamma_Dd)F=F^2\rho(d)-\rho(d)F^2\) we obtain
\[
 q\bigl(B_r(\xi)\bigr)=\rho(d)H(r)+\bigl[I-F^2,\rho(d)\bigr]\rho(r)=H(d)\rho(r).
\]
Thus \(L_r:P\to K\) is continuous, linear and even. Its value on \((0,0,k)\) is \(k\rho(r)\). If
\(k\rho(r)=k\) for all \(k\), the following formula, well defined on \(Q_C\), gives the required
lift.
\begin{equation}\label{v60einfacherlift}
                \widetilde H(d,c)=h\bigl(1-\rho(r)\bigr)+B_r(d,c,h).
\end{equation}

In the general case choose increasing defining seminorms \(v_n\) on the closed Fréchet space \(K\).
Set \(S_0=I_K\). For \(n\ge1\) choose an even \(r_n\in D\) for the continuous seminorm \(v_n\circ
S_{n-1}\) and put
\[
       A_n k=k\rho(r_n),\qquad S_n=S_{n-1}(I_K-A_n).
\]
Then \(S_n(K)\) belongs to \(\ker v_n\). Keep the order of factors fixed. The series
\[
             T(\xi)=\sum_{n\ge1} S_{n-1} L_{r_n}(\xi)
\]
has eventually constant partial sums in each seminorm. Indeed for \(n>j\) the range of \(S_{n-1}\)
lies in \(\ker v_{n-1}\subseteq\ker v_j\). Completeness of \(K\) gives a continuous operator
\(T:P\to K\) expressed by a finite sum in each seminorm. On \((0,0,k)\) its \(n\)th partial sum is
\((I_K-S_n)k\), hence \(T(0,0,k)=k\). The map \(\xi\mapsto h-T(\xi)\) descends continuously and
linearly through the open quotient \(P\to Q_C\). It has the required parity and its image under
\(q\) equals \(H(d)\).
\end{proof}
\Needspace{12\baselineskip}
\subsection{The product on the regular commutator graph}
\begin{satz}[A regular replacement for the defect algebra]\label{v60haupt}
Let \(D,B\) be regular graded Fréchet \(m\)-algebras, and let
\(y=(N,\pi,F)\) be an admitted padded cycle with \([y]\in\GK(A,B)\).
For the simple form \([a]\Delta_y\in\GK(D,B)\) of \eqref{simpleform},
let \(\rho(d)=a(d)|_N\) and put
\[
             K=\ker\!\left(\lambda_N:J_N\longrightarrow\mathcal L_B(N)\right).
\]
Assume the algebraic equality
\begin{equation}\label{v60wesentlich}
 K=\operatorname{span}\bigl\{\rho(d)k,\,k\rho(d):d\in D,\ k\in K\bigr\}.
\end{equation}
For every continuous seminorm \(v\) on \(K\) suppose there are \(\ell,r\in D_{\bar0}\) with
\begin{equation}\label{v60lokal}
       v\bigl(k-\rho(\ell)k\bigr)=v\bigl(k-k\rho(r)\bigr)=0\qquad(k\in K).
\end{equation}
Then \(Q_C\) of \eqref{v60graph} is regular. For every admitted scalar cycle
\(z\) with \([z]\in\GK(\C,D)\) there is a single weak cycle \(m\)
with \([m]\in\GK(\C,B)\) satisfying
\begin{equation}\label{v60produkt}
 [z]\,[a]\,\Delta_y=[m]=\bigl[\mathcal F_{X_B}(\theta)\bigr]
                    =\bigl[m^+\bigr]r_B\InGroup\GK(\C,B).
\end{equation}
Here \(\theta\) is the Fourier parameter of \(m\) given by
Theorem~\ref{alleskalarfrei}. In particular two fixed elements with \(\rho(\ell)k=k=k\rho(r)\) for \(k\in K\) suffice. The
hypothesis only involves their actions on the kernel.
\end{satz}
\begin{proof}
On the square-zero kernel of \(Q_C\to D\) the actions are multiplication by \(\rho(\gamma_D d)\) on
the left and \(\rho(d)\) on the right. Thus \eqref{v60wesentlich} gives \(\ker\pi\subseteq Q_C^2\).
Even lifts of the elements in \eqref{v60lokal} satisfy Lemma~\ref{v60erw}, proving regularity.

On \(Q_C\) the second coordinate lifts the commutator and Lemma~\ref{v60quadrat} lifts the square
defect. The other pair actions are the jointly continuous ones following
\eqref{effsynthetischedefekte}, pulled back along \(\pi\).
Thus \(k_Q=(N,\rho\pi,F)\) is admitted. For a defined simple form,
the pullback relation of Definition~\ref{gkaxioms} gives
\[
        [\pi][a]\Delta_y=\bigl[k_Q\bigr] \InGroup\GK(Q_C,B).
\]
This is the comparison used in Theorem~\ref{nuklearerpraefix}.
For its \(C^*\)-analogue see \cite[\S\,3, Lemma~3.1]{symmetrie}.

Write \([z]=x_\eta^D\) by Theorem~\ref{alleskalarfrei}. Lemma~\ref{quadratnullparameter} lifts
\(\eta\) to a symmetric \(\omega\) over \(Q_C\) with \(\pi_*\omega=\eta\). Now
\cite[Lemma~134]{lang} gives
\[
 x_\eta^D[a]\Delta_y
       =x_\omega^{Q_C}[\pi][a]\Delta_y
       =x_\omega^{Q_C} \bigl[k_Q\bigr] \InGroup\GK(\C,B).
\]
Theorems~\ref{parameterbeliebigerrechter} and~\ref{alleskalarfrei} give the single weak
representative. Change of coefficients \eqref{koeffrechts} gives the last equality in
\eqref{v60produkt}. The argument applies to every regular square-zero extension \(\pi:Q\to D\)
carrying both continuous linear defect lifts.
\end{proof}
Set \(K_\ell=\overline{\mathrm{span}}\,\rho(D)K\) and \(K_r=\overline{\mathrm{span}}\,K\rho(D)\).
Products of subspaces without a closure sign denote finite sums of products.
\subsection{Powers of the defect algebra}
\begin{lemma}[Powers of \(P\) and the square defect]\label{v61potenzen}
For the full defect algebra \(p:P\to D\) of \eqref{quellebeiderlifte}, put
\(E=\overline{P^2}\), \(L=\ker p\), \(K_\ell=\overline{\rho(D)K}\) and
\(K_r=\overline{K\rho(D)}\), where products denote their linear spans. Then \(P^n=P^2\) for all \(n\ge2\), also \(p(E)=D\), and
\begin{equation}\label{v61kern}
 E\cap L=0\oplus\overline{K_\ell+K_r}\oplus K_r,\qquad
 E\ \text{regular}\quad\Longleftrightarrow\quad K_\ell=K_r=0 .
\end{equation}
There is a unique continuous even right \(D\)-module lift \(T_r:D\to J/K_r\) of
\(H(d)=\bigl(I-F^2\bigr)\rho(d)\) relative to \(J/K_r\to J/K\). For \(d,e\in D\) one has
\begin{equation}\label{v61teillift}
       T_r(de)=h_d\rho(e)+K_r \qquad\bigl(q(h_d)=H(d)\bigr).
\end{equation}
In particular \(K\rho(D)=0\) suffices for such a lift to \(J\).
\end{lemma}
\begin{proof}
By \(D^2=D\) one has \(P=P^2+L\). Since \(L^2=0\), one obtains \(LP=LP^2\subset P^3\) and therefore
\(P^2=P^3+LP=P^3\). Multiplication by \(P\) gives the assertion for each \(n\).

By \eqref{produktderdefektquelle} one has
\[
 M=\overline{PL+LP}=0\oplus\overline{K_\ell+K_r}\oplus K_r .
\]
Here products of subspaces denote their linear span. The kernel of \(P/M\to D\) is annihilated on
both sides. For \(\tau:P\to P/M\), the relation \cite[Lemma~235]{lang} gives a continuous even
section \(s:D\to P/M\) with \(\tau\bigl(P^2\bigr)=s(D)\) closed. Since \(M\subset E\) one obtains
\(E=P^2+M=\tau^{-1}\bigl(s(D)\bigr)\), hence \(E\cap L=M\). A left approximate identity in \(E\) forces
\(K_r=0\) because \(E(0,0,K_r)=0\). If \(K_r=0\) then also \((0,K_\ell,0)E=0\). A right approximate
identity then forces \(K_\ell=0\). For \(M=0\) one has \(E=s(D)\cong D\).

The third coordinate of \(s(d)\) modulo \(K_r\) defines \(T_r(d)\). Multiplying any two lifts of
\(d,e\) represents \(s(de)\) and gives \eqref{v61teillift}. Choosing the first lift above \(s(d)\)
yields \(T_r(de)=T_r(d)\rho(e)\). The difference of two right-module lifts takes values in \(K/K_r\)
on which \(D\) acts trivially from the right. It vanishes on \(D^2=D\).
\end{proof}
\subsection{Two product ideals}\label{productidealssection}
\begin{satz}[An existence criterion inside \(P\)]\label{v62existenz}
Let \(p:P=P_a\twoheadrightarrow D\) be the defect algebra
\textup{\eqref{quellebeiderlifte}} of a simple form \([a]\Delta_y\in\GK(D,B)\),
where \(y=(N,\pi,F)\) is an admitted padded cycle with \([y]\in\GK(A,B)\).
With \(\rho(d)=a(d)|_N\), \(L=\ker p\) and \(K=\ker\lambda_N\), put
\[
 I=\bigl\{d\in D:\rho(d)K=K\rho(d)=0\bigr\},\qquad P_I=p^{-1}(I).
\]
The closed product ideals are
\begin{equation}\label{v62produktideale}
               U=\overline{PP_I},\qquad V=\overline{P_IP}.
\end{equation}
Suppose \(D\) is regular and \(D/I\) is unital. A closed regular graded
subalgebra of \(P\) mapping onto \(D\) exists exactly when
\begin{equation}\label{v62idealtest}
   p(U)=p(V)=I,\qquad U\cap L=PL,\qquad V\cap L=LP.
\end{equation}
For every even \(u\in D\) mapping to \(1_{D/I}\) and every even lift
\(t\in P_{\bar0}\) of \(u\), these conditions give the subalgebra
\begin{equation}\label{v62unteralgebra}
 \begin{aligned}
 S_t&=\{x\in P:x-tx\in U,\ x-xt\in V\},\\
 p(S_t)&=D,\qquad
 S_t\cap L=tLt=0\oplus\rho(u)K\rho(u)\oplus0.
 \end{aligned}
\end{equation}
In particular \(S_t\subseteq P^2\) and its third coordinate gives the continuous even right
\(D\)-module lift \(T:D\to J\) of \(H\) in \eqref{v61vollerlift}.
This lift is determined by the chosen \(t\).
\end{satz}
\begin{proof}
One has \(P_I L=L P_I=0\) by \eqref{produktderdefektquelle}. Since \(t^2-t\in P_I\), multiplication
by \(t\) on the left and right gives commuting projections on \(L\). For each \(x\in P\) both
\(x-tx\) and \(x-xt\) belong to \(P_I\). Consequently
\[
        PL=tL,\qquad LP=Lt,\qquad PL\cap LP=tLt .
\]
In particular \(PL\) and \(LP\) are closed ideals.

First let \(W\subseteq P\) be closed and regular with \(p(W)=D\). For \(k\in W\cap L\) two-sided
approximation in \(W\) gives \(k\in PL\cap LP\). Put \(W_I=W\cap P_I\). The open quotient \(p|_W\)
induces a continuous algebra section \(D\to P/PL\) by sending \(w\in W\) to \(w+PL\). The image of
\(I\) under this section is closed, since projection onto \(D\) is its continuous left inverse and
\(I\) is closed. Hence \(W_I+PL\) is closed in \(P\). From \(P=W+L\), \(P_I=W_I+L\) and \(LP_I=0\)
we get
\[
          PP_I=WW_I+PL,\qquad U=W_I+PL .
\]
The second equality uses \(w_\nu z\to z\) for \(z\in W_I\) and a left approximate identity
\((w_\nu)\) in \(W\). On the right one likewise gets \(V=W_I+LP\). Thus \eqref{v62idealtest}.

Conversely suppose \eqref{v62idealtest}. Then
\[
 R_t=\{x\in P:x-tx\in U\},\qquad
 A_t=\{x\in P:x-xt\in V\}
\]
are respectively a closed right ideal and a closed left ideal, both mapping onto \(D\). Indeed,
given \(x\in P\) choose \(y\in U\) with \(p(y)=p(x-tx)\). For \(k=x-tx-y\in L\) one has
\((x-k)-t(x-k)=y+tk\in U\), so \(x-k\in R_t\) is a preimage of \(p(x)\). On the right the same
calculation gives \((x-k')-(x-k')t=y'+k't\in V\) with \(k'=x-xt-y'\in L\). Hence
\[
        R_t A_t\subseteq R_t\cap A_t=S_t,\qquad
        p(R_t A_t)=D^2=D .
\]
The kernel equalities give \(R_t\cap L=tL\) and \(A_t\cap L=Lt\). Thus each even lift of \(u\) in
\(S_t\) acts as the identity on both sides of \(S_t\cap L=tLt\). Lemma~\ref{v60erw} gives regularity
and therefore \(S_t=S_t^2\subseteq P^2\). The coordinate formula for \(tLt\) follows from
\eqref{produktderdefektquelle}. Its third coordinate descends via \(p|_{S_t}\) to \(D\) and
multiplication in \(S_t\) gives \(T(de)=T(d)\rho(e)\).
\end{proof}
Explicitly the right-module lift satisfies
\begin{equation}\label{v61vollerlift}
 T(de)=T(d)\rho(e),\quad qT=H,\qquad
 T(d)=h_u\rho(d)+G(d-ud),
\end{equation}
where \(G:I\to J\) is the third coordinate of the inverse of \(U/PL\to I\). For \(i\in I\) and
\(q(h_d)=H(d)\) one has \(G(di)=h_d\rho(i)\).
\subsection{Factorization of the annihilator ideal}
\begin{korollar}[Factorization of the ideal over \(D\)]\label{v62faktoren}
Let \(I=\bigl\{d\in D:\rho(d)K=K\rho(d)=0\bigr\}\) under the hypotheses of
Theorem~\ref{v62existenz} on \(D\) and \(D/I\). Its criterion
\eqref{v62idealtest} holds when both multiplication maps
\begin{equation}\label{v62tensormult}
         D\otpi I\longrightarrow I,\qquad I\otpi D\longrightarrow I
\end{equation}
are surjective. In particular \(DI=I=ID\) suffices. The same conclusion holds if \(D\) has a locally bounded
two-sided approximate identity. Explicitly, for each defining seminorm \(a\)
there is \(C_a>0\) such that for every finite \(F\subset D\) and every
\(\varepsilon>0\) one can choose \(e\in D\) with
\[
 a(e)\le C_a,\qquad a(ed-d)<\varepsilon,\quad a(de-d)<\varepsilon
                       \quad(d\in F).
\]
\end{korollar}
\begin{proof}
Write \(j:P\to P/PL\). For \(d\in D,\ i\in I\) and arbitrary lifts \(x_d,x_i\in P\) the element
\[
            b(d,i)=j(x_dx_i)
\]
is well defined since \(LP_I=0\) and \(j(PL)=0\). The open quotients \(P\to D\) and \(P_I\to I\)
give joint continuity. Associativity gives \(b(da,i)=b(d,ai)\) for \(a\in D\).

It suffices to find a continuous linear map \(\eta:I\to P/PL\) with \(\eta(di)=b(d,i)\). Since
\(DI\) is dense in \(I\), the map \(\eta\) is then a section over \(I\) with closed image. From
\(PL\subset PP_I\) we obtain \(U=j^{-1}\bigl(\eta(I)\bigr)\) and hence \(p(U)=I\) and \(U\cap L=PL\). For
\(V\) apply the argument in the opposite algebra.

First let \(\mu:D\otpi I\to I\) be multiplication and \(\widehat b\) the extension of \(b\) to the
tensor product. For a compact-uniform left approximate identity \((e_\nu)\) in \(D\) and \(z\in
D\otpi I\) one has
\[
 e_\nu z\longrightarrow z,\qquad
 \widehat b(e_\nu z)=b(e_\nu,\mu z).
\]
The first assertion follows as in \cite[Lemma~235]{lang} by a projective series expansion with null
sequences in \(D,I\), the second by balancing and continuity. Hence \(\ker\mu\subseteq\ker\widehat
b\). The surjection \(\mu\) is open and gives \(\widehat b=\eta\mu\).

In the second case let \(v\) be a continuous seminorm on \(P/PL\). Choose a defining seminorm \(a\)
on \(D\) and a continuous seminorm \(w\) on \(I\) with \(v\bigl(b(d,i)\bigr)\le a(d)w(i)\). For a finite
family \(d_j\in D,\ i_j\in I\) and \(\varepsilon>0\), the condition on \cite[Eq.~(35)]{lang}
supplies \(e\in D\) with \(a(e)\le C_a\) and \(a\bigl(ed_j-d_j\bigr)<\varepsilon\) for each \(j\)
\cite[Definition~6.1, Remark~6.2]{pirk}. Balancing gives
\[
 v\!\left(\sum_j b\bigl(d_j,i_j\bigr)\right)
 \le \varepsilon\sum_j w\bigl(i_j\bigr)+
       C_a w\!\left(\sum_j d_j i_j\right).
\]
For \(\varepsilon\downarrow0\) the map \(\sum_j d_j i_j\mapsto\sum_j b\bigl(d_j,i_j\bigr)\) is well defined
and continuous on \(DI\). Completeness of \(P/PL\) gives the extension \(\eta\) to \(I\).
\end{proof}
It also suffices that \(u\) can be chosen central or that \(I\) is regular in the subspace topology.
In the latter case the annihilator extension splits over \(I\). In both cases the commutator with
\(t\) on the kernel extends to a continuous map \(P\to L\). The simultaneous eigenspaces for the
left and right actions of \(u\) isolate the part of the kernel supported on both sides. This gives a
regular subalgebra mapping onto \(D\) with kernel \(tLt\) \cite[Theorems~362 and~365]{lang}.

\subsection{A triangular example}
\begin{beispiel}[A limitation of regular subalgebras in \(P\)]\label{v63gegen}
There exist a nuclear regular graded Fréchet \(m\)-algebra \(D\), an admitted
padded cycle \(y\) with \([y]\in\GK\bigl(\mathrm{Cl}_1(\C)^{\oplus2},\C\bigr)\), and a
continuous even homomorphism \(a:D\to Y_y\) with the following properties. For
the full defect algebra \(p:P\to D\), let \(L=\ker p\) and take \(I,U,V\) as in
Section~\ref{productidealssection}. Then
\begin{equation}\label{v63bruch}
 \begin{gathered}
  D/I\cong\C,\qquad ID=I\quad\text{and}\quad DI\ne I,\\
  p(U)=p(V)=I,\qquad V\cap L=LP,\\
  U\cap L=PL\oplus\C\ell,\qquad 0\ne\ell\in L_{\bar1}.
 \end{gathered}
\end{equation}
The square defect \(H\) vanishes and the commutator \(C\) has a continuous linear lift to \(J\).
There is no closed regular subalgebra of \(P\) mapping onto \(D\).
\end{beispiel}
\begin{proof}[Construction and calculation]
Use a Banach space without the approximation property and a nonzero tensor \(k\) acting by zero. The
weighted sequence construction of \cite[Theorem~368]{lang} gives an upper triangular algebra
\[
 D=\begin{pmatrix}A_w&s(\mathbb N)\\0&\C\end{pmatrix},
 \qquad
 A_w=\left\{a:\ \sum_j w_j^r\bigl|a_j\bigr|<\infty\text{ for every }r\ge1\right\},
\]
with odd upper right entry. It gives a continuous linear section \(s:D\to P\) and a kernel vector
\(\ell\) for which, writing \(d=(a,m,\lambda)\) and \(d'=(b,n,\mu)\),
\[
 s(d)s\bigl(d'\bigr)-s\bigl(dd'\bigr)=\left(\sum_j2^j a_j n_j\right)\ell .
\]
With \(d_j=\bigl(e_j,0,0\bigr)\), \(i_j=\bigl(0,2^{-j}e_j,0\bigr)\in I\), one has \(i_j\to0\) and
\(s\bigl(d_j\bigr)s\bigl(i_j\bigr)=s\bigl(i_j\bigr)+\ell\to\ell\). The two closed product ideals are \(U=s(I)\oplus
PL\oplus\C\ell\) and \(V=s(I)\oplus LP\). Theorem~\ref{v62existenz} applies. Both defects already
have continuous linear lifts on \(D\), so Theorem~\ref{nuklearerpraefix} represents every scalar
prefix product in this example.
\end{proof}

\Needspace{9\baselineskip}
\section{Scalar \texorpdfstring{\(K\)}{K}-theory for graded Fréchet algebras}\label{fullscalar}
For every graded Fréchet \(m\)-algebra \(B\), Fourier parameters
classify the full group with source \(\C\). We prove that both arrows
below are isomorphisms.
\[
  \xi\longmapsto x_\xi^B,\qquad
  \PP(B)\xrightarrow{\ \cong\ }\GK_\bullet(\C,B)
            \xrightarrow{\ \cong\ }\overline{\GK}_\bullet(\C,B).
\]
We work with all graded Fréchet \(m\)-algebras in
Definition~\ref{gkaxioms}. The calculation also applies to a chosen
list containing the unitizations, triangular algebras and auxiliary objects
it uses. The two assertions have separate proofs. For the first arrow
we replace each intermediate \(D\) by \(D^+\), obtain a single cycle
and recover its parameter at the regular target \(B^+\).
For the second arrow we compute the actions of the coefficient Dirac
relations and scalar completeness on parameters in
Sections~\ref{scalarcompletenessparameter}--\ref{dirstab:reg}.

Let \(S=\Sc(\R)\) have pointwise multiplication and the reflection grading
\(\gamma_S f(t)=f(-t)\). Write
\(\Sigma A=S\widehat\otimes_{\pi,\mathrm{gr}}A\) for the graded projective
tensor product. For \(\bullet\in\{\mathrm{lift},\mathrm{eff}\}\), the
coefficient cycles of Proposition~\ref{vten:admittedcoeff} give
\[
 E_A\in\GK_\bullet(A,\Sigma A),\qquad
 D_A^+,D_A^-\in\GK_\bullet(\Sigma A,A).
\]
At \(\C\) put \(e_+=E_\C\), \(e_-=e_+[\gamma_S]\),
\(d=D_\C^+\) and \(d^\sharp=[\gamma_S]d=D_\C^-\).
Conjugation by reflection changes the sign of the Dirac operator.
The class \(d\) is denoted by \(b(d)\) in \cite{middle}.

Let \(\mathcal I_\bullet\) be the two-sided additive ideal generated by the
differences of the two sides of each equality below, and write
\(\pi_\bullet:\GK_\bullet\to\overline{\GK}_\bullet
=\GK_\bullet/\mathcal I_\bullet\) for the quotient. Suppressing
\(\pi_\bullet\) on cycle classes, the \emph{coefficient Dirac relations}
of \cite[\S\,4.2]{symmetrie} read
\begin{equation*}\tag{D}\label{dirstab:d}
   E_A D_A^+=1_A,\qquad E_A D_A^-=0
              \InGroup\overline{\GK}_\bullet(A,A).
\end{equation*}
The \emph{scalar completeness relation} of \cite[(4.1)]{middle} is
\begin{equation*}\tag{V}\label{dirstab:v}
    1_S=d e_+ + d^\sharp e_-
              \InGroup\overline{\GK}_\bullet(S,S).
\end{equation*}

\subsection{The coefficient cycles}\label{vten:coeffcycles}
The coordinate algebras $J_W\otpi B$ used below have
ordinary tensor multiplication and the total grading, as in
Section~\ref{fourierdata}. For the smooth odd cutoff $\chi$ of that section put
$\theta=\pi\chi/2$, $q=\sin\theta$ and $h=\cos\theta$.
Thus $0\leq h\leq1$ and $q(t)=\operatorname{sgn}(t)$ for $|t|\geq1$. For $P=-i\partial_t$ and
reflection $R$ on $S=\Sc(\R)$ put
\[
                    F_d=-iR\tanh(P).
\]
The scalar Schwartz pair has integral rows
$\ell_v(u)=\int_{\R} v(t)u(t)\,dt$, $v\in S$. Both $F_d$ and its
transpose preserve this pair. Since $RPR=-P$, the operator $F_d$ is odd
and $F_d^2=\tanh^2(P)$.

\begin{prop}[Admissible representatives for the coefficient Dirac and dual Dirac classes]\label{vten:admittedcoeff}
Let \(A\) be a graded Fréchet \(m\)-algebra, \(S=\Sc(\R)\) with reflection grading,
and \(\Sigma A=S\widehat\otimes_{\pi,\mathrm{gr}}A\). Both presentations
admit the cycles
\[
 \begin{aligned}
 D_A^\pm&=\Bigl[\bigl(S\otpi A,\rho_A,\pm F_d\otimes I\bigr)\Bigr]&&\InGroup\GK_\bullet(\Sigma A,A),\\
 E_A&=\Bigl[\bigl(\Sigma A,\pi_A,L_{q\otimes1}\bigr)\Bigr]&&\InGroup\GK_\bullet(A,\Sigma A),
 \end{aligned}
\]
where $\rho_A(f\otimes a)=M_fR^{|a|}\otimes L_a$ for homogeneous $a$
and $\pi_A(a)=L_{1\otimes a}$. Here $M_f$ is pointwise multiplication
and $L_a$ is left multiplication by $a$.
\end{prop}
\begin{proof}
For $D_A^\pm$ take columns $S\otpi A$, rows $S\otpi\Phi_A$ and pairing
$(v\otimes\phi)(u\otimes a)=\ell_v(u)\phi(a)$, where $\Phi_A$ is the
distinguished row space of Definition~\ref{functionalpairs} and the
paragraph following it. Hermite coordinate projections converge on both
Schwartz factors. They show that the rows act faithfully as functionals
and separate the columns. The reflection implements the sign in the graded product. Multiplication,
reflection and precomposition by $L_a$ act jointly continuously on the
associated columns and rows. The rank formulas in Section~\ref{ranktopology}
then give strict continuity. If $b(\xi)=\tanh\xi$, the Fourier kernels
of $\bigl[b(P),M_f\bigr]$ and $\bigl(1-b(P)^2\bigr)M_f$ are, up to Fourier normalization,
\[
 \bigl(b(\xi)-b(\eta)\bigr)\widehat f(\xi-\eta),\qquad
                   \bigl(1-b(\xi)^2\bigr)\widehat f(\xi-\eta).
\]
Both kernels belong continuously to \(\Sc\bigl(\R^2\bigr)\). In the second one
use the coordinates \((\xi,\xi-\eta)\). In the first put
\(r=\max\bigl(|\xi|,|\eta|\bigr)\). For \(|\xi-\eta|\ge r/2\) the Fourier factor
controls every weight. Otherwise both frequencies have the same sign
and modulus at least \(r/2\). All positive derivatives of \(b\) decay
exponentially on the intervening segment. The mean value theorem
gives the estimate for the undifferentiated difference as well.

Since \(F_d R=-R F_d\) and \(RM_f R=M_{\gamma_S f}\), the two defects
in \eqref{defekte} on \(f\otimes a\) are
\[
 \begin{aligned}
 {}\bigl[\pm F_d\otimes I,\rho_A(f\otimes a)\bigr]_{\rm gr}
    &=\mp i R\bigl[b(P),M_f\bigr]R^{|a|}\otimes L_a,\\
 \Bigl(\bigl(I-F_d^2\bigr)\otimes I\Bigr)\rho_A(f\otimes a)
    &=\bigl(I-b(P)^2\bigr)M_f R^{|a|}\otimes L_a .
 \end{aligned}
\]
Tensoring the scalar kernels with \(\kappa_A(a)\) gives the two
projective lifts. They extend continuously to \(\Sigma A\) by the
projective estimate on ranks, also when the left action of \(A\)
on itself has a kernel.

For $E_A$ put $B=\Sigma A$ and take columns $B$, representation $\pi_A$ and operator $F=L_{q\otimes1}$. On regular
$B$ use its distinguished rows $L(B)$. On a nonregular $B$ give the
active coordinate the rows
\[
 \begin{gathered}
 \widetilde S=S+\C1+\C q,\qquad
 H_A=\widetilde S\widehat\otimes_{\pi,\mathrm{gr}}A^+,\\
 \Phi_E=\{L_m|_B:m\in H_A\}\cong H_A/\{m:mB=0\}.
 \end{gathered}
\]
Here $A^+$ is the external unitization, and $\widetilde S$ has the
direct-sum topology. The identities $qS\subset S$ and $q^2=1-h^2$
give a unital Fr\'echet algebra in which $S$ is a closed ideal.
Likewise \(B\) is a closed ideal of \(H_A\), so its left annihilator
in \(H_A\) is a closed two-sided ideal. The identity row separates
columns. Evaluation and the module actions descend continuously from
multiplication. Precomposition by $F$ and $\pi_A(a)$ is induced by right
multiplication by $q\otimes1$ and $1\otimes a$, respectively. These
observations also give strict continuity on ranks. The multipliers
\(q\otimes1\) and \(1\otimes a\) supercommute. Thus the graded
commutator vanishes and \(\bigl(1-F^2\bigr)\pi_A(a)=L_{h^2\otimes a}\) has lift
\[
 a\longmapsto
 \begin{cases}
     \kappa_B\bigl(h^2\otimes a\bigr),& B\text{ regular},\\
     \theta_{h^2\otimes a,\id_B},& B\text{ nonregular}.
 \end{cases}
\]
The padding coordinate always has its distinguished rows. In particular
the extra multiplier rows on the active coordinate impose no change on
the corner used for the parameter transfer.
\end{proof}

\subsection{Change of coefficients for the two cycles}\label{vten:coeffnat}
\begin{prop}[Naturality of the two parameter actions]\label{vten:unitnat}
For every continuous even algebra homomorphism $g:A\to C$ one has
\[
 (\Sigma g)_* L_{E_A}=L_{E_C}g_*,\qquad
       g_* L_{D_A^\pm}=L_{D_C^\pm}(\Sigma g)_* .
\]
In particular a calculation of $L_{D_{A^+}^\pm}L_{E_{A^+}}$ as the
identity or zero yields the same answer over $A$.
\end{prop}
\begin{proof}
Write \(i:A\hookrightarrow A^+\). For the dual Dirac and Dirac cycles
the inclusions of their targets are, respectively,
\[
 \Sigma i:\Sigma A\hookrightarrow\Sigma\bigl(A^+\bigr),\qquad i:A\hookrightarrow A^+ .
\]
Each corresponding quotient homomorphism has an even algebra section.
Thus both inclusions induce injections on \(\PP\). In the two cases
write \(j:B\hookrightarrow B'\) for the target inclusion. Both larger targets are regular. For \(A^+\) this follows from
unitality. We give the argument for \(\Sigma\bigl(A^+\bigr)\) in a form that
also covers \(S\) and \(\Sigma S\). View the underlying spaces as
\(\Sc\bigl(\R^d,H\bigr)\), with \(d=1,2\) and \(H=A^+\) or \(\C\) as appropriate.
Even radial cutoffs equal to one on increasing balls form a two-sided
approximate identity. The convergence is uniform on compact sets by
boundedness there in every stronger Schwartz seminorm.

Every \(f\in\Sc\bigl(\R^d,H\bigr)\) admits a factorization
\[
 f=a g,\qquad 0<a\in\Sc\bigl(\R^d\bigr),\qquad g\in\Sc\bigl(\R^d,H\bigr),
\]
with \(a\) radial. Indeed, on the shells \(2^{j-1}\le |x|\le 2^{j+1}\)
choose integers \(m_j\nearrow\infty\), increasing by at most one,
so slowly that
\[
 \sup_{x\ {\rm in\ the\ shell},\ |\alpha|\le m_j}
 p_{m_j}\bigl(\partial^\alpha f(x)\bigr)\le 2^{-jm_j^2}
\]
for all large \(j\). Rapid decay gives this bound eventually for
each fixed level. Weight a nonnegative smooth radial dyadic partition
of unity by \(2^{-jm_j}\), with weight one at the centre, to obtain
\(a\). On the \(j\)-th shell, finite overlap and the bound on the
increments give
\[
 \bigl|\partial^\alpha(1/a)\bigr|\le C_k 2^{C_k j\left(m_j+1\right)}
                         \qquad \bigl(|\alpha|\le k\bigr).
\]
Indeed \(a\) is bounded below by the least neighbouring weight and
its derivatives are bounded. Hence \(g=f/a\) is Schwartz. Since
\(a\) is even in each variable, multiplication by \(a\,1_H\) is
ordinary pointwise multiplication also in the graded algebra.
This proves regularity in all three cases.

For either cycle the normalized Fourier output has columns
$Z=W\otpi B$, for a fixed scalar coordinate pair $W$ built from the
Fourier Hilbert pair, $\bigl(\ell^1,c_0\bigr)$, finite sums and parity reversals,
and for $D^\pm$ also the Schwartz pair. These pairs admit simultaneous
finite coordinate projections converging on rows and columns. Put
$V=\C\oplus W$ with its first line even, and let $e_B:B\to J_{B\oplus Z}$
be the distinguished corner of Section~\ref{parametercornersection}.
There is an even algebra map
\[
 \chi_B:J_V\otpi B\longrightarrow J_{B\oplus Z},\qquad
 \chi_B c_B=e_B,\qquad c_B(b)=e_{00}\otimes b .
\]
For regular $B$ it is the free-pair identification. Finite coordinate
projections reduce this to the matrix blocks of $J_B=B$ and converge
on both factors in the projective presentation \eqref{rank}. For
nonregular $B$ every coefficient row space used here contains $\id_B$.
On each block set
\[
 \chi_B\bigl(\theta_{v,\psi}\otimes b\bigr)
          =\theta_{v\otimes b,\psi\otimes\id_B}.
\]
The output acts by $w\otimes b'\mapsto\psi(w)v\otimes bb'$.
Consequently a finite scalar null rank goes to a finite null rank.
The projective estimate gives descent to the closed rank kernels and
continuity. The rank multiplication formula also holds across the
distinguished line, where the displayed map is precisely $\kappa_B$.
In particular no faithfulness of the action of $B$ on itself is
required.

The free corner \(c_B\) induces an isomorphism on \(\PP\) for any
\(B\). Apply \cite[Theorems~370 and~373]{lang} to the free pairs over
\(B^+\) and \(\C\) and pass to the kernels of their split augmentations. Together with
Section~\ref{parametercornersection} this gives
\begin{equation}\label{vten:cornereq}
                    (e_B)_*^{-1}(\chi_B)_*=(c_B)_*^{-1}.
\end{equation}
This direction of comparison includes coefficients having a nonzero
left annihilator.

Start with a parameter over the smaller input and apply the Fourier
formula of Section~\ref{parameteractionsection} over $B'$. For its active exponential write
\[
             1+k'=-\exp\bigl(-\pi iG'\bigr),\qquad k'\in J_W\otpi B'.
\]
The free compact operators over \(B'\) and over the quotient
\(B'/B\) act faithfully. Indeed, the quotients are \(S\) and \(\C\),
respectively, so finite coordinate projections reduce the assertion
to a single regular coordinate. Modulo \(B\) the input parameter is
the identity. The Fourier operator then squares to \(I\), so the image
of \(k'\) vanishes. The continuous linear splitting persists after
tensoring with \(J_W\). Hence
\[
 k'\in J_W\otpi B,\qquad \gamma\bigl(1+k'\bigr)=\bigl(1+k'\bigr)^{-1}
                  \quad\text{in }\bigl(J_W\otpi B\bigr)^+ .
\]

The multipliers, the polynomial normalized doubles of
\eqref{rightnormal}, and the input in the Fourier formula restrict on
$W\otpi B$ to those of the smaller cycle. Thus the active block of
$1+\chi_B(k')$ represents $-\exp(-\pi iG)$ there. This can equally
be checked using the two entire functions of $1-G^2$ in
Section~\ref{parameteractionsection}. The square-zero lifting lemma
(Lemma~\ref{quadratnullparameter}) identifies its parameter class with
the one used in the definition of $L$. Insert the active block on an
even external coordinate. By \eqref{vten:cornereq}, the two transfers
are $(c_B)_*^{-1}$ and $(c_{B'})_*^{-1}$ on the same relative block.
The free corners commute with $j$. This proves both asserted
identities for $i$.

For the unital map $g^+:A^+\to C^+$ the normalized formulas commute
directly with coefficient substitution. The input is $I+\Theta(\eta-I)$,
the other scalar operators are fixed, and the multipliers $q,h$ in the
$S$ coordinate are preserved. Substitution commutes with the convergent
exponential series and with the free corners. Applying the identities
already proved for the two unitization inclusions and using injectivity
at $C$ and $\Sigma C$ yields the result for $g$. In particular, for \(N_A^\pm=L_{D_A^\pm}L_{E_A}\),
\[
                       i_*N_A^\pm=N_{A^+}^\pm i_* .
\]
\end{proof}

\subsection{Scalar completeness on Fourier parameters}\label{scalarcompletenessparameter}
We compute the two scalar branches on the entire parameter group of the reflected line.
\begin{satz}[Scalar completeness on the reflected line]\label{scalarcompletenessverified}
For \(S=\Sc(\R)\) with reflection grading, place
\(\epsilon_\pm=\bigl[-\exp(\mp\pi i q)\bigr]\) on one even coordinate. Then
\[
    \PP(S)=\Z\epsilon_+\oplus\Z\epsilon_-,\qquad
    \PP(\C)=\Z\delta_\C,\qquad \delta_\C=[1-2e],
\]
where \(e\) projects onto one even coordinate. On these groups the
dual Dirac classes \(e_\pm\) and the Dirac classes \(d,d^\sharp\) act by
\[
 L_{e_\pm}(\delta_\C)=\epsilon_\pm,\qquad
 L_d(m\epsilon_++n\epsilon_-)=m\delta_\C,\qquad
 L_{d^\sharp}(m\epsilon_++n\epsilon_-)=n\delta_\C .
\]
\end{satz}
\begin{proof}
Regard \(R_X\otpi S\) as the \(R_X\)-valued Schwartz functions.
For a compact family of parameters, simultaneous finite coordinate
projections and a common even spatial cutoff approximate the
deviations from \(I\) uniformly in the supremum norm with values
in the Banach algebra \(R_X\). Along the short linear interpolation
\(b\), correct the symmetry by
\[
 \widetilde b=b\bigl(\gamma(b)b\bigr)^{-1/2},\qquad
                   \gamma\bigl(\widetilde b\bigr)\widetilde b=I .
\]
Indeed, \(\bigl\|\gamma(b)b-I\bigr\|_\infty\) is uniformly less than one.
For any fixed derivative the binomial series has only polynomially
many terms at each order after differentiation, with geometric decay
from the undifferentiated factors. One Schwartz factor absorbs every
spatial weight. This gives smooth paths and works relative to endpoints
already supported in a finite corner and a compact interval.

Let \(\Gamma\) be the finite coordinate grading. A parameter on the
positive half-line is a path \(v\) from \(v(0)\) to \(I\), constant at
infinity, with \(\bigl(v(0)\Gamma\bigr)^2=I\). Put
\[
 \begin{aligned}
 p&=\tfrac12\bigl(I-v(0)\Gamma\bigr),&
 r&=\operatorname{rank}p-\operatorname{rank}\tfrac12(I-\Gamma),\\
 j&=\pi^{-1}\Delta\arg\det v,&
 \det v(0)&=(-1)^r,\qquad j\equiv r\pmod{2}.
 \end{aligned}
\]
After stabilization, two paths of equal \(r\) have initial idempotents
in the same rank component. Join those idempotents there. The
corresponding initial matrices \((I-2p)\Gamma\) have constant
determinant, so the resulting difference loop has winding number
\((j-j')/2\). Since the determinant induces an isomorphism on
\(\pi_1\bigl(GL_N(\C)\bigr)\), this is the only obstruction. One can first
flatten the paths at zero by an odd reparametrization, then smooth
the homotopy relative to its boundary and flatten the spatial
ends before reflection. For \(\PP(\C)\) only the rank difference
remains, and \(\delta_\C\) has rank difference one. On the line we get
\[
 \epsilon_\pm\longleftrightarrow (1,\mp1),\qquad
 [v]=\frac{r-j}{2}\epsilon_+ +\frac{r+j}{2}\epsilon_- .
\]

The transferred exponential of \(M_q\) gives
\(L_{e_+}(\delta_\C)=\epsilon_+\) by Lemma~\ref{reversepar}.
Reflection interchanges the two generators and conjugates \(F_d\)
to \(-F_d\). It remains to evaluate \(L_d\) on both generators.
For \eqref{leftindividual} use the normalized double
\[
 T_0=\begin{pmatrix}F_d&C\\ C&-F_d\end{pmatrix},\qquad
 C=\operatorname{sech}(P),\qquad \rho(f)=\diag\bigl(M_f,0\bigr).
\]
Here \(C\) commutes with \(F_d\) and \(F_d^2+C^2=I\). Scaling the
two off-diagonal entries up from zero is admitted since \(CM_f\)
and \(M_fC\) have Schwartz kernels for \(f\in S\).
On the inactive copy extend \(q\) by the odd involution \(J\)
interchanging consecutive even and odd Hermite functions and \(h\)
by zero. For \(\epsilon_-\) pull back the representation by reflection.
The only off-diagonal entry in the continued scalar operator is
\(M_h C\), which has a Schwartz kernel and can be scaled to zero.
The inactive \(J\) is degenerate. The two active operators are
\(B_+\) and \(-B_-\), respectively, where
\[
                    B_\pm=M_q\pm M_h F_d .
\]

We compute their even-to-odd indices on \(L^2(\R)\). Replacing
\(F_d\) in the localized term by \(K=-iR\,\operatorname{sgn}(P)\)
changes each operator by a Hilbert--Schmidt operator since \(h\)
and \(\tanh-\operatorname{sgn}\) belong to \(L^2(\R)\).
Deform the angle \(\pi\chi(x)/2\) linearly to \(\arctan x\),
writing \(q_t,h_t\) for its sine and cosine. This norm-continuous
path squares to \(I\) modulo compact operators. Indeed
\(\bigl[\operatorname{sgn}(P),M_f\bigr]\) is compact for \(f\in C_0(\R)\).
For Schwartz \(f\) its squared Hilbert--Schmidt norm is proportional
to \(\int|\xi|\bigl|\widehat f(\xi)\bigr|^2\,d\xi\) by integration over the
two quadrants of opposite signs, and uniform approximation suffices
for general \(f\). Apply this to \(h_t,q_th_t\), using
\(K^2=I\) and the opposite parities of the two functions.

At the endpoint put \(x=\tan(\theta/2)\). The unitary
\[
 (Wu)(\theta)=2^{-1/2}\sec(\theta/2)u\bigl(\tan(\theta/2)\bigr),
                  \qquad -\pi<\theta<\pi ,
\]
preserves reflection. For \(n\ge0\), \(W^{-1}e^{i(n+1/2)\theta}\)
is proportional to \((1+ix)^n/(1-ix)^{n+1}\) and has only positive
frequencies, by expansion in the powers \((1-ix)^{-k}\), \(k\ge1\).
Write \(C_a=\cos(a\theta)\) and \(S_a=\sin(a\theta)\).
In these coordinates \(K C_{n+1/2}=-S_{n+1/2}\), so
\[
 \begin{aligned}
 \bigl(M_{\sin(\theta/2)}+M_{\cos(\theta/2)}K\bigr)C_{n+1/2}&=-S_n,\\
 \bigl(M_{\sin(\theta/2)}-M_{\cos(\theta/2)}K\bigr)C_{n+1/2}&= S_{n+1}.
 \end{aligned}
\]
The half-integer cosines form an orthogonal basis of the even
subspace. The integer sines starting at \(1\) form one of the odd
subspace. All these basis vectors have the same norm. Both maps are onto. Only the
first has a kernel, of dimension one. The indices are \(1,0\).

We now return to the original Schwartz operators. The Hilbert space
deformation was used only to compute the indices. For \(B=B_\pm\),
\(k=I-B^2\) has a Schwartz kernel by the commutator estimates for
\(h,qh\) and the localized square defect. We spell out the spectral
cut of \cite[Lemma~B.1]{middle}. For \(z\ne0\) off the spectrum of
\(k\) one has
\[
 (z-k)^{-1}=z^{-1}I+z^{-2}k+z^{-2}k(z-k)^{-1}k .
\]
For bounded \(V\), the map \(V\mapsto kVk\) is continuous into the
Schwartz kernels by rapid decay of the two outer Hermite matrices.
Choose \(0<r<1\) with \(|z|=r\) disjoint from the spectrum. The
Riesz projection for \(|z|>r\) is finite rank and smoothing. Set
\[
 U=\frac1{2\pi i}\int_{|z|=r}(1-z)^{-1/2}(z-k)^{-1}\,dz .
\]
Then \(U-I\) is smoothing by the resolvent identity above. The
operator \(U\) commutes with \(B\) and is even. It is zero on the
finite spectral subspace and equals \((I-k)^{-1/2}\) on the
complement. Thus \(BU\) is zero on the former and an involution
on the latter.
The segment from \(B\) to \(BU\) is odd, acts smoothly on Schwartz
columns and rows and has smooth Schwartz-kernel square defect.
On the finite subspace the even dimension minus the odd dimension
is the even-to-odd index. The transferred exponential gives one
\(\delta_\C\) per even zero line and \(-\delta_\C\) per odd zero
line. Negating the operator leaves this calculation unchanged.

Thus \(L_d\) has the stated values, and \(L_{d^\sharp}=L_d(\gamma_S)_*\).
In particular
\[
        L_{e_+}L_d+L_{e_-}L_{d^\sharp}=\id_{\PP(S)} .
\]
Since \(S\) is regular, Theorem~\ref{classifyall} gives
\[
    e_+d=e_-d^\sharp=1_\C,\qquad
    e_-d=e_+d^\sharp=0\InGroup\GK_\bullet(\C,\C).
\]
\end{proof}

\subsection{The dual Dirac action on the Schwartz line}\label{fullscalar:schwartz}
For a graded Fréchet \(m\)-algebra \(A\), let
\[
  N_A^\pm=L_{D_A^\pm}\circ L_{E_A}:\PP(A)\longrightarrow\PP(A).
\]
We compute \(L_{E_S}(\epsilon_+)\) on the graded plane. The next
subsection applies the two Dirac signs to this class. Write
\(\mathfrak e(u)=-\exp(-\pi i u)\). In the graded product
\(\Sigma S=S_1\widehat\otimes_{\pi,\mathrm{gr}}S_2\), use subscripts for the
two variables, with \(S_2\) the coefficient copy. The odd multipliers
\(q_1,q_2\) anticommute. The multipliers \(h_1,h_2\) are even and central.
Set
\[
 C=q_2+h_2q_1,\qquad s=h_1h_2,\qquad
 C^2=q_2^2+h_2^2q_1^2=1-s^2 .
\]
Here $0\leq s\leq1$ and $s$ is compactly supported on $\R^2$.

In \eqref{leftindividual} for \(E_S\), the operator and source
representation on the free \(\Sigma S\)-line and its parity reversal are
\[
       T_0=\begin{pmatrix}q_1&h_1\\ h_1&-q_1\end{pmatrix},\qquad
       f\longmapsto\diag\bigl(L_{1\otimes f},0\bigr).
\]
Scaling its off-diagonal entries from zero to \(h_1\) has projective
local lifts since \(h_1\otimes f\in \Sigma S\) for \(f\in S_2\).
To extend this representation to \(S+\C1+\C q\), extend \(q\) on the first line by
\(q_2\). On the inactive complement extend it by an odd involution
\(J\), and extend \(h\) by zero. Such a \(J\) exists after adjoining
an inactive free pair with countably many coordinates of each parity and its degenerate flip. Then the enlarged inactive
complement admits a permutation pairing all even and odd coordinates.
The continued scalar operator has active diagonal \(L_C\), inactive
diagonal \(J\), and a single off-diagonal entry \(L_s\). This last
entry has a projective lift since \(\Sigma S\) is regular by the
factorization in Proposition~\ref{vten:unitnat}. Scaling it to zero
leaves the active diagonal and a degenerate summand. The free
coordinate transfer gives
\[
                   L_{E_S}(\epsilon_+)=\bigl[\mathfrak e(C)\bigr]\in\PP(\Sigma S).
\]

Put \(\tau(u)=\tan(\pi u/2)\) for \(-1<u<1\). For \(f\in S\),
the function \(F(u)=f\bigl(\tau(u)\bigr)\) extends smoothly and flatly at
\(\pm1\), with each derivative bounded by finitely many Schwartz
seminorms of \(f\). Write \(F_{\rm e},F_{\rm o}\) for its even and
odd parts. For \(v=\sqrt{1-s^2}\) the formula
\[
        \varphi(f)=F(C)=F_{\rm e}(v)
                    +C\,\frac{F_{\rm o}(v)}{v}
\]
defines an even continuous algebra homomorphism \(S\to \Sigma S\).
Indeed the two scalar functions in this formula are smooth functions
of \(v^2\), including at zero by even Taylor expansion with remainder.
The expression vanishes off \(\operatorname{supp}s\) since both
boundary values are zero. The identity \(C^2=v^2\) gives
multiplicativity. The constant values near the endpoints give the multiplier images
\[
                   Q=(q\circ\tau)(C),\qquad H=(h\circ\tau)(C).
\]

A smooth deformation from \((Q,H)\) to \((C,s)\) is
\[
 \begin{aligned}
 U_t&=(1-t)Q+tC,& V_t&=(1-t)H+ts,\\
 (Q_t,H_t)&=\bigl(U_t^2+V_t^2\bigr)^{-1/2}(U_t,V_t) &&(0\le t\le1).
 \end{aligned}
\]
The denominator is a positive central scalar function. At \(s=0\)
the two initial pairs coincide. At \(s>0\) and \(t>0\) one has
\(V_t>0\), and at \(t=0\) the denominator is one. Hence its inverse
is smooth, uniformly on the compact support and equal to one outside.
In particular \(H_t,Q_tH_t\) are smooth paths in \(\Sigma S\) and
\(Q_t^2+H_t^2=1\). The path \(\mathfrak e(Q_t)\) differs from the unit by a smooth family
supported in \(\operatorname{supp}s\). Hence
\[
          L_{E_S}(\epsilon_+)=\bigl[\mathfrak e(C)\bigr]=\varphi_*\epsilon_+
                                \InGroup\PP(\Sigma S).
\]

\subsection{The two Dirac signs on the Schwartz line}\label{fullscalar:schwartzsigns}
Keep the homomorphism \(\varphi:S\to\Sigma S\) and the path \((Q_t,H_t)\)
from Section~\ref{fullscalar:schwartz}. We have
\(L_{E_S}(\epsilon_+)=\varphi_*\epsilon_+\). To evaluate
\(N_S^\pm(\epsilon_+)\) using \eqref{leftindividual}, take the pullback
of \(D_S^\pm\) along \(\varphi\), using the identity
\(L_{\varphi^*D_S^\pm}=L_{D_S^\pm}\varphi_*\).
In the first variable use the normalization
\[
 T_{0,\pm}=\begin{pmatrix}\pm F_d&K\\K&\mp F_d\end{pmatrix},\qquad
 K=\operatorname{sech}(-i\partial).
\]
Since \(KF_d=F_dK\) and \(F_d^2+K^2=I\), one has \(T_{0,\pm}^2=I\). Scaling the off-diagonal entries gives the admitted
normalization path since each localization of \(K\) with a Schwartz
multiplier has a Schwartz kernel. On the active copy the extended
images of \(q,h\) are \(\rho_S(Q),\rho_S(H)\). The multiplier extension
of \(\rho_S\) from Proposition~\ref{vten:admittedcoeff} acts by the
same multiplication and reflection formula.
On the inactive copy use an odd Hermite-coordinate flip \(J\) for
\(q\) and zero for \(h\).

In the continued scalar operator replace \((Q,H)\) by
\((Q_t,H_t)\), keeping the same inactive extension and normalized
involution \(T_0=T_{0,\pm}\). Put
\[
 A=\diag\bigl(\rho_S(Q_t),J\bigr),\qquad B'=\diag\bigl(\rho_S(H_t),0\bigr).
\]
Here \(A\) is odd, \(B'\) is even, \(AB'=B'A\) and
\(A^2+(B')^2=I\). Writing \(\partial X=T_0X-\gamma(X)T_0\), we get
\[
 \bigl(A+B'T_0\bigr)^2-1=\partial\bigl(B'A\bigr)-\partial\bigl(B'\bigr)A+B'\partial\bigl(B'\bigr)T_0 .
\]
The inputs to the two commutators are the represented elements
\(H_tQ_t,H_t\) of \(\Sigma S\) with zero inactive block. Admissibility
of the normalized \(D_S^\pm\) thus gives smooth projective lifts for
the path. No commutator lift for \(Q_t\) alone is needed.
At \(t=1\) the sole off-diagonal term is
\(M_{h_1}K\otimes L_{h_2}\), a Schwartz kernel times a coefficient.
Scaling it to zero leaves the active scalar operator
\[
   R\otimes L_{q_2}+B_\pm\otimes L_{h_2},
          \qquad B_\pm=M_{q_1}\pm M_{h_1}F_d .
\]
The reflection in the first term implements the grading of the
coefficient \(q_2\).

Use the segment from \(B_\pm\) to \(B_\pm U\) constructed in the
proof of Theorem~\ref{scalarcompletenessverified}. Write \(B_{\pm,t}\)
for its operators. The even dimension minus the odd dimension of the
finite zero subspace is \(1,0\), respectively. Since
\(RB_{\pm,t}=-B_{\pm,t}R\), the defect over \(S_2\) is
\[
 I-\bigl(R\otimes L_{q_2}+B_{\pm,t}\otimes L_{h_2}\bigr)^2
                      =\bigl(I-B_{\pm,t}^2\bigr)\otimes L_{h_2^2}.
\]
The smooth Schwartz kernels in the first factor and
\(\kappa_{S_2}\bigl(h_2^2\bigr)\) in the second provide the projective lifts.
At the endpoint the involutive complement is degenerate. An even zero
line has remaining operator \(L_{q_2}\). An odd zero line has
\(-L_{q_2}\) on a parity-reversed copy and contributes
\(-\epsilon_+\) by opposition. This proves
\[
               N_S^+(\epsilon_+)=\epsilon_+,\qquad
               N_S^-(\epsilon_+)=0 .
\]

\subsection{The coefficient Dirac identities on parameters}\label{dirstab:reg}
\begin{prop}[The positive and negative coefficient Dirac actions]\label{dirstab:ident}
For every graded Fr\'echet $m$-algebra $A$ in the presentation put
$N_A^\pm=L_{D_A^\pm}L_{E_A}$. Then
\[
                 N_A^+=\id_{\PP(A)},\qquad N_A^-=0 .
\]
\end{prop}
\begin{proof}
Proposition~\ref{vten:unitnat} gives $g_*N_A^\pm=N_{A'}^\pm g_*$
for every continuous even homomorphism \(g:A\to A'\). By
\eqref{unitparam} the inclusion \(A\to A^+\) induces an injection on
parameters. It suffices to treat unital \(A\).

\noindent\emph{Reduction to a single parameter.}
Consider the algebra
\[
 U=\bigl\{f\in\mathcal O(\C): f(-1)=f(1)\bigr\},\qquad
 \gamma_U f(w)=f(-w),\qquad \kappa(w)=-\exp(-\pi iw).
\]
Give $U$ its compact-open Fr\'echet topology and place $\kappa$ on one
even coordinate. For $\xi=[\eta]\in\PP(A)$, let $F_\eta$ be the Fourier
operator \eqref{fourierbeliebigesmodul} on its free pair $Z$. Put
$K=J_{A\oplus Z}$ and let $c:A\to K^+$ be the distinguished corner
followed by unitization. Section~\ref{parametercornersection} and
\eqref{unitparam} give injectivity of \(c_*\). Put
\[
 F=F_\eta,\qquad k=I-F^2,\qquad d=Fk .
\]
The free compact operators on \(Z\) act faithfully, by the finite
coordinate argument in the proof of Theorem~\ref{parameterbeliebigerrechter}.
Thus \(k,d\in J_Z\) satisfy \(kd=dk\) and \(d^2=k^2(1-k)\) in \(J_Z\).

Each \(f\in U\) has a unique expression \(f(w)=\lambda+\bigl(1-w^2\bigr)g(w)\)
with \(\lambda=f(1)\) and \(g\) entire. Write
\(g(w)=g_0\bigl(w^2\bigr)+wg_1\bigl(w^2\bigr)\). The preceding identities give an even
unital homomorphism
\[
 \ell:U\longrightarrow K^+,\qquad
 \ell(f)=\lambda1+\bigl(kg_0(1-k)+dg_1(1-k)\bigr)_{ZZ}.
\]
Indeed the second term acts as \(\bigl(I-F^2\bigr)g(F)\) on \(Z\).
Division by \(1-w^2\) after subtraction of \(\lambda\) is continuous
by the maximum principle on circles of radius greater than one.
For any submultiplicative seminorm \(p\) on \(J_Z^+\), Cauchy
estimates for \(g\) on a circle of radius \(a\) with \(a^2>p(1-k)\)
give absolute convergence and continuity of both series.
The image of \(\kappa\) is the exponential of \(F\) on \(Z\) with
identity on the other block. By Lemma~\ref{reversepar} and naturality,
\[
       c_*\xi=\ell_*[\kappa],\qquad
       c_*N_A^\pm\xi=\ell_*N_U^\pm[\kappa].
\]

\noindent\emph{Restriction of entire parameters.}
Let \(B_0=\Bigl\{f\in C\bigl([-1,1]\bigr):f(-1)=f(1)\Bigr\}\), graded by reflection, and
let \(j:U\to B_0\) be restriction. We show that
\[
             j_*:\PP(U)\longrightarrow\PP(B_0)
             \quad\text{is injective}.
\]
Let \(a,b\) be stabilized entire symmetric representatives joined
after restriction by a smooth parameter path \(v_t\). Put
\[
 G=\bigl\{I+k:k\in M_n(R_X),\ I+k\text{ invertible}\bigr\},\qquad
 \sigma(x)=\Gamma x^{-1}\Gamma ,
\]
where \(\Gamma\) is the amplification of \(\Gamma_X\) to \(n\) copies.
Pointwise evaluation gives a continuous family \(v_t(w)\) with
\(v_t(-w)=\sigma\bigl(v_t(w)\bigr)\), smooth in \(t\) with continuous
\(t\)-derivatives on the rectangle. This only uses the continuous
map from the projective tensor product to continuous functions.

Temporarily allow unequal boundary values. Concatenate the paths of
entire maps
\[
                a\bigl((1-t)w\bigr),\qquad v_t(0),\qquad b(tw),
\]
using smooth reparametrizations flat at the joins. Deform their trace
at \(w=1\), relative to the two ends of the concatenation, by using
at \(r\in[0,1]\) the three paths with the same reparametrizations
\[
             a(1-t+tr),\qquad v_t(r),\qquad b\bigl(r+t(1-r)\bigr).
\]
At \(r=0\) this gives the original trace. At \(r=1\) every value is a
fixed point of \(\sigma\). To change the value \(x=u(1)\) of an entire
symmetric map to a nearby \(x'\), put
\[
 \begin{aligned}
 M(w)&=\exp\!\left(\tfrac{1+w}{2}\log\bigl(x'x^{-1}\bigr)\right),\\
 u'(w)&=M(w)u(w)\Gamma M(-w)^{-1}\Gamma .
 \end{aligned}
\]
Since \(M(-1)=I\), we have \(u'(1)=x'\). Direct multiplication gives
\(u'(-w)=\sigma\bigl(u'(w)\bigr)\), and \(u'=u\) if \(x'=x\).
Compactness permits one finite subdivision in \(r\) on which the
logarithm series works uniformly in the path parameter. Applying the
formula at successive subdivision points gives a smooth path of entire
maps with the original end maps and with equal values at \(-1,1\).

Taylor expansion on larger disks, also for every path derivative,
identifies the deviations from \(I\) with elements of
\(M_n(R_X)\otpi\mathcal O(\C)\). The endpoint difference has the
continuous linear section \(\lambda\mapsto\lambda w/2\), for the
difference taken in the order \(1,-1\). Its kernel after tensoring is
therefore \(M_n(R_X)\otpi U\). Symmetry gives the inverse in the same
unitization. This proves injectivity of \(j_*\).

\noindent\emph{Evaluation on the reflected line.}
The even continuous homomorphism \(b:S\to B_0\) sends \(f\) to
\(f\circ\tau\), extended by zero at the identified endpoints.
The odd profiles \(q\circ\tau\) and \(w\mapsto w\) both take the
values \(-1,1\) at \(-1,1\), respectively. Applying
\(u\mapsto-\exp(-\pi iu)\) to their linear interpolation yields a
parameter homotopy in \(B_0\). Thus \(b_*\epsilon_+=j_*[\kappa]\).
Naturality for \(b\) and Section~\ref{fullscalar:schwartzsigns} give
\[
  N_{B_0}^+\bigl(j_*[\kappa]\bigr)=j_*[\kappa],\qquad
  N_{B_0}^-\bigl(j_*[\kappa]\bigr)=0.
\]
By injectivity of \(j_*\) we have
\(N_U^+[\kappa]=[\kappa]\) and \(N_U^-[\kappa]=0\).
The identities for \(c_*\xi\) and injectivity of \(c_*\) give the
assertion for unital \(A\), hence for all \(A\).
\end{proof}

Let \(U\) be a regular target and let \(\Psi_U^\bullet\) denote the
evaluation of Theorem~\ref{injective}. For each generating difference
\(r\) of \(\mathcal I_\bullet\), Theorem~\ref{scalarcompletenessverified}
and Proposition~\ref{dirstab:ident} give \(L_r=0\). Thus every composite
\(a r b\) from \(\C\) to \(U\) has value
\[
          \Psi_U^\bullet(a r b)=L_b L_r L_a(\delta_\C)=0.
\]
By additivity the evaluation descends to the quotient and satisfies
\begin{equation}\label{scalar:detect}
 \overline\Psi_U^\bullet:\overline{\GK}_\bullet(\C,U)\longrightarrow\PP(U),
 \qquad \overline\Psi_U^\bullet\Bigl(\pi_\bullet\bigl(x_\xi^U\bigr)\Bigr)=\xi .
\end{equation}
In any list supporting these calculations, \eqref{scalar:detect} splits
the Fourier summand \(\pi_\bullet(W_U^\bullet)\cong\PP(U)\) off the quotient.
Thus \(\pi_\bullet(1_\C)\) has infinite order, and the antipodal circle
class \(\pi_\bullet\bigl(x_{\eta_*}^A\bigr)\) of Example~\ref{torsionnew} has order two.

\subsection{Single scalar cycles at arbitrary targets}\label{fullscalar:cycles}
We use the amplification of ranks and the map \(\chi_D\) of
Section~\ref{freeamplification}. They give the Fourier class
\(x_\xi^D=\Bigl[\mathcal F_{X_D}\bigl(1+\chi_D(\eta-I)\bigr)\Bigr]\in\GK(\C,D)\)
for \(\xi=[\eta]\in\PP(D)\), even when \(\kappa_D\) has a kernel.

\begin{lemma}[A single Fourier representative over an arbitrary coefficient]\label{fullscalar:nf}
Let \(D\) be any graded Fréchet \(m\)-algebra. Every admitted scalar
cycle \(z\) with \([z]\in\GK(\C,D)\) admits a parameter \(\xi\) such that
\[
          \xi\in\PP(D),\qquad [z]=x_\xi^D\InGroup\GK(\C,D).
\]
\end{lemma}
\begin{proof}
Compress to the active pair \(M\), with operator \(G\). We explain
why the argument of Section~\ref{normalform:active} works on this pair
over any \(D\). Take an even lift \(d\in J_M\) of \(I-G^2\).
Then \(v=(L_G-R_G)d\in K_M\), and \eqref{annih} gives
\[
 L_G^2v=R_G^2v=v,\qquad (L_G+R_G)v=0 .
\]
Hence \(r=d-\tfrac12 L_Gv\) commutes with \(G\) in the sense
\(L_Gr=R_Gr\). In the extension of \(J_M\) by \(1,t\) from
\eqref{formkohdefekt} we have \(t^2=1-r\), and
\(w=-\exp(-\pi it)\in1+J_M\) since its two symbol values are one.

On the second copy of the Fourier pair use the even change of
coordinates from the proof of Lemma~\ref{diracfourier},
\[
 \begin{aligned}
 R e^{-\pi it/2}U_w^{-1}&=-iK:\Pi V_M\to V_M,\qquad K_0=-iR(p_+-p_-),\\
 K&=K_0\otimes\cos(\pi t/2)+R\otimes\sin(\pi t/2).
 \end{aligned}
\]
Here \(t\) acts as \(G\) on \(M\). Scalar diagonalization gives the
two operators \(M_q\pm M_hK\). At the \(\arctan\) endpoint of the
profile homotopy in Section~\ref{normalform:active}, write
\(H=M_{\left(1+x^2\right)^{-1/2}}\). Replacing \(HK_0\) by
\(H^{1/2}K_0H^{1/2}\) changes the two operators by
\[
        \pm H^{1/2}\bigl[K_0,H^{1/2}\bigr]\otimes\cos(\pi t/2)
                            \in\mathcal S_1(L)\otpi J_M .
\]
Indeed the scalar commutator is trace class by the same dyadic
estimate, now \(O\bigl(2^{-j/2}\bigr)\), and the cosine vanishes at both
symbol values.

The entire comparison of \cite[\S\S\,3--9]{ganzervergleich} has
error \(\bigl(1-\zeta^2\bigr)H_1(\zeta)\) with \(H_1(\zeta)=\sum_{n\ge0}A_n\zeta^n\)
entire in trace norm. For each submultiplicative seminorm \(p\)
of the lifted algebra and \(a>p(t)\),
\[
 \sum_{n\ge0}\|A_n\|_1\,p(t^nr)
 \le \frac{p(r)\max_{|\zeta|=a}\bigl\|H_1(\zeta)\bigr\|_1}{1-p(t)/a}.
\]
The lifted algebra acts continuously on columns and rows. The same
Cauchy estimate in operator norm for the scalar intertwiner and its
inverse thus gives a pair isomorphism after substitution of \(t\).
Its error has a projective lift by the displayed estimate, so the
linear correction is an admitted homotopy. The initial even coordinate
of the shift carries \(G\), and the remaining block squares to \(I\).
Consequently
\[
            [z]=\bigl[\mathcal F_M(w)\bigr]\InGroup\GK(\C,D).
\]

Now put $N=D\oplus M$. Let $i_M:J_M\to J_N$ insert the $M$-block
and let $e_D:D\to J_N$ insert $\kappa_D$ on the first coordinate.
Fix one even coordinate projection $p$ on $X$. By
Section~\ref{parametercornersection}, $(e_D)_*:\PP(D)\to\PP(J_N)$
is an isomorphism for this pair over every $D$. Choose $\xi=[\eta]$ so that
\[
       (e_D)_*\xi=\bigl[I+p\otimes i_M(w-1)\bigr]\InGroup\PP(J_N).
\]
This equality supplies a stabilized smooth path of symmetric parameters
over $J_N$. Amplify the whole path on $\bigl(X\otpi N\bigr)^{\oplus n}$ by the
rank map of Section~\ref{freeamplification} and apply the Fourier cycle
along it. At one end the sole
nonidentity block is $w$ on the chosen even copy of $M$. At the other
it is $1+\chi_D(\eta-I)$ on $X_D$. All complementary Fourier blocks
square to the identity. Removing them proves the assertion.
\end{proof}

\subsection{Scalar change of coefficients}\label{fullscalar:covsec}
Let \(U\) be regular, \(H\) any coefficient algebra, and \(v\) an admitted
cycle with \([v]\in\GK(U,H)\). For \(\xi\in\PP(U)\), the scalar cycle
of \eqref{parameterbeliebigprodukt} gives
\begin{equation}\label{fullscalar:onestep}
               x_\xi^U[v]=\bigl[m_v(\xi)\bigr]\InGroup\GK(\C,H).
\end{equation}
The proof of Theorem~\ref{parameterbeliebigerrechter} uses faithfulness
of the compact operators on the padded Fourier flip over \(U\).
Use the notation of that proof with \(U,H,v\) in place of \(D,B,y\).
The given lifts for \(v\) supply the commutator lift
\(\widetilde\delta_0\) after normalization. On \(k\otimes u'\)
the commutator of \(W_0\) has lift
\(\Gamma_P k\otimes\widetilde\delta_0(u')\), and it vanishes on
\(\mathcal B\). The formula for \(G^2-I\) uses only the crossed
blocks of \(h,qh\) and these lifts. The representation \(\Lambda\) gives
\[
 \begin{aligned}
 {}[k_u][\ell]&=[v]&&\InGroup\GK(U,H),\\
 [s_u][i_u][\ell]&=\bigl[c_{\eta,v_0}\bigr]&&\InGroup\GK(S,H)
 \end{aligned}
\]
for \(\xi=[\eta]\). Applying \eqref{weakscalar} to the flip over
\(U\) and its normalized pullback proves \eqref{fullscalar:onestep}.

\begin{prop}[Scalar change of coefficients]\label{fullscalar:cov}
For every continuous even homomorphism $f:D\to B$ and every
$\xi\in\PP(D)$ one has
\[
              x_\xi^D[f]=x_{f_*\xi}^B\InGroup\GK(\C,B).
\]
\end{prop}
\begin{proof}
First suppose $P$ is a coefficient whose external unitization $P^+$
acts faithfully by left multiplication on $P$. The unitization flip
$r_P$ of Section~\ref{splitcycles} satisfies
\begin{equation}\label{fullscalar:split}
      r_P[\iota_P]=1_{P^+}-[\epsilon_P][s_P]
                                      \InGroup\GK\bigl(P^+,P^+\bigr).
\end{equation}
Here $\iota_P,\epsilon_P,s_P$ are the inclusion, augmentation and scalar
section. The matrix proof of \eqref{splitfromcycles} applies to this
extension. Indeed $J_P=R_P=P$ on the distinguished coordinate. For
nonregular $P$ this follows from $J_P=P/\{p:pP=0\}$ and faithfulness.
Thus the padded compact algebra is $M_3(P)$ and the enlarged flip is
admitted. The representation $\Lambda$ of Section~\ref{splitcycles} on
the three free $P^+$-coordinates is well defined since a matrix over
$P^+$ that annihilates $P^3$ is zero. Its two pullbacks give
$[\iota_P]$ and $1_{P^+}-[\epsilon_P][s_P]$, so the $KK$-relation gives
\eqref{fullscalar:split}.

For any continuous even homomorphism $g:P\to H$, let $v_g$ be the
cycle on the distinguished pair $H\oplus\Pi H$ with operator the flip
and representation
\[
   p+\lambda1\longmapsto
           \diag\bigl(L_{g(p)}+\lambda I,\lambda I\bigr).
\]
The two commutator entries are
\(-L_{g(\gamma_Pp)}\) and \(L_{g(p)}\), with lifts
\(-\kappa_Hg(\gamma_Pp)\) and \(\kappa_Hg(p)\). The square defect
vanishes. On restriction to \(P\), scaling the flip to zero gives
\([\iota_P]\bigl[v_g\bigr]=[g]\). On the scalar section we have
\([s_P]\bigl[v_g\bigr]=0\) by degeneracy. Thus \eqref{fullscalar:split} gives
\[
                     r_P[g]=\bigl[v_g\bigr]\InGroup\GK\bigl(P^+,H\bigr).
\]
For $\nu=[\eta]\in\PP(P)$, formula \eqref{fullscalar:onestep} therefore gives
\begin{equation}\label{fullscalar:push}
          x_{(\iota_P)_*\nu}^{P^+}\,r_P[g]=x_{g_*\nu}^H
                                      \InGroup\GK(\C,H).
\end{equation}
Indeed, the input deviation \(\eta-I\) has coefficients in \(P\).
The representation in \(\Theta\) acts on each \(p\in P\) by
\(\diag\bigl(L_{g(p)},0\bigr)\). After interchanging the two blocks, the
operator in \eqref{parameterbeliebigprodukt} becomes
\[
 -\begin{pmatrix}
 M_q&M_hV_0\\ \beta_\omega(h)V_0&\beta_\omega(q)
 \end{pmatrix},\qquad
 \begin{aligned}
 V_0&=R\otimes\Gamma_X\otimes I_H,\\
 \omega&=I+\chi_H\Bigl(\bigl(\id_{R_X}\otimes g\bigr)(\eta-I)\Bigr).
 \end{aligned}
\]
Conjugating by \(\diag(-V_0,I)\) gives \(F_\omega\) of
\eqref{fourierbeliebigesmodul}. This proves \eqref{fullscalar:push}
with regular middle algebra \(P^+\) and arbitrary target \(H\).

For arbitrary $D$ put $U=D^+$ and use the graded triangular algebra
\[
 P=\left\{\begin{pmatrix}a&u\\0&\lambda1_U\end{pmatrix}
            :a\in D,\ u\in U,\ \lambda\in\C\right\}\subset M_2(U).
\]
This closed graded Fréchet \(m\)-subalgebra has projection
\(p:P\to D\) onto its upper left entry and even section \(j(a)=\diag(a,0)\).
Since \(U=D^+\) is the external unitization even for unital \(D\),
we have \(1_U\notin D\). Adjoining \(I_2\) therefore embeds \(P^+\)
into \(M_2(U)\).
If \(bP=0\), then \(b(e_{12}\otimes1_U)=b(e_{22}\otimes1_U)=0\).
These two products recover both columns of \(b\), so \(P^+\) acts faithfully.
Put \(x=x_{(\iota_P\circ j)_*\xi}^{P^+}\) and apply \eqref{fullscalar:push}
to \(p\) and \(f\circ p\). Since \(p\circ j=\id_D\),
functoriality of homomorphism cycles gives
\[
 x_\xi^D[f]=x\,r_P[p][f]
           =x\,r_P[f\circ p]=x_{f_*\xi}^B\InGroup\GK(\C,B).
\]
\end{proof}

\Needspace{20\baselineskip}
\subsection{Classification of the full scalar-source group}
\begin{satz}[Scalar \(K\)-theory for all graded Fréchet \(m\)-algebras]\label{fullscalar:main}
In the presentation on all graded Fréchet \(m\)-algebras, let \(B\) be
any coefficient and \(\bullet\in\{\mathrm{lift},\mathrm{eff}\}\).
Every finite sum of words from \(\C\) to \(B\) through arbitrary
coefficients has a single Fourier representative. Its parameter is
unique up to stable smooth homotopy. The Fourier map and the quotient
map give isomorphisms
\[
  \PP(B)
  \xrightarrow[\ \xi\mapsto x_\xi^B\ ]{\ \cong\ }
  \GK_\bullet(\C,B)
  \xrightarrow[\ \pi_\bullet\ ]{\ \cong\ }
  \overline{\GK}_\bullet(\C,B).
\]
The quotient imposes the coefficient Dirac relations \eqref{dirstab:d}
and scalar completeness \eqref{dirstab:v}. Its scalar-source ideal is zero,
also when either family is imposed separately. For the comparison between
presentations one has
\[
 Q_B:\GKl(\C,B)\xrightarrow{\ \cong\ }\GKe(\C,B),\qquad
 Q_B\bigl(x_\xi^{B,\mathrm{lift}}\bigr)=x_\xi^{B,\mathrm{eff}}
                            \quad\bigl(\xi\in\PP(B)\bigr),
\]
where the superscript records the presentation of the Fourier cycle.
\end{satz}
\begin{proof}
\emph{Existence before passage to the quotient.}
Let \(y=(E,\sigma,T)\) be an admitted cycle with
\([y]\in\GK_\bullet(D,B)\), and let \(\iota_D:D\to D^+\) be the
external unitization inclusion. The normalization \eqref{rightnormal}
gives an involution \(T_0\) and a representation \(\sigma_0\).
Keep \(T_0\) and extend the representation by
\[
   \widehat\sigma(d+\lambda1)=\sigma_0(d)+\lambda I .
\]
The square defect is zero, and the graded commutator at \(d+\lambda1\)
is the old commutator at \(d\). Thus the extension \(\widehat y\) is
admitted and \([y]=[\iota_D][\widehat y]\). For \(\xi\in\PP(D)\),
Proposition~\ref{fullscalar:cov} and \eqref{fullscalar:onestep} at the
unital middle algebra \(D^+\) give
\[
 \begin{aligned}
   x_\xi^D[y]
       &=x_{(\iota_D)_*\xi}^{D^+}[\widehat y]\\
       &=\Bigl[m_{\widehat y}\bigl((\iota_D)_*\xi\bigr)\Bigr]
                       \InGroup\GK_\bullet(\C,B).
 \end{aligned}
\]
Lemma~\ref{fullscalar:nf} puts this scalar cycle into Fourier form.
Starting with \(1_\C=x_{\delta_\C}^\C\), induction gives such a
representative for every word. Direct sums and opposites treat finite
integral sums. This proves surjectivity of the first map.

\noindent\emph{Uniqueness before passage to the quotient.}
The target \(B^+\) is regular. Define
\[
 T_B^\bullet:\GK_\bullet(\C,B)\longrightarrow\PP\bigl(B^+\bigr),\qquad
 T_B^\bullet(w)=\Psi_{B^+}^\bullet\bigl(w[\iota_B]\bigr).
\]
Proposition~\ref{fullscalar:cov} and Theorem~\ref{injective} yield
\[
 T_B^\bullet\bigl(x_\xi^B\bigr)
     =\Psi_{B^+}^\bullet\bigl(x_{(\iota_B)_*\xi}^{B^+}\bigr)
     =(\iota_B)_*\xi .
\]
Applying the left inverse from \eqref{unitparam} recovers the parameter
of any \(w=x_\xi^B\) in \(\GK_\bullet(\C,B)\):
\[
 \xi=d_s\!\left(\Psi_{B^+}^\bullet\bigl(w[\iota_B]\bigr)\right).
\]
Thus the Fourier map is already bijective and \(T_B^\bullet\) is injective.
For regular \(B\) we obtain \(W_B^\bullet=\GK_\bullet(\C,B)\)
with inverse parameter map \(\Psi_B^\bullet\).

\noindent\emph{The additional ideal.}
For each generating difference \(r\) in \eqref{dirstab:d} or
\eqref{dirstab:v}, Proposition~\ref{dirstab:ident} and
Theorem~\ref{scalarcompletenessverified} give \(L_r=0\).
For all words \(a,b\) with \(arb\) from \(\C\) to \(B\),
\[
 T_B^\bullet(arb)=(\iota_B)_*L_b L_r L_a(\delta_\C)=0 .
\]
Injectivity and additivity now give
\[
                \mathcal I_\bullet(\C,B)=0 .
\]
This holds also for either family separately, so \(\pi_\bullet\)
is an isomorphism at scalar source. The comparison \(Q_B\) fixes
the Fourier representative of every parameter and hence corresponds
to the identity of \(\PP(B)\).
\end{proof}

The proof uses no division by two in \(\PP(B)\). In particular the
order-two class of Example~\ref{torsionnew} survives in both quotients.
Whether \eqref{dirstab:v} already holds in \(\GK_\bullet(S,S)\)
remains open.

\clearpage
\appendix
\section{Counterexamples to Chakraborty, Tang and Yao}\label{ctyapp}
We prove that the published article by Chakraborty, Tang and Yao
\cite{cty} is incorrect in claiming that every split-exact, diffotopy
invariant, \(\mathcal K^\infty\)-stable functor satisfies the
Connes--Thom isomorphism of Theorems~1.2 and~4.1.
For the trivial action on \(\C\) in dimension two, the two groups
in the claimed isomorphism can be \(\Z\oplus\Z\) and \(\Z\)
even though the functor satisfies all three hypotheses
(Proposition~\ref{cty:cor}). We also show where the proposed maps fail
to define graded quasihomomorphisms and why the proposed dual Dirac
operator can violate the smooth commutator condition.
All page and result numbers for \cite{cty} refer to the journal
version, article~188 in volume~405 of \emph{Communications in
Mathematical Physics} (2024).

\subsection{From a graded module to a quasihomomorphism}
Let \(\epsilon\) implement the grading of \(\widehat B\) and put
\(P_\pm=(1\pm\epsilon)/2\). Starting with a locally convex Kasparov
module \(\bigl(\widehat B,\varphi,F\bigr)\), the construction at the foot of
\cite[p.~5]{cty} first forms the quadruple
\[
 x=\bigl(P_+\varphi,P_-\varphi,W_F,\widehat B\bigr),\qquad
 W_F=P_+F+P_-F\bigl(2-F^2\bigr)+\epsilon\bigl(1-F^2\bigr).
\]
The resulting pair \(\mathrm{Qh}(x)=(\alpha,\beta)\) is given by
\[
 \alpha(a)=P_+\varphi(a),\qquad
 \beta(a)=W_F^{-1}P_-\varphi(a)W_F .
\]
Section~2.2.1 requires two degree-zero morphisms in the quadruple.
Section~2.2.3 speaks of degree-zero maps in the pair. The paragraph
preceding Proposition~2.2 on p.~6 explicitly extends the construction
to graded algebras.

\begin{prop}[Failure of multiplicativity and of degree preservation]\label{cty:maps}
Let \(B=\widehat B=M_{1|1}(\C)\) with \(\epsilon=E_{11}-E_{22}\)
and \(J=E_{12}+E_{21}\). The following two modules satisfy
\cite[\S\,2.2.2, p.~5]{cty}. Their proposed maps satisfy
\[
 \begin{aligned}
 A=B,\quad\varphi=\id,\quad F=J
   &\quad\Longrightarrow\quad \alpha(E_{12}E_{21})\ne\alpha(E_{12})\alpha(E_{21}),\\
 A=\C,\quad\varphi(\lambda)=\lambda1,\quad F=J/2
   &\quad\Longrightarrow\quad \epsilon\beta(1)\epsilon\ne\beta(1).
 \end{aligned}
\]
\end{prop}
\begin{proof}
Both operators are odd, both representations are even homomorphisms,
and all required defects belong continuously to the finite-dimensional
ideal \(B=\widehat B\). In the first example \(P_+=E_{11}\), whence
\[
 \begin{aligned}
 \alpha(ab)-\alpha(a)\alpha(b)&=P_+\varphi(a)P_-\varphi(b),\\
 \alpha(E_{12}E_{21})&=E_{11},\qquad
 \alpha(E_{12})\alpha(E_{21})=E_{12}\,0=0 .
 \end{aligned}
\]
Thus the first entry of \(x\) already fails the morphism requirement.
Even if one allows arbitrary even linear maps in the pair, the product
on \(D_\alpha=A\oplus B\) following Proposition~2.2 in \cite[p.~6]{cty},
\[
 (a,b)\bigl(a',b'\bigr)=\Bigl(aa',\alpha(a)b'+b\alpha\bigl(a'\bigr)+bb'\Bigr),
\]
fails associativity. Indeed \(W_F=J\) is odd, so both maps are even.
For \(u=(E_{12},0)\), \(v=(E_{21},0)\) and \(w=(0,1_B)\) we have
\[
             (uv)w=(0,E_{11}),\qquad u(vw)=0.
\]
In the second example both compressions are even homomorphisms.
The quadruple therefore satisfies the abstract module conditions.
With \(F=rJ\) and \(d=1-r^2\) one has
\[
 W_F=\begin{pmatrix}d&r\\r\bigl(2-r^2\bigr)&-d\end{pmatrix},
 \qquad W_F^2=I,\qquad
 \beta(1)=W_FP_-W_F .
\]
At \(r=1/2\) direct multiplication gives
\[
 W_F=\begin{pmatrix}3/4&1/2\\7/8&-3/4\end{pmatrix},\qquad W_F^2=1,\qquad
 \beta(1)=\begin{pmatrix}7/16&-3/8\\-21/32&9/16\end{pmatrix}.
\]
The two off-diagonal entries are nonzero. Thus the homomorphism
\(\beta\) sends the even element \(1\) to an inhomogeneous idempotent.
\end{proof}

\noindent\emph{The Bott cycles in \cite[pp.~13--14]{cty}.}
Both obstructions occur in the proposed application. Take \(A=\C\),
\(G=\{1\}\), \(n=2\) and the trivial action. After Fourier transformation
the proposed dual Dirac operator for \(y_2^\infty\) is multiplication by
\(\chi\bigl(c(\xi)\bigr)\), where \(\chi\) is the normalizing function of
\cite[p.~10]{cty}. Choose \(c(e_1)=J\) and the grading implementer
\(\epsilon=E_{11}-E_{22}\). There is \(t_0>0\) with \(\chi(t_0)=1/2\).
Oddness gives
\[
       \chi\bigl(c(t_0e_1)\bigr)=\chi(t_0)J=J/2 .
\]
Evaluation at \(t_0e_1\) preserves the grading and gives exactly the
second matrix above. For the normalizations considered in
Section~\ref{cty:symbolsec}, \(I-F^2\) is Schwartz. In this example
\(\beta(1)-P_+\) is Schwartz as well, since every term of the
difference contains \(I-F^2\). The degree condition still fails.

For the canonical inclusion \(\varphi\) used for \(x_2^\infty\), take
\(a=f\otimes c(e_1)\) with \(0\ne f\in\Sc\bigl(\R^2\bigr)\).
If the inclusion is even as required, then \(a\) is odd and
\[
 \bigl(P_\pm\varphi(a)\bigr)^2=0,\qquad
 P_+\varphi\bigl(a^2\bigr)+P_-\varphi\bigl(a^2\bigr)=\varphi\bigl(f^2\otimes1\bigr)\ne0 .
\]
Thus at least one of the compressions fails to be multiplicative.
These objections concern the construction preceding Proposition~2.2
of \cite{cty}. They leave intact the rules of that proposition for
genuine pairs of degree-zero homomorphisms.

\Needspace{14\baselineskip}
\subsection{The functorial Connes--Thom isomorphism}
Theorem~1.2 of \cite[p.~2]{cty} concerns locally convex algebras.
Its restatement in Theorem~4.1 on pp.~9--10 explicitly includes graded
algebras. The authors mention bivariant \(kk\)-theory on p.~3.
We use the ungraded locally convex \(kk\) of \cite[\S\,15]{cuntzweyl}.

\begin{prop}[Two counterexamples to the functor assertion]\label{cty:cor}
For a graded locally convex algebra \(D\) let \(U(D)\) denote its
underlying algebra and \(D_{\bar 0}\) its even subalgebra. Both functors
\[
 H_U(D)=kk_0\bigl(\C,U(D)\bigr),\qquad
 H_{\rm ev}(D)=kk_0(\C,D_{\bar 0})
\]
are split exact, diffotopy invariant and stable under the smooth
compact operators of \cite[\S\,2.3, p.~7]{cty}. For \(A=\C\),
\(G=\{1\}\) and trivial action put
\[
 L_n=\bigl(\C\widehat\otimes\mathrm{Cl}_n\bigr)\rtimes^\infty_{\id}\R^n
     \ \cong\ \mathrm{Cl}_n\widehat\otimes\Sc(\R^n).
\]
Then
\[
 \begin{aligned}
 H_U(\C)&=\Z, & H_U(L_1)&=0,\\
 H_{\rm ev}(\C)&=\Z, & H_{\rm ev}(L_2)&=\Z\oplus\Z.
 \end{aligned}
\]
\end{prop}
\begin{proof}
Put \(K(D)=kk_0(\C,D)\) on ungraded complete locally convex algebras
with jointly continuous multiplication. We use \(kk\) of
\cite[Definition~15.4]{cuntzweyl} throughout.
For split exactness consider an extension
\[
 0\longrightarrow I\longrightarrow E\xrightarrow{q}D
       \longrightarrow0,\qquad qs=\id_D ,
\]
where \(s\) is a continuous algebra homomorphism, as in
\cite[author's version, Definitions~3--4]{grensing}. After taking the completed projective
tensor product with any \(m\)-algebra \(C\), the topological direct sum
and the algebra section persist. For a test homomorphism
\(\psi:P\to D\otpi C\) from an \(m\)-algebra, the required lift on
the tensor algebra is
\[
 \widehat TP\xrightarrow{\pi_P}P\xrightarrow{\psi}D\otpi C
        \xrightarrow{s\otimes\id_C}E\otpi C .
\]
On elementary tensors this is the prescribed product of the lifted
entries. The extension is therefore admissible in the sense of
\cite[\S\,15]{cuntzweyl}. Since \(\C\) is an \(m\)-algebra,
\cite[Theorem~15.6]{cuntzweyl} applies. In both degrees \(q_*s_*=\id\),
so both boundary maps vanish and the six-term sequence splits.

Diffotopy invariance follows from the definition by diffotopy classes.
For stability choose a real Hermite basis. The algebra of Schwartz
kernels in \cite[p.~7]{cty} becomes the algebra \(\mathcal K^\infty\)
of rapidly decreasing matrices. The targets in
\cite[Definition~15.4]{cuntzweyl} already have a smooth compact factor,
and the corner
\[
     \mathcal K^\infty\longrightarrow
     \mathcal K^\infty\otpi\mathcal K^\infty,\qquad
     k\longmapsto e_{00}\otimes k
\]
is diffotopic to an isomorphism by \cite[\S\,2.2]{cuntzweyl}.

Both \(T=U\) and \(T(D)=D_{\bar0}\) preserve graded split extensions.
An even section restricts to a section on the even subalgebras.
The grading on the smooth cylinder acts pointwise and commutes with
differentiation and endpoint evaluation. Thus both operations preserve
diffotopies. Finally the grading on \(\mathcal K^\infty\) is trivial
and \(D_{\bar0}\) is complemented by \((1+\gamma_D)/2\). Hence
\[
 T\bigl(\mathcal K^\infty\otpi D\bigr)\cong\mathcal K^\infty\otpi T(D).
\]
This proves all three hypotheses for both composites \(K\circ T\).

Fourier transformation gives the displayed identification of \(L_n\)
with pointwise multiplication and trivial grading on the Schwartz
factor. In the canonical Clifford grading,
\[
 U(\mathrm{Cl}_1)\cong\C\oplus\C,\qquad
 \mathrm{Cl}_2\cong M_{1|1}(\C),\qquad
 (\mathrm{Cl}_2)_{\bar 0}\cong\C\oplus\C .
\]
Thus, writing \(X_j=K\Bigl(\Sc\bigl(\R^j\bigr)\Bigr)\), split exactness gives
\[
 H_U(L_1)=X_1\oplus X_1,\qquad
 H_{\rm ev}(L_2)=X_2\oplus X_2 .
\]
Already \(X\oplus X\cong\Z\) is impossible for any abelian group
\(X\). Modulo \(2\) it would give two copies of \(X/2X\) of total
dimension one over \(\mathbb F_2\).

For the exact values, pullback by \(t\mapsto\tan\bigl(\pi(t-1/2)\bigr)\)
identifies \(\Sc(\R)\) with the smooth suspension \(\C(0,1)\) of
functions flat at both endpoints, including order zero. The chain
rule converts rapid decay into flatness. Conversely Taylor estimates
at both endpoints give all Schwartz bounds after the inverse change
of variable. Applying this in each coordinate and using
\cite[Definition~15.4 and Theorem~15.5]{cuntzweyl} gives
\[
 X_j=kk_{-j}(\C,\C),\qquad
 K(\C)=\Z,\quad X_1=0,\quad X_2=\Z .\qedhere
\]
\end{proof}

The first example applies to the ungraded reading of Theorem~1.2.
Both contradict Theorem~4.1 and Corollary~4.11 of \cite{cty} in
the graded category. The second uses an even dimension.

\noindent\emph{The target of the proposed inverse in Theorem~4.10.}
For \(G=\{1\}\), the target announced for the Dirac element on
p.~10 of \cite{cty} is \(A^\infty\otpi\mathcal K^\infty\).
After Takesaki--Takai duality the target displayed on p.~14 is
\[
        A^\infty\otpi\mathrm{Cl}_{2n}\otpi\mathcal K^\infty .
\]
At \(A=\C,\ n=2\) the even part of \(\mathrm{Cl}_4\) is
\(M_2(\C)\oplus M_2(\C)\). By matrix stability and split exactness,
\[
 H_{\rm ev}\bigl(\mathrm{Cl}_4\otpi\mathcal K^\infty\bigr)=\Z\oplus\Z,
 \qquad H_{\rm ev}(\mathcal K^\infty)=\Z .
\]
Thus the stability required in \cite[\S\,2.3]{cty} does not justify
the target identification needed to compose the proposed inverses.
For instance the even corner \(\C\to M_{1|1}(\C)\) induces
\(m\mapsto(m,0)\) on \(H_{\rm ev}\). The proposed maps in
Theorem~4.10 cannot implement the asserted isomorphism in this generality.

\Needspace{13\baselineskip}
\subsection{The symbol and the smooth crossed product}\label{cty:symbolsec}
For the symbol of \cite[\S\,4.1, pp.~10--11]{cty} put
\[
 \sigma(\xi)=\chi\bigl(c(\xi)\bigr),\qquad
 \Sigma(\xi)=1\otimes\sigma(\xi),\qquad
 X_\alpha^\infty=\int_{\R^n}\widehat\Sigma(x)V_x\,dx .
\]
Here \(c\) is Clifford multiplication, \(V_x\) is the canonical
crossed product unitary and \(\chi\) is the odd normalizing function
of that section. It is independent of the cutoff in
Section~\ref{fourierdata}. Write \(e_1,e_2\) for the standard basis of
\(\R^2\). We use the scalar Fourier convention
\(\chi(r)=\int\widehat\chi(s)e^{isr}\,ds\) of \cite[p.~10]{cty},
with distributional interpretation when needed.

To meet also the extra Fourier restrictions on \(\chi\), choose a
nonzero real, even, nonnegative \(\eta\in C_c^\infty(\R)\). Put
\[
 \psi=\mathcal F^{-1}\eta,\qquad
 \chi(t)=
 \frac{\displaystyle\int_0^t\psi(u)^2\,du}
      {\displaystyle\int_0^\infty\psi(u)^2\,du}.
\]
This function is smooth and odd, takes values in \([-1,1]\), is
positive for \(t>0\) since \(\psi(0)>0\), and tends to \(\pm1\) at
the respective ends. Since \(is\widehat\chi(s)=\widehat{\chi'}(s)\)
is a constant multiple of \(\eta*\eta\), it is smooth with compact
support, and \(\widehat\chi\) itself has compact support as a
distribution. These Fourier conditions and the limits imply
\(\chi'\in\Sc(\R)\) and \(1-\chi^2\in\Sc(\R)\). The following
calculation works for every normalizing function with these properties.

\begin{prop}[Counterexamples to Lemmas 4.2 and 4.5 and Proposition 4.8]\label{cty:symbol}
Let \(n=2\), \(G=\{1\}\), \(A=M_2(\C)\) with trivial grading, and
\(B=A\otimes\mathrm{Cl}_2\). Set
\[
 U_x=\diag\bigl(e^{2\pi i x_2},1\bigr),\qquad
 \alpha_x=\operatorname{Ad} U_x,\qquad a=E_{12}\in A^\infty .
\]
Extend \(\alpha\) trivially on the Clifford factor. Then
\[
 \partial_{\xi_2}\Sigma\notin\Sc\bigl(\R^2,B\bigr),\qquad
 [a,X_\alpha^\infty]\notin B^\infty\rtimes^\infty_\alpha\R^2 .
\]
\end{prop}
\begin{proof}
As \(c(\xi)^2=|\xi|^2\,1\), odd functional calculus gives
\[
 \sigma(\xi)=\frac{\chi\bigl(|\xi|\bigr)}{|\xi|}\,c(\xi)\quad(\xi\ne0).
\]
The quotient \(\chi(r)/r\) is smooth in \(r^2\) at zero. At infinity
\(\sigma\) differs from \(c(\xi)/|\xi|\) by a rapidly decreasing term
with all derivatives. Thus it is an order-zero symbol as in
\cite[Appendix~B]{cty}. Writing \(r=|\xi|>0\) and \(c_j=c\bigl(e_j\bigr)\), we get
\[
 \partial_j\sigma(\xi)
   =\frac{\chi(r)}r c_j+
   \left(\frac{\chi'(r)}{r^2}-\frac{\chi(r)}{r^3}\right)\xi_j c(\xi).
\]
At \(\xi=te_1\), \(t>0\), the second term vanishes for \(j=2\). Hence
\[
 t\,\partial_{\xi_2}\Sigma(te_1)=1\otimes\chi(t)c(e_2)
     \ \longrightarrow\ 1\otimes c(e_2)\ne0
       \qquad(t\to+\infty).
\]
This contradicts Lemma~4.2 on p.~11 even with the extra Fourier
support condition on \(\chi\).

\noindent\emph{The estimate in \cite[Appendix~C]{cty}.}
Let \(h(y)=\sin(y)/y,\ h(0)=1\) in this calculation. The middle of
the three integrals below Lemma~C.3 on p.~26 has a factor \(s^2\)
where the first display on that page gives \(s\).
For \(j=2,\ \xi=te_1\), the other two terms vanish. The printed
middle term vanishes as well, since \(s^2\widehat\chi(s)h(st)\)
is odd. With the corrected factor one recovers precisely the
nonzero term computed above. Indeed put
\(\kappa(s)=is\widehat\chi(s)\in C_c^\infty(\R)\). Evenness of
\(\chi'\) gives, for \(r>0\),
\[
 \begin{aligned}
 \int_\R\kappa(s)h(sr)\,ds
 &=\int_0^1\!\!\int_\R\kappa(s)\cos(usr)\,ds\,du\\
 &=\int_0^1\chi'(ur)\,du=\frac{\chi(r)}{r}.
 \end{aligned}
\]
The bound in (C.1) is therefore false. The weight \(r^2\) gives
\(r\chi(r)\sim r\). Even for a derivative of positive order, taking
\(\partial_{\xi_1}\) at \(\xi=re_1\) gives
\[
             r^3\left(\frac{\chi(r)}r\right)'
                    =r^2\chi'(r)-r\chi(r)\sim-r .
\]
The first equality after (C.2) on p.~27 misses \(\ell\) derivatives.
The chain rule gives
\[
  \frac{d^\ell}{ds^\ell}\bigl(h^{(k)}(sr)\bigr)
           =r^\ell h^{(k+\ell)}(sr).
\]
Thus the integration by parts in (C.3) does not give the claimed bound.

\noindent\emph{The commutator.}
The action is smooth and
isometric, so \(A^\infty=A\) and \(B^\infty=B\). Identify \(U_x\)
with \(U_x\otimes1\). In the crossed product we use
\(e(s)=e^{2\pi i s}\) as on p.~7 of \cite{cty}. The sign in the
transform of \(\Sigma\) on p.~11 fixes the inverse Fourier convention.
The algebra isomorphism
\[
 \begin{aligned}
 T\colon B^\infty\rtimes^\infty_\alpha\R^2
       &\longrightarrow\Sc\bigl(\R^2,B\bigr),\\
 (Tf)(\xi)&=\int_{\R^2}f(x)U_x\,e(x\cdot\xi)\,dx
 \end{aligned}
\]
takes twisted convolution to pointwise multiplication. Indeed
\(\alpha_y\bigl(f(x-y)\bigr)U_x=U_y f(x-y)U_{x-y}\).
Right multiplication by \(U_x\) and by \(U_x^*\) preserves Schwartz
functions since all derivatives of these matrices are bounded.

At fixed \(\xi\), the integrated covariant representation
\(b\mapsto b,\ V_x\mapsto e(x\cdot\xi)U_x\) is \(\ev_\xi T\).
Removing the inner action likewise identifies the \(C^*\)-crossed
product with \(C_0\bigl(\R^2,B\bigr)\). To compute the multiplier, first replace
\(\sigma(\xi)\) by \(e^{-\varepsilon|\xi|^2/2}\sigma(\xi)\), as in
\cite[Remark~4.4]{cty}. For \(\varepsilon>0\) ordinary Fourier
inversion applies. The resulting matrix multipliers are uniformly
bounded and converge uniformly on compact sets, hence strictly in
\(M\Bigl(C_0\bigl(\R^2,B\bigr)\Bigr)\). On Schwartz test functions this is also the
distributional Fourier limit. As \(a\) acts by the constant matrix
\(E_{12}\otimes1\), we obtain
\[
 \begin{aligned}
 X_\alpha^\infty&\longmapsto
    \begin{pmatrix}\sigma(\xi+e_2)&0\\0&\sigma(\xi)\end{pmatrix},\\[2pt]
 [a,X_\alpha^\infty]&\longmapsto
    \begin{pmatrix}0&\sigma(\xi)-\sigma(\xi+e_2)\\0&0\end{pmatrix}.
 \end{aligned}
\]
The continuous functional \(z\mapsto\tfrac12\operatorname{tr}(c_2z)\)
on \(\mathrm{Cl}_2=M_2(\C)\) extracts the \(c_2\)-coefficient.
At \(\xi=te_1\) it gives on the upper right entry
\[
       -\frac{\chi\bigl(\sqrt{t^2+1}\bigr)}{\sqrt{t^2+1}}
            \ \sim\ -\frac1t\qquad(t\to+\infty).
\]
The seminorm with weight \(1+|\xi|^2\) is infinite, contradicting
Lemma~4.5 on pp.~11--12. On the other hand, the derivative estimate
above gives \(\sigma(\xi)-\sigma(\xi+e_2)=O\bigl(|\xi|^{-1}\bigr)\) at infinity.
The commutator therefore belongs to the \(C^*\)-crossed product.
The square defect is even Schwartz since \(1-\chi^2\) is Schwartz.
For \(G=\{1\}\) the multiplier in Proposition~4.8 on p.~13 is
\(X_\alpha^\infty\) itself. Since \(a\) is even, the same computation
violates the graded commutator condition of \cite[\S\,2.2.2]{cty}.
Adding an element of the smooth crossed product to \(X_\alpha^\infty\)
cannot remove the obstruction, since \(a\) multiplies that algebra on
both sides.
\end{proof}

\Needspace{13\baselineskip}
\subsection{An ungraded counterexample in even dimension}
The functor \(H_U\) of Proposition~\ref{cty:cor} also contradicts the
general assertion in dimension two if the finite group acts by a
reflection. The orthogonal representation below satisfies
\cite[(1.1), p.~1]{cty}. No orientation condition occurs there.

\begin{beispiel}[Reflection in a line]\label{cty:reflection}
Let \(A=\C\) with trivial actions and let \(G=\{1,g\}\) act on
\(\R^2\) by \(g(x,y)=(-x,y)\). Give \(\mathrm{Cl}_2\) the induced
action and \(L_2=\mathrm{Cl}_2\otpi\Sc\bigl(\R^2\bigr)\) the diagonal action.
Then the groups in \cite[Theorem~1.2]{cty} are
\[
       H_U(L_2\rtimes G)=0,\qquad H_U\bigl(\C[G]\bigr)=\Z\oplus\Z .
\]
\end{beispiel}
\begin{proof}
Put \(K(D)=kk_0(\C,D)\) as before. The right-hand group follows from
\(\C[G]\cong\C\oplus\C\). Write \(c_j=c\bigl(e_j\bigr)\).
On the ungraded algebra \(\mathrm{Cl}_2=M_2(\C)\) the action of \(g\)
is conjugation by
\(c_2\), since \(c_2^2=1\) and \(c_2c_1c_2=-c_1\). Sending the group
multiplier to \(c_2\otimes g\) gives an ungraded isomorphism
\[
 U(L_2\rtimes G)\cong M_2(\C)\otimes\Bigl(\Sc\bigl(\R^2\bigr)\rtimes G\Bigr).
\]
By matrix stability it suffices to compute \(K\Bigl(\Sc\bigl(\R^2\bigr)\rtimes G\Bigr)\).

Let \(D\) be the closed subalgebra of \(\Sc\bigl(\R^2\bigr)\) defined by
\[
             \partial_x^j f(0,y)=0\qquad (j\ge1).
\]
Choose a smooth odd function \(h\) vanishing near zero with \(h(x)=x\)
for \(|x|\ge1\). Pullback in the first variable by
\(x\mapsto(1-t)x+t h(x)\) preserves \(D\) and at \(t=1\) maps
\(\Sc\bigl(\R^2\bigr)\) into \(D\). The chain rule on \(|x|\le1\) and the
identity outside control all Schwartz seminorms, also after
differentiation in \(t\). Flattening the parameter at its endpoints
gives an equivariant diffotopy equivalence. It extends coefficientwise
to the finite crossed product.

Put \(Y=\Sc(\R)\) in the variable \(y\). Restriction to the fixed line
gives an extension
\[
 0\longrightarrow J\longrightarrow D\rtimes G
 \longrightarrow Y\otimes\C[G]\longrightarrow0.
\]
Multiplication by an even smooth compactly supported cutoff in \(x\)
equal to one near zero gives a continuous linear section.
These are \(m\)-algebras. One may sum the weighted supremum seminorms
of derivatives up to each order with factors \(1/\alpha!\), using
reflection-invariant weights at least one, and then sum over \(G\).
Leibniz' rule gives submultiplicativity. Thus
\cite[Lemma~15.3 and Theorem~15.6]{cuntzweyl} apply to this linearly
split extension. Since \(K(Y)=0\), we have a surjection
\[
                   K(J)\longrightarrow K(D\rtimes G).
\]

In the kernel the functions vanish to all orders on the fixed line.
On each open half-plane the change of variables
\(u=2\arctan|x|/\pi\) gives a copy of the smooth suspension
\(I=Y(0,1)\). Flatness at zero and rapid decay at infinity are exactly
the two flat endpoint conditions, by the Taylor estimates used in
Proposition~\ref{cty:cor}, now with the seminorms of \(Y\).
Reflection interchanges the copies, so
\[
                  J\cong(I\oplus I)\rtimes G\cong M_2(I).
\]
The map \(F\mapsto F(u,y)(1+g)/2\) corresponds to the matrix with
all four entries \(F/2\). It is a rank-one corner and induces an
isomorphism on \(K\). Its composite with \(J\hookrightarrow D\rtimes G\)
factors through the cone
\[
 Y[0,1)=\Bigl\{F\in C^\infty\bigl([0,1],Y\bigr):
       F^{(k)}(0)=0\ (k\ge1),\ F^{(k)}(1)=0\ (k\ge0)\Bigr\}.
\]
Indeed the same even extension in \(x\), multiplied by \((1+g)/2\),
is a continuous algebra homomorphism on this cone. To contract it,
choose smooth \(p:[0,1]\to[0,1]\) equal to zero near zero and one near
one. Pullback successively by
\[
            u\longmapsto(1-t)u+t p(u),\qquad
            u\longmapsto(1-t)p(u)+t
\]
preserves the two endpoint conditions and joins the identity to the
zero map after flattening the path parameter. Hence the surjection
above is zero. This proves the assertion.
\end{proof}

\noindent\textit{Scope.}
The proof of Corollary~4.12 in \cite[p.~16]{cty} invokes Lemma~2.5
and Theorem~4.1. The three properties in Lemma~2.5 alone cannot
justify this inference. The counterexamples above do not disprove
the isomorphism for graded periodic cyclic homology in Theorem~1.1
or the deformation invariance asserted in Theorem~1.3.

\clearpage
\phantomsection
\end{document}